\documentclass[11pt]{extarticle}
\def\version{30 December 2026}

\nonstopmode

\usepackage{eufrak}

\makeatletter
\newcommand{\Span}{\mathop{\mathrm{Span}}}

\newcommand{\pushright}[1]{\ifmeasuring@#1\else\omit\hfill$\displaystyle{#1}$\fi\ignorespaces}
\newcommand{\pushleft}[1]{\ifmeasuring@#1\else\omit$\displaystyle{#1}$\hfill\fi\ignorespaces}

\renewcommand{\pushright}{\qquad\qquad }
\newcommand{\sotimes}{{\scriptstyle\otimes}}
\newcommand{\bpp}{f}

\newcommand{\lanle}{\bm{(\!\!\!(}}
\newcommand{\ranle}{\bm{)\!\!\!)}}
\newcommand{\Lanle}{\bm{\Big(\!\!\!\!\Big(}}
\newcommand{\Ranle}{\bm{\Big)\!\!\!\!\Big)}}
\makeatother

\usepackage{comment}

\usepackage[normalem]{ulem}
\newcommand{\msout}[1]{\mbox{\sout{$#1$}}}
\usepackage{cancel}

\newcommand{\ac}[1]{\noindent\textcolor{red}
{{\rm [\![}\mbox{\sc{AC}$\blacktriangleright\!\!\blacktriangleright$}: {#1}{\rm ]\!]}}}
\newcommand{\ak}[1]{\noindent\textcolor{MyDarkGreen}
{{\rm [\![}\mbox{\sc{AC}$\blacktriangleright\!\!\blacktriangleright$}: {#1}{\rm ]\!]}}}
\newcommand{\mm}[1]{\noindent\textcolor{magenta}
{{\rm [\![}\mbox{\sc{MM}$\blacktriangleright\!\!\blacktriangleright$}: {#1}{\rm ]\!]}}}

\newcommand{\nb}[1]{\noindent\textcolor{blue}
{{\rm [\![}\mbox{\sc{NB}}: {#1}{\rm ]\!]}}}

\newcommand{\scrB}{\mathscr{B}}
\newcommand{\scrC}{\mathscr{C}}

\newcommand{\bfD}{\mathbf{D}}
\newcommand{\bfJ}{\mathbf{J}}
\newcommand{\bfL}{\mathbf{L}}
\newcommand{\bfS}{\mathbf{S}}

\newcommand{\eubD}{\mathbf{D}}

\newcommand{\eubR}{\eub{R}}

\newcommand{\eubQ}{\eub{Q}}
\newcommand{\eurQ}{\eur{Q}}

\newcommand{\e}{\bm{e}}

\newcommand{\End}{\mathop{\mathrm{End}}}
\newcommand{\ch}{\mathop{\mathrm{ch}}\nolimits}
\newcommand{\sh}{\mathop{\mathrm{sh}}\nolimits}

\providecommand{\dx}{\,\mathrm{d}x}
\providecommand{\dy}{\,\mathrm{d}y}

\newcommand{\bfE}{\mathbf{E}}
\newcommand{\bfF}{\mathbf{F}}
\DeclareMathSymbol{\varOmega}{\mathord}{letters}{"0A}
\newcommand{\calB}{\mathcal{B}}
\newcommand{\calC}{\mathcal{C}}
\newcommand{\hatA}{\hat{A}}
\providecommand{\longhookrightarrow}{\lhook\joinrel\longrightarrow}
\newcommand{\shortto}[1][3pt]{\mathrel{%
  \hbox{\hskip 1pt\rule[\dimexpr\fontdimen22\textfont2-.2pt\relax]{#1}{.4pt}}%
  \mkern-6mu\hbox{\usefont{U}{lasy}{m}{n}\symbol{41}}}}
\newcommand{\doma}{\dom(\hatA)}

\newcommand{\Range}{\mathfrak{R}}
\newcommand{\ran}{\mathfrak{R}}
\newcommand{\posthat}{\!\widehat{\phantom{h}}}

\usepackage{color}

\definecolor{MyDarkBlue}{rgb}{0,0.08,0.45}
\definecolor{MyDarkGreen}{rgb}{0,0.45,0.0}
\usepackage[backref=none]{hyperref}
\hypersetup{pdfborder={0 0 0},
  colorlinks,
  urlcolor={MyDarkBlue},
  linkcolor={MyDarkBlue},
  citecolor={MyDarkBlue},
  breaklinks=true}
\usepackage{doi}
\providecommand{\eprint}[1]{}
\renewcommand{\eprint}[1]{arXiv:\href{http://arxiv.org/abs/#1}{#1}}

\usepackage{latexsym}
\usepackage{bm}
\usepackage{upgreek}

\usepackage{mathrsfs}
\usepackage{times}
\usepackage{amsmath}
\usepackage{amsthm}
\usepackage{amssymb}
\usepackage[final]{graphicx}

\newcommand{\jj}{\mathrm{i}}
\providecommand{\itref}[1]{{\it (\ref{#1})}}

\DeclareOldFontCommand{\brianup}{\upshape}{\mathrm}

\DeclareSymbolFont{EUR}{U}{eur}{m}{n}
\SetSymbolFont{EUR}{bold}{U}{eur}{b}{n}
\DeclareSymbolFontAlphabet{\eur}{EUR}

\DeclareSymbolFont{EUB}{U}{eur}{b}{n}
\SetSymbolFont{EUB}{bold}{U}{eur}{b}{n}
\DeclareSymbolFontAlphabet{\eub}{EUB}

\DeclareSymbolFont{AMSb}{U}{msb}{m}{n}
\DeclareSymbolFontAlphabet{\mathbb}{AMSb}

\newcommand{\calA}{\mathcal{A}}

\newcommand{\calL}{\mathcal{L}}
\newcommand{\calV}{\mathcal{V}}
\newcommand{\calW}{\mathcal{W}}

\newcommand{\notyet}[1]{{}}

\newcommand{\dom}{\mathfrak{D}}
\renewcommand{\ker}{\mathop{\mathbf{ker}}}

\newcommand{\rank}{\mathop{\rm rank}}

\newcommand{\supp}{\mathop{\rm supp}}

\newcommand{\p}{\partial}

\newcommand{\at}[1]{\vert\sb{\sb{#1}}}

\def\R{\mathbb{R}}
\newcommand{\C}{\mathbb{C}}
\newcommand{\N}{\mathbb{N}}
\newcommand{\Abs}[1]{\left\vert#1\right\vert}
\newcommand{\abs}[1]{\vert #1 \vert}
\newcommand{\Norm}[1]{\left\Vert #1 \right\Vert}
\newcommand{\norm}[1]{\Vert #1 \Vert}

\newcommand{\sothat}{{\rm ;}\ }

\newcommand{\unity}{\textrm{{\usefont{U}{fplmbb}{m}{n}1}}}

\DeclareMathSymbol{\varGamma}{\mathord}{letters}{"00}
\DeclareMathSymbol{\varDelta}{\mathord}{letters}{"01}
\DeclareMathSymbol{\varTheta}{\mathord}{letters}{"02}
\DeclareMathSymbol{\varLambda}{\mathord}{letters}{"03}
\DeclareMathSymbol{\varXi}{\mathord}{letters}{"04}
\DeclareMathSymbol{\varPi}{\mathord}{letters}{"05}
\DeclareMathSymbol{\varSigma}{\mathord}{letters}{"06}
\DeclareMathSymbol{\varUpsilon}{\mathord}{letters}{"07}
\DeclareMathSymbol{\varPhi}{\mathord}{letters}{"08}
\DeclareMathSymbol{\varPsi}{\mathord}{letters}{"09}
\DeclareMathSymbol{\varOmega}{\mathord}{letters}{"0A}

\theoremstyle{plain}
\newtheorem{theorem}{Theorem}[section]
\newtheorem{lemma}[theorem]{Lemma}

\newtheorem{proposition}[theorem]{Proposition}

\theoremstyle{definition}
\newtheorem{definition}[theorem]{Definition}
\newtheorem{assumption}[theorem]{Assumption}

\theoremstyle{remark}
\newtheorem{remark}[theorem]{Remark}
\newtheorem{example}[theorem]{Example}

\usepackage{xpatch}
\makeatletter
\AtBeginDocument{\xpatchcmd{\@thm}{\thm@headpunct{.}}{\thm@headpunct{}}{}{}}
\makeatother

\renewcommand{\theequation}{\thesection.\arabic{equation}}

\makeatletter\@addtoreset{equation}{section}
\makeatletter\@addtoreset{theorem}{section}
\makeatother

\renewcommand{\Re}{\mathop{\rm{R\hskip -1pt e}}\nolimits}
\renewcommand{\Im}{\mathop{\rm{I\hskip -1pt m}}\nolimits}

\newcommand{\bfR}{\mathbf{R}}
\newcommand{\bfX}{\mathbf{X}}
\newcommand{\bfY}{\mathbf{Y}}

\newcommand{\bfW}{\mathbf{W}}

\usepackage{epigraph}

\begin{document}
\renewcommand{\theequation}{\thesection.\arabic{equation}}
\newcommand{\sect}[1]{\setcounter{equation}{0}\section{#1}}

\title{On the point spectrum and virtual levels of the linearization
at solitary waves in the Gross--Neveu model}

\author{
{\sc Nabile Boussa{\"\i}d}
\\
{\small\it
Universit\'e Marie et Louis Pasteur, CNRS, Institut UTINAM,
\'{e}quipe de physique th\'{e}orique}
\\
{\small\it
F-25000 Besan\c{c}on, France
}
\\~\\
{\sc Andrew Comech}
\\
{\small\it
Mathematics Department,
Texas A\&M University, College Station, TX 77843-3368, USA}
\\~\\
{\sc Jonas L\"uhrmann}
\\
{\small\it
Department of Mathematics and Computer Science, University of Cologne, Cologne, Germany
}
\\~\\
{\sc Michael McNulty}
\\
{\small\it
Department of Mathematics and Computer Science, University of Cologne, Cologne, Germany
}
\\~\\
}

\date{\version}

\maketitle

\begin{abstract}
We consider the one-dimensional nonlinear Dirac equation with cubic self-interaction of scalar type, known as the massive Gross--Neveu model. We investigate the spectral properties of the operator obtained by linearizing about weakly relativistic (that is, small amplitude) solitary waves of the form $e^{-\jj\omega t} \phi(x,\omega)$, $\omega\in(\omega_0,m)$, where
$\omega_0\in(0,m)$
is sufficiently close to $m$.
We establish that the linearized operator has no isolated or embedded eigenvalues except for the zero eigenvalue as well as additional symmetry-induced eigenvalues $\pm 2\omega \jj$ and no non-$L^2$ virtual levels.
The argument is based on considering the operator of linearization at Gross--Neveu solitary waves as a perturbation of the linearization of the 1D focusing cubic nonlinear Schr\"odinger equation at its solitary waves. While the linearization corresponding to NLS is known to have non-$L^2$ virtual levels at the thresholds of the essential spectrum, we show that the linearization operator of Gross--Neveu at weakly relativistic solitary waves has no such virtual levels and satisfies the limiting absorption principle everywhere at the essential spectrum except at the embedded eigenvalues $\pm 2\omega\jj$ induced by the $\mathbf{SU}(1,1)$ symmetry of the Gross--Neveu model. For the proof, we develop a non-selfadjoint version of the Rayleigh--Schr\"odinger perturbation theory and apply it to the operator obtained by the Schur reduction from the linearization operator around Gross--Neveu solitary waves.
\end{abstract}

\section{Introduction} \label{sect-introduction}

We consider the massive Gross--Neveu model with cubic self-interaction of scalar type
\begin{equation}\label{gn}
\jj\p\sb{t}\psi
=D_m\psi-(\psi^*\sigma_3\psi)\sigma_3\psi,
\quad
\psi(t,x)\in\C^2,
\ \ x\in\R,
\end{equation}
where $D_m := \jj\sigma_2\p_x+\sigma_3 m$, $m>0$, is the Dirac operator.
We recall that the Pauli matrices are given by
\[
\sigma_1=\begin{bmatrix}0&1\\1&0\end{bmatrix},
\qquad
\sigma_2=\begin{bmatrix}0&-\jj\\\jj&0\end{bmatrix},
\qquad
\sigma_3=\begin{bmatrix}1&0\\0&-1\end{bmatrix},
\]
and that the Dirac conjugate of $\psi\in\C^2$ is denoted by $\bar\psi=\psi^*\sigma_3$, with $\psi^*$ the Hermitian conjugate of $\psi$.
The massive Gross--Neveu model \eqref{gn} admits explicit solitary wave solutions $e^{-i\omega t} \phi(x,\omega)$ for $\omega \in (0,m)$ with $
\phi(x,\omega)
=
\begin{bmatrix}
v(x,\omega)
\\
u(x,\omega)
\end{bmatrix}\in\mathbb R^2,
$
$\epsilon=\sqrt{m^2-\omega^2}$,
and 
\begin{align}\label{nld-sw}
v(x,\omega)
=\frac{\sqrt{2(m-\omega)}}
{
\big(1-\frac{\epsilon^2}{(m+\omega)^2}
\tanh^2(\epsilon x)\big)
\cosh(\epsilon x)},
\qquad
u(x,\omega)
=\frac{
\frac{\epsilon}{m+\omega}
\sqrt{2(m-\omega)}
\tanh(\epsilon x)
}
{
\big(1-\frac{\epsilon^2}{(m+\omega)^2}
\tanh^2(\epsilon x)\big)
\cosh(\epsilon x)}.
\end{align}
See for instance \cite[Section IX.5.3]{boussaid2019nonlinear}.
For notational convenience, we will often drop the $\omega$-dependence of $\phi,v,$ and $u$.

In this article, we study the linearization of \eqref{gn} about the solitary wave $e^{-i\omega t} \phi(x,\omega)$. Substituting
$$
    \psi(t,x)=e^{-\jj\omega t}\big(\phi(x,\omega)+\rho(t,x)\big)
$$
into \eqref{gn} and retaining terms linear in $\rho$ yields 
\begin{equation} \label{linear evolution equation}
    \jj\partial_t\rho=\big(D_m-\omega-(\bar\phi\phi)\sigma_3\big)\rho-2\Re(\bar\phi\rho)\sigma_3\phi. 
\end{equation}
The operator on the right-hand side of \eqref{linear evolution equation} is real-linear but not complex-linear, owing to the term $\operatorname{Re}(\bar\phi\rho)$.
To study its spectrum in the usual complex-linear framework, we first rewrite the equation as a real system and then complexify the resulting operator.
Separating real and imaginary parts gives the system
\begin{equation}
    \partial_t\boldsymbol{\rho}
        = \bfJ\mathbf{L}(\omega)\boldsymbol{\rho},
    \qquad
    \boldsymbol{\rho}(t,x) = \begin{bmatrix} \Re\rho(t,x) \\ \Im\rho(t,x) \end{bmatrix} \in \mathbb{R}^4.
\end{equation}
For spectral analysis, we consider the complex-linear extension of this operator, denoted by the same symbol, on
$L^2(\mathbb{R},\mathbb{C}^4)$, with domain $\dom(\bfJ\bfL(\omega)) = \dom(\bfL(\omega)) = H^1(\R,\C^4)$,
where $\mathbf{L}(\omega)$ is defined by
\begin{equation} \label{def-L}
\bfL(\omega)
:=
\bfD_x
+\big(m-\bar\phi\phi\big)\Sigma_3
-
2(\Phi^*\Sigma_3\,\cdot\,)
\Sigma_3\Phi
-\omega.
\end{equation}
Here, the solitary wave profile is represented by
\begin{equation}
\label{nld-lin-sw}
\Phi(x,\omega)
= \begin{bmatrix} \phi(x,\omega) \\ 0 \end{bmatrix}
= \begin{bmatrix}
v(x,\omega)\\u(x,\omega)
\\ 0\\0 \end{bmatrix}
\in\R^4,
\end{equation}
satisfying the relation
\begin{equation} \label{nld-stationary}
\omega\Phi
=\bfD_x\Phi
+(m-\bar\phi\phi)\Sigma_3\Phi \quad \text{with} \quad \bfD_x=\jj\Sigma_2\p_x.
\end{equation}
Moreover, we use the notation 
\begin{equation} \label{def-jd}
\bfJ=
\begin{bmatrix}0&I_2
\\-I_2&0
\end{bmatrix},
\qquad
\Sigma_j=I_2\otimes\sigma_j
=\begin{bmatrix}
\sigma_j&0\\0&\sigma_j
\end{bmatrix}
,
\qquad
1\le j \le 3.
\end{equation}
In particular, we note that the zero eigenvalue of $\bfJ\bfL(\omega)$ is due to translation invariance and $\mathbf{U}(1)$-invariance of \eqref{gn}.
The absence of higher-order Jordan blocks corresponding to zero eigenvalue was proved in \cite{berkolaiko2015vakhitov}. Moreover, $\pm 2\omega\jj$ are also eigenvalues due to the internal $\mathbf{SU}(1,1)$ symmetry of the model; see \cite{boussaid2018spectral}.

\medskip 

The three-dimensional nonlinear Dirac equation (NLD) with cubic self-interaction of scalar type was introduced in
\cite{PhysRevD.1.2766}. The one-dimensional version with the same cubic
nonlinearity was first considered in \cite{PhysRevD.10.3235,PhysRevD.12.3880}. Numerical evidence for the stability of solitary waves goes back
to the dynamical simulations in \cite{alvarez1981interaction,alvarez1983numerical,lakoba2018numerical}. 
More detailed numerical investigations of the spectrum of the linearization operator, based on the Evans
function technique, were carried out in \cite{berkolaiko2012spectral} and indicated spectral
stability, that is, the absence of exponentially growing modes for the linearized
equation.

To date, a rigorous analytic proof of
the absence
of eigenvalues
(except zero and $\pm 2\omega\jj$)
and virtual levels
for the massive Gross--Neveu model with cubic nonlinearity, even for weakly relativistic solitary waves, i.e., when $\omega$ is close to $m$, has remained open.
The virtual levels are defined
in the sense of
\cite{virtual-levels-review,virtual-levels};
see Definition~\ref{def-virtual} below.
Informally, these are the points
from which an arbitrarily small relatively compact
perturbation can produce an eigenvalue.
These points are also
referred to as
\emph{embedded resonances}
in
\cite{marzuola2008strichartz,metcalfe2020local, tataru2015decay}.
We point out that another common name
for a virtual level is 
\emph{a threshold resonance}.
This terminology could be misleading,
though, since in general
the eigenvalues
can emerge from
a point 
of the essential spectrum
which is not necessarily a
\emph{threshold} (in some appropriate sense),
unlike in the case
of selfadjoint operators
where the eigenvalues are bound
to the real axis
and can only emerge from the endpoints
of the essential spectrum.

In order to explain the main difficulty of the proof,
we remark that in the appropriate limiting sense, spectral properties of the linearized operator $\bfJ\bfL(\omega)$ can be connected to spectral properties of the one-dimensional cubic nonlinear Schr\"odinger equation (NLS) linearized at a solitary wave solution. 
The corresponding linearization operator has virtual levels at the edges of its essential
spectrum. This threshold obstruction places the cubic one-dimensional case outside the scope
of the perturbative theory developed in \cite{boussaid2019spectral}. Although the numerical
results of \cite{berkolaiko2012spectral, berkolaiko2015vakhitov} suggested that virtual levels are absent for the NLD linearization, a rigorous analytic proof was not previously available.
In the present work, we close this gap. Namely, we prove that, in passing from the cubic NLS to the cubic NLD, the virtual levels disappear without producing any new eigenvalues, so that the only eigenvalues left in the spectrum are those known from the symmetries of the equation, namely $\{0,\pm2\omega\jj\}$.
We expect that this provides a key ingredient for a proof of asymptotic stability of solitary waves in the Gross--Neveu model in the weakly relativistic limit under suitable symmetry restrictions.

\subsection{Main results}

\begin{theorem}
\label{theorem-main}
There exists $\omega_0\in(0,m)$ such that for all $\omega\in(\omega_0,m)$ one has:
\begin{enumerate}
\item \label{main-theorem-1} \textbf{Essential spectrum:} $\sigma_{\mathrm{ess}}(\bfJ\bfL(\omega))
=
\jj\big(\R\setminus(\omega-m,m-\omega)
\big)$.
\item \label{main-theorem-2} \textbf{Absence of nontrivial eigenvalues:}
$\sigma_{\mathrm{p}}(\bfJ\bfL(\omega))=\{0,\pm2\omega\jj\}$, where eigenvalue $0$ has geometric multiplicity $2$ and algebraic multiplicity $4$, while eigenvalues $\pm 2\omega\jj$ are of geometric multiplicity $1$.
\item \label{main-theorem-3}  \textbf{Absence of genuine virtual levels:}
$\bfJ\bfL(\omega)$
has no non-$L^2$ virtual levels
relative to
$(L^2_s,\,L^2_{-s},\C_{\pm})$,
with
$s\ge1$
and
$\C_\pm
=\{z\in\C\sothat
\pm\Re z>0\}$.
\end{enumerate}
\end{theorem}

\begin{remark}
    Part (1) of the statement of Theorem~\ref{theorem-main} is included for completeness; the principal assertions are parts (2) and (3).
\end{remark}

\begin{remark}
According to the numerics in \cite{berkolaiko2012spectral, berkolaiko2015vakhitov},
the edges $z=\pm\jj(m-\omega)$ of the essential spectrum
of $\bfJ\bfL(\omega)$ are not virtual levels
for $\omega\in(\omega_1,m)$,
with $\omega_1\approx 0.57 m$.
At $\omega=\omega_1$, the operator $\bfJ\bfL(\omega)$ seems to have virtual levels at
$\pm\jj\Lambda(\omega_1)=\pm\jj(m-\omega_1)$;
for $\omega \lesssim \omega_1$, there are eigenvalue families $\pm\jj\Lambda(\omega)$,
with $0<\Lambda(\omega)<m-\omega$, bifurcating from thresholds
$\pm\jj(m-\omega)$ at $\omega=\omega_1$ and approaching zero as $\omega\to 0$.
As $\omega$ gets smaller, further purely imaginary eigenvalues of $\bfJ\bfL(\omega)$ bifurcate from the thresholds.
\begin{figure}[htbp]
\begin{center}
\includegraphics[width=11cm]{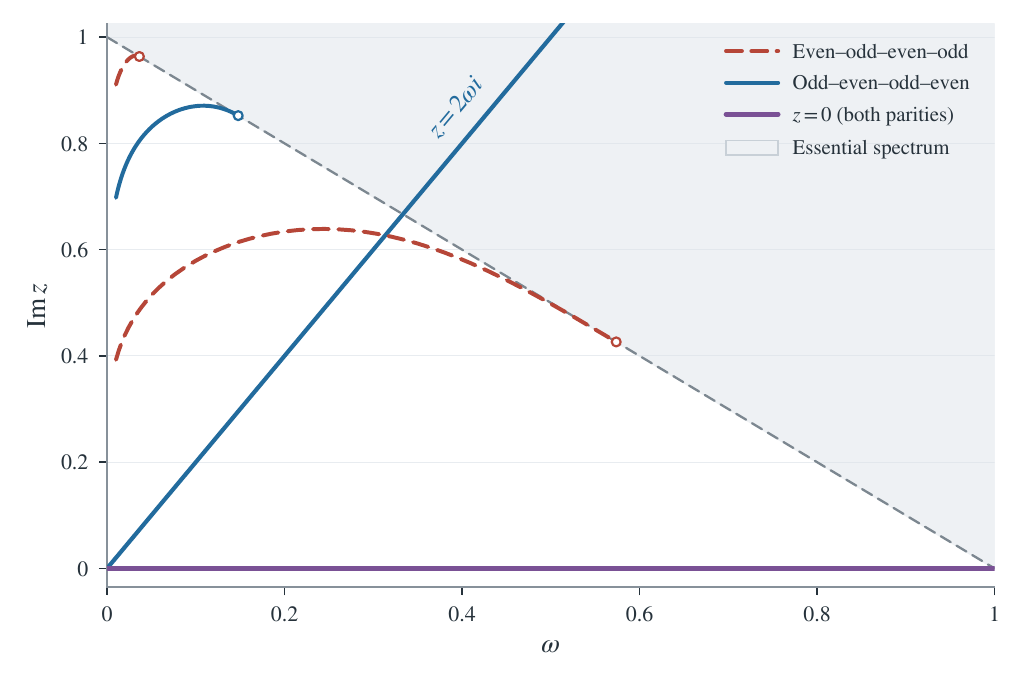}
\end{center}
\caption{\footnotesize
Numerical investigation from \cite{berkolaiko2015vakhitov} of the spectrum of $\bfJ\bfL(\omega)$ on $\jj\R_{+}$ as a function of $\omega\in(0,m)$ for the Gross--Neveu model with $m=1$.
The red and blue curves represent eigenvalue families that correspond to eigenfunctions from even-odd-even-odd and odd-even-odd-even spectral subspaces, respectively.
The straight blue line corresponds to the eigenvalue $z=2\omega\jj$; for $\omega\ge m/3$, it is embedded into the essential spectrum.
The horizontal purple line represents the zero eigenvalue.
}
\label{fig-spectrum}
\end{figure}

\end{remark}

\begin{remark}
We expect that the proof of Theorem~\ref{theorem-main} extends to the more general setting
$$
    \jj\p\sb{t}\psi
=D_m\psi-f(\psi^*\sigma_3\psi)\sigma_3\psi
$$
with cubic-type nonlinearities of the form
$f(\tau)=\tau+O(\tau^2)$;
here one needs to check that the matrix elements computed in Lemma~\ref{lemma-w-positive} and in Lemma~\ref{lemma-w-positive-5}
remain positive-definite.
In particular, this positivity automatically holds if
$f\in C^1(\R)$ satisfies
\[
    f(\tau)=\tau+O(\tau^3), \quad f'(\tau) = 1 + O(\tau^2), \quad \tau\in\R.
\]
\end{remark}

\medskip 

The proof of Theorem~\ref{theorem-main} is partially based
on a version of the Rayleigh--Schr\"odinger perturbation theory
for the operator of linearization at a solitary wave.
The original Rayleigh--Schr\"odinger perturbation theory
\cite[pp. 115--118]{strutt1877}, \cite{sch-80-437}
allows one to compute corrections to eigenvalues of a Hamiltonian $H$
when a perturbation $W$ is added,
showing that
the correction to an eigenvalue
has the same sign as
the value of the perturbation-based
quadratic form evaluated at the corresponding eigenstate.

We apply this idea to a virtual level of $H$ at the threshold of the essential spectrum,
showing that
if the quadratic form corresponding to $W$ is positive-definite
on the virtual space,
then under this perturbation
no eigenvalues
bifurcate from the essential spectrum
while the virtual level
dissolves
(a standard scenario is that it moves onto an unphysical sheet of the Riemann surface 
of the related dispersion relation,
where it corresponds to an ``antibound state''
that has exponential growth at infinity).

Moreover, we show that there is a generalization to the operators
$JL$ which correspond to the linearization at a solitary wave.
Let the point
$z_0\in\jj\R_{+}$
at the edge
of the essential spectrum
of $JL$ be a virtual level of rank one
(in the sense of Definition~\ref{def-virtual} below).
We prove that if $L$ is perturbed by a symmetric operator such that the 
corresponding quadratic form
is positive-definite
on the virtual space,
then under this perturbation
no eigenvalues bifurcate
from the essential spectrum
while the virtual level is dissolved;
see Theorem~\ref{theorem-rs} below.
For the convenience of the reader, here we present a simplified statement of Theorem~\ref{theorem-rs} that applies to a class of linearization operators including those obtained from linearizing around NLS solitary waves. 
Its proof is presented right after the formulation of Theorem~\ref{theorem-rs}.

\begin{theorem}[Rayleigh--Schr\"odinger perturbation theory for the linearization operator] \label{Thm:RSIntro}
For $0 < \tau_0 \ll 1$ and 
$s\ge 1$, suppose that
\[
\calV
\in
C^1\big([0, \tau_0],
\scrB\big(L^2_{-s}(\R,\C^2),\,L^2_s(\R,\C^2)\big)\big)
\]
satisfies $\calV(\tau)\big(L^2(\R,\C^2)\big)\subset L^2(\R,\C^2)$. Let $V(\tau)$ be its restriction to $L^2(\R,\C^2)$ considered as an operator from $L^2(\R,\C^2)$ to itself which is assumed to be symmetric. Assume that 
$\calV(\tau)$
is compact from 
$H_{-s}^2(\R,\C^2)$ to
$L_{s}^2(\R,\C^2)$:
\[
\calV(\tau)
\in\scrB_0\big(H^2_{-s}(\R,\C^2),L^2_{s}(\R,\C^2)\big),
\qquad
\tau\in[0,\tau_0],
\]
and $V(0)$ is an operator of multiplication.
Denote
\[
L(\tau)=\begin{pmatrix}-\Delta+1&0\\
0&-\Delta+1
\end{pmatrix}
+V(\tau),
\qquad
\tau\in[0,\tau_0],
\]
so that
\[
\sigma_{\mathrm{ess}}(JL(\tau))
=\jj(\R\setminus(-1,1)),
\qquad
\tau\in[0,\tau_0].
\]

We assume that $z_0=\jj\not\in \sigma_{\mathrm{p}}(JL(0))$
is a virtual level
of $JL(0)$
relative 
to $(L^2_{s}, L^2_{-s}, \varOmega_{\delta})$,
where
\[
\varOmega_\delta:=
\mathbb{D}_\delta(z_0)
\setminus\jj[1,+\infty),
\]
for some
$\delta\in(0,2)$.

We assume that the space of
virtual states of $JL(0)$ 
corresponding to $z_0$,
see Definition~\ref{def-virtual-state} below,
is of dimension~$1$ and  that
\begin{align*}
\lanle\,\varTheta\,,\p_\tau\calV(\tau)\at{\tau=0}\,\varTheta\,\ranle_{L^2_{-s},L^2_{s}}>0
\end{align*}
with $\varTheta$ a nonzero virtual state of $JL(0)$ 
corresponding to $z_0$.
Then:
\begin{enumerate}
\item
For any
$\tau_*\in(0,\tau_0)$,
there is no eigenvalue family
$\jj\Lambda_\tau
\in\sigma_{\mathrm{d}}(JL(\tau))$,
$\tau\in(0,\tau_*)$,
such that
$\Lambda_\tau<1$
for $\tau\in(0,\tau_*)$,
$\lim_{\tau\to 0+}\jj\Lambda_\tau=z_0$;
\item
There is $\tau_*\in(0,\tau_0)$
such that
$z_0$
is a regular point
of the essential spectrum
of $JL(\tau)$
relative 
to $(L^2_{s}, L^2_{-s}, \varOmega_{\delta/2})$ for $\tau\in(0,\tau_*)$.
\end{enumerate}
\end{theorem}

\subsection{Discussion of the proof of
Theorem~\ref{theorem-main}}

In this subsection, we outline the strategy of the proof of Theorem \ref{theorem-main} and place it into the context of previous work.

We begin by briefly recalling the structure of the essential spectrum of $\bfJ\bfL(\omega)$ for arbitrary $0 < \omega < m$.
Since it is a relatively compact perturbation of the corresponding free operator
$\bfJ(\jj\Sigma_2\p_x+m\Sigma_3-\omega)$, cf. \eqref{def-L},
it has the same essential spectrum.
The operator
$\bfJ(\jj\Sigma_2\p_x+m\Sigma_3-\omega)$
is unitarily equivalent to
a direct sum of operators $\pm \jj (\jj\sigma_2\p_x+\sigma_3 m-\omega)
$. 
The first summand contributes $\jj\big(
\R\setminus(-m-\omega,m-\omega)\big)$ to the essential spectrum whereas the second contributes $\jj\big(\R\setminus(-m+\omega,m+\omega)\big)$. In this sense, the subset $\jj\big(\mathbb R\setminus(-m-\omega,m+\omega)\big)$
of the essential spectrum
is covered twice, once by each summand. The points $\pm\jj(m+\omega)$ are called \emph{embedded thresholds} of the essential spectrum. On the other hand, the subset $\jj\big((-m-\omega,-m+\omega]\cup[m-\omega,m+\omega)\big)$ is only covered once; the first summand covering only the right half and the second summand covering only the left half. The points $\pm\jj(m-\omega)$ are called the \emph{true thresholds} of the essential spectrum.

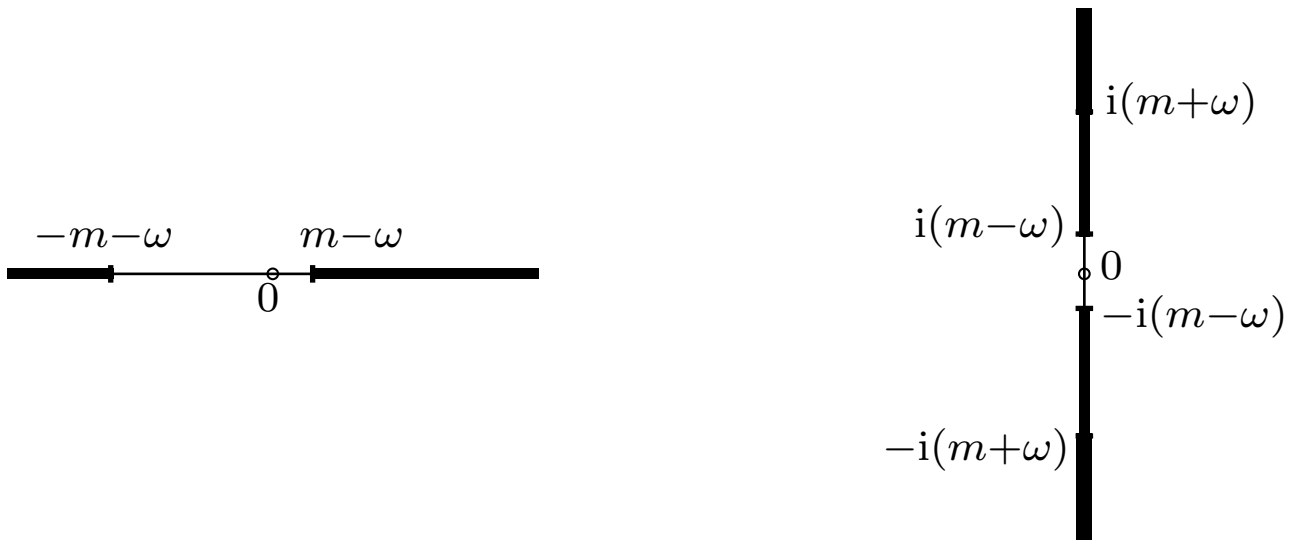
\begin{figure}[ht]
\begin{center}
\setlength{\unitlength}{1pt}
\begin{picture}(-100,70)(170,-30)
\font\gnuplot=cmr10 at 10pt
\gnuplot
\put(-3,-7){$\scriptstyle 0$}
\put( 5,5){$\scriptstyle m-\omega$}
\put(-45,5){$\scriptstyle -m-\omega$}
\put(0,0){\circle{2}}
\linethickness{0.5pt}
\put(-40, 0){\line(1,0){80}}
\linethickness{2pt}
\put(7,0){\line(1,0){43}}
\put(-30,0){\line(-1,0){20}}
\linethickness{3.3pt}
\put(7,0){\line(1,0){1}}
\put(-30,0){\line(-1,0){1}}
\end{picture}
\begin{picture}(-100,70)(-80,-30)
\linethickness{0.5pt}
\put(3,-1){$\scriptstyle 0$}
\put(-32,7){$\scriptstyle \jj(m-\omega)$}
\put(3,-10){$\scriptstyle -\jj(m-\omega)$}
\put(4,30){$\scriptstyle \jj(m+\omega)$}
\put(-38,-35){$\scriptstyle -\jj(m+\omega)$}
\put(0,-40){\line(0,1){80}}

\linethickness{2pt}
\put(0,7){\line(0,1){43}}
\put(0,-7){\line(0,-1){43}}
\linethickness{3pt}
\put(0, 30){\line(0,1){20}}
\put(0,-30){\line(0,-1){20}}
\put(0,0){\circle{2}}
\linethickness{3.3pt}
\put(0, 7){\line(0,1){1}}
\put(0,-7){\line(0,1){1}}
\put(0,30){\line(0,1){1}}
\put(0,-30){\line(0,-1){1}}

\end{picture}
\end{center}
\caption{
\small
Essential spectra of $\bfL(\omega)$ (left) and $\bfJ\bfL(\omega)$ (right). On the right, the thinner line segments indicate the singly-covered portion of the essential spectrum, $\jj\big((-m-\omega,-m+\omega]\cup[m-\omega,m+\omega)\big)$, whereas the thicker line segments indicate the doubly-covered portion of the essential spectrum, $\jj\big(\mathbb R\setminus(-m-\omega,m+\omega)\big)$.
}
\label{linear-b-fig-spectrum-dm}
\end{figure}

We now focus on establishing the absence of eigenvalues (other than $\{0, \pm 2\omega \jj\}$) and virtual levels on the imaginary axis in the weakly relativistic regime $0 < m - \omega \ll 1$.
The linearization operator could have eigenvalues in the spectral gap
$\jj(\abs{\omega}-m,m-\abs{\omega})$.
It could also have eigenvalues
embedded into the essential spectrum
between the true thresholds
and embedded thresholds,
$z\in\pm\jj[m-\abs{\omega},m+\abs{\omega})$.
As a matter of fact, there are eigenvalues
$\pm 2\omega\jj$ that are in the essential spectrum
whenever $\omega\ge m/3$ \cite{boussaid2018spectral}.
There can be no eigenvalues
$z$
embedded in the essential spectrum
beyond the embedded thresholds;
that is, no $z\in\jj\R$
with $\abs{z}>m+\abs{\omega}$.
This follows trivially from the analysis
of Jost solutions
when they are available,
while \cite[Theorem 2.10]{boussaid2016spectral}
proves the absence of such
embedded eigenvalues
in any spatial dimension.

Just like the eigenvalues of the linearization operator
in the limit $\omega\to m$
may only concentrate to zero or to $\pm 2m\jj$
(\cite[Theorem 2.19]{boussaid2016spectral}),
we show in
Lemma~\ref{lemma-lap-away}
that the same conclusion holds for virtual levels.
So, in the weakly relativistic regime $0 < m-\omega \ll 1$, it suffices to exclude eigenvalues (other than $0,\pm2\omega\jj$) and virtual levels in small neighborhoods of the true and embedded thresholds. To achieve this, we prove that the limiting absorption principle (LAP) holds in
the neighborhood of zero
(Proposition~\ref{prop-true-threshold})
and in the neighborhoods of 
$\pm 2m\jj$
(Proposition~\ref{prop-embedded-threshold}) after removing the contributions of the symmetry eigenvalues. 
That is, we prove uniform resolvent estimates between appropriately weighted $L^2$ spaces in these neighborhoods. 

To prove LAP near the thresholds
$\pm \jj(m-\omega)$
and near the embedded thresholds
$\pm \jj(m+\omega)$,
we exploit a connection to the one-dimensional cubic NLS 
\begin{align}\label{nls}
\jj\p_t \psi
=-\frac{1}{2m}\partial_y^2\psi-\abs{\psi}^{2}u,
\qquad
\psi(t,y)\in\C,
\quad
y\in\R,
\end{align}
which admits solitary wave solutions of the form 
\begin{equation} \label{equ:intro_nls_solitary_wave}
e^{i\frac{t}{2m}} q(y), \qquad q(y) = \frac{1}{\sqrt{m}\ch y}.
\end{equation}
The operator of linearization around a solitary wave solution \eqref{equ:intro_nls_solitary_wave} to the cubic NLS \eqref{nls} is given by
\[
\calA_{NLS}
=\begin{bmatrix}0&\ell_{-}\\-\ell_{+}&0\end{bmatrix},
\qquad
\ell_{-}:=\frac{1}{2m}-\frac{1}{2m}\partial_y^2
-q^{2},
\qquad
\ell_{+}:=\frac{1}{2m}-\frac{1}{2m}\partial_y^2
-3q^{2}.
\]
We recall the most relevant facts about this linearization operator in Appendix~\ref{appendix-sw-nls},
while the details of the spectra of operators of linearization at solitary wave solutions to pure power focusing NLS --- including some details on the virtual levels at threshold points --- can be found in \cite{chang2007}.
In particular,
\begin{align}\label{spectrum-nls}
\sigma(\ell_{-})
=\{0\}\cup
\Big[\frac{1}{2m},+\infty\Big),
\qquad
\sigma(\ell_{+}) = \Big\{-\frac{3}{2m}, 0 \Big\} \cup \Big[\frac{1}{2m},+\infty\Big),
\end{align}
with all the eigenvalues
being simple
and
$1/(2m)$
being a virtual level
of each of $\ell_\pm$,
and
\[
\sigma(\calA_{NLS})
=\{0\}\cup\jj
\Big(
\Big(-\infty,-\frac{1}{2m}
\Big]
\cup
\Big[\frac{1}{2m},+\infty\Big)
\Big),
\]
with eigenvalue zero of
multiplicity two
and $\pm\jj/(2m)$
being virtual levels.
For the
smallest eigenvalue
of $\ell_{+}$
and its corresponding eigenfunction
$\psi(y)=\frac{1}{\cosh^2 y}$,
see e.g.
\cite[Problem 39]{fluegge1973practical}.

Building on and extending the proof strategy of \cite[Theorem 2.2]{boussaid2019spectral},
we apply the Schur complement decomposition to $\bfJ\bfL(\omega)$,
thereby reducing properties of its spectrum in a neighborhood of zero
(which includes true thresholds $\pm\jj(m-\omega)$)
to the spectrum of $\calA_{NLS}$, or, more precisely, to its
perturbation by a relatively compact operator bounded by $O(m-\omega)$.
We remark that the operator of linearization $\calA_{NLS}$
has no nonzero real eigenvalues
while eigenvalue zero is
of geometric multiplicity two and of algebraic multiplicity exactly four
(the Jordan block associated to $\mathbf{U}(1)$ symmetry is of size at least two,
and so is the Jordan block associated to the spatial translations);
this allows us to reduce the question
whether the LAP is satisfied
to the spectral analysis of a perturbation of $\calA_{NLS}$.
The novelty of this situation
compared to \cite{boussaid2019spectral}
is that now $\calA_{NLS}$ has virtual levels at the thresholds of the essential spectrum,
yet we show that the above-mentioned perturbation is free from nonzero eigenvalues and virtual levels;
this is the content of
Proposition~\ref{prop-true-threshold}.
The argument is based on the
version of the Rayleigh--Schr\"odinger perturbation theory
for the linearization operator
(Theorem~\ref{theorem-rs}):
the positivity of a certain matrix element
--- the quadratic form based on the perturbation evaluated at the virtual state of $\calA_{NLS}$ at the threshold ---
shows that the virtual level
at the threshold does not produce eigenvalues but rather dissolves.

Similarly, extending the proof strategy of \cite[Theorem 2.3]{boussaid2019spectral}, 
we show that the only eigenvalue families converging to $\pm 2 m\jj$
as $\omega\to m$ are the symmetry-induced families $\pm2\omega \jj$.
Now the Schur reduction allows us to reduce the question of embedded eigenvalues and virtual levels of $\bfJ\bfL(\omega)$
near the embedded threshold $\jj(m+\omega)$ to the analysis of the spectrum of the operator $\ell_{-}$ from the NLS theory
perturbed by a relatively compact operator bounded by $O(m-\omega)$.
While
the zero eigenvalue of
$\ell_{-}$
gives rise to the
eigenvalue family
$2\omega\jj$ of $\bfJ\bfL(\omega)$,
we show that the virtual level of
$\ell_{-}$
under the above-mentioned perturbation does not produce eigenvalues and instead disappears.
This is based on the Rayleigh--Schr\"odinger perturbation in the classical setting: positivity of the perturbation-based quadratic form on the virtual level shows that there could be no eigenvalue family
of $\bfJ\bfL(\omega)$ moving downwards from the threshold of
perturbation of $\ell_{-}$ as $\omega$ decreases.

\subsection{Outline of the paper}

In Section~\ref{sect-easy}, we first establish in Lemma~\ref{lemma-lap-away} the absence of eigenvalues and virtual levels except perhaps in small neighborhoods of thresholds or embedded thresholds.
We then give the proof of Theorem~\ref{theorem-main} assuming Propositions \ref{prop-true-threshold} and \ref{prop-embedded-threshold}.
In Section~\ref{sect-lap}, we 
review the concept of
virtual levels and virtual states
and present an approach to the limiting absorption principle
in a context slightly more general than that for the resolvent estimates;
we will need this generality
for our applications.
In Section~\ref{sect-rs}, we 
develop the Rayleigh--Schr\"odinger perturbation theory for the linearization operator.
We then apply this theory to the analysis of the resolvent nearby the true thresholds
(Section~\ref{sect-thresholds})
and near the embedded thresholds
(Section~\ref{sect-embedded-thresholds}).
Nonexistence of nonzero eigenvalues
and virtual levels
in an open neighborhood
of zero
is proved 
in Proposition~\ref{prop-true-threshold}.
Nonexistence of
virtual levels or eigenvalues
of $\bfJ\bfL(\omega)$
near $\pm 2m\jj$
(other than $\pm 2\omega\jj$)
is proved
in Proposition~\ref{prop-embedded-threshold}.

\subsection{Notation}
\label{sect-notation}

We denote
\begin{align}
\C_{\pm}
:=
\{z\in\C \sothat \pm \Re z > 0\}
\label{C-rl}
\end{align}
and
\begin{align}
\C^{\pm}
:=
\{z\in\C \sothat \pm \Im z > 0\}.
\label{C-ud}
\end{align}

For complex Banach spaces
$\bfE$ and $\bfF$,
we denote by
$\scrC(\bfE,\bfF)$,
$\scrB(\bfE,\bfF)$,
$\scrB_0(\bfE,\bfF)$,
and
$\scrB_{00}(\bfE,\bfF)$
the spaces of closed,
bounded, compact, and finite-rank operators
$\bfE\to\bfF$,
respectively;
in the case $\bfE=\bfF$,
we write
$\scrC(\bfE)$
for $\scrC(\bfE,\bfE)$
and so on.

For a complex Banach space $\bfX$, we denote the coupling
$\bfX^\ast\times\bfX\to\C$ by
\[
\langle\,\cdot\,,\,\cdot\,\rangle_\bfX:\;
\bfX^*\times\bfX\to\C,
\quad
(\xi,\psi)
\mapsto
\langle\xi,\psi\rangle_{\bfX}.
\]
When $\bfX$ is a Hilbert space, we follow the convention that the dual coupling as well as the scalar product $\lanle\,\cdot\,,\,\cdot\,\ranle_{\bfX}$ are $\C$-antilinear-linear.
For
$\phi,\,\chi\in\C^N$,
we use the notation
$
\phi\sotimes\chi^*:=\phi
\lanle\chi,\,\cdot\,\ranle_{\C^N}
$
for the mapping
\[
\phi\sotimes\chi^*:\;
\C^N\to\C^N,
\quad
\psi\mapsto
\phi\lanle\chi,\psi\ranle_{\C^N}.
\]
By default, the scalar product
and the norm
are considered in $L^2$; in this case, the subscript is omitted:
\[
\lanle u,v\ranle
=\lanle u,v\ranle_{L^2},
\qquad
\norm{u}=\norm{u}_{L^2},
\qquad
u,\,v\in L^2(\R).
\]

The composition
$\p_y\circ \rho$
of the derivative
with the operator of multiplication
by a smooth function
$\rho\in C^\infty(\R)$
is defined by
\[
(\p_y\circ\rho) u=\p_y(\rho u),
\]
understood
in the sense of distributions
if $u$ is a distribution.

Throughout the paper, we will make repeated use of the parameter
    \begin{equation}
        \epsilon:=\sqrt{m^2-\omega^2},
    \end{equation}
which will be made small in the weakly relativistic limit.

The discrete spectrum of an operator $A$, denoted by $\sigma_{\mathrm{d}}(A)$,
is defined as the set of all
isolated points $z$ of $\sigma(A)$
such that
$A-z I_\bfX$ is a Fredholm operator,
or, equivalently,
the corresponding Riesz projection is of finite rank
(see e.g. \cite[Theorem III.88]{boussaid2019nonlinear}).

The spectrum
$\sigma_{\mathrm{ess},1}(A)
\subset
\sigma(A)
$
is defined as
the set of all points
$z\in\sigma(A)$
such that the operator $A-z I$
is either not
semi-Fredholm
or its range is not closed.
We also recall that
one defines
$\sigma_{\mathrm{ess},2}(A)$,
$\sigma_{\mathrm{ess},3}(A)$,
$\sigma_{\mathrm{ess},4}(A)$
as the points $z$ of the spectrum
such that
$A-z I$ has infinite-dimensional kernel,
or it has infinite-dimensional kernel or cokernel,
or it is Fredholm but with nonzero index,
respectively,
or the range of $A-z I$ is not closed.
The Browder spectrum
$\sigma_{\mathrm{ess},5}(A)$
is defined as
the union of
$\sigma_{\mathrm{ess},1}(A)$
and the components of
$\C\setminus
\sigma_{\mathrm{ess},1}(A)$
that do not intersect the
resolvent set of $A$.
We mention that
there are the inclusions
$
\sigma_{\mathrm{ess},1}(A)
\subseteq
\sigma_{\mathrm{ess},2}(A)
\subseteq
\sigma_{\mathrm{ess},3}(A)
\subseteq
\sigma_{\mathrm{ess},4}(A)
\subseteq
\sigma_{\mathrm{ess},5}(A)
$;
we refer to \cite[Chapter 9]{edmunds2018spectral}
for more details.

In view of the relation
\[
\sigma_{\mathrm{ess,5}}(A)
=
\sigma(A)
\setminus
\sigma_{\mathrm{d}}(A)
\]
(see e.g. \cite[Lemma III.125]{boussaid2019nonlinear}),
we denote
\[
\sigma_{\mathrm{ess}}(A) := \sigma_{\mathrm{ess,5}}(A).
\]

For
$\sigma\in\R$, the weighted Lebesgue and Sobolev spaces are defined by
\[
L^2_\sigma(\R)
=\{u\in L^2_{\mathrm{loc}}(\R)
\sothat
\langle x\rangle^\sigma u\in L^2(\R)
\},
\qquad
H^t_\sigma(\R)
=\{u\in H^t_{\mathrm{loc}}(\R)
\sothat
\langle x\rangle^\sigma u\in H^t(\R)
\},
\quad
t\in\R,
\]
where
$\langle x\rangle
$
denotes the operator of multiplication
by $(1+x^2)^{1/2}$.

The notation
\[
f=
O_{H^{t+k}_\sigma\to H^t_\sigma}
(\epsilon^a)
\]
will be used to indicate that
for a given $a\in\R$ and $k\in\N_0$
and
any $t\in\R$, $\sigma\in\R$,
one has
$\norm{f}_{H^t_\sigma\to H^t_\sigma}
=O(\epsilon^a)$.

The notation
\[
f=
O_{C^\infty_b}(\epsilon^a)
\]
will be used to indicate that
for given $a\in\R$ and
any $k\in\N_0$
one has
$\sup_{y\in\R}
\abs{\p_y^k f(y)}=O(\epsilon^a)$.
We note that
$f=O_{C^\infty_b}(\epsilon^a)$
implies that
$f=O_{H^t_\sigma\to H^t_\sigma}(\epsilon^a)$.

\section{Proof of Theorem~\ref{theorem-main}} \label{sect-easy}

In this section, we derive Theorem~\ref{theorem-main} from Propositions~\ref{prop-true-threshold} and \ref{prop-embedded-threshold}, whose proofs are deferred to Sections~\ref{sect-thresholds} and \ref{sect-embedded-thresholds}, respectively.

We begin by collecting in the following lemma several elementary properties of the linearized operator $\bfJ \bfL(\omega)$ defined in \eqref{def-L}.
We emphasize that these conclusions 
do not rely on Propositions~\ref{prop-true-threshold} and~\ref{prop-embedded-threshold}.

\begin{lemma}[Spectrum of the linearization operator] \label{lemma-spectrum}
Let 
$\omega\in(0,m)$
and $\bfJ \bfL(\omega)$
be the operator of linearization
at the solitary wave
$\phi(x,\omega)e^{-\jj\omega t}$. 
\begin{enumerate}
\item
\label{lemma-spectrum-1}
The operator $\bfJ\bfL(\omega)$ 
with domain
$\dom(\bfJ\bfL(\omega))
=H^1(\R,\C^4)$
is closed in $L^2(\R,\C^4)$,
its essential spectrum
is given by
\[
\sigma_{\mathrm{ess}}(\bfJ\bfL(\omega))
=
\jj\big(\R\setminus(\omega-m,m-\omega)
\big);
\]
if $z
\in\sigma_{\mathrm{p}}(\bfJ\bfL(\omega))$,
then also
$-z\in\sigma_{\mathrm{p}}(\bfJ\bfL(\omega))$ and
$\pm \bar z\in\sigma_{\mathrm{p}}(\bfJ\bfL(\omega))$.
\item
\label{lemma-spectrum-2}
\begin{enumerate}
\item
\label{lemma-spectrum-2a}
If $z_0\in\jj
\big(\R\setminus[\omega-m,m-\omega]
\big)$
is a virtual level
of $\bfJ\bfL(\omega)$
relative to a triple
$\big(L^2_s,\,L^2_{-s},\,
\C_{\pm}\big)$,
with some $s>0$,
then it is also a virtual level
relative to
$\big(L^2_s,\,L^2_{-s},\,
\C_{\mp}\big)$,
while $\bar z_0$
is a virtual level
relative to both
$\big(L^2_s,\,L^2_{-s},\,
\C_{+}\big)$
and
$\big(L^2_s,\,L^2_{-s},\,
\C_{-}\big)$;
\item
\label{lemma-spectrum-2b}
If $z_0\in \{ \pm \jj (m -\omega)\}$
is a virtual level
of $\bfJ\bfL(\omega)$
relative to a triple
$\big(L^2_s,\,L^2_{-s},\,\varOmega\big)$,
with some $s>0$
and with $\varOmega
=
\C\setminus\sigma(\bfJ\bfL(\omega))
$,
then so is $\bar z_0$.
\end{enumerate}
\item
\label{lemma-spectrum-3}
One has
$
\{0, \pm 2\omega\jj\}
\subset
\sigma_{\mathrm{p}}(\bfJ\bfL(\omega))$.
The kernel and the generalized null space of $\bfJ\bfL(\omega)$
are given by
\begin{align*}
\ker(\bfJ\bfL(\omega))
&
=\Span \,
\bigl\{
\bfJ\Phi,
\,\p_x\Phi \bigr\},
\qquad
\mathfrak{L}
(\bfJ\bfL(\omega))
=
\Span \, 
\bigl\{
\bfJ\Phi,\,\p_x\Phi,\,
\p_\omega\Phi,\,
\jj\bfJ\Sigma_2\Phi+2\omega x\bfJ\Phi
\bigr\},
\end{align*}
with $\Phi(x,\omega)$ from
\eqref{nld-lin-sw}.
The eigenspaces
corresponding to
$\pm 2\omega\jj$
contain eigenvectors
\begin{align}
\label{def-psi-2-omega-i}
\Psi_{\pm 2\omega\jj}
=\Sigma_1\Phi\pm\jj\bfJ\Sigma_1\Phi
.
\end{align}
\end{enumerate}
\end{lemma}

We note that
\begin{align}\label{psi-pi-pm}
\bfJ\Psi_{\pm 2\omega\jj}
=\bfJ(1\pm\jj\bfJ)\Sigma_1\Phi
=\mp\jj(\pm\jj\bfJ+1)\Sigma_1\Phi
=\mp\jj\Psi_{\pm 2\omega\jj}.
\end{align}

\begin{remark} \label{rmk:2omegai mult}
We point out that
eigenvalues $\pm 2\omega\jj$
have geometric multiplicity one for $\omega$ near $m$
(see
Proposition~\ref{prop-embedded-threshold}~\itref{prop-embedded-threshold-1})
but not necessarily so
in general:
for smaller values of $\omega$,
their multiplicity
can be larger than one;
one can see this on Figure~\ref{fig-spectrum}.
\end{remark}

\begin{remark}
We note that
for $\abs{\omega}\ge m/3$
the projectors
$P_{\pm 2\omega\jj}
=\frac{1}{\norm{\Psi_{\pm 2\omega\jj}}^2}
\Psi_{\pm 2\omega\jj}
\lanle \Psi_{\pm 2\omega\jj},\,\cdot\,
\ranle
$
are not the Riesz projectors
since eigenvalues $\pm 2\omega\jj$
are embedded into the essential spectrum,
yet they are the spectral projectors which commute with
$\bfJ\bfL(\omega)$:
\[
\bfJ\bfL(\omega)
\circ P_{\pm 2\omega\jj}
=
P_{\pm 2\omega\jj}
\circ
\bfJ\bfL(\omega),
\qquad
\ker
(\bfJ\bfL(\omega)
\mp 2\omega\jj I)
\at{\ran(I-P_{\pm 2\omega\jj})}
=0.
\]
\end{remark}


\begin{proof}[Proof of Lemma~\ref{lemma-spectrum}]
We begin with Part~\itref{lemma-spectrum-1}. The closedness of $\bfJ\bfL(\omega)$ is proved in \cite[Lemma\,IX.25]{boussaid2019nonlinear}.
Let us consider the essential spectrum of $\bfJ\bfL(\omega)$.
Let $\bfL_0(\omega)$ denote the part of
$\bfL(\omega)$
(cf. \eqref{def-L})
at $x=\pm\infty$:
\begin{align}
&\bfL_0(\omega):\;
L^2(\R,\C^4)\to L^2(\R,\C^4),
\qquad
\dom(\bfL_0(\omega))
=H^1(\R,\C^4),\nonumber
\\[1ex]
\noindent
&
\bfL_0(\omega)\Psi
=\bfD_x\Psi+m\Sigma_3\Psi-\omega\Psi,
\label{Eq:DefL0}
\end{align}
so that
$\bfL(\omega)=\bfL_0(\omega)+\bfW(\omega)$,
with
\begin{equation}\label{Eq:W}
\bfW(\omega):=-\begin{bmatrix}
(\bar\phi\phi)\sigma_3
+2
\sigma_3\phi
\sotimes
(\sigma_3\phi)^*
&0
\\
0&(\bar\phi\phi)\sigma_3
\end{bmatrix}.
\end{equation}
By Weyl's theorem
on the stability of the essential spectrum
under relatively compact perturbations
\cite[Theorem 9.2.1]{edmunds2018spectral},
\begin{align}
\label{ess-k-nld}
\sigma_{\mathrm{ess},k}(\bfJ\bfL(\omega))
=\sigma_{\mathrm{ess},k}(\bfJ\bfL_0(\omega))
=
\jj
\big(\R\setminus(\omega-m,m-\omega)\big)
,
\qquad
k\in\{1,\,2,\,3,\,4\},
\quad
\omega\in(0,m).
\end{align}
In the present case, \eqref{ess-k-nld} also holds for $k=5$.
Indeed, by \eqref{ess-k-nld},
the set
$\C\setminus\sigma_{\mathrm{ess},1}
(\bfJ\bfL(\omega))$
consists of a single component.
This component has nonzero intersection
with the resolvent set of
$\bfJ\bfL(\omega)$
since
\[
\bfJ\bfL(\omega)-z
=
\big(I+\bfJ\bfW(\omega)(\bfJ\bfL_0(\omega)-z I)^{-1}\big)
(\bfJ\bfL_0(\omega)-z)
\]
is invertible for
$\abs{\Re z}$ sufficiently large
due to boundedness of $\bfW(\omega)$
(considered
as a mapping in $L^2$)
and the fact that $\bfL_0(\omega)$ is selfadjoint and commutes with $\bfJ$, thus
\[
\norm{(\bfJ\bfL_0(\omega)-z I)^{-1}}\leq |\Re z|^{-1},
\qquad
z\in\C\setminus\jj\R.
\]
Therefore, by definition
of $\sigma_{\mathrm{ess},5}$
(see Section~\ref{sect-notation}),
\begin{equation}\label{5-is-1}
\sigma_{\mathrm{ess},5}(\bfJ\bfL(\omega))
=
\sigma_{\mathrm{ess},1}(\bfJ\bfL(\omega))
=\jj\big(\R\setminus(\omega-m,m-\omega)\big).
\end{equation}
Define $\Gamma:=\sigma_3\otimes I_2$. For $z\in\sigma_{\mathrm{p}}(\bfJ\bfL(\omega))$, denote by $\psi$ an eigenfunction;
the direct calculation yields
$$
\bfJ\bfL(\omega)(\Gamma\psi)=-z(\Gamma\psi),
$$
which shows that
$-z\in\sigma_{\mathrm{p}}(\bfJ\bfL(\omega))$.
Since both $\bfJ$ and $\bfL(\omega)$
have real coefficients,
$\pm \bar z$
are also eigenvalues.
This completes
Part~\itref{lemma-spectrum-1}.

Let us prove
Part~\itref{lemma-spectrum-2a}.
If $z_0$ is a virtual
level
of $\bfJ\bfL(\omega)$
relative to,
for definiteness,
$(L^2_s, L^2_{-s},\C_{+})$,
then
there are sequences
$\bfW_j\in\scrB(L^2_{-s},L^2_s)$
and
$z_j\in
\sigma_{\mathrm{p}}(\bfJ(\bfL(\omega)+\bfW_j))
\cap\C_{+}$,
$j\in\N$,
such that
$\norm{\bfW_j}_{L^2_{-s}\to L^2_s}\to 0$
and
$z_j\to z_0$
as $j\to\infty$.
Since
$\bar z_j\in
\sigma_{\mathrm{p}}((\bfL(\omega)+\bfW_j^*)\bfJ^*)
\cap\C_{+}
=
\sigma_{\mathrm{p}}(-(\bfL(\omega)+\bfW_j^*)\bfJ)
\cap\C_{+}
$,
one has
$-\bar z_j\in
\sigma_{\mathrm{p}}((\bfL(\omega)+\bfW_j^*)\bfJ)
\cap\C_{-}
=
\sigma_{\mathrm{p}}(\bfJ(\bfL(\omega)+\bfW_j^*))
\cap\C_{-}
$,
implying that
$z_0=-\bar z_0$ is a virtual level
relative to $(L^2_s,L^2_{-s},\C_{-})$.
Since $\bfJ$ and $\bfL(\omega)$
have real coefficients,
$\bar z_j\in
\sigma_{\mathrm{p}}
(\bfJ(\bfL(\omega)+
\overline{\bfW_j}
))
\cap\C_{+}$,
implying that
$\bar z_0$ is a virtual level
relative to $(L^2_s,L^2_{-s},\C_{+})$.
By the previous argument,
$-z_0$ is a virtual level
relative to $(L^2_s,L^2_{-s},\C_{-})$.
Part~\itref{lemma-spectrum-2b}
is proved similarly.

Next, we turn to the point spectrum described in Part~\itref{lemma-spectrum-3}.
For the kernel and the generalized
null space of $\bfJ\bfL(\omega)$,
see e.g., \cite[Lemma\,IX.26]{boussaid2019nonlinear}.
Concerning the dimension, we consider the charge and energy of the solitary wave, given respectively by
    $$
        Q(\omega)=\int_{\mathbb R}\phi(x)^*\phi(x)\dx,\quad E(\omega)=\int_{\mathbb R}\left(\phi(x)^*D_m\phi(x)-\frac12\big(\bar\phi(x)\phi(x)\big)^2\right)\dx.
    $$
By \cite{berkolaiko2015vakhitov},
the dimension of the generalized null space is exactly $4$ and not larger
due to the inequalities
$Q'(\omega)<0$, $E(\omega)>0$
for all $\omega\in(0,m)$
(the first inequality
for subcritical nonlinearities
is well-known, see e.g.
\cite[Lemma 5.1]{aldunate2023results};
the second inequality
holds for any pure power nonlinearity
\cite[Lemma 1]{berkolaiko2015vakhitov}).

Let us show that 
the point spectrum of the linearization operator
contains eigenvalues
$\pm 2\omega\jj$
(their presence is a consequence
of the $\mathbf{SU}(1,1)$-symmetry
of the Soler model;
see \cite{boussaid2018spectral}).
Since
$\bfD_x+(m-\bar\phi\phi)\Sigma_3$
anticommutes with $\Sigma_1$,
one can rewrite
\eqref{nld-stationary}
as
$
\big(\bfD_x+(m-\bar\phi\phi)\Sigma_3-\omega\big)\Sigma_1\Phi
=-2\omega\Sigma_1\Phi$.
It follows that
\begin{align}\label{jj1}
\bfL(\omega)\Sigma_1\Phi
=
\big(\bfD_x+(m-\bar\phi\phi)\Sigma_3-\omega\big)\Sigma_1\Phi
=-2\omega\Sigma_1\Phi;
\end{align}
we took into account that the coefficient
at $\Sigma_3\Phi$ in \eqref{def-L}
vanishes:
$\Phi^*\Sigma_3\Sigma_1\Phi=\Phi^*\jj\Sigma_2\Phi=0$.
Similarly,
one has
\begin{align}\label{jj2}
\bfL(\omega)\bfJ\Sigma_1\Phi
=
\big(\bfD_x+(m-\bar\phi\phi)\Sigma_3-\omega\big)\bfJ\Sigma_1\Phi
=-2\omega\bfJ\Sigma_1\Phi.
\end{align}
Rewriting
\eqref{jj1} and \eqref{jj2} as
$
\bfJ\bfL\Sigma_1\Phi=-2\omega\bfJ\Sigma_1\Phi
$
and
$
\bfJ\bfL(\bfJ\Sigma_1\Phi)=2\omega\Sigma_1\Phi$,
one concludes that
$\bfJ\bfL(\omega)$
has eigenvalues $\pm 2\omega\jj$,
with the corresponding eigenvectors
\[
\Psi_{2\omega\jj}(x)
=\Sigma_1\Phi(x)+\jj\bfJ\Sigma_1\Phi(x)
=
\begin{bmatrix}
u(x)\\v(x)\\-\jj u(x)\\-\jj v(x)
\end{bmatrix},
\qquad
\Psi_{-2\omega\jj}(x)
=\Sigma_1\Phi(x)-\jj\bfJ\Sigma_1\Phi(x)
=
\begin{bmatrix}
u(x)\\v(x)\\\jj u(x)\\\jj v(x)
\end{bmatrix},
\]
with $v(x)$ and $u(x)$
from \eqref{nld-sw}.
\end{proof}



Next, we
follow
\cite[Theorem 2.19]{boussaid2016spectral}
to
prove that LAP holds everywhere except in small neighborhoods of the thresholds.
\begin{lemma}[LAP for $\bfJ\bfL(\omega)$ away from thresholds]
\label{lemma-lap-away}
There are $K\ge 1/m$, $C>0$,
and $\omega_0\in(0,m)$
such that for
$\omega\in(\omega_0,m)$
one has:
\[
\norm{(\bfJ\bfL(\omega)-z I)^{-1}}_{L^1\to L^\infty} \le \frac{C}{\epsilon},
\]
for all
\[
z\not\in \jj \big(\R\setminus[\omega-m,m-\omega]\big)
\cup
\mathscr{U}_{K\epsilon^2},
\qquad
\epsilon=\sqrt{m^2-\omega^2},
\]
with $\mathscr{U}_\delta$
denoting
the union of
open $\delta$-neighborhoods of all four thresholds:
\begin{equation}
\label{def-u-delta}
\mathscr{U}_\delta
=
\mathbb{D}_\delta(-\jj(m-\omega))
\cup\mathbb{D}_\delta(-\jj(m+\omega))
\cup\mathbb{D}_\delta(\jj(m-\omega))
\cup\mathbb{D}_\delta(\jj(m+\omega)).
\end{equation}
\end{lemma}

\begin{proof}
We start with the resolvent of
$\bfJ\bfL_0(\omega)$,
with $\bfL_0$
defined in \eqref{Eq:DefL0}.
Let us show that
there is $c_0>0$ such that
for any $0<\delta\leq1$
and any
$\omega\in(0,m)$,
\begin{align}
\label{jl0-small}
\norm{(\bfJ\bfL_0(\omega)-z I_4)^{-1}}_{L^1\to L^\infty}
\le
\frac{c_0}{\sqrt\delta}
\qquad
\forall z\not\in
\jj\big(
\R\setminus[\omega-m,m-\omega]
\big)
\cup
\mathscr{U}_\delta,
\end{align}
with $\mathscr{U}_\delta$
from \eqref{def-u-delta}.
Indeed, the operator
$\bfJ\bfL_0(\omega)-z I_4$
is unitarily equivalent to
a direct sum of operators
\begin{equation*}
\pm \jj (\jj\sigma_2\p_x+\sigma_3 m-\omega I_2)-z I_2 
=
\pm \jj (\jj\sigma_2\p_x+\sigma_3 m-\omega I_2 \pm \jj z I_2).
\end{equation*}
Consequently, it is enough to prove that
there is $c_0>0$
such that
for any $\delta>0$
the mapping
\[
\big(
\jj\sigma_2\p_x
+\sigma_3 m
-\zeta I_2\big)^{-1}
:\;
L^1(\R,\C^2)
\to L^\infty(\R,\C^2)
\]
is bounded by
$c_0/\sqrt{\delta}$
as long as
$\zeta\not\in
(\R\setminus[-m,m])
\cup_\pm
\mathbb{D}_\delta(\pm m)
$.
We can write
$\big(
\jj\sigma_2\p_x
+\sigma_3 m
-\zeta I_2\big)^{-1}$
as
\begin{align}\label{wh}
\big(
\jj\sigma_2\p_x
+\sigma_3 m
+\zeta I_2\big)
\big(-\p_x^2+m^2-\zeta^2\big)^{-1},
\qquad
\zeta\not\in
\R\setminus[-m,m].
\end{align}
We note that
the integral kernel of
$
(-\p_x^2+m^2-\zeta^2)^{-1}$
is given by
$
\frac{e^{-\abs{x-y}\sqrt{m^2-\zeta^2}}}{2\sqrt{m^2-\zeta^2}}
$
(we take the branch of the square root with
$\Re\sqrt{m^2-\zeta^2}>0$
for $\zeta\not\in\R\setminus[-m,m]$)
and hence is bounded
in absolute value
by
$\abs{m^2-\zeta^2}^{-1/2}/2$,
while
\[
\p_x
\frac{e^{-\abs{x-y}\sqrt{m^2-\zeta^2}}}{2\sqrt{m^2-\zeta^2}}
\]
is bounded
in absolute value
by $1/2$
for all $x,\,y\in\R$,
$x\ne y$,
and all $\zeta\not\in\R\setminus[-m,m]$.
It follows that
\eqref{wh},
considered as a mapping
$L^1(\R,\C^2)\to L^\infty(\R,\C^2)$,
is bounded by
$
\frac 1 2+\frac{m+\abs{\zeta}}{2\abs{m^2-\zeta^2}^{1/2}}$,
which provides the needed bound.

Now we consider the resolvent of $\bfJ\bfL(\omega)$.
The asymptotics
of the solitary wave profile
$\phi(x)$
from \cite[Theorem 2.1]{boussaid2017nonrelativistic}
are such that
both
$\bar\phi(x)\phi(x)$
and
$\norm{\phi(x)}_{\C^2}^2$
(cf. \eqref{Eq:W})
are bounded
by
$\epsilon^2 g(\epsilon x)$,
with some
$g\in L^1(\R)\cap C(\R)$.
Since the multiplication
by such functions,
considered as a mapping
$L^\infty(\R)\to L^1(\R)$,
is bounded
by $\epsilon\norm{g}_{L^1}$,
the mapping
\[
\bfW(\epsilon) \colon L^\infty(\R,\C^4)\to L^1(\R,\C^4),
\]
defined by
\eqref{Eq:W} with $\omega=\sqrt{m^2-\epsilon^2}$, is bounded by
$c_1\epsilon$,
with some $c_1>0$.
At the same time,
using~\eqref{jl0-small},
we conclude that
\begin{align*}
\norm{(\bfJ\bfL(\omega)-z I)^{-1}}_{L^1\to L^\infty}
&=
\norm{ 
(\bfJ\bfL_0(\omega)-z I)^{-1} \big( I + \bfJ \bfW(\epsilon)(\bfJ\bfL_0(\omega)-z I)^{-1} \big)^{-1}
}_{L^1\to L^\infty}
\\
&\le 2
\norm{(\bfJ\bfL_0(\omega)-z I)^{-1}}_{L^1\to L^\infty}
\end{align*}
as long as
\[
\norm{\bfW(\epsilon)}_{L^\infty\to L^1}
\norm{(\bfJ\bfL_0(\omega)-z I)^{-1}}
_{L^1\to L^\infty}
\le
\frac{c_0 c_1\epsilon}{\sqrt{\delta}}
\le \frac 1 2;
\]
it suffices to take
$\delta=K\epsilon^2$
with $K=c_0^2 c_1^2$.
\end{proof}

Assuming Propositions \ref{prop-true-threshold} and \ref{prop-embedded-threshold}, we now present a short proof of Theorem~\ref{theorem-main}.

\begin{proof}[Proof of Theorem~\ref{theorem-main}]
Part~\itref{main-theorem-1}
follows from Lemma~\ref{lemma-spectrum}~\itref{lemma-spectrum-1}.
The inclusion $\{0,\pm2\omega\jj\}\subseteq\sigma_{\mathrm{p}}(\mathbf J\mathbf L(\omega))$, with $0$ having geometric multiplicity two and algebraic multiplicity four,
follows from Lemma~\ref{lemma-spectrum}~\itref{lemma-spectrum-3}.
By Proposition~\ref{prop-embedded-threshold}\itref{prop-embedded-threshold-1}, $\pm2\omega\jj$ have geometric multiplicity one for $\omega$ sufficiently close to $m$. Thus, it remains to exclude the existence of additional eigenvalues and to establish Theorem~\ref{theorem-main}~\itref{main-theorem-3}.

Fix $s\geq1$. Suppose, by way of contradiction, that there is no $\omega_0\in(0,m)$ such that the conclusion of Theorem~\ref{theorem-main}~\itref{main-theorem-3} holds
for all $\omega\in(\omega_0,m)$.
Then there must exist a sequence $\omega_j\in(0,m)$, $j\in\N$, $\omega_j\to m$, and, after passing to a subsequence and using symmetries of the spectrum, either
a sequence of eigenvalues $z_j\in\sigma_{\mathrm{p}}(\bfJ\bfL(\omega_j))\setminus\{0,
2 \omega_j\jj\}$,
$j\in\N$,
with
$\Re z_j\ge 0$,
$\Im z_j\ge 0$,
or a sequence of genuine virtual levels $z_j\in\sigma_{\mathrm{ess}}(\bfJ\bfL(\omega_j))$,
with $\Im z_j\ge 0$,
relative to $(L^2_s,L^2_{-s},\C_{\pm})$ (taking one fixed sign at a time).

Set $\epsilon_j=(m^2-\omega_j^2)^{1/2}$. By Lemma~\ref{lemma-lap-away},
there is $K\ge 1/m$ such that for all sufficiently large $j$, we have that  
    $$
        (\bfJ\bfL(\omega_j)-z I)^{-1} \colon L^2_s(\R,\C^4)\to L^2_{-s}(\R,\C^4)
    $$
is bounded uniformly for 
    $$
        z\not\in\sigma_\mathrm{ess}(\mathbf J\mathbf L(\omega_j))\cup\mathscr{U}_{K\epsilon_j^2};
    $$
hence $z_j$ can only belong to the $K\epsilon_j^2$-neighborhoods.

On the other hand, by Proposition \ref{prop-true-threshold}, for all sufficiently large $j$, we have that
    $$
        (\mathbf J\mathbf L(\omega_j)-zI)^{-1}(I-P_0)\colon L^2_s(\R,\C^4)\to L^2_{-s}(\R,\C^4)
    $$
is bounded uniformly in
    $$
        z\in\mathbb D_{K\epsilon_j^2}(\jj(m-\omega_j))
        \setminus\sigma_{\mathrm{ess}}(\mathbf J\mathbf L(\omega_j)),
    $$
where $P_0$ is the Riesz
projector onto the generalized
eigenspace corresponding to
eigenvalue $0$ of
$\bfJ\bfL(\omega_j)$. Consequently, there are no eigenvalues other than $0$ and no genuine virtual levels in $\mathbb D_{K\epsilon_j^2}(\jj(m-\omega_j))$ for all sufficiently large $j$.

Similarly, by Proposition \ref{prop-embedded-threshold}~\itref{prop-embedded-threshold-2}, for all sufficiently large $j$, we have that
        \[
            (\bfJ\bfL(\omega_j)-z I)^{-1}(I-P_{2\omega_j\jj}
)
:\;
L^2_{s}(\R,\C^4)\to L^2_{-s}(\R,\C^4)
        \]
is bounded uniformly in
    $$
        z\in\mathbb D_{K\epsilon_j^2}(\jj(m+\omega_j))
        \setminus\sigma_{\mathrm{ess}}(\mathbf J\mathbf L(\omega_j)),
    $$
where $P_{\pm2\omega_j\jj}$ are the spectral
projectors defined in \eqref{def-p-2-omega}. Consequently, there are no eigenvalues other than $\pm2\omega_j\jj$ and no genuine virtual levels in $\mathbb D_{K\epsilon_j^2}(\jj(m+\omega_j))$ for all sufficiently large $j$.
A similar conclusion holds
in neighborhoods
$\mathbb{D}_{K\epsilon_j^2}(-\jj(m+\omega_j))$
of the embedded
threshold $z=-\jj(m+\omega)$.

Thus, no such sequence $z_j$ as described above can exist, thereby concluding the proof.
\end{proof}

\medskip

\section{
Virtual levels,
virtual states,
and the
limiting absorption principle}
\label{sect-lap}

\subsection{Virtual levels and virtual states}
In this section, we introduce the relevant framework from~\cite{virtual-levels}. 
In
an infinite-dimensional complex Banach space $\bfX$,
we consider
a closed linear operator
$A\in\scrC(\bfX)$
with domain $\dom(A)\subset\bfX$.

Let $\bfE$, $\bfF$ be two Banach spaces with continuous embeddings
\begin{equation}
\label{def-e-f}
\bfE\mathop{\longhookrightarrow}\limits\sp{\imath}
\bfX\mathop{\longhookrightarrow}\limits\sp{\jmath}\bfF
\end{equation}
which 
we assume to be dense.
%
For definiteness,
let us also assume that
$\dom(A)$ is dense in $\bfX$
and 
that the space
$\bfE$
in
\eqref{def-e-f}
is reflexive.

We assume that $A\in\scrC(\bfX)$
has a closable extension onto $\bfF$:
\begin{assumption}
\label{ass-virtual}
The operator
$A\in\scrC(\bfX)$,
considered as a mapping
$\bfF\to\bfF$,
\begin{eqnarray}\label{def-a-f-f}
\dom(A\sb{\bfF\shortto\bfF}):=\jmath(\dom(A)),
\qquad
A\sb{\bfF\shortto\bfF}:\,
\Psi\mapsto\jmath(A\,\jmath^{-1}(\Psi)),
\end{eqnarray}
is closable in $\bfF$, with closure $\hatA\in\scrC(\bfF)$
and
domain
$\doma\supset
\dom(A\sb{\bfF\shortto\bfF})$.
\end{assumption}

\begin{definition}[Virtual levels
\cite{virtual-levels}]
\label{def-virtual}
Let $A\in\scrC(\bfX)$
and let $\varOmega\subset\C\setminus\sigma(A)$
be
such that $\sigma_{\mathrm{ess}}(A)\cap\p\varOmega\ne\emptyset$.
We say that a point
$z_0\in\sigma_{\mathrm{ess}}(A)\cap\p\varOmega$
is a
\emph{point of the essential spectrum of rank $r\in\N_0$
relative to $(\bfE,\bfF,\varOmega)$}
if it is the smallest nonnegative integer
for which there is
an operator
$\calB\in\scrB_{00}(\bfF,\bfE)$
of rank $r$
such that
$\varOmega\cap\sigma(A+B)\cap\mathbb{D}_\delta(z_0)=\emptyset$
with some $\delta>0$,
where $B=\imath\circ\calB\circ\jmath\in\scrB_{00}(\bfX)$,
and such that the following limit exists:
\begin{eqnarray}\label{lim}
(A+B-z_0 I_\bfX)^{-1}_{\bfE,\bfF,\varOmega}:=
\lim\sb{z\to z_0,\,z\in\varOmega\cap\mathbb{D}_\delta(z_0)}
\jmath\circ (A+B-z I_\bfX)^{-1}\circ\imath
:\;\bfE\to\bfF,
\end{eqnarray}
with the convergence in the weak 
operator topology of $\scrB(\bfE,\bfF)$.
\end{definition}

\begin{itemize}
\item
If $r=0$,
so that the limit \eqref{lim} with $B=0$ exists in the
weak 
operator topology,
then $z_0$ is called
a \emph{regular point of the essential spectrum
relative to $(\bfE,\bfF,\varOmega)$}.
We will also say that the resolvent of $A$
\emph{satisfies the limiting absorption principle
at $z_0$
relative to $(\bfE,\bfF,\varOmega)$}.

\item
If $r\ge 1$,
then $z_0$ is called
an \emph{exceptional point of rank $r$}
relative to $(\bfE,\bfF,\varOmega)$.
We will also say that
$z_0$ is a \emph{virtual level}
of rank $r$
relative to $(\bfE,\bfF,\varOmega)$.
\end{itemize}

We also define virtual states.

\begin{definition}[Virtual states]\label{def-virtual-state}
Let $\calB\in\scrB_{00}(\bfF,\bfE)$ be such that
the limit \eqref{lim} exists in the weak operator topology and let $B=\imath\circ\calB\circ\jmath$. If $\Psi\in\bfF\setminus\{0\}$
is in $\Range\big((A+B-z_0 I_\bfX)^{-1}_{\bfE,\bfF,\varOmega}\big)$
and satisfies $(\hatA-z_0 I_\bfF)\Psi=0$,
with $\hatA$ the closed extension of $A$ onto $\bfF$
from Assumption~\ref{ass-virtual},
then $\Psi$ is called a \emph{virtual state} of $A$
corresponding to the virtual level $z_0$
relative to $(\bfE,\bfF,\varOmega)$.
\end{definition}

\begin{example}
\label{example-laplace}
For the resolvent of the Laplacian in one dimension,
the point $z_0=0$ is a 
singularity:
the integral kernel
of $(-\Delta-z I)^{-1}$,
\begin{equation}
\label{def-r-1}
R(x,y;z)
=\frac{e^{-\abs{x-y}\sqrt{-z}}}{2\sqrt{-z}},
\qquad
\mbox{
$\Re\sqrt{-z}>0$
\ for
\ $z\in\C\setminus\overline{\R_{+}}$,
}
\end{equation}
does not have a limit
as a mapping $L^2_s\to L^2_{-s}$
as $z\to z_0$,
$z\in\C\setminus\overline{\R_{+}}$, $s\geq 1$.
At the same time,
if
$v\in C^\infty_{\mathrm{comp}}
(\R,\R)$
is nonnegative and not identically zero, then,
by \cite[Lemma 3.3, Theorem 3.4]{virtual-levels},
$\sigma(-\Delta+v)
=
\sigma_{\mathrm{ess}}(-\Delta+v)
=[0,+\infty)$
and 
any $\Lambda_0\ge 0$
is a regular point of the essential spectrum
of $-\Delta + v$ 
relative to
$\big(L^2_s(\R),\,L^2_{-s}(\R),\,\C^{\pm}\big)$
with $s\ge 1$
(relative to
$\big(L^2_s(\R),\,L^2_{-s}(\R),\,\C\setminus\overline{\R_+}\big)$
if $\Lambda_0=0$). Moreover, the convergence 
of the resolvent $(-\Delta+v-z)^{-1}$
in $\scrB(L^2_s(\R),\,L^2_{-s}(\R))$
as $z$ tends to $z_0\in [0,+\infty)$
holds in 
the strong operator topology.

Hence $0$ is a virtual level of $-\Delta$
relative to
$\big(L^2_s(\R),\,L^2_{-s}(\R),\,\C\setminus\overline{\R_+}\big)$. The solutions $\theta$
to $-\Delta\theta=0$ are affine functions. If $s\in [1,3/2]$, only constant solutions are in $L^2_{-s}(\R)$. So $0$ is a virtual level of rank $1$.

Let us also mention that 
the resolvent of 
$-\Delta+v\lanle v,\cdot\ranle$
(with $v$ as above)
has a limit as $z\to z_0=0$,
$z\in\C\setminus\overline{\R_{+}}$.
This is another way of showing
that this virtual level
is of rank one since
it is removed by a particular
rank one perturbation;
see~\cite[Theorem 4.1]{virtual-levels}
(the same result
but for the Laplacian in $\R^2$).
\end{example}

We will use the following assertion.
\begin{lemma}[Jensen--Kato lemma {\protect \cite[Lemma 2.4]{virtual-levels}}]
\label{lemma-jk}
Let the embeddings
$\bfE\mathop{\longhookrightarrow}\limits\sp{\imath}
\bfX\mathop{\longhookrightarrow}\limits\sp{\jmath}
\bfF$ be continuous,
and let $A\in\scrC(\bfX)$ satisfy Assumption~\ref{ass-virtual}.
Let $\varOmega\subset\C\setminus\sigma(A)$
and let $z_0\in\sigma_{\mathrm{ess}}(A)\cap\p\varOmega$
be a regular point of $A$
relative to
$(\bfE,\bfF,\varOmega)$:
that is, we assume that
the mapping
$\jmath\circ (A-z I_\bfX)^{-1}\circ\imath:\,\bfE\to\bfF$,
$z\in\varOmega$,
has a limit as $z\to z_0$, $z\in\varOmega$,
in the weak operator topology of $\scrB(\bfE,\bfF)$,
denoted by
$(A-z_0 I_\bfX)^{-1}_{\bfE,\bfF,\varOmega}:\,\bfE\to\bfF$.
Then:
\begin{enumerate}
\item
\label{lemma-jk-jk1}
There exists $\alpha\in\scrC(\bfF,\bfE)$
with $\dom(\alpha)=\Range\big((A-z_0 I_\bfX)^{-1}_{\bfE,\bfF,\varOmega}\big)$
such that
\[
\jmath\circ\imath\circ\alpha
=(\hatA-z_0I_\bfF)
\at{\Range\big((A-z_0 I_\bfX)^{-1}_{\bfE,\bfF,\varOmega}\big)}
\]
and such that
$\alpha:\,\dom(\alpha)\to\bfE$
is invertible with the
inverse $(A-z_0 I_\bfX)^{-1}_{\bfE,\bfF,\varOmega}$.
In particular,
\begin{eqnarray*}
&
\ker\big((A-z_0 I_\bfX)^{-1}_{\bfE,\bfF,\varOmega}\big)
=
\{0_\bfE\},
\qquad
\Range
\big((A-z_0 I_\bfX)^{-1}_{\bfE,\bfF,\varOmega}\big)
\subset
\doma,
\\[1ex]
&
(\hatA-z_0 I_\bfF)
(A-z_0 I_\bfX)^{-1}_{\bfE,\bfF,\varOmega}
=
\jmath\circ\imath,
\\[1ex]
&
(A-z_0 I_\bfX)^{-1}_{\bfE,\bfF,\varOmega}
\circ (\jmath\circ\imath)^{-1}\circ
(\hatA-z_0 I_\bfF)
\at{\Range\big((A-z_0 I_\bfX)^{-1}_{\bfE,\bfF,\varOmega}\big)}
=
I_{\Range((A-z_0 I_\bfX)^{-1}_{\bfE,\bfF,\varOmega})}.
\end{eqnarray*}
\item
\label{lemma-jk-jk2}
If $\phi\in\bfE$, $\imath(\phi)\in\dom(A)$,
and $(A-z_0 I_\bfX)\imath(\phi)\in\imath(\bfE)$,
then
$
\jmath\circ\imath(\phi)\in\Range\big((A-z_0 I_\bfX)^{-1}_{\bfE,\bfF,\varOmega}\big).
$
Moreover,
\[
\jmath\circ\imath(\phi)
=
(A-z_0 I_\bfX)^{-1}_{\bfE,\bfF,\varOmega}\phi_1
\quad
\mbox{with}
\quad
\phi_1=\imath^{-1}\circ (A-z_0 I_\bfX)\imath(\phi).
\]
\end{enumerate}
\end{lemma}
We now consider a more restricted framework
of $\bfX$ being a
(complex, infinite-dimensional) Hilbert space,
with the scalar product
$
\lanle\,\cdot\,,\,\cdot\,\ranle_{\bfX}
$,
which we consider
to be $\C$-antilinear
in the first argument.
We assume that 
the mapping
\[
\jmath(\bfX)\times\bfE
\to\C,
\qquad
(\phi,\psi)
\mapsto
\lanle\jmath^{-1}(\phi),\imath(\psi)\ranle_\bfX
\]
extends continuously to $\bfF\times \bfE$
and denote this extension by
$\lanle\,\cdot\,,\,\cdot\,\ranle_{\bfF,\bfE}$.
This extension defines an antilinear embedding
of $\bfF$ into $\bfE^*$ 
which is dense (since $\phi\in \bfE$ is in the annihilator if $\imath(\phi)\in \bfX^\bot$). We assume it has a closed range and hence is a continuous bijection, denoted by
\begin{equation}\label{def-sigma}
\sigma:\,\bfF\to\bfE^*.
\end{equation}
We similarly define 
$\lanle\,\cdot\,,\,\cdot\,\ranle_{\bfE,\bfF}$.
This second  extension defines an antilinear embedding
of $\bfE$ into $\bfF^*$ and,
assuming again
that it has closed range, we can define
$\upmu:\,\bfE\to\bfF^*$.
Alternatively, note that $\sigma^*$ is a continuous linear bijection from $\bfE^{**}$ to $\bfF^*$.
Composing with the canonical evaluation mapping
$J_{\bfE}:\,\bfE\to\bfE^{**}$,
we obtain a continuous antilinear bijection from $\bfE$ to $\bfF^*$ which is equal to $\upmu$:
\begin{equation}
\label{def-tau}
\upmu=\sigma^*\circ J_{\bfE}:
\;\bfE\to\bfF^*.
\end{equation}


We recall that the conjugate
of $T$,
denoted by
$T^*:\,\bfF^*\to\bfE^*$
(sometimes called dual),
is defined by
$
\langle T^*\xi,\phi\rangle_{\bfE}
=
\langle \xi,T\phi\rangle_{\bfF}$
in the case
when $T$ is bounded;
for
$T\in\scrC(\bfE,\bfF)$,
it is defined as an operator
with the domain
\[
\dom(T^*)
=\big\{
\eta\in\bfF^*
\sothat
\exists\xi\in\bfE^*,
\ \forall \phi\in\dom(T),
\langle\eta,T\phi\rangle_{\bfF}
=
\langle\xi,\phi\rangle_{\bfE}
\big\},
\]
with $T^*:\,\eta\mapsto\xi$.
Here is an immediate corollary of \cite[Theorem 2.23]{virtual-levels}:
\begin{proposition}
\label{theorem-adjoint}
Let $\varOmega\subset\C\setminus\sigma(A)$,
and let
$z_0\in\sigma_{\mathrm{ess}}(A)\cap\p\varOmega$.
\begin{enumerate}
\item
\label{theorem-adjoint-1}
The mapping
$\jmath\circ (A-z I_\bfX)^{-1}\circ\imath$
converges in the weak operator topology of
$\scrB(\bfE,\bfF)$ as $z\to z_0$, $z\in\varOmega$,
if and only if
the mapping
$\imath^*\circ (A^*-\zeta I_{\bfX^*})^{-1}\circ\jmath^*$
converges in the weak
operator topology of
$\scrB(\bfF^*,\bfE^*)$ as $\zeta\to\bar z_0$,
$\zeta\in\varOmega^*$,
where
$
\varOmega^*
=\big\{\zeta\in\C\sothat\bar\zeta\in\varOmega\big\}.
$

\item
\label{theorem-adjoint-3}
Assume that
$
\left\{\phi\in\bfE\sothat A\imath(\phi)\in\imath (\bfE)\right\}$
is dense in $\bfE$.
Then 
$\zeta_0\in\sigma_{\mathrm{ess}}(A^*)$
is of rank $r\in\N$ relative to $\big(\bfF^*,\bfE^*,\varOmega^*\big)$
if and only if $\bar\zeta_0\in\sigma_{\mathrm{ess}}(A)$
is of rank $r$ relative to
$(\bfE,\bfF,\varOmega)$.
\end{enumerate}
\end{proposition}

\begin{definition}
\label{def-adjoint}
For
$T\in \scrB(\bfE,\bfF)$,
its adjoint 
$T'\in\scrB(\bfE,\bfF)$
is defined by
$
\lanle T' \chi,\phi\ranle_{\bfF,\bfE}
=
\lanle  \chi,T \phi\ranle_{\bfE,\bfF}$,
for all
$\phi,\,\chi\in\bfE$.
If
$T\in\scrC(\bfE,\bfF)$
is an unbounded operator
with dense domain
$\dom(T)$,
we define the domain
of $T'$ by
\[
\dom(T')
=\big\{
\chi\in\bfE
\sothat
\exists\theta\in\bfF,
\ \forall \phi\in\dom(T),
\lanle\chi,T\phi\ranle_{\bfE,\bfF}
=
\lanle\theta,\phi\ranle_{\bfF,\bfE}
\big\}.
\]
Since $T$
is densely defined,
such $\theta\in\bfF$ is unique;
we define
$T'\in\scrC(\bfE,\bfF)$
by
\begin{align}\label{def-prime}
T':\,
\dom(T')\ni
\chi
\mapsto\theta.
\end{align}
\end{definition}

\begin{remark}
We consider the
\emph{conjugate},
or \emph{dual} operator
$T^*$
as defined
with respect to the dual coupling
$\langle\,\cdot\,,\,\cdot\,\rangle$
and the \emph{adjoint operator}
with respect to
the scalar product
$\lanle\,\cdot\,,\,\cdot\,\ranle$,
following
the terminology from 
\cite[Chapter 6]{MR617913}
and
\cite[Chapter 2.2.14]{pietsch2007history}.
We note that
\[
\sigma\circ T'= T^* \circ\upmu:\;
\bfE\to\bfE^*
\quad
\mbox{
on $\ \dom(T')$.
}
\]
Hence, if $z$ is from the resolvent set of $T$, then $\bar{z}$ is from the resolvent set of $T'$ (its adjoint as a densely defined operator in $\bfX$).
\end{remark}

Assume that
the adjoint of $A$
(in the sense of
Definition~\ref{def-adjoint}),
$A':\,\bfX\to\bfX$,
has a closed extension to $\bfF$ in the sense of Assumption~\ref{ass-virtual}.
If $R(z)=\jmath\circ (A-zI_\bfX)^{-1}\circ\imath$, then
its adjoint is
$R(z)'=\jmath\circ (A'-\bar{z}I_\bfX)^{-1}\circ\imath$. 
It follows that if $z_0$ is a regular point of $A$
relative to $(\bfE,\bfF,\varOmega)$, then $ R(z)' $ has a limit 
$(A'-\bar z_0 I_\bfX)_{\bfE,\bfF,\varOmega^*}^{-1}$ 
in the weak operator topology of $\scrB(\bfE,\bfF)$ such that
\begin{align}\label{sa}
 \sigma\circ (A'-\bar z_0 I_\bfX)_{\bfE,\bfF,\varOmega^*}^{-1}
 = 
 (A^*-\bar z_0 I_\bfX)_{\bfF^*,\bfE^*,\varOmega^*}^{-1}\circ \upmu;
\end{align}
that is,
$\bar z_0$ is a 
regular point
of $A'$
relative to
$(\bfE,\bfF,\varOmega^*)$
(see \cite[Theorem 2.23\,{\it (1)}]{virtual-levels}).
Let
\begin{align}
\label{dom-alpha}
&
\alpha:\;
\bfF\to\bfE,
\qquad
\dom(\alpha)
=\Range\big(
(A-z_0 I_\bfX)^{-1}_{\bfE,\bfF,\varOmega}
\big),
\\
\label{dom-beta}
&
\beta:\;
\bfF\to\bfE,
\qquad
\dom(\beta)
=\Range\big(
(A'-\bar z_0 I_\bfX)^{-1}_{\bfE,\bfF,\varOmega^*}
\big)
\end{align}
be the mappings
from Lemma~\ref{lemma-jk}
associated with $A-z_0 I_\bfX$
and 
$A'-\bar z_0 I_\bfX$
(relative to
$(\bfE,\bfF,\varOmega)$
and
$(\bfE,\bfF,\varOmega^*)$,
respectively).
Applying to
\eqref{sa}
$\alpha^*$ on the left
and $\beta$ on the right
(and using relations from Lemma~\ref{lemma-jk}~\itref{lemma-jk-jk1}), one has:
\begin{align}
\label{alpha-sigma}
\alpha^*\circ \sigma= \upmu\circ \beta
\quad
\mbox{on}
\ \ \dom(\beta).
\end{align}

\begin{lemma}
\label{lemma-alpha-is-beta}
$\beta$ coincides with
the adjoint $\alpha'$
restricted onto
$\dom(\beta)$.
\end{lemma}

\begin{proof}
For any
$\xi,\,\eta\in\bfF$
such that $\xi\in\dom(\beta)$,
$\eta\in\dom(\alpha)$,
using \eqref{alpha-sigma},
we have:
\[
\lanle\beta(\xi),\eta\ranle_{\bfE,\bfF}
=
\langle\upmu\circ\beta(\xi),\eta\rangle_{\bfF}
=
\langle\alpha^*\circ\sigma(\xi),\eta\rangle_{\bfF}
=
\langle\sigma(\xi),\alpha\eta\rangle_{\bfE}
=
\lanle\xi,\alpha\eta\ranle_{\bfF,\bfE}
.
\]
It follows that $\xi\in \dom(\alpha')$,
and then
\[
\langle\upmu\circ\beta(\xi),\eta\rangle_{\bfF}
=
\lanle\xi,\alpha\eta\ranle_{\bfF,\bfE}
=
\lanle\alpha'\xi,\eta\ranle_{\bfE,\bfF}
=
\langle
\upmu(\alpha'\xi),\eta
\rangle_{\bfF};
\]
thus, since $\dom(\alpha)$ is dense,
$
\upmu\circ\beta
=\upmu\circ\alpha'$ on $\dom(\beta)$
which implies by
\eqref{alpha-sigma}
that
$\beta=\alpha'$
on $\dom(\beta)$.
\end{proof}

\subsection{Generalization
of the limiting absorption principle}
\label{Sec:GenLAP}

We need a version of the limiting absorption principle that allows for additional parameters which may change the essential spectrum.
Here we present
a small extension which is sufficient for the intended applications.

Let
$v\in C^\infty_{\mathrm{comp}}
(\R,\R)$
be nonnegative and not identically zero.
Then
zero is a regular point of the essential spectrum
of $-\Delta + v$ 
relative to
$\big(L^2_s(\R),\,L^2_{-s}(\R),\,\C\setminus[0,+\infty)\big)$, $s\geq 1$, and
the convergence 
of the resolvent $(-\Delta+v-z I)^{-1}$, as $z\to 0$, $z\not\in\overline{\R_{+}}$
(or $z\to z_0\in\R_{+}$
with either $z\in\C^{+}$
or $z\in\C^{-}$)
in $\scrB\big(L^2_s(\R),\,L^2_{-s}(\R)\big)$ 
holds in 
the strong operator topology
(cf. Example~\ref{example-laplace}).
We
denote
\[
V(x)=v(x)I_{2N}
\in C^\infty_{\mathrm{comp}}(\R,\End(\C^{2N})),
\]
with some
$N\in\N$.
Let us consider the operator
\[
H_0(\zeta,\mu):=J((-\Delta+1)I_{2N}+V-\mu I_{2N}) - \zeta I_{2N}:
\;
L^2(\R,\C^{2N})
\to
L^2(\R,\C^{2N}),
\]
$\dom(H_0(\zeta,\mu))
=
H^2(\R,\C^{2N})$,
with $\mu,\,\zeta\in\C$,
$J\in\End(\C^{2N})$
and $J^2=-I_{2N}$ and $J^*=-J$.
For brevity,
in this section we
will not write
$I_N$ and $I_{2N}$
explicitly,
so that e.g. $H_0(\zeta,\mu)$
can be written as
$J(-\Delta+1+V-\mu) - \zeta$.

Let
\[
(\zeta_0,\mu_0)=(\jj\Lambda_0,0), \quad \Lambda_0\geq 1.
\]
Denote
\begin{equation}\label{def-varOmega}
\varOmega
=\begin{cases}
\C_{+}\quad \mbox{or} \quad\C_{-},
&\Lambda_0>1,
\\
\C\setminus\jj
\big((-\infty,-1]\cup[1,+\infty)\big),
&\Lambda_0=1,
\end{cases}
\end{equation}
so that
$\varOmega\cap
\sigma(\pm\jj(-\Delta+V+1))=\emptyset$.

\begin{lemma}\label{Lemma:OneBis}
Let $s\ge 1$.
The operator $H_0(\zeta,\mu)$ is invertible (as an operator acting in $L^2(\R,\C^{2N})$)
and $H_0(\zeta,\mu)^{-1}$ has a limit in the
strong operator topology
of $\scrB\big(L^2_s(\R,\C^{2N}),L^2_{-s}(\R,\C^{2N})\big)$ as
$(\zeta,\mu)\to (\zeta_0,\mu_0)$,
$\zeta+\jj\mu\in\varOmega$,
$\zeta-\jj\mu\not\in\jj(-\infty,-1]$.
We denote this limit by
\[
 H_0(\zeta_0,\mu_0)^{-1}_{L^2_s(\R,\C^{2N}),\,L^2_{-s}(\R,\C^{2N}),\,\mathfrak{W}}
:=
\mathop{\mathrm{s\mbox{-}lim}}\sb{
\substack{
(\zeta,\mu)\to (\zeta_0,\mu_0)
\\
\zeta+\jj\mu
\in \varOmega
\\
\zeta-\jj\mu
\not\in\jj(-\infty,-1]
}
}
H_0(\zeta,\mu)^{-1},
\]
where
\[
\mathfrak{W}:=
\big\{(\zeta,\mu)\in\C\times\C
\sothat
\ \zeta+\jj\mu\in\varOmega,
\ \ \zeta-\jj\mu\not\in
\jj(-\infty,-1]
\big\}.
\]
This limit coincides with
\[
\big(J(-\Delta+1+V)-\zeta_0\big)^{-1}
_{L^2_s(\R,\C^{2N}),L^2_{-s}(\R,\C^{2N}),\varOmega}
:=
\mathop{\mathrm{s\mbox{-}lim}}_{\zeta\to\zeta_0,\zeta\in\varOmega}
\big(J(-\Delta+1+V)-\zeta\big)^{-1}.
\]
\end{lemma}
\begin{proof}
Since $V$ commutes with $J$,
the operator
$H_0(\zeta,\mu)$ is
unitarily equivalent
to
$$
\begin{bmatrix}
\jj (-\Delta+ 1 + v -\mu)-\zeta&0\\
0&-\jj (-\Delta+ 1 + v -\mu)-\zeta
\end{bmatrix}
:\;
L^2(\R,\C^{2N})
\to L^2(\R,\C^{2N}).
$$
The upper block is invertible
for $\zeta+\jj\mu
\in\varOmega$
as an operator in $L^2(\R,\C^N)$
(since $\varOmega$ is inside the resolvent set of
$\jj(-\Delta+1+v)$)
and has a limit
as a mapping
$L^2_s(\R,\C^N)\to L^2_{-s}(\R,\C^N)$
(in the strong operator topology)
as
$\zeta+\jj\mu\to
\zeta_0+\jj\mu_0
=
\jj\Lambda_0$
since $-\Delta+1+v$ does not
have virtual levels anywhere
in the essential spectrum.
This limit coincides with
$\big(\jj(-\Delta+1+v)-\zeta_0\big)^{-1}_{L^2_s,L^2_{-s},\varOmega}$
(see \eqref{lim}).

The lower block is invertible
as an operator in $L^2(\R,\C^N)$
since $\zeta-\jj\mu\not\in
\jj(-\infty,-1]$
and thus
belongs to the resolvent set
of $-\jj(-\Delta+1+v)$
and has a limit
as $\zeta-\jj\mu
\to \zeta_0-\jj\mu_0
=\jj\Lambda_0
$
(in the norm topology of $L^2(\R,\C^N)$)
since the limit point
$
\jj\Lambda_0$
also belongs to this resolvent set.
Of course, this limit,
$\big(-\jj(-\Delta+1+v)-\zeta_0\big)^{-1}$,
considered as a mapping
$L^2_s(\R,\C^N)\to L^2_{-s}(\R,\C^N)$,
coincides with
\[
\mathop{\mathrm{s\mbox{-}lim}}_{
\substack{
\zeta\to \zeta_0,
\,\zeta\in\varOmega
}
}
\big(-\jj(-\Delta+1+v)-\zeta\big)^{-1}.
\]
This concludes the proof.
\end{proof}

\begin{lemma}
\label{lemma-3}
Let $s\ge 1$.
Let
$\calW\in\scrB_0
 \big(H^2_{-s}(\R,\C^{2N}),L^2_s(\R,\C^{2N})\big)$.
Let
$W:=\imath\circ\calW\circ\jmath
:\,L^2(\R,\C^{2N})\to L^2(\R,\C^{2N})$
(then it is $\Delta$-compact)
and assume that
$\zeta_0=\jj\Lambda_0$,
with $\Lambda_0\ge 1$,
is a regular point of
$J(-\Delta+1+V)+W$ relative to
$\big(L^2_s(\R,\C^{2N}),\,L^2_{-s}(\R,\C^{2N}),\,
\varOmega
\big)$,
with $\varOmega\subset\C$
from \eqref{def-varOmega}.
Then
there is $\delta\in(0,1)$ such that
the resolvent
\[
 \big( J(-\Delta+1+V-\mu)
 +W
 -\zeta\big)^{-1}
\]
is bounded from
$L^2_s(\R,\C^{2N})$ to $L^2_{-s}(\R,\C^{2N})$
uniformly in
$(\zeta,\mu)
\in
\mathbb{D}_\delta(\jj\Lambda_0)
\times
\mathbb{D}_\delta(0)
$
and satisfying
$\zeta+\jj\mu\in\varOmega$.
\end{lemma}

\begin{proof}
We note that
since
$(\zeta,\mu)
\in
\mathbb{D}_\delta(\jj\Lambda_0)
\times
\mathbb{D}_\delta(0)
$,
with $\delta\in(0,1)$,
for any $\Lambda'\ge 1$
one has:
\[
\abs{\zeta-\jj\mu-(-\jj\Lambda')}
=\abs{\zeta-\jj\mu-\jj\Lambda_0
+\jj(\Lambda_0+\Lambda')}
\ge\Lambda_0+\Lambda'-
\abs{\zeta-\jj\Lambda_0}-\abs{\jj\mu}
\ge
\Lambda_0+\Lambda'-2\delta>0;
\]
therefore,
$\zeta-\jj\mu\not\in\jj(-\infty,-1]$.
Since we also require that
$\zeta+\jj\mu\in\varOmega$,
the operator
$J(-\Delta+1+V-\mu)-\zeta$
has a bounded inverse in $L^2$
(cf. Lemma~\ref{Lemma:OneBis}).
Then
one can see that
\[
J(-\Delta+1+V-\mu)+W - \zeta
=
\big(J(-\Delta+1+V-\mu) - \zeta\big)
\big(1 +
\big(J(-\Delta+1+V-\mu)
-\zeta\big)^{-1}W\big)
\]
is invertible (as an operator acting in $L^2(\R,\C^{2N})$), with
\begin{align*}
&
\jmath\circ\big( J(-\Delta+1+V
-\mu)+W -\zeta\big)^{-1}\circ\imath
\\
&=
\big(I_{L^2_{-s}} +\jmath\circ\left( J(-\Delta+1+V-\mu)
-
\zeta\right)^{-1}\circ
\imath\circ\calW\big)^{-1}
\circ \jmath\circ\big( J(-\Delta+1+V-\mu)
-
\zeta\big)^{-1}\circ\imath
\end{align*}
bounded from $L^2_s(\R,\C^{2N})$ to $L^2_{-s}(\R,\C^{2N})$ for
$(\zeta,\mu)
\in
\mathbb{D}_\delta(\jj\Lambda_0)
\times
\mathbb{D}_\delta(0)
$
such that
$\zeta+\jj\mu\in\varOmega$
uniformly
in $(\zeta,\mu)$
close to $(\zeta_0,\mu_0)
=(\jj\Lambda_0,0)$,
as long as the operator
\[
I_{L^2_{-s}} +\jmath\circ\big( J(-\Delta+1+V-\mu)
-
\zeta\big)^{-1}\circ\imath\circ \calW
\]
is invertible with bounded inverse in $L_{-s}^2(\R,\C^{2N})$.
For that purpose it is enough
for the Fredholm operator
in the limit $\mu\to 0$, $\zeta\to \jj\Lambda_0$,
$\zeta+\jj\mu\in\varOmega$,
$\zeta-\jj\mu\not\in\jj(-\infty,-1]$,
given by
\begin{align}\label{fredBis}
I_{L^2_{-s}} +H_0(\zeta_0,\mu_0)^{-1}_{L^2_s(\R,\C^{2N}),L^2_{-s}(\R,\C^{2N}),
\mathfrak{W}}\calW,
\end{align}
to have zero kernel. 
Indeed, by Lemma~\ref{Lemma:OneBis},  
$H_0(\zeta,\mu)^{-1}$ tends to 
\[
H_0(\zeta_0,\mu_0)^{-1}_{L^2_s(\R,\C^{2N}),L^2_{-s}(\R,\C^{2N}),
\mathfrak{W}}
\]
in the
strong operator topology
of $\scrB\big(L^2_s(\R,\C^{2N}),L^2_{-s}(\R,\C^{2N})\big)$ as
$(\zeta,\mu)\to (\zeta_0,\mu_0)$,
with
$\zeta+\jj\mu\in\varOmega$
and
$\zeta-\jj\mu\not\in\jj(-\infty,-1]$,
while $\calW$ is compact from $H^2_{-s}(\R,\C^{2N})$ to $L^2_s(\R,\C^{2N})$ ($\Delta$-compact in $L^2_{-s}(\R,\C^{2N})$; see~\cite[Appendix B]{virtual-levels}).
Hence
the operator function $I_{L^2_{-s}} +\jmath\circ\big( J(-\Delta+1+V-\mu)
-
\zeta\big)^{-1}\circ\imath\circ \calW$
converges 
in the
uniform operator topology
of $\scrB\big(L^2_s(\R,\C^{2N}),L^2_{-s}(\R,\C^{2N})\big)$
to the operator in~\eqref{fredBis};
see e.g.~\cite[Lemma A.4]{virtual-levels}.
By Lemma~\ref{Lemma:OneBis},
the operator \eqref{fredBis} is equal to
$$
I_{L^2_{-s}} +
\big(J(-\Delta+1+V)
- \zeta_0\big)^{-1}_{L^2_s(\R,\C^{2N}),L^2_{-s}(\R,\C^{2N}), \varOmega}
\calW.
$$
By \cite[Lemma~2.4]{virtual-levels},
the kernel of the above operator
is the space of virtual states of
$J(-\Delta+1+V)+W$
corresponding to
$\zeta_0=\jj\Lambda_0$
relative to the triple
$\big(L^2_s(\R,\C^{2N}),\,L^2_{-s}(\R,\C^{2N}),\,\varOmega\big)$,
which is trivial by the assumption
of the lemma.
\end{proof}

\section{Rayleigh--Schr\"odinger perturbation theory
for the linearization operator}
\label{sect-rs}

In this section,
we assume that
$\bfX$ is an infinite-dimensional
separable Hilbert space over $\C$
and that $\bfE$, $\bfF$ are the Banach
spaces with continuous embeddings
\[
\bfE
\mathop{\longhookrightarrow}\sp{\imath}
\bfX
\mathop{\longhookrightarrow}\sp{\jmath}
\bfF.
\]
We develop a Rayleigh--Schr\"odinger-type perturbation theory, Theorem~\ref{theorem-rs}, for $L$ and $JL$, where $L$ is a selfadjoint operator
on $\bfX$
bounded from below and $J$ a unitary skew-symmetric operator.
This will provide a criterion for
excluding the persistence of virtual levels and bifurcations
of eigenvalues from virtual levels
in a perturbative approach.
A related result
in the NLS context appears in
\cite[Proposition 3.4]{cuccagna2005bifurcations}.

\begin{theorem}
[Rayleigh--Schr\"odinger perturbation theory
for the linearization operator]
\label{theorem-rs}
Let
$\bfX$ be a Hilbert space and let
$L\in\scrC(\bfX)$
be selfadjoint, bounded below,
and assume that
\[
\sigma_{\mathrm{ess}}(L)
=
[\Lambda,+\infty),
\qquad
\Lambda>0.
\]
Assume that if $\psi$ is an eigenvector corresponding to
some $z\in\sigma_{\mathrm{d}}(L)$,
then $\psi\in \imath(\bfE)$
and
$\imath(\dom(L_{\bfE\shortto\bfE}))$
is dense in $\bfX$ for the graph norm of $L$.
Assume that
$L$ has a closed extension
$\hat{L}$
to $\bfF$.

Let
$\calW
\in
C^1\big([0,\tau_0],\scrB\big(\dom(\hat{L}),\bfE\big)\big)
$
be
such that
\[
\calW(0)=0,
\qquad
\calW(\tau)
\in\scrB_0\big(\dom(\hat{L}),\bfE\big),
\qquad
\tau\in[0,\tau_0],
\]
and assume that $W(\tau):=\imath\circ \calW(\tau)\circ\jmath$
is symmetric.

Denote
\[
L(\tau)=L+W(\tau),
\qquad
\tau\in[0,\tau_0].
\]

\begin{enumerate}
\item
\label{theorem-rs-part1}
Let
$\Lambda$
be a genuine virtual level of $L$ of rank $1$
relative to $(\bfE,\bfF,\varOmega_\delta)$,
where
\[
\varOmega_\delta:=
\mathbb{D}_\delta(\Lambda)
\setminus[\Lambda,+\infty),
\]
with some $\delta>0$.

We assume that 
\begin{align}
\label{twt}
\lanle\,\varTheta\,,\p_\tau\calW(\tau)\at{\tau=0}\,\varTheta\,\ranle_{\bfF,\bfE}>0
\end{align}
where $\varTheta\in\bfF\setminus\{0\}$
is a virtual state corresponding to
virtual level $\Lambda$ of $L$.
Then:
\begin{enumerate}
\item
There is
$\tau_*\in(0,\tau_0)$
such that
$\Lambda$
is a regular point
of the essential spectrum
of $L(\tau)$ 
relative to
$(\bfE,\bfF,\varOmega_{\delta/2})$
for $\tau\in(0,\tau_*)$;
\item
For any
$\tau_*\in(0,\tau_0)$,
there is no
continuous
eigenvalue family
$\Lambda_\tau
\in\sigma_{\mathrm{d}}(L(\tau))$,
$\tau\in(0,\tau_*)$,
such that
$\Lambda_\tau<\Lambda$
for $\tau\in(0,\tau_*)$,
$\lim_{\tau\to 0+}\Lambda_\tau=\Lambda$.
\end{enumerate}

\item
\label{theorem-rs-part2}
Let $J\in\scrB(\bfX)$ be a bounded unitary skew-symmetric operator
which is invariant and bounded in $\bfE$
and which admits a bounded extension
onto $\bfF$
(which we also denote by $J$).
Assume that
\[
\sigma_{\mathrm{ess}}(JL)
=
\jj\big(
\R\setminus(-\Lambda,\Lambda)
\big).
\]
Let
$\jj\Lambda$
be a genuine virtual level
of $JL$
of rank $1$
relative to 
$(\bfE, \bfF,\jj\varOmega_\delta)$,
with some
$\delta\in(0,2\Lambda)$.

We assume that
\eqref{twt}
holds
for $\varTheta\in\bfF\setminus\{0\}$
a virtual state corresponding to
virtual level $\jj\Lambda$ of $JL$.
Then:
\begin{enumerate}
\item
\label{theorem-rs-2a}
There is $\tau_*\in(0,\tau_0)$
such that
$\jj\Lambda$ 
is a regular point
of the essential spectrum
of $JL(\tau)$
relative to
$(\bfE,\bfF,\jj\varOmega_{\delta/2})$
for $\tau\in(0,\tau)$;
\item
\label{theorem-rs-2b}
For any
$\tau_*\in(0,\tau_0)$,
there is no
continuous
eigenvalue family
$\jj\Lambda_\tau
\in\sigma_{\mathrm{d}}(JL(\tau))$,
$\tau\in(0,\tau_*)$,
such that
$\Lambda_\tau<\Lambda$
for $\tau\in(0,\tau_*)$,
$\lim_{\tau\to 0+}\Lambda_\tau=\Lambda$.
\end{enumerate}
\end{enumerate}
\end{theorem}


Let us first show how Theorem~\ref{theorem-rs}
allows one to prove the result stated in
Theorem~\ref{Thm:RSIntro}.

\begin{proof}[Proof of Theorem~\ref{Thm:RSIntro}]
We 
will use Theorem~\ref{theorem-rs} with
$J=\begin{pmatrix}0&1\\-1&0\end{pmatrix}$, $\bfX=L^2(\R,\C^2)$ and
\[
L=L_0=\begin{pmatrix}-\Delta+1&0\\
0&-\Delta+1
\end{pmatrix}
+V(0).
\]
As in the proof of Lemma~\ref{lemma-spectrum}, Part~\itref{lemma-spectrum-1},
\[
\sigma_{\mathrm{ess}}(L_0)=[1,\infty)
\quad
\text{ and }
\quad
\sigma_{\mathrm{ess}}(JL_0)=\jj(\R\setminus(-1,1)),
\]
and hence
$\Lambda=1$.

Let
$\bfE=L^2_s(\R,\C^2)$ and
$\bfF=L^2_{-s}(\R,\C^2)$,
with $s\ge 1$;
note that
$L$ has a closed extension 
onto $\bfF$
by \cite[Appendix B]{virtual-levels}.
Let $v=\unity_{[-1,1]}$.
By \cite[Lemma 3.3]{virtual-levels}, the limit $\lim_{z\to0, z\not\in\overline{\R^{+}}}(-\Delta+v-z)^{-1}$ 
exists in the strong operator topology of
$\scrB(L^2_{s},L^2_{-s})$. From~\cite[Theorem 2.5]{virtual-levels}, for any relatively compact perturbation $\calB:\bfF\to\bfE$,
if $z_0=\jj\Lambda$
is a regular point of $JL+B$,
with
$B=\imath\circ\calB\circ\jmath$,
then 
\[
\lim_{z\to \Lambda,\,z\in\varOmega_\delta}
\jmath\circ (JL+B-\jj z I_\bfX)^{-1}\circ\imath
\]
exists in the strong operator topology of $\scrB(\bfE,\bfF)$.

%
%

Recall that
$V(0)$ is an operator of multiplication which is  $\Delta$-compact.
Let $\chi$ be a smooth function with support on $[1,+\infty)$ and equal to $1$ on $[2,+\infty)$, and define 
\[
\eta_n(x)=\chi\Big(\frac{|x|}n\Big), \quad x\in\R.
\]
Then the sequence of operators of multiplication by $\eta_n$ is from $\scrB\big(H^2(\R,\C^2), H^2(\R,\C^2)\big)$ and converges strongly to $0$.
Therefore,
$(V(0)\circ\eta_n )_{n\in\N}$
tends to $0$ in $\scrB\big(H^2(\R,\C^2),L^2(\R,\C^2)\big)$, and for any $\varepsilon>0$ there exists $N>0$ such that for $n\in\N$, $n\geq N$,
\[
\norm{\eta_n V(0)}_{\scrB(H^2(\R,\C^2),L^2(\R,\C^2))}\leq \varepsilon.\]
Let $\psi\in L^2(\R,\C^2)$ be an eigenvector of $L_0$ associated to an eigenvalue $\lambda\in \sigma_{\mathrm{d}}(L_0)\subset (-\infty, 1)$; then,
for $a\in\C$,
\[
e^{a\langle x\rangle}L_0\psi
=\lambda e^{a\langle x\rangle}\psi,
\]
which we rewrite as
\[
\left(A_{a,\lambda}
+\eta_n V(0)
\right)e^{a\langle x\rangle}\psi
=-
(1-\eta_n)V(0)
e^{a\langle x\rangle}\psi,
\]
where $A_{a,\lambda}$ is the matrix operator
\[
\begin{bmatrix}
-\Delta+1-\lambda+a\left(\frac{x}{\langle x\rangle}\partial_x+\partial_x\frac{x}{\langle x\rangle}\right)-
a^2 \frac{x^2}{1+ x^2}
&0 \\
0&-\Delta+1-\lambda+a\left(\frac{x}{\langle x\rangle}\partial_x+\partial_x\frac{x}{\langle x\rangle}\right)
-
a^2 \frac{x^2}{1+ x^2}
\end{bmatrix}.
\]
Note that if
$\abs{a}$ is sufficiently small,
then $A_{a,\lambda}$ is invertible from $H^2(\R,\C^2)$ to $L^2(\R,\C^2)$ and if
$n\in\N$ is sufficiently large,
then $A_{a,\lambda}+V(0)\eta_n$ is invertible. Its inverse 
is bounded and analytic in $a$ for $|a|$ sufficiently small.
Thus, 
for $a\in \jj\R$, we have
\begin{equation}\label{whhh}
e^{a\langle x\rangle}\psi=-
\big(A_{a,\lambda}
+V(0)\circ\eta_n\big)^{-1}
(1-\eta_n) V(0)e^{a\langle x\rangle}\psi,
\end{equation}
with the right-hand side
extending analytically
in $a\in\C$
(with values in $L^2(\R,\C^2)$)
for $\abs{a}$ small,
while the left-hand side extends analytically 
with values
in $L^2(\R,\C^2,e^{-\nu|x|}\mathrm{d}x)$,
$\nu>0$, to $a\in\mathbb{D}_\nu$.
We infer that the identity
\eqref{whhh}
is true for
$\abs{a}$ small. Consequently, the left-hand side is in $L^2(\R,\C^2)$,
so $\psi$ is exponentially decaying and thus in $\bfE$.

Therefore,
the assumptions of
Theorem~\ref{theorem-rs}
are satisfied;
the statement of Theorem~\ref{Thm:RSIntro}
follows.
\end{proof}

\begin{proposition}\label{proposition-rs}
Let $L\in\scrC(\bfX)$
be selfadjoint, bounded below,
and assume that
\[
\sigma_{\mathrm{ess}}(L)
=
[\Lambda,+\infty),
\qquad
\Lambda>0.
\]
Assume that if $\psi$ is an eigenvector corresponding to
some $z\in\sigma_{\mathrm{d}}(L)$,
then $\psi\in \imath(\bfE)$
and
$\imath(\dom(L_{\bfE\shortto\bfE}))$
is dense in $\bfX$ for the graph norm of $L$.
Assume that
$L$ has a closed extension
$\hat{L}$
onto $\bfF$.
Let ${\mathcal{O}}\subset \R^d$, $d\in\N$,  
be an open set such that $0\in \partial \mathcal{O}$,
and
let
$\calW
\in
C\big(\overline{\cal O},\scrB\big(\dom(\hat{L}),\bfE)\big)
$
be
such that
\[
\calW(0)=0,
\qquad
\calW(\bm\tau)
\in\scrB_0\big(\dom(\hat{L}),\bfE\big),
\qquad
\bm\tau\in\mathcal{O},
\]
and that
$W(\bm\tau):=\imath\circ \calW(\bm\tau)\circ\jmath$
is symmetric.

Denote
\[
L(\bm\tau)=L+W(\bm\tau),
\qquad
\bm\tau\in\overline{\mathcal{O}}.
\]
%
%
%
%
%
Let $J\in\scrB(\bfX)$ be a bounded unitary skew-symmetric operator
which is invariant and bounded in $\bfE$
and which admits a bounded extension
onto $\bfF$
(which we also denote by $J$).
Assume that
\[
\sigma_{\mathrm{ess}}(JL)
=
\jj\big(
\R\setminus(-\Lambda,\Lambda)
\big).
\]
Let
$\jj\Lambda$
be a genuine virtual level
of $JL$
of rank $1$
relative to
$(\bfE, \bfF,\jj\varOmega_\delta)$,
where
\[
\varOmega_\delta:=
\mathbb{D}_\delta(\Lambda)
\setminus[\Lambda,+\infty),
\]
with some
$\delta\in(0,2\Lambda)$.

If
$\ \jj\Lambda_{\bm\tau}
\in\sigma_{\mathrm{d}}(JL(\bm\tau))$,
$\bm\tau\in\mathcal{O}$,
is a family of
eigenvalues
such that $\Lambda_{\bm\tau}<\Lambda$,
$\lim_{\bm\tau\to 0, \bm\tau \in
\mathcal{O}
}\Lambda_{\bm\tau}=\Lambda$,
then there exists
an open set
${\mathcal{O} }'\subset {\mathcal{O}}$,
with $0\in \partial {\mathcal{O}}'$,
such that
eigenvalues
$\jj\Lambda_{\bm\tau}$
are simple for $\bm\tau\in\mathcal{O}'$,
and if
$\Psi_{\bm\tau}\in\bfX\setminus\{0\}$
are the corresponding eigenvectors
satisfying $\norm{\jmath(\Psi_{\bm\tau})}_{\bfF}=1$,
$\bm\tau\in\mathcal{O}$,
then
\begin{equation}\label{Prop-Eq:JPositive}
\lim_{\bm\tau \to 0,\, \bm\tau\in 
{\mathcal{O}}}\jj\lanle J \Psi_{\bm\tau},
\Psi_{\bm\tau}\ranle_\bfX
=+\infty.
\end{equation}
\end{proposition}


\begin{proof}
From~\cite[Remark 2.8]{virtual-levels}, we have
that $W(\bm\tau):=\imath\circ \calW(\bm\tau)\circ\jmath$
is 
relatively compact
with respect to $L$;
that is,
$
W(\bm\tau)
\in\scrB_0\big(\dom(L),\bfX\big)$,
$\bm\tau\in\mathcal{O}$.
Then
\[
W(\bm\tau)
(L-z_1 I_\bfX)^{-1}\in\scrB_0(\bfX)
\]
for some (and then for any)
$z_1\in\C\setminus\sigma(L)$,
and then also
\[
J W(\bm\tau)
(J L-z_2 I_\bfX)^{-1}\in\scrB_0(\bfX)
\]
for some (and then for any)
$z_2\in\C\setminus\sigma(JL)$,
that is,
$JW(\bm\tau)$ is relatively compact
with respect to $JL$:
this follows from
$
J W(\bm\tau)(JL-z_1 J)^{-1}
=
J W(\bm\tau)(L-z_1 I_\bfX)^{-1}J^{-1}
\in\scrB_0(\bfX)$
and
(omitting $\bm\tau$-dependence)
\begin{align*}
J W(JL-z_1 J)^{-1}
-
J W(J L-z_2 I_\bfX)^{-1}
=
J W
(JL-z_1 J)^{-1}
(z_1 J-z_2I_\bfX)
(J L-z_2 I_\bfX)^{-1}
\in\scrB_0(\bfX),
\end{align*}
for $z_1\in \C\setminus\sigma(L)$
and $z_2\in \C\setminus\sigma(JL)$.

By Weyl's theorem
on the stability of the essential spectrum
under relatively compact perturbations
\cite[Theorem 9.2.1]{edmunds2018spectral},
for all
$k\in\{1,\,2,\,3,\,4\}$
and
$\bm\tau\in\overline{\mathcal{O}}$,
\begin{equation}
\label{Prop-ess-k}
\sigma_{\mathrm{ess},k}(L(\bm\tau))
=\sigma_{\mathrm{ess},k}(L)
=[\Lambda,+\infty),
\qquad
\sigma_{\mathrm{ess},k}(JL(\bm\tau))
=\sigma_{\mathrm{ess},k}(JL)
=
\jj
\big(\R\setminus(-\Lambda,\Lambda)\big)
.
\end{equation}
The first equality
also takes place
for $k=5$
since for selfadjoint operators
all five types of the essential spectrum
coincide \cite[Theorem 9.1.6]{edmunds2018spectral}.
Since
 $\sigma_{\mathrm{ess},1}(JL(\bm\tau))
 =
 \jj(\R\setminus(-\Lambda,\Lambda))$,
 the set
 $\C\setminus
 \sigma_{\mathrm{ess},1}(JL(\bm\tau))$
 consists of a single connected
 component.
 Moreover, the resolvent set of $JL(\bm\tau)$
is nonempty
for $\bm\tau$ close enough to $0$.
Indeed,
for $z_1\in\C$
from the resolvent set of $JL$
(which is nonempty by assumption), as long as
\begin{align}\label{ala}
\norm{JW(\bm\tau)}
_{\scrB(\dom(L),\bfX)}
\norm{(JL-z_1)^{-1}}_{\scrB(\bfX, \dom(L))}<1,
\end{align}
one has
$z_1\in\C\setminus\sigma(J(L+W(\bm\tau)))$.
Since $W(0)=0$ and 
$W(\bm\tau)\in\scrB(\dom(L),\bfX)$
is continuous by assumption,
there is an open set
$\mathcal{O}'\subset\mathcal{O}$,
$0\in\p\mathcal{O}'$,
such that the inequality \eqref{ala}
is satisfied for all
$\bm\tau\in\overline{\mathcal{O}'}$
and thus 
the set
 $\C\setminus
 \sigma_{\mathrm{ess},1}(JL(\bm\tau))$,
which is connected,
has nonempty intersection
with the resolvent set.
Hence
 $\sigma_{\mathrm{ess},1}(JL(\bm\tau))
 =\sigma_{\mathrm{ess},5}(JL(\bm\tau))
 $.

Consider
an eigenvalue family
$\jj\Lambda_{\bm\tau}
\in\sigma_{\mathrm{d}}(JL(\bm\tau))$,
$\bm\tau\in\mathcal{O}$,
bifurcating from $\jj\Lambda$
into the spectral gap:
that is, $\Lambda_{\bm\tau}<\Lambda$
for $\bm\tau\in\mathcal{O}$,
and
$\lim_{\bm\tau\to 0,\,
\bm\tau\in \mathcal{O}}\Lambda_{\bm\tau}=\Lambda$.
Let us show that if 
$(\Psi_{\bm\tau})_{\bm\tau\in\mathcal{O}}$ is a family of vectors in $\bfX$ such that
\begin{align}\label{Psi}
JL(\bm\tau) \Psi_{\bm\tau}=\jj\Lambda_{\bm\tau} \Psi_{\bm\tau},
\qquad
\norm{\jmath(\Psi_{\bm\tau})}_{\bfF}=1,
\qquad
\bm\tau\in\mathcal{O},
\end{align}
then, up to a subsequence, $(\jmath(\Psi_{\bm\tau}))_{\bm\tau\in\mathcal{O}}$ converges weakly to a virtual state as $\bm\tau\to 0$.
Since $\jj \Lambda$ is a virtual level  of $JL$
of rank~$1$,
there exists a rank $1$ operator $\calB\in\scrB_{00}(\bfF,\bfE)$ such that, for $B=\imath\circ\calB\circ\jmath $, the limit
\begin{equation}\label{Prop-Eq:LAPLin}
(JL+B-\jj \Lambda I_\bfX)^{-1}_{\bfE, \bfF, \jj\varOmega_\delta}:=
\lim_{z\to \Lambda,\,z\in\varOmega_\delta}
\jmath\circ (JL+B-\jj z I_\bfX)^{-1}\circ\imath
\end{equation}
exists in the weak operator topology of $\scrB(\bfE,\bfF)$.
Note that since
the resolvent is bounded uniformly in
$\varOmega_\delta$,
there is no possible accumulation of eigenvalues at $\jj\Lambda$ and hence
for $\bm\tau$ sufficiently small,
$\jj[\Lambda_{\bm\tau},\Lambda)$ is
in the resolvent set of $JL+B$.
Moreover,
    $$
        \sup_{\bm\tau\in{\mathcal{O}}}\|\jmath\circ (JL+B-\jj\Lambda_{\bm\tau} I_\bfX)^{-1}\circ\imath\|_{\scrB(\bfE,\bfF)}<\infty.
    $$
We write
\eqref{Psi}
in the form
\begin{align}\label{Prop-psi-epsilon}
\Psi_{\bm\tau}=(JL+B-\jj \Lambda_{\bm\tau} I_\bfX)^{-1}(B
-JW(\bm\tau)) \Psi_{\bm\tau};
\end{align}
since
$\big((J\hat{L}+\hat{B})\jmath(\Psi_{\bm\tau})\big)_{\bm\tau\in{\mathcal{O}}}$
is bounded in $\bfF$,
the family
$(\jmath(\Psi_{\bm\tau}))_{\bm\tau\in{\mathcal{O}}}$
is bounded in $\dom(\hat{L})$
in the graph norm of $J\hat{L}$. Since $\calB$ is compact from
$\dom(\hat{L})$
to $\bfE$
and
$\calW \in C\big(\overline{\cal O},\scrB\big(\dom(\hat{L}),\bfE\big)\big)$
is 
continuous
in $\bm\tau$
with $\calW(0)=0$,
both
$\big(\calB\jmath(\Psi_{\bm\tau})
\big)_{\bm\tau\in{\mathcal{O}}}$
and
$\big(\calW(\bm\tau)\jmath(\Psi_{\bm\tau})\big)_{\bm\tau\in{\mathcal{O}}}$
are precompact
in $\bfE$ and therefore
so is
$\big((\calB-J\calW(\bm\tau))\jmath(\Psi_{\bm\tau})\big)_{\bm\tau\in\mathcal{O}}$. Let $\bm\tau_j\to0$ be any sequence in ${\mathcal{O}}$. Upon passing to a subsequence, there exists $\phi\in\bfE$ such that
$\big(\calB\jmath(\Psi_{\bm\tau_j})
\big)_{j\in\mathbb N}$
converges strongly to $\phi$ in $\bfE$. In particular, we note that $\phi\neq0$,
or else
one arrives at a contradiction:
    $$
        1=\|\jmath(\Psi_{\bm\tau_j})\|_{\bfF}=\|\jmath\circ (JL+B-\jj \Lambda_{\bm\tau_j} I_\bfX)^{-1}\circ\imath(\calB-J\calW(\bm\tau_j))\jmath(\Psi_{\bm\tau_j})\|_\bfF\leq C\|(\calB-J\calW(\bm\tau_j))\jmath(\Psi_{\bm\tau_j})\|_\bfE\to0.
    $$
Define $\varTheta=(JL+B-\jj \Lambda I_\bfX)^{-1}_{\bfE, \bfF, \jj\varOmega_\delta}\phi\in\bfF$ and note that we have $\jmath(\Psi_{\bm\tau_j})\rightharpoonup\varTheta$ in $\bfF$
(and $\dom(J\hat{L})$)
as $j\to\infty$. In particular, by Lemma \ref{lemma-jk}, $\varTheta\neq0$. Since $\calB\in\scrB_{00}(\bfF,\bf E)$, we have $\calB\jmath(\Psi_{\bm\tau_j})\to\calB\varTheta$ strongly in $\bfE$.
Thus, $\phi=\calB\varTheta$ and
    $$
        \varTheta=(JL+B-\jj \Lambda I_\bfX)^{-1}_{\bfE, \bfF, \jj\varOmega_\delta}\calB\varTheta.
    $$
Lemma \ref{lemma-jk} combined with the previous equation yields
    $$
        (J\hat L+\hat B-\jj\Lambda)\varTheta=\hat B\varTheta.
    $$
Thus, $J\hat L\varTheta=\jj\Lambda\varTheta$, implying that $\varTheta$ is a virtual state for the virtual level $\jj\Lambda$. Note that since the space of virtual states is assumed to be one-dimensional, if we had picked a different sequence, say $\bm\tau_j'\to 0$, in ${\mathcal{O}}$, then there exists $c'\neq0$ such that, upon passing to a subsequence, we have $\jmath(\Psi_{\bm\tau_j'})\rightharpoonup c'\varTheta$ in $\bfF$.

Let us now show that possibly choosing 
${\mathcal{O}}'\subset {\mathcal{O}}$ with $0\in \partial \mathcal{O}'$, 
$\jj\Lambda_{\bm\tau}$ is a simple eigenvalue of $JL(\bm\tau)$, for all
$\bm\tau\in\mathcal{O}'$.
First we show that it is semisimple.
Let $\Psi_{\bm\tau}\in\bfX\setminus\{0\}$
be a corresponding eigenvector (say, with $\norm{\jmath(\Psi_{\bm\tau})}_\bfF=1$). Note that the adjoint of $JL(\bm\tau)-\jj \Lambda_{\bm\tau}$ is $-L(\bm\tau) J+\jj \Lambda_{\bm\tau}$ and $J\Psi_{\bm\tau}$ is in its kernel. If $\jj\Lambda_{\bm\tau}$ were not a semisimple eigenvalue, we could choose $\Psi_{\bm\tau}\in \ran(JL(\bm\tau)-\jj \Lambda_{\bm\tau})$,
that is,
we could choose
$\Psi_{\bm\tau}$
orthogonal to $\ker(-L(\bm\tau) J+\jj \Lambda_{\bm\tau})$ and so $\Psi_{\bm\tau}$ should be orthogonal to $J\Psi_{\bm\tau}$.
This is not possible for small 
nonzero
values 
of
$\abs{\bm\tau}>0$
and as a matter of fact we will prove
a stronger statement~\eqref{Prop-Eq:JPositive}.
Coupling the relation
$
 \left(L+W(\bm\tau)+\jj\Lambda_{\bm\tau} J \right)\Psi_{\bm\tau}=0
$
with $J\Psi_{\bm\tau}$,
one has:
\begin{equation}\label{Prop-Eq:PostiveJIntermed}
 \Lambda_{\bm\tau} \jj \lanle J\Psi_{\bm\tau},  \Psi_{\bm\tau}\ranle_\bfX
 =
 \lanle \Psi_{\bm\tau}, L\Psi_{\bm\tau}\ranle_\bfX  +\lanle \Psi_{\bm\tau},W(\bm\tau)\Psi_{\bm\tau}\ranle_\bfX
.
\end{equation}
Note that
the spectral projector
$\unity_{(-\infty,0]}(L)$
of $L$
is of finite rank
since $L$
is bounded below and
has only discrete spectrum in $(-\infty,\Lambda)$,
with $\Lambda>0$ the only possible point
of accumulation. Since $\unity_{(-\infty,0]}(L)\bfX$ is finite-dimensional, we get
\[
 \sup_{\bm\tau\in {\mathcal{O}}}\left|
 \lanle\unity_{(-\infty,0]}(L)\Psi_{\bm\tau},
 L
 \unity_{(-\infty,0]}(L)\Psi_{\bm\tau}
 \ranle_\bfX\right|<+\infty.
\]
Note that
$
\norm{\Psi_{\bm\tau}}_\bfX
\mathop{\longrightarrow}\limits_{\bm\tau\to 0}+\infty$,
or else there would be
a sequence $\bm\tau_j\to 0$, from ${\mathcal{O}}$, such that $\sup_j\|\Psi_{\bm\tau_j}\|<\infty$ and $\jmath(\Psi_{\bm\tau_j})\rightharpoonup c\varTheta$ for some $c\neq0$. From the eigenvalue equation, we get that $(\Psi_{\bm\tau_j})_{j\in\mathbb N}$ is bounded in the graph norm of $JL$. Passing to a further subsequence, there exists $\Psi\in\mathfrak{D}(JL)$ such that $\Psi_{\bm\tau_j}\rightharpoonup\Psi$ in $\mathfrak D(JL)$. By continuity of $\jmath$, we get $\varTheta=\jmath(\Psi)$. In particular, this means that $\Psi\neq0$.
This implies that
$JL\Psi=\jj\Lambda\Psi$, contradicting the assumption that $\jj\Lambda\not\in\sigma_{\mathrm{p}}(JL)$.

Note as well that
\[
 \lanle \Psi_{\bm\tau}, L\Psi_{\bm\tau}\ranle_\bfX
 \ge a_0
 \norm{\unity_{(0,+\infty)}(L)\Psi_{\bm\tau}}_\bfX^2
 +
 \lanle
 \unity_{(-\infty,0]}(L)\Psi_{\bm\tau}, L \unity_{(-\infty,0]}(L)\Psi_{\bm\tau}
 \ranle_\bfX,
\]
with
$a_0=\inf\{\sigma(L)\cap\R_{+}\}>0$,
and
\[
\lanle
 \unity_{(-\infty,0]}(L)\Psi_{\bm\tau}, L \unity_{(-\infty,0]}(L)\Psi_{\bm\tau}
 \ranle_\bfX
 =
 \sum_{\lambda_j
 \in\sigma(L)\cap\overline{\R_{-}}}
 \lambda_j
\abs{\lanle\psi_j,\Psi_{\bm\tau}\ranle_\bfX}^2
\]
is finite
(we note that $\sigma(L)$
only contains finitely many negative eigenvalues
since the essential spectrum is
$[\Lambda,+\infty)$ with $\Lambda>0$),
while
\[
\norm{\unity_{(0,+\infty)}(L)\Psi_{\bm\tau}}_\bfX^2
\ge
\norm{\Psi_{\bm\tau}}_\bfX^2
-
\sum_{\lambda_j
\in\sigma(L)\cap\overline{\R_{-}}}
\abs{\lanle\psi_j,\Psi_{\bm\tau}\ranle_\bfX}^2
\mathop{\longrightarrow}\limits_{\bm\tau\to 0,\, \bm\tau\in {\mathcal{O}}}+\infty.
\]
We conclude that
$
 \lanle \Psi_{\bm\tau}, L\Psi_{\bm\tau}\ranle_\bfX\mathop{\longrightarrow}\limits_{\bm\tau\to 0\, \bm\tau\in {\mathcal{O}}} +\infty
$
and then also
\[
 \lanle \Psi_{\bm\tau}, L(\bm\tau)\Psi_{\bm\tau}\ranle_\bfX
=
 \lanle \Psi_{\bm\tau}, L\Psi_{\bm\tau}\ranle_\bfX
+ \lanle \Psi_{\bm\tau},W(\bm\tau)\Psi_{\bm\tau}\ranle_\bfX\mathop{\longrightarrow}\limits_{\bm\tau\to 0\, \bm\tau\in {\mathcal{O}}} +\infty.
\]
Since $\Lambda_{\bm\tau}>0$ for
$\abs{\bm\tau}$ sufficiently small,
the relation
\eqref{Prop-Eq:PostiveJIntermed}
leads to \eqref{Prop-Eq:JPositive} for
$\bm\tau\in {\mathcal{O}}'\subset {\mathcal{O}}$ with $0\in \partial \mathcal{O}'$.
As a consequence $\Psi_{\bm\tau}$ is not orthogonal to $J\Psi_{\bm\tau}$ and $\jj\Lambda_{\bm\tau}$ is a semisimple eigenvalue of $JL(\bm\tau)$ for
$\bm\tau\in\mathcal{O}'$.

Let us now show that
the open set
$\mathcal{O}'\subset
\mathcal{O}$,
$0\in\p\mathcal{O}'$,
can be taken small enough
so that
$\jj\Lambda_{\bm\tau}$ is a simple eigenvalue of $JL(\bm\tau)$ for
$\bm\tau\in\mathcal{O}'$.
To that end, let $\Psi\in\ker(JL(\bm\tau)-\jj\Lambda_{\bm\tau})$. From before, we know that we can write
\begin{align}\label{tpe}
\jmath(\Psi)=\jmath\circ (JL+B-\jj\Lambda_{\bm\tau} I_\bfX)^{-1}\circ\imath(\calB-J\calW(\bm\tau))\jmath(\Psi).
\end{align}
We claim that
for $\bm\tau \in {\mathcal{O}}'$
sufficiently close to $0$,
the mapping
\begin{align}\label{tm}
\calB\circ\jmath:\ker(JL(\bm\tau)-\jj\Lambda_{\bm\tau})\to\Range(\mathcal{B})
\end{align}
is injective.
Indeed, let
$\Psi\in\ker(JL(\bm\tau)-\jj\Lambda_{\bm\tau})$
satisfy
$\calB(\jmath(\Psi))=0$;
equation \eqref{tpe}
implies that
\begin{align}\label{it}
\jmath(\Psi)=-\jmath\circ (JL+B-\jj\Lambda_{\bm\tau} I_\bfX)^{-1}\circ
\imath
\big(
J\calW(\bm\tau)\jmath(\Psi)
\big).
\end{align}
We note that
for $\abs{\bm\tau}>0$
small enough,
one has
\[
\norm{
(JL+B-\jj\Lambda_{\bm\tau}I_\bfX)^{-1}
}_{\scrB(\bfE,\dom(\hat{L}))}
\norm{\calW(\bm\tau)}_{\scrB(\dom(L),\bfE)}<1
\]
(as $\bm\tau\to 0$,
the first factor has a
finite limit,
while the second factor
tends to zero),
and then \eqref{it}
leads to $\Psi=0$.
Since $\Range(\mathcal{B})$
is one-dimensional,
the injectivity of the
mapping
\eqref{tm}
implies that
$\dim\ker(JL(\bm\tau)-\jj\Lambda_{\bm\tau})=1$.
This completes the proof of
Proposition~\ref{proposition-rs}.
\end{proof}

\begin{proof}[Proof of Theorem~\ref{theorem-rs}]
Let us show that
Part~\itref{theorem-rs-part1}
follows from
Part~\itref{theorem-rs-part2}.
First,
since $L$ is bounded below,
we may assume that
$L$ is positive definite
(we add a positive
constant if necessary),
and consider
$A:=\begin{bmatrix}0&I\\-I&0
\end{bmatrix}
\begin{bmatrix}
L&0\\0&L
\end{bmatrix}
$
in $\bfX\times\bfX$.
Since
$A$ is similar to
$
\tilde A=\begin{bmatrix}
\jj L&0\\0&-\jj L
\end{bmatrix}$
and using
the assumptions on $L$,
we conclude that
the operator
$\tilde A$
(and hence $A$)
has 
the essential
spectrum 
$\sigma_{\mathrm{ess}}(A)
=\jj \sigma_{\mathrm{ess}}(L) \cup (-\jj \sigma_{\mathrm{ess}}(L))=\jj (\R\setminus (-\Lambda,\Lambda))$.
Taking into account that
$L\ge 0$ and
$\Lambda>0$,
hence $L+\Lambda$ is invertible,
we conclude that
$\pm \jj \Lambda$ are two distinct virtual levels of $\tilde A$, 
both genuine and of rank one relative to $(\bfE\times\bfE,\bfF\times\bfF,\pm \jj \varOmega_\delta)$.
Note that if $\varTheta$ is the virtual state of $L$ corresponding to $\Lambda$,
then
$\begin{bmatrix}\varTheta \\ \jj \varTheta \end{bmatrix}$ is the virtual state of $\begin{bmatrix}0&I\\-I&0
\end{bmatrix}
\begin{bmatrix}
L&0\\0&L
\end{bmatrix}
$ corresponding to $\jj \Lambda$ and
\[
\left\langle \begin{bmatrix}\varTheta \\ \jj \varTheta \end{bmatrix},
\begin{bmatrix}
\p_\tau\calW(\tau)\at{\tau=0}&0\\0&\p_\tau\calW(\tau)\at{\tau=0}
\end{bmatrix}\begin{bmatrix}\varTheta \\ \jj \varTheta \end{bmatrix}
\right\rangle
=2 
\left\langle \varTheta,
\p_\tau\calW(\tau)\at{\tau=0}\varTheta
\right\rangle>0.
\]

Let us prove
Part~\itref{theorem-rs-2a}.
We need to show that $\jj\Lambda$ cannot be a virtual level
of $JL(\tau)$,
$\tau\in(0,\tau_0)$,
if $\tau>0$ is small enough.
By Lemma~\ref{lemma-jk}, there
is a mapping
\begin{align}\label{def-alpha}
\alpha:\,\bfF\to\bfE,
\quad
\dom(\alpha)
=
\Range((JL+B-\jj\Lambda I_\bfX)^{-1}_{\bfE,\bfF,\jj\varOmega_\delta}),
\quad
\jmath\circ\imath\circ \alpha=\big(
J\hat{L}-\jj\Lambda I_\bfF
+\hat{B}
\big)\at{
\dom(\alpha)
},
\end{align}
where $B=\imath\circ\calB\circ\jmath\in\scrB_{00}(\bfX)$ is from~\eqref{Prop-Eq:LAPLin} and $\hat{B}=\jmath\circ\imath\circ\calB$ is its extension
onto $\bfF$.
The set
$\jmath\big(\dom(L)\big)$
is dense in
$\dom(\hat{L})$
for the graph norm of $J\hat{L}$
(since $L$ admits a closed
extension onto $\bfF$),
and by assumption
$\imath(\dom(L_{\bfE\shortto\bfE}))$
is dense in $\bfX$ for the graph norm of $JL$.
Therefore, for any 
$\Phi$ in $\dom(\alpha')$
and $\Psi$ in $\dom(\alpha)$,
there exist $(\phi_n)_{n\in\N}$,  $(\psi_n)_{n\in\N}$
in $\bfE$ such that $(\jmath\circ\imath(\phi_n))_{n\in\N}$
and
$(\jmath\circ\imath(\psi_n))_{n\in\N}$
converge to $\Phi$ and $\Psi$, respectively, in the graph norm of $J\hat{L}$.
For any $n\in\N$,
using \eqref{alpha-sigma},
we have
\[
\lanle  \phi_n, \jmath\circ\imath\circ\alpha\circ\jmath\circ\imath(\psi_n)\ranle_{\bfE,\bfF}
=\lanle \jmath\circ\imath\circ\alpha'\circ \jmath\circ\imath(\phi_n), \psi_n\ranle_{\bfF,\bfE},
\]
and then
\[
\lanle  \jmath\circ\imath(\phi_n), \alpha\circ\jmath\circ\imath(\psi_n)\ranle_{\bfF,\bfE}
=\lanle \alpha'\circ \jmath\circ\imath(\phi_n), \jmath\circ\imath(\psi_n)\ranle_{\bfE,\bfF}.
\]
Taking the limit $n\to\infty$,
we conclude that
\begin{align}
\label{phi-psi}
\lanle  \Phi, \alpha \Psi\ranle_{\bfF,\bfE}
=\lanle \alpha'\Phi, \Psi\ranle_{\bfE,\bfF},
\qquad
\forall 
\Phi\in\dom(\alpha'),\,
\forall
\Psi\in\dom(\alpha).
\end{align}
\begin{lemma}
\label{lemma-ab}
Let $\varTheta$
be a virtual state
corresponding to the virtual level $\jj\Lambda$
of $JL$
relative to
$(\bfE,\bfF,\jj\varOmega_\delta)$.
Then
$J\varTheta\in\ker(\alpha'-\calB')$.
\end{lemma}

\begin{proof}
We have:
$
(JL+B)'
=-LJ+B'
=J(JL+B)J
-JBJ
+B'$.
Extending this relation onto $\bfF$
and taking into account that $J$
is bounded in $\bfF$,
we have:
\begin{align}\label{wh1}
\big((JL+B)'\big)\posthat
=J(J\hat{L}+\hat{B})
J
-J\hat{B}J
+\widehat{B'}.
\end{align}
We note that, since
for any $\psi_1,\,\psi_2\in\bfX$,
one has
\[
\lanle B'\psi_1,\psi_2\ranle_\bfX
=
\lanle\psi_1,B\psi_2\ranle_\bfX
=
\lanle\jmath(\psi_1),\calB\jmath(\psi_2)\ranle_{\bfF,\bfE}
=
\lanle\calB'\jmath(\psi_1),\jmath(\psi_2)\ranle_{\bfE,\bfF}
=
\lanle\imath\circ\calB'\jmath(\psi_1),\psi_2\ranle_{\bfX},
\]
there is the relation
$
B'=\imath\circ\calB'\circ\jmath
\in\scrB_{00}(\bfX)$,
and so $\widehat{B'}=\jmath\circ\imath\circ\calB'$.
Therefore,
taking into account that
$J\hat{L}+\hat{B}
=\jmath\circ\imath\circ\alpha$
on $\dom(\alpha)$
(see \eqref{def-alpha})
and 
$\big((JL+B)'\big)\posthat
=\jmath\circ\imath\circ\beta
=\jmath\circ\imath\circ\alpha'
\at{\dom(\beta)}$
(by
Lemma~\ref{lemma-jk}
and then by
Lemma~\ref{lemma-alpha-is-beta}),
the relation
\eqref{wh1} takes the form
$
\jmath\circ\imath\circ\alpha'
=J
(\jmath\circ\imath\circ\alpha)
J
-J\hat{B}J
+\jmath\circ\imath\circ\calB'
$
on the domain
of $\beta$
(see \eqref{dom-beta}).
It follows that
$
\alpha'
=J
\alpha
J
-J\calB J
+\calB'$.
It remains to apply this last relation
to $J\varTheta$
and take into account that
$\alpha\varTheta=\calB\varTheta$.
\end{proof}

Now we return to the proof
of Part~\itref{theorem-rs-2a}.
Let us argue by contradiction.
Assume that there exists $\tau_j\to0^{+}$ such that $\jj\Lambda$ is a virtual level of $JL(\tau_j)$. Since $ W(\tau_j)$ is $L$-compact, 
\cite[Theorem 2.5]{virtual-levels} implies that for each $j\in\mathbb N$ there exists $\varTheta_j\in\Range((JL+B-\jj\Lambda)^{-1}_{\bfE,\bfF,\jj\varOmega_\delta})
$,
$\|\varTheta_j\|_{\bfF}=1$,
such that $$\big(J\hat L+\hat B+
\jmath\circ\imath\circ
(J\calW(\tau_j)-
\calB)-\jj\Lambda\big)\varTheta_j=0.
$$
Hence
\begin{align}
\label{tlr}
(\alpha-\calB+J \calW(\tau_j)
)\varTheta_j=0,
\end{align}
with $\alpha$
from \eqref{def-alpha}.
Since the sequence
$((\calB-J\calW(\tau_j))\varTheta_j)_{j \in\N}$ 
is precompact in $\bf E$,
we can pass to a convergent subsequence and define
\[
\varphi:=\lim_{j\to\infty}(\calB-J\calW(\tau_j))\varTheta_j.
\] Moreover,
as $j\to\infty$,
$$\varTheta_j=(JL+B-\jj\Lambda)^{-1}_{\bfE,\bfF,\jj\varOmega_\delta}(\calB-J\calW(\tau_j))\varTheta_j\to(JL+B-\jj\Lambda)^{-1}_{\bfE,\bfF,\jj\varOmega_\delta}\varphi=:\varTheta
\in
\dom(\hat{L}),
$$
where the convergence takes place in the graph topology of $\dom(\hat{L})$,
see~\cite[Lemma 2.3 (3)]{virtual-levels},
with $\norm{\varTheta}_{\bfF}=1$.
Since $\varphi=\calB\varTheta$, we get $(J\hat L-\jj\Lambda)\varTheta=0$ and thus
$\varTheta$ is a virtual state
of $JL$ corresponding
to the virtual level
$\jj\Lambda$.
Coupling
\eqref{tlr}
with $J\varTheta$
and using \eqref{phi-psi},
we have:
\begin{align*}
0&=
\lanle 
J \varTheta,
(\alpha+  J
\calW(\tau_j) )\varTheta_j
\ranle_{\bfF,\bfE}
-\lanle 
J \varTheta, \calB \varTheta_j
\ranle_{\bfF,\bfE}
\\
&=
\lanle 
\alpha' J \varTheta,
\varTheta_j
\ranle_{\bfE,\bfF}
+
\lanle 
  \varTheta,
 \calW(\tau_j) \varTheta_j
\ranle_{\bfF,\bfE}
-\lanle 
\calB' J \varTheta, \varTheta_j
\ranle_{\bfE,\bfF}.
\end{align*}
Using the relation 
$\alpha'J\varTheta= \calB'J\varTheta$
from Lemma~\ref{lemma-ab},
we conclude that
\begin{align}
\label{tt}
\lanle 
\varTheta,
\calW(\tau_j) \varTheta_j
\ranle_{\bfF,\bfE}
=0,
\qquad
\forall j\in\N.
\end{align}
Writing the above as
\begin{align*}
0
=
\tau_j
\lanle 
\varTheta,
\p_\tau\calW(\tau)
\at{\tau=0}
\varTheta
\ranle_{\bfF,\bfE}
+
\tau_j
\lanle 
\varTheta,
\p_\tau\calW(\tau)
\at{\tau=0}
(\varTheta_j-\varTheta)
\ranle_{\bfF,\bfE}
+o(\tau_j),
\qquad
\forall j\in\N,
\end{align*}
we obtain a contradiction
to the strict positivity
of the quadratic form
\eqref{twt}
on the space of virtual states.

\medskip

\noindent
\textit{Part~\itref{theorem-rs-2b}:}
By Proposition~\ref{proposition-rs},
with $\tau\in\R$
in place of $\bm\tau\in\R^d$
and
${\mathcal{O}}=(0,\tau_0)$,
with some $\tau_0>0$,
there exists $\tau_*\in (0,\tau_0)$ such that the continuous
eigenvalue family
$\jj\Lambda_\tau$, $\tau\in (0,\tau_*)$,
has geometric and algebraic multiplicity equal to~$1$, and if $\Psi_\tau\neq 0$
is a corresponding eigenvector
family, then
\begin{equation}\label{Eq:JPositive2}
\jj\lanle J \Psi_\tau,
\Psi_\tau\ranle_\bfX
>0,
 \quad \tau\in(0,\tau_*).
\end{equation}

Let us now show that there is
a nonzero $C^1$-map
$\tau\mapsto\Psi_\tau$
defined on $\tau\in(0,\tau_*)$.
Let
$P_\tau$ be a family of
Riesz projectors
corresponding to
eigenvalues $\jj\Lambda_\tau$;
since for $\tau\in(0,\tau_*)$
the eigenvalues
$\jj\Lambda_\tau$
are simple,
the projectors
$P_\tau$ are of rank $1$.

Moreover, the mapping
$\tau\mapsto P_\tau$ is $C^1$
as a mapping
from $(0,\tau_*)$ to $\scrB(\bfX)$.
Note that the trace of $JL(\tau) P_\tau$, namely $\jj\Lambda_\tau$, is $C^1$ on $(0,\tau_*)$.
There exists $\psi_0\in\bfX$ such that
$P_{\tau_*}\psi_0\neq0$. Let us define
\[
\Psi_\tau:=
P_\tau\psi_0
,
\qquad
\tau\in U_0,
\]
where 
$U_0\subset(0,\tau_*)$
is the largest 
open neighborhood
such that $\tau_*\in\p U_0$
and
where $P_\tau\psi_0\ne 0$.
Note that
the mapping
$\tau\mapsto \Psi_\tau$ is $C^1$ on $U_0$. 
Assume that
$U_1\subset(0,\tau_*)$,
$U_1\supset U_0$,
is the largest interval such that
there is a nonzero $C^1$ function
$\Psi_\tau
\in\ran(P_\tau)$.
Let $\tau_1=\inf U_1$.
Let us argue that 
$\tau_1=0$: if
$\tau_1>0$,
we choose $\psi_2\in\bfX$
such that $P_{\tau_1}\psi_2\ne 0$
and define
\[
\tilde\Psi_\tau:=
P_\tau\psi_2
,
\qquad
\tau\in U_2,
\]
where $U_2\subset(0,\tau_*)$
is the largest open neighborhood of
$\tau_1$
such that $P_\tau\psi_2\ne 0$
for $\tau\in U_2$.
Since $\Psi_\tau$
and $\tilde\Psi_\tau$
are both $C^1$
and collinear and nonzero on
$U_1\cap U_2$,
there are $C^1$-functions
$\alpha:\,U_2\to \R_{+}$
and
$\gamma:\,U_2\to \R$
such that
\[
\alpha(\tau)
e^{\jj\gamma(\tau)}
\tilde\Psi_\tau
=\Psi_\tau,
\qquad
\tau
\in
\big(
\tau_1
+(\tau_*-\tau_1)/4,
\tau_1
+(\tau_*-\tau_1)/2).
\]
Then
\[
\hat\Psi_\tau
=\begin{cases}
\alpha(\tau)
e^{\jj\gamma(\tau)}
\tilde\Psi_\tau,
&
\tau
\in
\big(\inf U_2,\tau_1+(\tau_*-\tau_2)/2
\big),
\\
\Psi_\tau,
&\tau
\in\big(
\tau_1+(\tau_*-\tau_1)/4,\tau_*
\big)
\end{cases}
\]
is a nonzero $C^1$ function
on an open interval $U_1\cup U_2$,
contradicting our assumption that
$U_1$ was the largest such interval.
It follows that
we can construct
a nonzero $C^1$-function
$\hat\Psi_\tau$
on the interval $(0,\tau_*)$.

Before we continue the proof, we note that as a limit 
in the uniform topology of 
$\scrB\big(\dom(\hat{L}),\bfE\big)$ of
compact operators,
$$\partial_\tau\calW(\tau)\in \scrB_0\big(\dom(\hat{L}),\bfE\big)\qquad
\tau\in[0,\tau_0].$$
In particular,
for $\Phi_\tau=\hat\Psi_\tau/\norm{\jmath(\hat\Psi_{\tau})}_\bfF$,
$\partial_\tau\calW(0)\in \scrB_0\big(\dom(\hat{L}),\bfE\big)$,
and $\jmath(\Phi_{\tau_j})
\rightharpoonup\varTheta$
in $\dom(\hat{L})$,
one has
$\partial_\tau\calW(\tau_j)\jmath(\Phi_{\tau_j})\to\partial_\tau\calW(0)\varTheta$ in $\bfE$ and then
\[
\lim_{\tau\to 0}
\lanle\Phi_\tau,
\p_\tau W(\tau)
\Phi_\tau\ranle_\bfX=
\lanle\varTheta,\p_\tau\calW(\tau)
\at{\tau=0}\varTheta\ranle_{\bfF,\bfE},
\]
while the right-hand side
\eqref{twt} is strictly positive by assumption;
thus,
\begin{equation*}
\lanle\Phi_\tau,
\p_\tau W(\tau)\Phi_\tau\ranle_\bfX>0,
\qquad
\tau\in(0,\tau_*)
\end{equation*}
(we take $\tau_*>0$ smaller if necessary),
or, equivalently,
\begin{equation}\label{pwp}
\lanle\hat\Psi_\tau,
\p_\tau W(\tau)\hat \Psi_\tau\ranle_\bfX>0,
\qquad
\tau\in(0,\tau_*)
\end{equation}
and moreover there would be 
$\tau_1,\,\tau_2\in(0,\tau_*)$
such that
\begin{align}\label{e1-e2}
0<\tau_1<\tau_2<\tau_*,
\qquad
0<\Lambda_{\tau_2}<\Lambda_{\tau_1}<\Lambda.
\end{align}
We claim that
\eqref{e1-e2},
with $\tau_2$ sufficiently close to $\tau_1$,
is incompatible with
\eqref{pwp} at $\tau_1$,
thus \eqref{twt} effectively prohibits the virtual level
$\jj\Lambda$ from producing a bifurcating family of eigenvalues.
Indeed,
using the relation
\begin{align}
\label{jl-lambda}
JL(\tau) \Psi_\tau=\jj \Lambda_{\tau} \Psi_\tau,
\qquad
\tau\in(0,\tau_*),
\end{align}
one has
$
\lanle  \Psi_\tau,
L(\tau) \Psi_\tau\ranle_\bfX
=
\jj \Lambda_{\tau} \lanle J \Psi_\tau,
 \Psi_\tau\ranle_\bfX$.
Taking the $\tau$-derivative of
this relation,
we arrive at
\begin{align*}
&
\lanle  \p_\tau\Psi_\tau,
L(\tau) \Psi_\tau\ranle_\bfX
+
\lanle  \Psi_\tau,
L(\tau) \p_\tau\Psi_\tau\ranle_\bfX
+
\lanle  \Psi_\tau,
\p_\tau
W(\tau) \Psi_\tau\ranle_\bfX
\\
&
=
\lanle J \Psi_\tau,
\Psi_\tau\ranle_\bfX
\jj \p_\tau \Lambda_{\tau} 
+
\jj \Lambda_{\tau}
\big(
\lanle J \p_\tau\Psi_\tau,
\Psi_\tau\ranle_\bfX
+
\lanle  J\Psi_\tau,
\p_\tau\Psi_\tau\ranle_\bfX
\big)
;
\end{align*}
using \eqref{jl-lambda}
once again to cancel most of the terms,
one arrives at
\begin{align}
\label{lambda-prime}
\lanle\Psi_\tau,
\p_\tau
W(\tau) \Psi_\tau\ranle_\bfX
=
\jj\lanle J \Psi_\tau,
\Psi_\tau\ranle_\bfX
 \p_\tau \Lambda_{\tau}.
\end{align}
Due to \eqref{Eq:JPositive2} and \eqref{pwp},
one has
$\p_\tau \Lambda_\tau>0$.
We conclude that the function
$\tau\mapsto \Lambda_\tau$
is increasing
if $\tau>0$ is sufficiently small;
this contradicts~\eqref{e1-e2}.
\end{proof}

\begin{remark}
We give an alternative, explicit proof of Part~\itref{theorem-rs-2a} for Schrödinger-type operators arising from the linearization at NLS solitary waves.
We argue by contradiction.
Let $s>1$.
We suppose that
there exists $\varTheta_\tau\in L^2_{-s}(\R,\C^2)$
such that
\[
(JL(\tau)- \jj\Lambda)\varTheta_\tau=0,
\qquad
\norm{\varTheta_\tau}_{L^2_{-s}(\R,\C^2)}=1.
\]
Then 
\[
\lanle \eta_n \varTheta, 
L(\tau) \varTheta_\tau\ranle 
=-\jj \Lambda 
\lanle \eta_n \varTheta, 
J \varTheta_\tau\ranle 
\]
for $\eta_n=\eta(\cdot/n)$,
with
$\eta\in C^\infty(\R)$
such that
$\supp\eta=[-2,2]$,
$0\le\eta\le 1$,
and
$\eta\at{[-1,1]}=1$.
Therefore
\[
\lanle L(\tau) \eta_n \varTheta, 
\varTheta_\tau\ranle 
=-\jj \Lambda 
\lanle \eta_n \varTheta, 
J \varTheta_\tau\ranle 
\]
and thus
\[
\lanle  \eta_n L(\tau) \varTheta, 
 \varTheta_\tau\ranle 
+\lanle [L(\tau), \eta_n] \varTheta, 
 \varTheta_\tau\ranle 
=-\jj \Lambda 
\lanle \eta_n \varTheta, 
J \varTheta_\tau\ranle.
\]
Since $L(\tau) \varTheta=\tau W \varTheta -\jj \Lambda J \varTheta$ and
\[
\left([L(\tau), \eta_n]\varTheta\right)(x)=\frac1{n^2}\eta''(x/n)\varTheta(x)+ 2 \frac1{n}\eta'(x/n)\varTheta'(x),
\]
we infer that
\[
\tau
\lanle  \eta_n W  \varTheta, 
 \varTheta_\tau\ranle 
+\frac1{n^2}\lanle 
\eta''(\cdot/n)\varTheta, 
 \varTheta_\tau\ranle + 2 \frac1{n}\lanle \eta'(\cdot/n)\varTheta', 
 \varTheta_\tau\ranle 
=0.
\]
Note that
\[
\lim_{n\to \infty}\frac1{n}\lanle \eta'(\cdot/n)\varTheta', 
 \varTheta_\tau\ranle=0,
\quad
\lim_{n\to \infty}\frac1{n^2}\lanle \eta''(\cdot/n)
\begin{bmatrix}q^2\\0\end{bmatrix}, 
\varTheta_\tau\ranle=0
\]
and
\[
\Abs{\lanle \eta''(\cdot/n)
\begin{bmatrix}1\\\jj\end{bmatrix}, 
 \varTheta_\tau\ranle
}
 \leq 2\norm{\eta''(\cdot/n)}_{L^2_{s}}\leq C
\langle n\rangle^{s+\frac12}.
\]
In the limit $n\to\infty$, this leads to 
\[
\tau\lanle W  \varTheta, 
 \varTheta_\tau\ranle
=0.
\]
Since $(\varTheta_\tau)_{\tau\in (0,\tau_*)}$ is compact with accumulation points
as $\tau\to 0$
given by
$c \varTheta$ with $|c|=1$ 
(similarly to 
$(\Psi_\tau)_{\tau\in (0,\tau_*)}$),
the above equality
for $\tau>0$ sufficiently small
results in a contradiction
to the assumption
$\lanle W\varTheta,\varTheta\ranle>0$.
\end{remark}

\section{Limiting absorption principle near thresholds}
\label{sect-thresholds}

The goal of this section is to prove Proposition~\ref{prop-true-threshold}. That is, we establish weighted resolvent estimates uniformly in $z$ near the true thresholds $\pm\jj(m-\omega)$ for all $\omega$ sufficiently close to $m$ after projecting away the generalized kernel of $\mathbf J\mathbf L(\omega)$. By symmetry, it suffices to consider just $\jj(m-\omega)$.

The strategy we use is the following. First, we consider the linearized operator $\bfJ\bfL(\omega)$ acting on functions of the rescaled variable $y=\epsilon x$;
everywhere below,
$\epsilon>0$ and
$\omega\in(0,m)$
are related by
\begin{align}\label{oe}
\omega=\sqrt{m^2-\epsilon^2},
\qquad
\epsilon\in(0,\epsilon_0),
\quad
\epsilon_0\in(0,m).
\end{align}
We then decompose $\bfJ\bfL(\omega)-z$ into particle and antiparticle components (see \eqref{def-pi-p-a}) and use the Schur complement to eliminate the antiparticle component. After a further change of variables, we reduce the problem to the spectral analysis of a perturbation of the linearization about a solitary wave of the one-dimensional focusing cubic NLS,
    $$
\calA_{NLS}=
\begin{bmatrix}
0&\ell_-\\-\ell_+&0\end{bmatrix}
    $$
with $\ell_\pm$
the Schr\"odinger operators
from the linearization of NLS at solitary waves
(Appendix~\ref{appendix-sw-nls}).
The corresponding change of spectral parameter maps the threshold $\jj(m-\omega)$ to the fixed threshold $Z_0=\frac\jj{2m}$. The main difficulty is that $Z_0$ is a genuine virtual level of $\calA_{NLS}$.

We first consider the possibility of NLD eigenvalues or genuine virtual levels accumulating at the threshold from strictly above as $\omega\to m^{-}$. In Section~\ref{case1}, we show that such a sequence of NLD eigenvalues would give rise to an embedded eigenvalue of the limiting NLS linearization, contradicting known spectral properties of this operator. In Section~\ref{case2}, we exclude the existence of such a sequence of genuine virtual levels by combining the Sommerfeld radiation condition with local conservation of charge. 

Finally in Section~\ref{case3}, we analyze the NLD threshold itself and the spectral gap below it. In light of the above Schur reduction, this reduces to analyzing whether the virtual level $Z_0$ of $\mathcal A_{NLS}$ persists under perturbation or produces new eigenvalues in the corresponding spectral gap. For this, we rely on the Rayleigh--Schr\"odinger perturbation theory developed in Section~\ref{sect-rs}. Namely, an explicit computation shows that the matrix element of the perturbation evaluated at the NLS virtual state corresponding to $Z_0$ is strictly positive for $\epsilon>0$ sufficiently small. Theorem~\ref{theorem-rs} then allows us to exclude both possibilities. Returning to NLD via the Schur reduction, we thereby rule out a genuine virtual level at the NLD threshold $\jj(m-\omega)$ and bifurcation of eigenvalues from this threshold into the spectral gap.

\medskip

We recall that
\begin{align*}
\bfJ
=\begin{bmatrix}0&I_2\\-I_2&0
\end{bmatrix},
\qquad
\bfL(\omega)
\Psi
=
\bfD_x\Psi
+(m-\bar\phi\phi)\Sigma_3\Psi
-
2(\Phi^*\Sigma_3\Psi)\Sigma_3\Phi
-\omega\Psi,
\\
\nonumber
\Psi
=
\begin{bmatrix}\Re\psi\\\Im\psi\end{bmatrix}
\in\dom(\bfL(\omega))
=H^1(\R,\C^4).
\end{align*}
Denote the projections
onto ``particle'' and ``antiparticle'' components
(eigenvalues $\pm 1$
of $\Sigma_3$ which plays the role
of the Dirac matrix $\beta$)
by
\begin{align}
\label{def-pi-p-a}
\pi_P=\frac 1 2(I_4+\Sigma_3)
=
\begin{bmatrix}
1&0&0&0\\
0&0&0&0\\
0&0&1&0\\
0&0&0&0
\end{bmatrix},
\qquad
\pi_A=\frac 1 2(I_4-\Sigma_3)
=\begin{bmatrix}
0&0&0&0\\
0&1&0&0\\
0&0&0&0\\
0&0&0&1
\end{bmatrix}.
\end{align}
Denote
(cf.~\eqref{nld-sw},
\eqref{nld-lin-sw})
\begin{equation}
\label{def-phip-phia}
\upvarphi:=\pi_P\Phi=\begin{bmatrix}v\\0\\0\\0\end{bmatrix},
\qquad
\upchi:=\pi_A\Phi=\begin{bmatrix}0\\u\\0\\0\end{bmatrix}.
\end{equation}
We also introduce
projections onto
eigenspaces of $\bfJ$
(see \eqref{def-jd})
corresponding to $\pm\jj$:
\begin{align}\label{def-pi-pm}
\pi^{\pm}=\frac 1 2 (I_4\mp\jj\bfJ)
=\frac 1 2 
\Big(1\mp\jj\begin{bmatrix}0&I_2\\-I_2&0\end{bmatrix}\Big)
.
\end{align}
We point out that
$\pi_P$ and $\pi_A$
commute with $\pi^\pm$;
for brevity,
we also introduce the notations
for the compositions of
different projections
\begin{align}\label{def-pi-pa-pm}
\pi_P^\pm
=\pi_P\circ\pi^\pm,
\qquad
\pi_A^\pm
=\pi_A\circ\pi^\pm.
\end{align}
We note that
\[
\bar\phi\phi
=\phi^*\sigma_3\phi
=\Phi^*\Sigma_3\Phi
=v^2-u^2,
\qquad
\Re(\phi^*\sigma_3\psi)
=
\Phi^*\Sigma_3\Psi.
\]

Let us now consider the limiting absorption principle
near the thresholds
$z=\pm\jj(m-\omega)$.

\begin{proposition}
\label{prop-true-threshold}
Let $K\ge 1/m$
be from
Lemma~\ref{lemma-lap-away}.
There exists
$\omega_0\in(0,m)$
such that
for $\omega\in(\omega_0,m)$
the mapping
\[
(\bfJ\bfL(\omega)-z I)^{-1}(I-P_0
)
:\;
L^2_{s}(\R,\C^4)\to L^2_{-s}(\R,\C^4),
\qquad
s\ge 1,
\]
is bounded
uniformly in
$
z\in\mathbb{D}_{
K\epsilon^2}(\pm\jj(m-\omega))\setminus
\jj\big((-\infty,-m+\omega]\cup[m-\omega,+\infty)\big)$.
Above, $P_0$ is the Riesz
projector onto the generalized
eigenspace corresponding to
eigenvalue $0$ of
$\bfJ\bfL(\omega)$.
\end{proposition}

\begin{proof}
Due to the symmetry
(Lemma~\ref{lemma-spectrum}~\itref{lemma-spectrum-1}),
it is enough to consider
\begin{equation}\label{close-to-zero}
z\in
\overline{\C_{+}}
\cap
\mathbb{D}_{
K\epsilon^2}(\jj(m-\omega))\setminus
\jj\big((-\infty,-m+\omega]\cup[m-\omega,+\infty)\big).
\end{equation}
We will
prove the proposition
considering $\bfJ\bfL(\omega)$
as acting on functions of
\begin{align}\label{def-y}
y=\epsilon x,
\qquad
\epsilon=\sqrt{m^2-\omega^2};
\end{align}
we note that we consider the values
\[
\epsilon\in(0,\epsilon_0),
\qquad
\epsilon_0:=\sqrt{m^2-\omega_0^2}
\in(0,m).
\]
Then
$\bfD_x=\epsilon\bfD_y$
(cf.~\eqref{nld-stationary}),
with
\begin{equation}
\label{def-dy}
\bfD_y
:=\jj\Sigma_2\p_y
=
\begin{bmatrix}
0&\p_y&0&0\\
-\p_y&0&0&0\\
0&0&0&\p_y\\
0&0&-\p_y&0
\end{bmatrix}.
\end{equation}
We consider
the block decomposition
of $\bfJ\bfL(\omega)-z$
with respect to $\Range(\pi_P)\oplus\Range(\pi_A)$: \begin{align}
\label{a4}
&
\begin{bmatrix}
\pi_P(\bfJ\bfL-z)\pi_P&\pi_P
(\bfJ\bfL-z)\pi_A
\\
\pi_A(\bfJ\bfL-z)
\pi_P&\pi_A(\bfJ\bfL-z)\pi_A
\end{bmatrix}
\\
\nonumber
&
=
\begin{bmatrix}
\bfJ\big(m-\omega-\bar\phi\phi
-2\upvarphi\sotimes\upvarphi^*
\big)
-z
&\bfJ\big(\epsilon\bfD_y
+2\upvarphi\sotimes\upchi^*\big)
\\
\bfJ\big(\epsilon\bfD_y
+2\upchi\sotimes\upvarphi^*\big)
&\bfJ\big(-m-\omega+\bar\phi\phi
-2\upchi\sotimes\upchi^*\big)-z
\end{bmatrix},
\end{align}
considered as a mapping
$
L^2(\R,\ran(\pi_P)\oplus
\ran(\pi_A))
\to
L^2(\R,\ran(\pi_P)\oplus
\ran(\pi_A))
$ with domain
$H^1(\R,\Range(\pi_P)\oplus
\Range(\pi_A))$.
To simplify the notation, we do not explicitly indicate the restriction onto
\[
\Range(\pi_P)
=\Span\{\e_1,\,\e_3\}\subset\C^4,
\]
writing e.g. $z I_4$
or simply $z$
instead of
$z I_4\at{\ran(\pi_P)}$
or
$z I_{\ran(\pi_P)}$.
Above, we took into account
that
\begin{equation}
\label{def-L-y}
\bfL(\omega)
=
\epsilon\bfD_y
+\big(m-\bar\phi\phi\big)\Sigma_3
-
2(\Phi^*\Sigma_3\,\cdot\,)
\Sigma_3\Phi
-\omega
\end{equation}
(cf.
 \eqref{def-L}),
with $\bfD_y$ from \eqref{def-dy},
\[
\Sigma_3\at{\ran(\pi_P)}
=I_4\at{\ran(\pi_P)},
\qquad
\Sigma_3\at{\ran(\pi_A)}
=-I_4\at{\ran(\pi_A)},
\]
\[
\pi_P\circ\bfJ\bfL\circ\pi_P
=
\bfJ(
m-\omega-\bar\phi\phi-2\upvarphi\sotimes\upvarphi^*),
\qquad
\pi_P\circ\bfJ\bfL\circ\pi_A
=\bfJ(
\epsilon\bfD_y+2\upvarphi\sotimes\upchi^*
),
\]
\[
\pi_A\circ\bfJ\bfL\circ\pi_P
=\bfJ
(
\epsilon\bfD_y+2\upchi\sotimes\upvarphi^*),
\qquad
\pi_A\circ\bfJ\bfL\circ\pi_A
=
\bfJ(
-m-\omega
+\bar\phi\phi-2\upchi\sotimes\upchi^*).
\]
We note that
$\Phi^*\Sigma_3\pi_P\Psi=\upvarphi^*\Psi$
and
$\Phi^*\Sigma_3\pi_A\Psi=-\upchi^*\Psi$,
with
$\upvarphi=\pi_P\Phi$
and
$\upchi=\pi_A\Phi$
from \eqref{def-phip-phia}.

We will
handle the inverse of
$\bfJ\bfL-z I$
using
the Schur complement.

\begin{lemma}[\mbox{\cite[Lemma III.138]{boussaid2019nonlinear}}]
\label{lemma-schur-complement}
Let
$\bfX_1$ and $\bfX_2$
be Banach spaces
and let $A\in\scrC(\bfX_1\oplus\bfX_2)$
with dense domain $\dom(A)\subset\bfX_1\oplus\bfX_2$, such that
\[
A=\begin{bmatrix}A_{11}&A_{12}\\A_{21}&A_{22}\end{bmatrix},
\qquad
A_{j i}\in\scrC(\bfX_i,\bfX_j),
\quad
1\le i,\,j\le 2,
\]
with domains
$
\dom(A_{j1})=\{x_1\in\bfX_1\sothat (x_1,0)\in\dom(A)\}$,
$\dom(A_{j2})=\{x_2\in\bfX_2\sothat (0,x_2)\in\dom(A)\}$
which are dense in $\bfX_1$ and $\bfX_2$, respectively.
Assume that there are dense
and continuous embeddings of Banach spaces
\[
\mathbf{W}_i \hookrightarrow \bfX_i \hookrightarrow \bfY_i,
\qquad
1\le i\le 2,
\]
such that $A_{j i}$ extends to a bounded operator from $\mathbf{W}_i$ to $\bfY_j$,
with $1\le i,\,j\le 2$.

Assume that $A_{22}:\,\mathbf{W}_2\to\bfY_2$ has a bounded inverse.
Let $S$ be the Schur complement of $A_{22}$ defined by
\begin{eqnarray}\label{def-s-c-22}
S=A_{11}-A_{12}A_{22}^{-1}A_{21}:\;\mathbf{W}_1\to\bfY_1.
\end{eqnarray}
Then $A$
(as an operator from $\dom(A)$ to $\bfX_1\oplus \bfX_2$)
has a bounded inverse
if and only if
$S:\bfW_1 \to \bfY_1$
is invertible and 
the restrictions
$S^{-1}\at{\bfX_1}$, $A_{22}^{-1}A_{21}S^{-1}\at{\bfX_1}$,
$S^{-1}A_{12}A_{22}^{-1}\at{\bfX_2}$, and
$A_{22}^{-1}A_{21}S^{-1}A_{12}A_{22}^{-1}\at{\bfX_2}$
define the bounded operators
$
\ S^{-1}:\,\bfX_1\to\bfX_1$,
$\ A_{22}^{-1}A_{21}S^{-1}:\,\bfX_1\to\bfX_2$,
$\ S^{-1}A_{12}A_{22}^{-1}:\,\bfX_2\to\bfX_1$,
$\ A_{22}^{-1}A_{21}S^{-1}A_{12}A_{22}^{-1}:\;\bfX_2\to\bfX_2$.
 The inverse of $A$ in terms of the inverse of $S$
 is given in the explicit form by
 \begin{eqnarray}\label{linear-b-Schur-22}
 A^{-1}
 =
 \begin{bmatrix}
 S^{-1}
 &
 -S^{-1}A_{12}A_{22}^{-1}
 \\[1ex]
 -A_{22}^{-1}A_{21}S^{-1}
 &
 A_{22}^{-1}+A_{22}^{-1}A_{21}S^{-1}A_{12}A_{22}^{-1}
 \end{bmatrix}.
 \end{eqnarray}
\end{lemma}

\begin{remark}
\label{remark-Schur}
Let us mention that there is the equality
of the dimension of the null spaces of
$A$ and $S=A_{11}-A_{12}A_{22}^{-1}A_{21}$
from \eqref{def-s-c-22};
see e.g. \cite[Sect. IV]{bach1998quantum}.
It is immediate from the decomposition
\begin{align}\label{aaa}
A
=
\begin{bmatrix}
A_{11}&A_{12}
\\
A_{21}&A_{22}
\end{bmatrix}
=
\begin{bmatrix}
I&A_{12}A_{22}^{-1}
\\
0&I
\end{bmatrix}
\begin{bmatrix}
S&0\\0&A_{22}
\end{bmatrix}
\begin{bmatrix}
I&0
\\
A_{22}^{-1}A_{21}&I
\end{bmatrix}
.
\end{align}
We note that if $\phi=(u,v)\in \dom(A)$ with $A\phi= 0$,
then $Su = 0$ and $v=-A_{22}^{-1}A_{21}u$.
\end{remark}

Since $\omega$ is close to $m$
and
$z$ is close to $0$
(cf. \eqref{close-to-zero}),
the $\pi_A(\bfJ\bfL-z)\pi_A$-element
of \eqref{a4}
has a bounded inverse;
therefore, it suffices to consider
whether the Schur complement
of this element
satisfies LAP
at the points of the essential spectrum
near the edge
$\jj(m-\omega)$.

This Schur complement
$
\bfS(z,\epsilon)
:\;
\Range(\pi_P)
\to
\Range(\pi_P)
$
of the element $\pi_A(\bfJ\bfL-z)\pi_A$
in \eqref{a4}
is given by
\begin{align}
\label{saa}
\bfS(z,\epsilon)
&=
\pi_P\circ
\big(
\bfJ\bfL(\omega)-z
-
\bfJ\bfL(\omega)\pi_A
\big(\pi_A(\bfJ\bfL(\omega)-z)\pi_A\big)^{-1}
\pi_A\bfJ\bfL(\omega)
\big)
\circ\pi_P
\nonumber
\\
%
&
=
\bfJ\big(m-\omega-\bar\phi\phi-2\upvarphi\sotimes\upvarphi^*
\big)
-z I_4
\nonumber
\\
\nonumber
&
\qquad
-
\bfJ
\big(
\epsilon\bfD_y+2\upvarphi\sotimes\upchi^*
\big)
\circ
\big(
\bfJ
(
-m-\omega+\bar\phi\phi-2\upchi\sotimes\upchi^*
)
-z I_4
\big)^{-1}
\circ
\bfJ\big(
\epsilon\bfD_y+2\upchi\sotimes\upvarphi^*
\big)
\\
&
=
\bfJ
(m-\omega-\bar\phi\phi-2\upvarphi\sotimes\upvarphi^*)-z I_4
\nonumber
\\
&
\qquad
+
\bfJ\big(
\epsilon\jj\p_y+2\upvarphi\sotimes\tilde\upchi^*
\big)
\circ
\big(
m+\omega-\bar\phi\phi+2\tilde\upchi\sotimes\tilde\upchi^*-z\bfJ
\big)^{-1}
\circ
\big(
\epsilon\jj\p_y+2\tilde\upchi\sotimes\upvarphi^*
\big);
\end{align}
above, we used the notation
\[
\tilde\upchi
=\Sigma_2\upchi.
\]

Let us define
$\bm\upxi(z,\epsilon):\,
L^2(\R,\Range(\pi_P))
\to
L^2(\R,\Range(\pi_P))$
by
\begin{align}
\label{def-upxi}
\bm\upxi(z,\epsilon)
&
=\frac{m+\omega-\bar\phi\phi+2\tilde\upchi\sotimes\tilde\upchi^*-z\bfJ}{2m}
=I_4
-\frac{m-\omega+\bar\phi\phi+z\bfJ}{2m}
+q^2 O_{C^\infty_b}(\epsilon^4).
\end{align}
The estimate on the error term
is obtained by
taking into account that
$\norm{\upchi(x)}_{\C^4}
=\abs{u(x)}=q O_{C^\infty_b}(\epsilon^2)$
due to 
\eqref{def-phip-phia}
and the estimate
\eqref{u-small}
from Appendix~\ref{appendix-sw-nld}.
Then \eqref{saa}
can be written as
\begin{align}
\label{s-is}
\bfS(z,\epsilon)
=\bfJ
\Big(
m-\omega-\bar\phi\phi
-2\upvarphi\sotimes\upvarphi^*
+
\big(\epsilon\jj\p_y
+2\upvarphi\sotimes\tilde\upchi^*
\big)
(2m\bm\upxi)^{-1}
\big(\epsilon\jj\p_y
+2
\tilde\upchi\sotimes\upvarphi^*
\big)
\Big)
-z I_4.
\end{align}
So, 
we need to prove LAP
in $\Range(\pi_P)=\Span\{\e_1,\e_3\}$
for
\begin{align*}
\bfS(z,\epsilon)
&=
\bfJ
\big\{
m-\omega-\bar\phi\phi-2\upvarphi\sotimes\upvarphi^*
+
\big(
\epsilon\jj\p_y+2\upvarphi\sotimes
\tilde\upchi^*
\big)
\circ
(2m\bm\upxi(z,\epsilon))^{-1}
\big(
\epsilon\jj\p_y+2\tilde\upchi\sotimes\upvarphi^*
\big)
\big\}
-z I_4
\\
&
=
\bfJ\Big\{
m-\omega-\bar\phi\phi-2\upvarphi\sotimes\upvarphi^*
-
\epsilon^2\p_y
\circ
(2m\bm\upxi(z,\epsilon))^{-1}
\p_y
\\
&
\pushright
+\epsilon\jj\p_y\circ
\bm\upxi^{-1}
\frac{\tilde\upchi\sotimes\upvarphi^*}{m}
+\epsilon
\frac{\upvarphi\sotimes
\tilde\upchi^*}{m}\circ
\bm\upxi(z,\epsilon)^{-1}\circ\jj\p_y
\Big\}
-z I_4
+q^2 O_{C^\infty_b}(\epsilon^6)
\end{align*}
for $\epsilon\in(0,\epsilon_0)$.

Let
$\bm\upeta(z,\epsilon):\,
L^2(\R,\Range(\pi_P))
\to
L^2(\R,\Range(\pi_P))$
be an operator
such that
(cf. \eqref{def-upxi})
\[
\bm\upeta(z,\epsilon)^2
=\bm\upxi(z,\epsilon)
=I_4-\frac{m-\omega+\bar\phi\phi+z\bfJ}{2m}
+q^2 O_{C^\infty_b}(\epsilon^4),
\qquad
\lim\sb{\epsilon\to 0}
\bm\upeta(z,\epsilon)=I_4;
\]
since $z=O(\epsilon^2)$,
\begin{align}\label{def-upeta}
\bm\upeta(z,\epsilon)
=\Big(I_4-\frac{m-\omega+\bar\phi\phi+z\bfJ}{2m}\Big)^{1/2}
+q^2 O_{C^\infty_b}(\epsilon^4).
\end{align}
We note that there are the following relations:
\begin{align}\label{upeta-p}
\bm\upeta'
&=-\frac{\epsilon^2\p_y q^2}{4m}
+q^2 O_{C^\infty_b}(\epsilon^4)
=-\epsilon^2 \frac{qq'}{2m}
+q^2 O_{C^\infty_b}(\epsilon^4),
\\
\bm\upeta''
&=-\p_y^2\frac{\epsilon^2 q^2}{4m}+q^2 O_{C^\infty_b}(\epsilon^4)
=-\epsilon^2\frac{q q''+(q')^2}{2m}+q^2 O_{C^\infty_b}(\epsilon^4),
\label{upeta-pp}
\end{align}
where primes denote the partial
derivative $\p_y$.
For each $s\in\R$,
the operator
$\bm\upeta$ and its inverse
extend to bounded operators in $L^2_s$
as long as $\epsilon>0$
is small enough.
Therefore, it is enough to prove LAP
in $\Range(\pi_P)$
for
\begin{align}
\tilde\bfS(z,\epsilon)
&
=
\bfJ\bm\upeta\bfJ^{-1}
\bfS(z,\epsilon)\bm\upeta
\nonumber
\\
\nonumber
&=
\bfJ\bm\upeta
\Big\{
m-\omega-\bar\phi\phi-2\upvarphi\sotimes\upvarphi^*
-
\epsilon^2\p_y
\circ
(2m\bm\upxi)^{-1}
\p_y
+\epsilon\jj\p_y\circ
\bm\upxi^{-1}
\frac{\tilde\upchi\sotimes\upvarphi^*}{m}
+\epsilon\jj\frac{\upvarphi\sotimes\tilde\upchi^*}{m}
\bm\upxi^{-1}
\p_y
\Big\}
\bm\upeta
\\
\nonumber
&
\qquad
-z\bfJ\bm\upeta\bfJ^{-1}\bm\upeta
+q^2 O_{C^\infty_b}(\epsilon^6)
\\
\nonumber
&=
\bfJ
\Big\{
\bm\upeta\big(
m-\omega-\bar\phi\phi-2\upvarphi\sotimes\upvarphi^*
-
\epsilon^2\p_y
\circ
(2m\bm\upxi)^{-1}
\p_y
\big)\bm\upeta
+\epsilon\jj\p_y\circ
\bm\upxi^{-1}
\frac{\tilde\upchi\sotimes\upvarphi^*}{m}
+\epsilon\jj\frac{\upvarphi\sotimes\tilde\upchi^*}{m}
\bm\upxi^{-1}
\p_y
\Big\}
\\
&
\qquad
-z\bfJ\bm\upeta\bfJ^{-1}\bm\upeta
+O_{H^{t+1}_\sigma\to H^t_\sigma}(\epsilon^6),
\label{s-tilde}
\end{align}
for $\epsilon\in(0,\epsilon_0)$,
with $\epsilon_0\in(0,m)$
sufficiently small.
In the last equality above,
we used the relation
\eqref{upeta-p}
to simplify
in \eqref{s-tilde}
the terms
\begin{align*}
\bm\upeta\p_y\circ\bm\upxi^{-1}
&
=\bm\upeta
\p_y\bm\upxi^{-1}
+
\bm\upeta
\bm\upxi^{-1}\p_y
=\p_y+O_{H^{t+1}_\sigma\to H^t_\sigma}(\epsilon^2),
\\
\bm\upxi^{-1}\p_y\circ
\bm\upeta
&
=
\bm\upxi^{-1}\p_y\bm\upeta
+
\bm\upxi^{-1}\bm\upeta\p_y
=\p_y+O_{H^{t+1}_\sigma\to H^t_\sigma}(\epsilon^2)
\end{align*}
and took into account that
$\upvarphi=O_{C^\infty_b}(\epsilon)$,
$\tilde\upchi=O_{C^\infty_b}(\epsilon^2)$.
Using the relations
\begin{align}
\label{tia}
\bm\upeta=1+O_{C^\infty_b}(\epsilon^2),
\qquad
\bm\upeta'=q^2 O_{C^\infty_b}(\epsilon^2)
\end{align}
which follow from
\eqref{def-upeta}
and
\eqref{upeta-p},
we compute:
\begin{align}
\bm\upeta
\p_y\circ\bm\upxi^{-1}\p_y
\circ
\bm\upeta
&
=
\big(\p_y\circ\bm\upeta
-\bm\upeta'
\big)
\circ\bm\upeta^{-2}
\big(
\bm\upeta\p_y
+\bm\upeta'
\big)
=\p_y^2
+\p_y\circ\bm\upeta^{-1}\bm\upeta'
-\bm\upeta'\bm\upeta^{-1}\p_y
-\bm\upeta'\bm\upeta^{-2}\bm\upeta'
\nonumber
\\
&=\p_y^2
+\p_y(\bm\upeta^{-1}\bm\upeta')
+[\bm\upeta^{-1},\bm\upeta']
\p_y
-\bm\upeta'\bm\upeta^{-2}\bm\upeta'
=\p_y^2
+\bm\upeta''
+q^2 O_{H^{t+1}_\sigma\to H^t_\sigma}(\epsilon^4)
\nonumber
\\
&=
\Delta
-\epsilon^2\frac{(qq')'}{2m}
+q^2 O_{H^{t+1}_\sigma\to H^t_\sigma}(\epsilon^4);
\label{eta-d-xi}
\end{align}
in the last line,
we used
\eqref{upeta-pp}.
Substituting
into \eqref{s-tilde}
the relation
\eqref{eta-d-xi}
for 
$\bm\upeta\partial_y\circ
\bm\upxi^{-1}
\partial_y\circ\bm\upeta$,
we arrive at
\begin{align*}
\tilde\bfS(z,\epsilon)
&
=\bfJ\Big\{
\bm\upeta
(m-\omega-\bar\phi\phi-2v^2\Pi_1)
\bm\upeta
-\epsilon^2\frac{\Delta}{2m}
+\epsilon^4\frac{(qq')'}{4m^2}
+\jj\epsilon\p_y\circ\frac{\tilde\upchi\sotimes\upvarphi^*}{m}
+
\jj\epsilon\frac{\upvarphi\sotimes
\tilde\upchi^*}{m}\circ\p_y
\Big\}
\\
&
\qquad\qquad
\qquad\qquad
\qquad
-z\bfJ\bm\upeta\bfJ^{-1}\bm\upeta
+q^2 O_{H^{t+1}_\sigma\to H^t_\sigma}(\epsilon^6),
\end{align*}
where
\[
\Pi_1=\e_1\sotimes\e_1^*
\in\End(\C^4).
\]
Due to \eqref{def-upeta},
we have
\[
\bfJ\bm\upeta\bfJ^{-1}\bm\upeta
=\bm\upxi+q^2 O_{C^\infty_b}(\epsilon^4),
\]
and
hence
\begin{align*}
&\tilde\bfS(z,\epsilon)
=
\bfJ\Big\{
\bm\upxi
(m-\omega-\bar\phi\phi-2v^2\Pi_1)
-\bm\upeta 2v^2\Pi_1\bm\upeta
+\bm\upxi 2v^2\Pi_1
-\epsilon^2\frac{\Delta}{2m}
+\epsilon^4\frac{(qq')'}{4m^2}
\\
&
\qquad\qquad\qquad
+\jj\epsilon\p_y\circ\frac{\tilde\upchi\sotimes\upvarphi^*}{m}
+\jj\epsilon\frac{\upvarphi\sotimes
\tilde\upchi^*}{m}\circ\p_y
\Big\}
-
\Big(1-\frac{m-\omega+\bar\phi\phi+z\bfJ}{2m}\Big)z
+q^2 O_{H^{t+1}_\sigma\to H^t_\sigma}(\epsilon^6)
\\
&=
\bfJ\Big\{
\Big(1-\frac{m-\omega+\bar\phi\phi+z\bfJ}{2m}\Big)
(m-\omega-\bar\phi\phi-2v^2\Pi_1)
+
2v^2
\big(
\bm\upxi \Pi_1
-\bm\upeta \Pi_1\bm\upeta
\big)
-\epsilon^2\frac{\Delta}{2m}
+\epsilon^4\frac{(qq')'}{4m^2}
\\
&
\qquad\qquad\qquad
+\jj\epsilon\p_y\circ\frac{\tilde\upchi\sotimes\upvarphi^*}{m}
+\jj\epsilon\frac{\upvarphi\sotimes
\tilde\upchi^*}{m}\circ\p_y
+
\frac{z^2}{2m}
-
\frac{\bar\phi\phi z}{2m}\bfJ
\Big\}
-
\frac{m+\omega}{2m}z
+q^2 O_{H^{t+1}_\sigma\to H^t_\sigma}(\epsilon^6).
\end{align*}
We note that
\begin{align*}
\bm\upxi\Pi_1-\bm\upeta\Pi_1\bm\upeta
=
-
\bm\upeta
[\Pi_1,\bm\upeta]
=
\bm\upeta
\Big[\Pi_1,\frac{z\bfJ}{4m}\Big]
+O_{C^\infty_b}(\epsilon^4)
=
\Big[\Pi_1,\frac{z\bfJ}{4m}\Big]
+O_{C^\infty_b}(\epsilon^4);
\end{align*}
we took into account that
$z=O(\epsilon^2)$.
So, it is enough to establish
LAP for
\begin{align}\label{rst}
\tilde\bfS(z,\epsilon)
&=
\bfJ\Big\{
\Big(1-\frac{m-\omega+\bar\phi\phi}{2m}\Big)
(m-\omega-\bar\phi\phi-2v^2\Pi_1)
\nonumber
\\
&
\qquad
+v^2\Big[\Pi_1,\frac{z\bfJ}{2m}\Big]
-
\frac{z\bfJ}{2m}
(m-\omega-\bar\phi\phi-2v^2\Pi_1)
-\epsilon^2\frac{\Delta}{2m}
+\epsilon^4\frac{(qq')'}{4m^2}
\nonumber
\\
&
\qquad
+\jj\epsilon\p_y\circ\frac{\tilde\upchi\sotimes\upvarphi^*}{m}
+\jj\epsilon\frac{\upvarphi\sotimes\tilde\upchi^*}{m}\circ\p_y
+
\frac{z^2}{2m}
-
\frac{\bar\phi\phi z}{2m}\bfJ
\Big\}
-\frac{m+\omega}{2m}z
+q^2 O_{H^{t+1}_\sigma
\to H^t_\sigma}(\epsilon^6)
\nonumber
\\
&=
\bfJ\Big\{
\frac{m+\omega}{2m}
(m-\omega-\bar\phi\phi-2v^2\Pi_1)
-
\frac{\bar\phi\phi}{2m}
(m-\omega-\bar\phi\phi-2v^2\Pi_1)
\nonumber
\\
&
\qquad
+v^2
\Big[\Pi_1,\frac{z\bfJ}{2m}\Big]
+
\frac{z\bfJ}{m}
v^2\Pi_1
-\epsilon^2\frac{\Delta}{2m}
+\epsilon^4\frac{(qq')'}{4m^2}
\nonumber
\\
&
\qquad
+\jj\epsilon\p_y\circ\frac{\tilde\upchi\sotimes\upvarphi^*}{m}
+\jj\epsilon\frac{\upvarphi\sotimes\tilde\upchi^*}{m}\circ\p_y
+
\frac{z^2}{2m}
\Big\}
-\frac{2\omega}{2m}z
+q^2 O_{H^{t+1}_\sigma
\to H^t_\sigma}(\epsilon^6).
\end{align}
We rewrite \eqref{rst} as
\begin{align}
\label{not-yet}
\tilde\bfS(z,\epsilon)
&=
\bfJ\Big\{
\frac{\epsilon^2}{2m}
-\epsilon^2\frac{\Delta}{2m}
-\bar\phi\phi-2v^2\Pi_1
+
\frac{m-\omega}{2m}
(\bar\phi\phi+2v^2\Pi_1)
\nonumber
\\
&
\qquad
-
\frac{\bar\phi\phi}{2m}
(m-\omega-\bar\phi\phi-2v^2\Pi_1)
+
v^2
\Big[\Pi_1,\frac{z\bfJ}{2m}\Big]
+
\frac{z\bfJ}{m}
v^2\Pi_1
+\epsilon^4\frac{(qq')'}{4m^2}
\nonumber
\\
&
\qquad
+\jj\epsilon\p_y\circ\frac{\tilde\upchi\sotimes\upvarphi^*}{m}
+\jj\epsilon\frac{\upvarphi\sotimes\tilde\upchi^*}{m}\circ\p_y
+\frac{z^2}{2m}
\Big\}
-\frac{2\omega}{2m}z
+q^2 O_{H^{t+1}_\sigma
\to H^t_\sigma}(\epsilon^6)
\nonumber
\\
&=
\bfJ\Big\{
\frac{\epsilon^2+\Re(z^2)}{2m}
-\epsilon^2\frac{\Delta}{2m}
 -\epsilon^2 q^2-2\epsilon^2 q^2\Pi_1
+\underbrace{
\epsilon^2 q^2-\bar\phi\phi
-(2v^2-2\epsilon^2 q^2)
\Pi_1
 }_{\epsilon^2\bfW_1(\epsilon)}
\nonumber
\\
&
\qquad
\underbrace{
+
\frac{\epsilon^4 q^2}{2m^2}
\Pi_1
+
\frac{\epsilon^4 q^4}{2m}
\big(1+2\Pi_1\big)
+\epsilon^4\frac{(qq')'}{4m^2}
}_{\epsilon^2\bfW_{2a}(\epsilon)}
+
\underbrace{
v^2
\Big[\Pi_1,\frac{z\bfJ}{2m}\Big]
+
\frac{z\bfJ}{m}
v^2\Pi_1
}_{\epsilon^2\bfW_3(z,\epsilon)}
\nonumber
\\
&
\qquad
+
\underbrace{
\jj\epsilon\p_y\circ\frac{\tilde\upchi\sotimes\upvarphi^*}{m}
+\jj\epsilon\frac{\upvarphi\sotimes\tilde\upchi^*}{m}\circ\p_y
}_{\epsilon^2\bfW_{2b}(\epsilon)}
+\frac{\jj\Im(z^2)}{2m}
\Big\}
-\frac{2\omega}{2m}z
+q^2 O_{H^{t+1}_\sigma\to H^t_\sigma}(\epsilon^6)
.
\end{align}
We introduce the operator
\[
\calL_{NLS}=\frac{1}{2m}-\frac{\Delta}{2m}-q^2(1+2\Pi_1)
:\;
L^2(\R,\Range(\pi_P))
\to 
L^2(\R,\Range(\pi_P)),
\quad
\dom(\calL_{NLS})
=H^2(\R,\Range(\pi_P)).
\]
We note that this operator acts in
$L^2(\R,\ran(\pi_P))$,
with $\ran(\pi_P)\subset\C^4$
two-dimensional, so
$\calL_{NLS}$
is essentially the operator
$\begin{bmatrix}\ell_{+}&0\\0&\ell_{-}
\end{bmatrix}$
from the NLS theory
(cf. \eqref{def-l-nls-0}).
To recover $\calL_{NLS}$
in the right-hand side of 
\eqref{not-yet},
we will rescale $y$,
so that the coefficients at
$1/(2m)$ and $-\Delta/2m$
become the same. To have
\begin{align}\label{delta-new}
\epsilon^2\frac{\Delta}{2m}
=(\epsilon^2+\Re(z^2))
\frac{\Delta_{new}}{2m},
\end{align}
we use the following dilation:
\begin{align}\label{y-new}
y=\nu y_{new},
\qquad
\nu=\sqrt{\frac{1}{1+
\Re(z^2)\epsilon^{-2}}},
\quad
\mbox{so that}
\quad
\frac{\epsilon^2}{\epsilon^2
+
\Re(z^2)}
\frac{\Delta}{2m}
=
\nu^2
\frac{\Delta}{2m}
=\frac{\Delta_{new}}{2m}.
\end{align}
Let us compute the change of $q^2$
under this dilation:
\begin{align*}
q^2(y)
=q^2(y_{new})
+
q^2(y_{new}\nu)-q^2(y_{new})
=q^2(y_{new})
+2(\nu-1)qq'
y_{new}
+
q\,O_{C^\infty_b}(\epsilon^4),
\end{align*}
where we took into account that
$\abs{q'/q}$, $\abs{q''/q}$, and
$y^2 q(y)$ are uniformly bounded
and that
\begin{equation}\label{nu-1}
\nu-1
=
\sqrt{\frac{1}{1
+
\Re(z^2)\epsilon^{-2}}}
-1
=
-
\frac{\Re(z^2)}{2\epsilon^2}
+O_{C^\infty_b}(\epsilon^4)
=O_{C^\infty_b}(\epsilon^2)
.
\end{equation}
Thus, one has:
\begin{align}\label{q-y-new}
q^2(y)
-q^2(y_{new})
=
2(\nu-1)qq' y_{new}
+q\,O_{C^\infty_b}(\epsilon^4)
=
-
\frac{\Re(z^2)}{\epsilon^2}
qq' y_{new}
+q\,O_{C^\infty_b}(\epsilon^4)
,
\end{align}
where in the right-hand side
$q$ and $q'$ are functions
of $y_{new}$.

\begin{remark}
\label{remark-error}
We note that for the error term
we only write $q O_{C^\infty_b}(\epsilon^4)$,
since e.g. $y q q'$ is bounded by $q$ (times some constant)
but not by $q^2$.
\end{remark}
Now the first four terms
in the parentheses in the right-hand side of \eqref{not-yet}
can be written as follows:
\begin{align}
&
\frac{\epsilon^2
+
\Re(z^2)}{2m}
-\epsilon^2\frac{\Delta}{2m}
-\epsilon^2 q^2(1+2\Pi_1)
\nonumber
\\
&=
\frac{\epsilon^2+\Re(z^2)}{2m}
-\epsilon^2\frac{\Delta}{2m}
-(\epsilon^2+\Re(z^2))
q^2(1+2\Pi_1)
+
\Re(z^2)
q^2(1+2\Pi_1)
\nonumber
\\
&=
(\epsilon^2+\Re(z^2))
\Big(
\frac{
1}{2m}
-\frac{\epsilon^2}{(\epsilon^2+\Re(z^2))}
\frac{\Delta}{2m}
-q^2(1+2\Pi_1)
\Big)
+
\Re(z^2)
q^2(1+2\Pi_1)
\nonumber
\\
&=
(\epsilon^2+\Re(z^2))
\Big(
\frac{
1}{2m}
-
\frac{\Delta_{new}}{2m}
-(q(y_{new})^2+
q(y)^2
-q(y_{new})^2
)(1+2\Pi_1)
\Big)
+
\Re(z^2)
q^2(1+2\Pi_1)
\nonumber
\\
&=
(\epsilon^2+\Re(z^2))
\Big(
\frac{
1}{2m}
-
\frac{\Delta_{new}}{2m}
-q(y_{new})^2(1+2\Pi_1)
\Big)
-
\big(
\epsilon^2(q(y)^2
-q(y_{new})^2
)
-
\Re(z^2)
q^2
\big)
(1+2\Pi_1)
\nonumber
\\
&=
(\epsilon^2+\Re(z^2))
\Big(
\frac{
1}{2m}
-
\frac{\Delta_{new}}{2m}
-q(y_{new})^2(1+2\Pi_1)
\Big)
\nonumber
\\
&
\qquad\qquad
+
\underbrace{
\Re(z^2)
\big(
qq'y_{new}
+
q^2
\big)
(1+2\Pi_1)
}_{\epsilon^2\bfW_0(z,\epsilon)}
+q O_{C^\infty_b}(\epsilon^6).
\label{old-new}
\end{align}
Above, we used
\eqref{q-y-new}.

For $\epsilon\ge 0$,
$z\in\jj[0,+\infty)$,
let us define 
the operators
\[
\bfW_0(z,\epsilon),\,
\ \bfW_1(\epsilon),\,
\ \bfW_2(\epsilon)
=
\bfW_{2a}(\epsilon)
+
\bfW_{2b}(\epsilon)
,\,
\ \bfW_3(z,\epsilon):\;
L^2(\R,\Range(\pi_P))
\to
L^2(\R,\Range(\pi_P))
\]
with domain
$
\dom(\bfW_j)
=
\dom(\calL_{NLS})
=
H^2(\R,\Range(\pi_P))$,
$0\le j\le 3$,
by the following expressions:
\begin{align}
\label{W0}
\bfW_0(z,\epsilon)
&
=
\frac{\Re(z^2)}{\epsilon^2}
(q^2+yqq')(1+2\Pi_1)
+q O_{C^\infty_b}(\epsilon^4),
\\
\bfW_1(\epsilon)
&
=
q^2-\frac{\bar\phi\phi}{\epsilon^2}
%
-2(v^2-\epsilon^2 q^2)
=\frac{\epsilon^2}{4m^2}
\Big\{
-2q^2
+
m q^4
-2(3q^2-2m q^4)\Pi_1
\Big\}
+q^2 O_{C^\infty_b}(\epsilon^4)
,
\label{W1}
\end{align}
where we used
\eqref{vv-is} and
\eqref{bpp-is};
\begin{align*}
\bfW_{2a}(\epsilon)
&
=\frac{\epsilon^2q^2}{2m^2}\Pi_1
+
\frac{\epsilon^2q^4}{2m}(1+2\Pi_1)
+
\epsilon^2\frac{(qq')'}{4m^2}
+q^2 O_{C^\infty_b}(\epsilon^4),
\\
\bfW_{2b}(\epsilon)
&
=
\jj\p_y\circ\Sigma_2\frac{\upchi\sotimes\upvarphi^*}
{m\epsilon}
+\upvarphi\sotimes\upchi^*
\circ\frac{\Sigma_2\jj\p_y}{m\epsilon}
=\jj\p_y
\circ\Sigma_2
\frac{uv\e_2\sotimes\e_1^*}{m\epsilon}
+\e_1\sotimes\e_2^*\Sigma_2\frac{\jj\p_y}{m\epsilon}
\\
&
=\jj\p_y
\circ
\frac{uv(-\jj\e_1)\sotimes\e_1^*}{m\epsilon}
+\e_1\sotimes\jj\e_1^*\frac{\jj\p_y}{m\epsilon}
=\frac{\p_y(uv)}{m\epsilon}\Pi_1
=-\epsilon^2
\frac{(qq')'}{2m^2}
\Pi_1
+q^2 O_{C^\infty_b}(\epsilon^4),
\end{align*}
\begin{align}
\label{W2}
\bfW_2(\epsilon)
&=
\bfW_{2a}(\epsilon)
+\bfW_{2b}(\epsilon)
=\frac{\epsilon^2q^2}{2m^2}\Pi_1
+
\frac{\epsilon^2q^4}{2m}(1+2\Pi_1)
+
\epsilon^2\frac{(qq')'}{4m^2}
(1-2\Pi_1)
+q^2 O_{C^\infty_b}(\epsilon^4),
\end{align}
\begin{align}\label{W3}
\bfW_3(z,\epsilon)
=q^2\Big[\Pi_1,\frac{z\bfJ}{2m}\Big]
+\frac{z\bfJ}{m\epsilon^2}
v^2\Pi_1.
\end{align}
In what follows, we may sometimes write $\bfW_i(z,\epsilon)$ for the sake of notational convenience even when there is no dependence on $z$ (which is clearly the case for $i=1,2,3$).

Now,
using \eqref{old-new}
to rewrite
\eqref{not-yet}
in terms of $y_{new}$,
we have:
\begin{align}
\tilde\bfS(z,\epsilon)
&
=
\bfJ
\Big\{
\frac{\epsilon^2+
\Re(z^2)}{2m}
-\epsilon^2\frac{\Delta}{2m}
-\epsilon^2 q^2(1+2\Pi_1)
+
\frac{\jj\Im(z^2)}{2m}
+\epsilon^2
\sum_{k=1}^3 \bfW_k
\Big\}
-\frac{\omega}{m}z
+q O_{H^{t+1}_\sigma\to H^t_\sigma}(\epsilon^6)
\nonumber
\\
&=
(\epsilon^2+
\Re(z^2))
\bfJ
\Big\{
\frac{1}{2m}
-\frac{\Delta_{new}}{2m}
-q^2(1+2\Pi_1)
+
\frac{\jj\Im(z^2)}{2m(\epsilon^2
+
\Re(z^2))}
+
\sum_{k=0}^3\bfW_k
\Big\}
\nonumber
\\
&
\qquad\qquad\qquad
-\frac{\omega}{m}z
+q O_{H^{t+1}_\sigma\to H^t_\sigma}(\epsilon^6)
\nonumber
\\
&=(\epsilon^2+\Re(z^2))\Big(
\bfJ
\Big\{
\calL_{NLS}
+
\jj\mu(z,\epsilon)
+\sum_{k=0}^3\bfW_k
+ \bfR(z,\epsilon)
\Big\}
-Z(z,\epsilon)\Big), 
\label{jlwz}
\end{align}
with
\begin{align}\label{def-mu-a}
Z(z,\epsilon)=\frac{\omega}{m}
\frac{z}{\epsilon^2+\Re(z^2)},
\qquad
\mu(z,\epsilon)
=\frac{\Im(z^2)}{2m(\epsilon^2+\Re(z^2))},
\end{align}
and
\begin{equation}\label{bound-on-r}
\bfR
(z,\epsilon)
=q O_{H^{t+1}_\sigma\to H^t_\sigma}(\epsilon^4).
\end{equation}
We note that for
$z\in\overline{\C_{+}}\cap
\mathbb{D}_{K\epsilon^2}(\jj(m-\omega))
\setminus
\jj\big(
(-\infty,-m+\omega]\cup
[m-\omega,+\infty)
\big)$
and $\epsilon\in(0,\epsilon_0)$,
with $\epsilon_0\in(0,m)$
sufficiently small,
one has
\begin{equation}\label{mu-positive}
\mu(z,\epsilon)\ge 0.
\end{equation}

In the last line of
\eqref{jlwz},
we can consider all the expressions
as depending on the new variable;
we note that the errors
introduced by
writing $\bfW_i(y_{new})$
in place of $\bfW_i(y)$
and by dropping the coefficient
$\frac{\epsilon^2}{\epsilon^2+\Re(z^2)}=1+O(\epsilon^2)$
in front of $\bfW_i$
in the right-hand side
are absorbed into
$\bfR(z,\epsilon)=
q O_{H^{t+1}_\sigma\to H^t_\sigma}(\epsilon^4)$.
From now and until the end of this
section, we consider
all the expressions
in terms of $y_{new}$.

Thus, it suffices to prove
uniform $L^2_s\to L^2_{-s}$
bounds for the inverse
of the operator inside the parentheses in~\eqref{jlwz}
for $\epsilon\in(0,\epsilon_0)$,
with $\epsilon_0>0$ sufficiently small
and
$z$
in an open neighborhood of
the interval
$\jj[0,m-\omega+K\epsilon^2)
\subset\C$;
or, equivalently, for
$Z$ in an open neighborhood of
the interval
$\jj[0,1/(2m)+K]\subset\C$
(with $K$ from Lemma~\ref{lemma-lap-away}).

Let
$K'>0$ satisfy
\begin{equation}\label{kk}
K'<
\min\Big(K,\frac{3}{2m}\Big),
\end{equation}
with $K$ from Lemma~\ref{lemma-lap-away}.
We require that $K'<3/(2m)$
to later meet the conditions
of Lemma~\ref{Lem:JostPertubed}.

\begin{lemma}
\label{Lem:Kprime}
The operator
$\bfJ \calL(z,\epsilon)-Z(z,\epsilon)$,
with
\begin{equation}
\label{Eq:DefT}
\calL(z,\epsilon):=
\calL_{NLS}
+
\jj\mu(z,\epsilon)
+
\bfW_0(z,\epsilon)+\bfW_1(\epsilon)+\bfW_2(\epsilon)+\bfW_3(z,\epsilon)+ \bfR(z,\epsilon),
\end{equation}
is
invertible with the inverse 
from $L^2_{s}$ to $L^2_{-s}$
bounded uniformly
for $\epsilon>0$ sufficiently small and
$z\in
\C_{+}
\cap
\C^{+}$ with
$\Im z \ge
(1/(2m)+K')\epsilon^2$.
\end{lemma}

\begin{proof}
We recall that 
$\sigma(\bfJ\calL_{NLS})\subset \R\cup \jj \R$
and
\[
\sigma_{\mathrm{ess}}(\bfJ\calL_{NLS})
=\jj
\big((-\infty,-1/(2m)]\cup[1/(2m),+\infty)\big);
\]
see e.g.~\cite[Proposition 9.2]{krieger2006stable}.
By \cite[Lemmata 5.14 and 5.17]{krieger2006stable}, 
solutions to $(\bfJ\calL_{NLS}-Z)\Psi=0$
with $Z\in (1/(2m),+\infty)$ 
which are bounded\footnote{In \cite[Lemma 5.14]{krieger2006stable}, it corresponds to the case when the $2\times 2$ matrix $A(\lambda)$ has a kernel.} 
are eigenvectors\footnote{In \cite[Lemma 5.17]{krieger2006stable}, the determinant of $A(\lambda)$ vanishes only at eigenvalues in this case.},
while by~\cite{collot2025absence} there are no embedded eigenvalues. Hence, there are no virtual states 
with respect to $(L^2_{s}, L^2_{-s},\C_\pm)$
corresponding to
$Z\in \jj\left((-\infty,-1/(2m))\cup(1/(2m),+\infty)\right)$ for $\bfJ\calL_{NLS}$.
By Lemma~\ref{lemma-3}, for any $\Lambda_0>1/(2m)$, the operator
$\bfJ\big\{
\calL_{NLS}
+
\jj\mu
\big\}-Z
$
is invertible with bounded inverse 
from $L^2_{s}$ to $L^2_{-s}$,
with $s\ge 1$,
uniformly in
$(\mu,Z)$ close to $(0,\jj\Lambda_0)$
and satisfying
$Z+\mu\in\C_\pm$.

Using the expression
\eqref{def-r-1}
for the integral kernel of
$(-\Delta-z)^{-1}$,
we see that for $s>1/2$,
\begin{equation}
\label{Eq:FirstBound-0}
\norm{(-\Delta-z)^{-1}}_{\scrB(L^2_{s},L^2_{-s})}
\le
\norm{(-\Delta-z)^{-1}}_{\scrB(L^1,L^\infty)}
\leq C_0 |z|^{-1/2},
\qquad
z\in\C\setminus\overline{\R_{+}}.
\end{equation}
Similarly to
\cite[Theorem 2.19]{boussaid2016spectral}
(see proof of Lemma~\ref{lemma-lap-away}),
$\bfJ\big\{
\calL_{NLS}
+
\jj\mu \big\}-Z
$
is
invertible with bounded inverse 
from $L^2_{s}$ to $L^2_{-s}$,
if $-1-\jj \mu \mp \jj Z\in \C\setminus{\overline{\R^{+}}}$ and $|\mu\pm Z|$ is sufficiently large,
with the bound
\begin{equation*}
\norm{(\bfJ\big\{
\calL_{NLS}
+
\jj\mu \big\}-Z
)^{-1}}_{\scrB(L^2_{s},L^2_{-s})}
\leq C_1 \left(\sqrt{|Z-\mu|}^{-1}+\sqrt{|Z+\mu|}^{-1}\right).
\end{equation*}
Together with the previous paragraph, this shows that 
the inverse of
$\bfJ\big\{
\calL_{NLS}
+
\jj\mu \big\}-Z
$
is bounded from $L^2_{s}$ to $L^2_{-s}$
uniformly in
$(\mu,Z)$ satisfying
for instance
$\mu\in\R$ with $|\mu|\leq \frac12|Z|$, 
$Z\in\C_+$,
and $\Im Z\geq 1/(2m)+K'$
(where $K'$ is from \eqref{kk}),
with 
the bound
\begin{equation}
\label{Eq:FirstBound}
\norm{(\bfJ\big\{
\calL_{NLS}
+
\jj\mu \big\}-Z
)^{-1}}_{\scrB(L^2_{s},L^2_{-s})}
\leq C_2\sqrt{|Z|}^{-1}.
\end{equation}
Note that 
\[
\bfJ\big\{
\calL_{NLS}
+
\jj\mu \big\}(\bfJ\big\{
\calL_{NLS}
+
\jj\mu \big\}-Z)^{-1}
=1+Z(\bfJ\big\{
\calL_{NLS}
+
\jj\mu \big\}-Z)^{-1},
\]
and then 
\begin{equation*}
\norm{(\bfJ\big\{
\calL_{NLS}
+
\jj\mu \big\}-Z)^{-1}}_{\scrB(L^2_{s},H^2_{-s})}
\leq C_3\langle |Z|\rangle 
\sqrt{|Z|}^{-1}.
\end{equation*}
Interpolating with
~\eqref{Eq:FirstBound},
we deduce that
\begin{equation}
\label{Eq:SecondBound}
\norm{(\bfJ\big\{
\calL_{NLS}
+
\jj\mu \big\}-Z
)^{-1}}_{\scrB(L^2_{s},H^1_{-s})}
\leq C_{K'}
\end{equation}
uniformly in
$(\mu,Z)$ satisfying 
$\mu\in\R$ 
with $|\mu|\leq \frac12|Z|$, 
$Z\in\C_+$,
and
$\Im Z\geq 1/(2m)+K'$.

Therefore, the operator
$\bfJ \calL(z,\epsilon)-Z(z,\epsilon)$, with $\calL(z,\epsilon)$
from \eqref{Eq:DefT},
is invertible with bounded inverse 
from $L^2_{s}$ to $L^2_{-s}$,
for $\epsilon$ sufficiently small and $z\in\C^{+}$ with $\Im z \geq 1/(2m)+K'$.
This concludes the proof.
\end{proof}
\begin{remark}
As a matter of fact, below we 
prove
uniform $L^2_s\to L^2_{-s}$
bounds for the inverse
of the operator
$\bfJ \calL(z,\epsilon)-Z(z,\epsilon)$
for $\epsilon\in(0,\epsilon_0)$,
with $\epsilon_0>0$ sufficiently small
and
$z$
in an open neighborhood of
$\jj[0,m-\omega+K'\epsilon^2]$.
\end{remark}

We point out that
the virtual state of
$\bfJ\calL_{NLS}\at{\Range(\pi_P)}$
corresponding to $Z_0=\jj/(2m)$
is represented by
(cf. \eqref{ll-theta})
\begin{align}\label{d-theta}
\varTheta_1
=\begin{bmatrix}1-2mq^2\\0\\\jj\\0\end{bmatrix}.
\end{align}

Let us now present the rest
of the argument;
we need to justify the limiting
absorption principle
(absence of eigenvalues and,
more generally, virtual levels)
for
$\bfJ\bfL(\omega)$
for $z\in\jj\R_{+}$,
$z=O(\epsilon^2)$.

By Lemma~\ref{lemma-schur-complement},
the
uniform boundedness of the resolvent
takes place
for $\bfJ\bfL(\omega)$
for
$z\in\mathbb{D}_{K\epsilon^2}(\jj(m-\omega))\setminus\jj\R$,
$z\to\jj\R$,
if it takes place for
$\bfJ\{\calL_{NLS}
+\sum_{i=0}^3
\bfW_i(z,\epsilon)
+\bfR(z,\epsilon)\}$,
with
$z\in\mathbb{D}_{K\epsilon^2}(\jj(m-\omega))\setminus\jj\R$
and $\epsilon\in(0,\epsilon_0)$,
for $Z\in\mathbb{D}_{K}(\jj/(2m))$,
$Z\to \jj\R$.
To prove that this
uniform boundedness of the resolvent
indeed takes place
for small $\epsilon$
($\omega$ close enough to $m$),
we need to prove
the existence
of $\epsilon_0\in(0,m)$
such that for all
$\epsilon\in(0,\epsilon_0)$,
one has:

\begin{enumerate}
\item
Absence of (embedded) eigenvalues
of $\bfJ\{\calL_{NLS}
+\sum_{i=0}^3\bfW_i(z,\epsilon)+\bfR(z,\epsilon)\}$
at or above the threshold,
\begin{align}\label{cas1}
Z\in\C,
\qquad
\Im Z\ge 1/(2m);
\end{align}
\item
Absence of (genuine, non-$L^2$)
virtual levels $Z$
strictly above the threshold:
\begin{align}\label{cas2}
Z\in\jj\R,
\qquad
\Im Z>1/(2m);
\end{align}
\item
Absence of isolated eigenvalues
below the threshold,
\begin{align}\label{cas3}
Z\in\C,
\qquad
0\le\Im Z<1/(2m),
\end{align}
and absence of a virtual level
at the threshold
$Z=\jj/(2m)$.
\end{enumerate}

Now we will consider these
three cases.
Before doing so,
let us argue that
in \eqref{cas1}
and
in \eqref{cas3}
we may assume that
eigenvalues satisfy
\[
Z\in\jj\R.
\]
By \cite[Theorem 2.19]{boussaid2016spectral}
(cf. Lemma~\ref{lemma-lap-away}), 
the only accumulation points
of eigenvalues
(isolated or embedded)
of
$\bfJ\bfL(\omega)$
as $\omega\to m$
are $\{0,\pm 2m\jj\}$.
That is,
if there are sequences
$\big(\omega_j\in(0,m)\big)_{j\in\N}$
and
$\big(z_j
\in\sigma_{\mathrm{p}}
(\bfJ\bfL(\omega_j))\big)_{j\in\N}$
such that $\omega_j\to m$,
then the accumulation points
of $z_j$
are $\{0,\pm 2m\jj\}$.
Since in the case
of cubic focusing NLS in 1D
the spectrum
$\sigma(\bfJ\calL_{NLS})$
does not contain eigenvalues
with nonzero real part
and eigenvalue
$0\in\sigma(\bfJ\calL_{NLS})$
is of algebraic multiplicity
exactly $4$ and not larger
(see e.g. \cite[Appendix B]{weinstein1985modulational}),
by \cite[Theorem 2.2]{boussaid2019spectral},
there can be no sequence of nonzero real part
eigenvalues
$z_j$
that converge to $0$.
Therefore, there is
$\omega_0\in(0,m)$
such that there are no
eigenvalues
$z\in\sigma_{\mathrm{p}}
(\bfJ\bfL(\omega))$
with $\Re z\ne 0$ and
$\abs{z}<m/2$
as long as $\omega\in
(\omega_0,m)$,
with the exception of eigenvalue
$\lambda=0$.
By Remark~\ref{remark-Schur},
the inclusion
$z_j\in\sigma_{\mathrm{p}}(\bfJ\bfL(\omega_j))$
is equivalent to
$\ker\bfS(z_j,\epsilon_j)\ne 0$
(with $\epsilon_j=\sqrt{m^2-\omega^2}$)
and hence to
$\ker\tilde\bfS(z_j,\epsilon_j)\ne 0$
(cf. \eqref{s-tilde}),
which in turn is equivalent to
$Z_j\in\sigma_{\mathrm{p}}(\bfJ\calL(z_j,\epsilon_j))$,
with $z_j$ and $Z_j$
related by
\eqref{def-mu-a}.
Since eigenvalues $z_j$
are purely imaginary,
\eqref{def-mu-a} yields
\begin{align}\label{imagine}
\Re z_j=\Re Z_j=0,
\qquad
\Im z_j^2=0,
\qquad
\mu(z_j,\epsilon_j)=0,
\qquad
j\in\N.
\end{align}

\subsection{
Case 1.
Absence of eigenvalues
above the threshold}
\label{case1}

Let $K'>0$ be as in 
\eqref{kk}.
Let us assume that
there are sequences
$\omega_j\in(0,m)$,
$\omega_j\to m$,
and
$z_j\in\C$,
$z_j=O(\epsilon_j^2)$,
such that
$\ker \tilde\bfS(z_j,\epsilon_j)\ne 0$,
and such that
the corresponding values
$Z_j\in
\sigma_{\mathrm{p}}(\bfJ
\calL(z_j,\epsilon_j)
)$
(cf. \eqref{def-mu-a})
satisfy 
\begin{equation}\label{def-Z}
Z_j
=
\frac{\omega_j}{m}
\frac{z_j}{\epsilon^2+\Re z_j^2}
\in
\sigma_{\mathrm{p}}(\bfJ L(z_j,\epsilon_j))
\cap
\mathbb{D}_{K'}\Big(\frac1{2m}\Big),
\qquad
\Im Z_j\in  
\Big[
\frac{1}{2m},
\frac{1}{2m}+K'
\Big];
\end{equation}
we recall that $\calL(z,\epsilon)$
is defined in ~\eqref{Eq:DefT}
and also note that
$\Re z_j^2=z_j^2$
in view of \eqref{imagine}.

Passing to a convergent
subsequence, we have
\[
Z_0:=\lim\sb{j\to\infty}
Z_j
\in\jj
\Big[\frac{1}{2m},\frac{1}{2m}+K'\Big].
\]
Since $Z_j$ are eigenvalues
of $\bfJ \calL(z_j,\epsilon_j)$,
the two Jost solutions
of $\bfJ \calL(z_j,\epsilon_j)$
that are
exponentially decaying
to $+\infty$ and to $-\infty$
(see Appendix~\ref{sect-jost}):
\[
\theta_{\pm}(\epsilon_j,z_j,x)
\sim 
\frac{e^{\kappa_{1,j}|x|}}{\sqrt{2}}\begin{pmatrix}1\\-\jj\end{pmatrix},
\qquad
x\to \pm \infty,
\]
with
$\kappa_{1,j}
=\sqrt{
1/(2m)+\jj \mu(z_j,\epsilon_j)-\jj Z_j}
=\sqrt{
1/(2m)-\jj Z_j}
$
(cf. \eqref{imagine}),
are linearly dependent
for all $\epsilon_j>0$.
By 
continuous dependence
of the Jost solutions on the parameters
they would
also be linearly dependent
at $\epsilon=0$,
allowing us to conclude that
$Z_0\in
\sigma_{\mathrm{ess}}(\bfJ\calL_{NLS})
\cap
\sigma_{\mathrm{p}}(\bfJ\calL_{NLS})
$,
while by
\cite{collot2025absence}
this intersection is empty.

\subsection{Case 2.
Absence of genuine virtual levels
strictly above the threshold}
\label{case2}

\begin{remark}
The absence of genuine virtual levels
strictly between the thresholds
$\jj(m\pm\omega)$
is immediate in the case
when the Jost solutions for the
NLD linearization operator
are available; see
\cite[Lemma 4.6(1)]{comech2017asymptotic}.
\end{remark}
Using Remark~\ref{remark-Schur}, if there were a sequence
$\omega_j\to m-0$
and a sequence of 
genuine (non-$L^2$)
virtual levels
of $\bfJ\bfL(\omega_j)$,
$z_j\in\jj[m-\omega_j,
m-\omega_j+K'\epsilon_j^2)$,
there would be a family of
genuine (non-$L^2$)
virtual levels
$Z_j\in\jj\big[\frac{1}{2m},
\frac{1}{2m}+K'\big]$
of $\bfJ \calL(z_j,\epsilon_j)$
relative to
$(L^2_s,\,L^2_{-s},\,\C_{\pm})$,
with
$s\ge 1$.
According to
\eqref{bound-on-r},
the error term
in $\bfJ \calL(z_j,\epsilon_j)$
satisfies
$\bfR(z_j,\epsilon_j)
=q O_{H^1\to L^2}(\epsilon_j^4)$.

Let us consider the case when
there is an infinite subsequence
of virtual levels
strictly above the threshold;
thus, we may assume that
\begin{equation}\label{case2-1}
Z_j\in
\jj\Big(\frac{1}{2m},\frac{1}{2m}+K'
\Big];
\qquad j\in\N.
\end{equation}
The case
when
$Z_j=\jj/(2m)$
for infinitely many $j\in\N$
is covered in
Section~\ref{case3}.

Let us point out that
in $\bfJ \calL(z_j,\epsilon_j)$,
the total perturbation
including the error term,
$\sum_{i=0}^3\bfW_i(z_j,\epsilon_j)
+\bfR(z_j,\epsilon_j)$,
is self-adjoint
when $z_j\in\jj\R$;
this can be concluded from
\eqref{s-is}
and
\eqref{s-tilde}.

The following lemma shows that
having an infinite sequence of virtual states satisfying
\eqref{case2-1}
is not possible.
\begin{lemma}
\label{lemma-no-vl-a}
Let
\[
\calA=J(1-\Delta+V):\;
L^2(\R,\C^2)
\to
L^2(\R,\C^2),
\qquad
\dom(\calA)
=H^2(\R,\C^2),
\]
with
$J=
\begin{bmatrix}0&1\\-1&0
\end{bmatrix}
$,
and assume that
\begin{equation}\label{v-such}
V=V_0
+V_1\p_x-\p_x\circ V_1^*
,
\end{equation}
with
$V_0,\,V_1\in\mathscr{S}(\R,\End(\C^2))$
and with $V_0$
selfadjoint.
Assume that there are Jost solutions
$\theta_{\pm, k}(x,z)$,
$1\le k\le 4$,
which satisfy
$(\calA-z)\theta_{\pm,k}=0$
and have asymptotics
\begin{align}
\label{asymptotics-both}
\theta_{\pm,k}(x,z)
=\Xi_k(z) e^{\mu_k(z) x}(1+o(1)),
\quad
\p_x\theta_{\pm,k}(x,z)
=\mu_k(z)\Xi_k(z) e^{\mu_k(z) x}(1+o(1)),
\quad
x\to\pm\infty.
\end{align}
Assume that 
\begin{align}
&
\Re\mu_1(z)=0,
\qquad
\Re\mu_2(z)=0,
\qquad
\Re\mu_3(z)<0,
\qquad
\Re\mu_4(z)>0
\qquad
\mbox{for}
\quad
z\in\jj[1,+\infty);
\\
\label{dif}
&
\Im\mu_1(z)\Im\mu_2(z)<0
\qquad
\mbox{for}
\quad
z\in\jj(1,+\infty);
\\
&
\Re\mu_1(z)\Re\mu_2(z)<0
\qquad
\mbox{for}
\quad
z\in\C_{+}.
\end{align}
Then the operator
$\calA$
cannot have genuine
(non-$L^2$) virtual levels
$z\in\jj(1,+\infty)$
relative to
$(L^2_s,L^2_{-s},\C_{+})$.
\end{lemma}

\begin{remark}
\label{Rem:AbsVL}
Regarding applications to
the operator in
$\bfJ\calL(z_j,\epsilon_j)$,
we note that
$\sum_{i=0}^3\bfW_i(z_j,\epsilon_j)+\bfR(z_j,\epsilon_j)$
in $\bfJ \calL(z_j,\epsilon_j)$
is of the form \eqref{v-such},
as one can see from
\eqref{s-tilde}.
Note that from~\eqref{s-tilde} with~\eqref{def-upxi}
when
$z_j\in \jj \R $,
the operator
$\sum_{i=0}^3\bfW_i(z_j,\epsilon_j)
+\bfR(z_j,\epsilon_j)$
is symmetric.

We also note that
\[
\mu_1(z)=-\sqrt{m^2-(\omega-\jj z)^2}
,
\qquad
\mu_2(z)=-\mu_1(z)
=\sqrt{m^2-(\omega-\jj z)^2},
\]
\[
\mu_3(z)=
-\sqrt{m^2-(\omega+\jj z)^2},
\qquad
\mu_4(z)=-\mu_3(z)=\sqrt{m^2-(\omega+\jj z)^2}
\]
(for the square roots,
we choose the branch with positive real part
for $z\in\C_{+}$).
\end{remark}

\begin{proof}
Assume that $z_0\in\jj(1,+\infty)$
is a virtual level and
$\Psi$ is a corresponding
virtual state.
We rewrite the relation
$J(1-\Delta+V)\Psi=z_0\Psi$
as
\[
\p_x^2
\Psi
=(I_2+V+z_0 J)
\Psi.
\]
For definiteness,
we assume that
\begin{align}
\Re\mu_1(z)<0,
\qquad \Re\mu_2(z)>0
\qquad
\mbox{for}
\quad
z\in\jj[1,+\infty)+0.
\end{align}
Then, by
Appendix~\ref{sect-Sommerfeld},
the virtual state
$\Psi(x)$
has the asymptotics
corresponding to the 
Sommerfeld radiation condition:
\begin{equation}\label{asy}
\Psi(x)
=
\begin{cases}
c_{+}
\Xi_1(z_0)e^{\mu_1(z_0) x}(1+o(1)),
&x\to+\infty,
\\ 
c_{-}\Xi_2(z_0)e^{\mu_2(z_0)x}
(1+o(1)),&x\to -\infty,
\end{cases}
\qquad
c_\pm\in\C\setminus\{0\}.
\end{equation}
Consider the quantity
\begin{align}\label{def-m}
M(x)
=
\Re\big(\Psi^*(-\jj\p_x)\Psi\big).
\end{align}
Due to \eqref{asymptotics-both},
\begin{equation}
M(x)\to
\begin{cases}
\Re(-\jj\mu_1(z_0))\norm{c_{+}\Xi_1}^2
=\Im\mu_1(z_0)\norm{c_{+}\Xi_1}^2,
&x\to+\infty,
\\
\Re(-\jj\mu_2(z_0))\norm{c_{-}\Xi_2}^2
=\Im\mu_2(z_0)\norm{c_{-}\Xi_2}^2,
&x\to-\infty;
\end{cases}
\end{equation}
it follows that
\begin{equation}
\label{m-asymptotics}
\lim_{R\to+\infty}
(M(R)-M(-R))
=
\big(
\Im\mu_1(z_0)\norm{c_+\Xi_1}^2
-\Im\mu_2(z_0)\norm{c_{-}\Xi_2}^2
\big)\ne 0
\end{equation}
since the difference
is sign-definite in view of \eqref{dif}.
At the same time,
\begin{equation}
\label{true-zero}
\p_x M
=
\frac{1}{2}
\big(
-\jj\Psi^*\p_x^2\Psi
+\jj\p_x^2\Psi^*\Psi
\big)
=\frac{1}{2}
\big(
-\jj\Psi^*(I_2+V+z_0 J)\Psi
+\jj((I_2+V+z_0 J)\Psi)^*\Psi
\big);
\end{equation}
due to
$I_2+V+z_0 J$ being selfadjoint
with $V$ of the form
\eqref{v-such},
one has
\[
\lim_{R\to+\infty}
\int_{-R}^R
\p_x M(x)\dx
=
\frac 1 2
\lim_{R\to+\infty}
\jj\int_{-R}^R
(-\Psi^*V\Psi+(V\Psi)^*\Psi)\dx
=0,
\]
which contradicts \eqref{m-asymptotics}.
Thus, $z_0\in\jj(1,+\infty)$
is not a virtual level.
\end{proof}
Since the conditions of
Lemma~\ref{lemma-no-vl-a}
are satisfied by Appendix~\ref{sect-jost} for
$K'$ from \eqref{kk},
there can be no
virtual levels in the interval
$\jj\Big(\frac{1}{2m},\frac{1}{2m}+K'
\Big]$.
Note that, in view of
Lemma~\ref{lemma-schur-complement},
this proves the absence
of virtual levels
for $\bfJ\bfL(\omega)$
at $z\in\jj(m-\omega,m-\omega+K'\epsilon^2)$
relative to
$(L^2_s,L^2_{-s},\C_{+})$.

\subsection{Case 3.
Absence of isolated eigenvalues
and absence of a virtual level
at the threshold}
\label{case3}

It remains to show that there exists $\omega_0\in(0,m)$ such that for all $\omega\in(\omega_0,m)$, we have
    $$
        \sigma_\mathrm{d}(\mathbf J\mathbf L(\omega))\cap\jj(0,m-\omega)=\emptyset
    $$ 
and that $\jj(m-\omega)$ is a regular point of the essential spectrum of $\mathbf J\mathbf L(\omega)$. Suppose that this is not the case. Then, there is a sequence $\omega_j\in(0,m)$, $j\in\mathbb N$, with $\omega_j\to m^{-}$, such that, after passing to a subsequence if necessary, one of the following holds:
    \begin{enumerate}
        \item \label{5.3-contradiction-1} There is a sequence of eigenvalues
                $$
                    z_j\in\sigma_{\mathrm{d}}(\bfJ\bfL(\omega_j))\cap\jj(0,m-\omega_j).
                $$
        \item \label{5.3-contradiction-2} For every $j\in\mathbb N$, $z_j=\jj(m-\omega_j)$ is a genuine virtual level of $\mathbf J\mathbf L(\omega_j)$.
    \end{enumerate}
In case \itref{5.3-contradiction-1}, the Schur reduction implies that for each $j\in\mathbb N$,
the operator
\[
\bfJ\Big(\calL_{NLS}+
\sum_{i=0}^3
\bfW_i(z_j,\epsilon_j)+\mathbf R(z_j,\epsilon_j)\Big),
\qquad
\epsilon_j=\sqrt{m^2-\omega_j^2},
\]
has a sequence
of eigenvalues
\begin{equation}
\label{case3-z}
Z_j
=\frac{\omega_j}{m}
\frac{z_j}{\epsilon^2+\Re z_j^2}
\in\jj\Big[0,\frac{1}{2m}\Big],
\qquad
Z_j\to Z_0:=\frac{\jj}{2m}
\end{equation}
(the latter follows from
\cite{boussaid2019spectral}).
In case \itref{5.3-contradiction-2}, for each $j\in\mathbb N$, the same operator has a virtual level
at $Z_0=\jj/(2m)$. 

We will show that, in light of the calculations leading to Lemma~\ref{lemma-w-positive}, both of the previous conclusions are indeed impossible due to Theorem~\ref{theorem-rs}. Before proceeding with that, it is more convenient to proceed
with a change of variables: for $z=\jj\tau\rho\in\jj(0,\tau m^{-1})$, consider the two-parameter family of operators
\begin{align}\label{a-is-jl}
A(\rho,\tau):=\mathbf J\big(\calL_{NLS}+\tilde{\bfW}(\rho,\tau)
\big),
\end{align}
where 
\begin{equation}
\label{eq:DefTildeW}
\tilde\bfW(\rho,\tau)
=
\sum_{i=0}^3\bfW_i(\jj\tau\rho,\sqrt\tau)+\mathbf R(\jj\tau\rho,\sqrt\tau).   
\end{equation}
The map
$(\rho,\tau)\mapsto \tilde{\mathbf W}(\rho,\tau)$ 
is $C^1$ 
as a mapping
from
$
(0,m^{-1})
\times
[0,\tau_0)
$
to $\scrB(H^2_{-s},L^2_s)$ for some $\tau_0>0$ and $s\geq 1$. Moreover,
from \eqref{W0}, \eqref{W1}, \eqref{W2}, \eqref{W3}, and \eqref{bound-on-r}, we have
\[
\partial_\rho A(\rho,\tau)=o(1)
\quad\text{ and }\quad
(\partial_\tau A)(\rho,\tau)=O(1)
\] 
in $\scrB(\dom(\hat{\calL}_{NLS}),L^2_{-s})$ as $\tau\to0^{+}$
and
$\rho\to \frac{1}{2m}$. Furthermore, consider $\rho_{\mathrm{th}}\in C^1([0,\tau_0))$ defined as
    $$
        \rho_{\mathrm{th}}(\tau):=\frac{1}{m+\sqrt{m^2-\tau}}.
    $$

\begin{lemma}\label{lem:regularity of threshold}
    Let $s\geq1$. There exists $\tau_0>0$ sufficiently small such that for every $\tau\in(0,\tau_0)$, we have that $Z_0=\jj/(2m)$ is a regular point of the essential spectrum of $A\left(\rho_{\mathrm{th}}(\tau),\tau\right)$ relative to $\left(L^2_s,L^2_{-s},\jj\Omega_\delta\right)$ for some $\delta>0$.
\end{lemma}
\begin{proof}
    Note that $\tau\mapsto \tilde{\mathbf W}\left(\rho_\mathrm{th}(\tau),\tau\right)$ is $C^1$ as a mapping from $[0,\tau_0)$ to $\scrB(H^2_{-s},L^2_s)$. According to Lemma~\ref{lemma-w-positive}, we have
        \[
\lanle
\varTheta_1,
\p_\tau
\tilde\bfW(\rho_\mathrm{th}(\tau),\tau)
\varTheta_1
\ranle
\at{\tau=0}
>0.
\]
    By Part~\itref{theorem-rs-2a} of Theorem~\ref{theorem-rs}, the conclusion follows.
\end{proof}

Observe that we obtain as an immediate corollary that case~\itref{5.3-contradiction-2} cannot hold since, otherwise, we would have that for each $j\in\mathbb N$, $Z_0=\jj/(2m)$ is a genuine virtual level of the operator $A\left(\rho_\mathrm{th}(\tau_j),\tau_j\right)$. So, it remains to exclude case~\itref{5.3-contradiction-1}. To do this, we first identify $C^1$ families of eigenvalues passing through the sequences of eigenvalues $z_j$ according to the following lemma.

\begin{lemma}
\label{lemma-C1}
Suppose case~\itref{5.3-contradiction-1} holds and set $\tau_j:=m^2-\omega_j^2$. For every $j\in\mathbb N$ sufficiently large, there exist $\tau_\ast\in(\tau_{j},\tau_0)$ and a function $z^{(j)}\in C^1([0,\tau_\ast),\mathbb R)$ such that $z^{(j)}(\tau_{j})=z_{j}$ and 
    $$
z^{(j)}(\tau)\in\sigma_{\mathrm{d}}
\Big(
\bfJ\bfL\big(\sqrt{m^2-\tau}\big)
\Big)
\cap\jj\big(0,m-\sqrt{m^2-\tau}\big)
    $$
for every $\tau\in(0,\tau_\ast)$.
\end{lemma}

\begin{proof}

Consider the function
$$
Z(\rho,\tau)=\jj\frac{\sqrt{m^2-\tau}}m\frac{\rho}{1-\tau\rho^2}
$$
defined for $(\rho,\tau)\in(0,m^{-1})\times[0,\tau_0)$ with $\tau_0$ as before.
Set $\rho_j:=\frac{z_j}{\jj\tau_j}$. From the Schur reduction, we know that we have $Z(\rho_j,\tau_j)\in\sigma_{\mathrm{d}}(A(\rho_j,\tau_j))\cap\jj(0,\frac1{2m})$ and $Z(\rho_j,\tau_j)\to\frac\jj{2m}$ as $j\to\infty$. In particular, this implies that $\rho_j\to\frac{1}{2m}$ as $j\to\infty$. 

By Proposition~\ref{proposition-rs}, for all $j$ sufficiently large, $Z(\rho_j,\tau_j)$ is a simple eigenvalue of $A(\rho_j,\tau_j)$. For each such $j$, consider $\Gamma_j$ a positively oriented curve in $\mathbb C$ enclosing $Z(\rho_j,\tau_j)$ and no other spectral point of $A(\rho_j,\tau_j)$. Consider 
$$
P_j(\rho,\tau):=\frac1{2\pi\jj}\int_{\Gamma_j}(A(\rho,\tau)-\zeta)^{-1}d\zeta.$$ 
Since the mapping
$(\rho,\tau)\mapsto A(\rho,\tau)$ is $C^1$,
for $(\rho,\tau)$ close to $(\rho_j,\tau_j)$
the Riesz projector $P_j(\rho,\tau)$ 
is well-defined 
and $(\rho,\tau)\mapsto P_j(\rho,\tau)$ is of class $C^1$ in a neighborhood $\mathcal O_j$ of $(\rho_j,\tau_j)$. Since the rank is locally constant and $P_j(\rho_j,\tau_j)$ has rank one, $P_j(\rho,\tau)$ has rank one. So, in $\mathcal O_j$, $A(\rho,\tau)$ has a unique simple eigenvalue $\Lambda_j(\rho,\tau)$, with the mapping
$(\rho,\tau)\mapsto\Lambda_j(\rho,\tau)$
being $C^1$. By symmetry of the spectrum, we conclude that $\Lambda_j(\rho,\tau)\in\jj\mathbb R$ for $(\rho,\tau)\in\mathcal O_j$.

Now define $F_j(\rho,\tau):=\Lambda_j(\rho,\tau)-Z(\rho,\tau)$ on $\mathcal O_j$ and note that $F_j(\rho_j,\tau_j)=0$. We claim that for each $j\in\mathbb N$ sufficiently large, $\partial_\rho F_j(\rho_j,\tau_j)\neq0$. Note that direct calculation verifies that
    $$
        \partial_\rho Z(\rho_j,\tau_j)=\jj+o(1)
    $$
as $j\to\infty$. It suffices to prove 
    $$
        \partial_\rho\Lambda_j(\rho_j,\tau_j)=o(1)
    $$
as $j\to\infty$. To that end, for $j$ sufficiently large, let $\Psi_{j}(\rho,\tau)$ for $(\rho,\tau)\in\mathcal O_j$ be a family of vectors in $L^2$ with   
    $$
        A(\rho,\tau)\Psi_j(\rho,\tau)=\Lambda_j(\rho,\tau)\Psi_j(\rho,\tau)
    $$ 
and $\|\jmath(\Psi_j(\rho,\tau))\|_{L^2_{-s}}=1$. Repeating the arguments from Theorem~\ref{theorem-rs}, we know that $(\rho,\tau)\mapsto\Psi_j(\rho,\tau)$ is $C^1$ on ${\mathcal{O}_j}$ and $\jmath(\Psi_{j}(\rho,\tau))$ is uniformly bounded in
$\dom(\hat{\calL}_{NLS})$.
Differentiation yields
$$
(\Psi_j(\rho,\tau),J\partial_\rho A(\rho,\tau)\Psi_j(\rho,\tau))=\partial_\rho\Lambda_j(\rho,\tau)(J\Psi_j(\rho,\tau),\Psi_j(\rho,\tau)).
$$
Since $\partial_\rho A(\rho_j,\tau_j)\to0$ in $\scrB(\dom(\hat{\calL}_{NLS}),L^2_{-s})$ as $j\to\infty$, 
with~\eqref{Prop-Eq:JPositive}
this implies
$\partial_\rho\Lambda_j(\rho_j,\tau_j)=o(1)$ as $j\to\infty$.

Since $\partial_\rho F_j(\rho_j,\tau_j)\neq0$ for all sufficiently large $j$, the implicit function theorem implies that there exists an interval $I_j$ containing $\tau_j$ and a unique function $\rho^{(j)}\in C^1(I_j)$ with $\rho^{(j)}(\tau_j)=\rho_j$ and $F_j(\rho^{(j)}(\tau),\tau)=0$ for all $\tau\in I_j$. Shrinking $I_j$ if necessary, we can also ensure that
    $$
        0<\rho^{(j)}(\tau)<\rho_\mathrm{th}(\tau)\quad\text{and}\quad Z(\rho^{(j)}(\tau),\tau)\in\sigma_{\mathrm{d}}(A(\rho^{(j)}(\tau),\tau))\cap\jj(0,\frac1{2m})
    $$
for all $\tau\in I_j$. Now, let $\mathcal I_j=(\tau_-^{(j)},\tau_+^{(j)})$ be the maximal such interval. For each $j$ sufficiently large, we have that there exists $C>0$ such that
    $$
        \frac1{4m}<\rho^{(j)}(\tau)<\rho_\mathrm{th}(\tau)\quad\text{and}\quad|(\rho^{(j)})'(\tau)|<C
    $$
for all $\tau\in(\tau^{(j)}_-,\tau_j]$. This follows from continuity and the expression for $(\rho^{(j)})'(\tau)$ using the function $F$. In particular, this implies that
    $$
        \rho^{(j)}_-:=\lim_{\tau\to\tau^{(j)}_-}\rho^{(j)}(\tau)
    $$
exists and $\frac1{4m}\leq\rho^{(j)}_-\leq\rho_\mathrm{th}(\tau^{(j)}_-)$.

We claim that $\tau_-^{(j)}=0$. If not, then consider 
    $$
        A^{(j)}_-:=A(\rho^{(j)}_-,\tau^{(j)}_-),\quad Z_-^{(j)}:=Z(\rho^{(j)}_-,\tau^{(j)}_-)\in\jj\Big(0,\frac1{2m}\Big].
    $$
We claim that we must have $Z_-^{(j)}\in\sigma_\mathrm d(A^{(j)}_-)\cap\jj\left(0,\frac1{2m}\right)$. This follows from continuity of $A(\rho,\tau)$ and regularity of the threshold $\jj/(2m)$ from Lemma~\ref{lem:regularity of threshold}. In particular, this implies the strict inequality 
    $$
        0<\rho^{(j)}_-<\rho_\mathrm{th}(\tau^{(j)}_-).
    $$
By the Schur reduction, this means that 
    $$
        z_-^{(j)}:=\jj\tau_-^{(j)}\rho_-^{(j)}\in\sigma_\mathrm d(\mathbf J\mathbf L(\sqrt{m^2-(\tau_-^{(j)})^2}))\cap\jj\left(0,m-\sqrt{m^2-(\tau_-^{(j)})^2}\right).
    $$
So, we can repeat the implicit function theorem argument from before seeded by this sequence of NLD eigenvalues. In particular, since the new $C^1$ function matches the previous at the point $\tau^{(j)}_-$, local uniqueness implies that we have produced a continuation of $\rho^{(j)}_-$ beyond its maximal left endpoint. Therefore, we must have $\tau^{(j)}_-=0$.

Using similar arguments as before and 
    $$
        (\rho^{(j)})'(\tau)=-\frac{\partial_\tau F_{j}(\rho^{(j)}(\tau),\tau)}{\partial_\rho F_{j}(\rho^{(j)}(\tau),\tau)}
    $$
we get that
    $$
        \rho^{(j)}(\tau)\to\frac1{2m}\quad\text{and}\quad(\rho^{(j)})'(\tau)\to\frac1{8m^3}
    $$
as $\tau\to0^{+}$. We obtain the claim by setting $z^{(j)}(\tau)=\jj\tau\rho^{(j)}(\tau)$.
\end{proof}

\bigskip
Finally, to complete the proof, it remains to verify condition \eqref{twt} in Theorem~\ref{theorem-rs}. In particular, we note that the following calculations are independent of Lemmas~\ref{lem:regularity of threshold} and \ref{lemma-C1}.
\begin{lemma}
\label{lemma-w-positive}
Let $\rho\in C^1([0,\tau_0))$ satisfy $\rho(0)=\frac1{2m}$. Then with $\tilde{\bfW}$ defined in \eqref{eq:DefTildeW}, we have
\[
\lanle
\varTheta_1,
\p_\tau
\tilde\bfW(\rho(\tau),\tau)
\varTheta_1
\ranle
\at{\tau=0}
>0.
\]
\end{lemma}

We recall that the virtual state
$\varTheta_1$
of $\bfJ\calL_{NLS}\at{\Range(\pi_P)}$
corresponding to
$Z_0=\jj/(2m)$
is given by \eqref{d-theta}.

\begin{remark}
\label{remark-powers}
We will need the integrals
of even powers of
$q(y)=\frac{1}{\sqrt{m}\ch y}$;
we will use the notation
\begin{align}
\label{def-s}
s(y)=mq(y)^2=\ch^{-2} y,
\qquad
y\in\R.
\end{align}
Then
$\int_\R s(y)\dy
=2$,
and, using the recurrence relation
$
\int_{\R}\frac{dx}{\ch^{n}x}
=
\frac{n-2}{n-1}\int_{\R}\frac{dx}{\ch^{n-2}x}$,
we derive:
\begin{align}\label{powers}
\int_\R s(y)^2\dy
=\frac{4}{3},
\qquad
\int_\R s(y)^3\dy
=\frac{16}{15},
\qquad
\int_\R s(y)^4\dy
=\frac{32}{35}.
\end{align}
\end{remark}

\begin{proof}
It is enough to show that
there is $c>0$ such that
\begin{align}
\label{theta-positive-i}
\Lanle\varTheta_1,
\sum_{i=0}^3
\bfW_i(z,\epsilon)\varTheta_1\Ranle
=c\epsilon^2+O(\epsilon^4),
\qquad
c>0,
\qquad
\epsilon\in(0,\epsilon_0),
\qquad
z\in\jj[0,m-\omega].
\end{align}
Let us compute
the matrix element corresponding to
$\bfW_0(z,\epsilon)$
(cf. \eqref{W0}):
\begin{align*}
\lanle
\varTheta_1,
\bfW_0(z,\epsilon)
\varTheta_1
\ranle
&
=
\frac{\Re(z^2)}{\epsilon^2}
\int_{\R}
(
q^2
+qq'y)
\big(
\varTheta^*\varTheta
+
2\varTheta_1^*\Pi_1\varTheta_1
\big)\dy
+O(\epsilon^4)
\\
&=
\frac{\Re(z^2)}{\epsilon^2}
\int_{\R}
(q^2+qq'y)
\big(
1
+3(1-2mq^2)^2
\big)\dy
+O(\epsilon^4)
\\
&
=
\frac{\Re(z^2)}{m\epsilon^2}
\int_{\R}
(mq^2+mqq'y
)
\big(
4-12mq^2+12m^2q^4
\big)\dy
+O(\epsilon^4);
\end{align*}
rewriting the above in terms of
$s(y)=mq(y)^2$
from \eqref{def-s}, we continue:
\begin{align}
\nonumber
\lanle
\varTheta_1,
\bfW_0(z,\epsilon)
\varTheta_1
\ranle
&
=
\frac{\Re(z^2)}{m\epsilon^2}
\int_{\R}
\big[
4s-12s^2+12s^3
+
y
(2-6s+6s^2)s'
\big]
\dy
+O(\epsilon^4)
\nonumber
\\
&
=
\frac{\Re(z^2)}{m\epsilon^2}
\int_{\R}
(2s-9s^2+10s^3)\dy
+O(\epsilon^4)
\nonumber
\\
&
=
\frac{\Re(z^2)}{m\epsilon^2}
\frac{8}{3}
+O(\epsilon^4).
\label{tco2}
\end{align}
Above, for the second equality
we used an integration by parts and then
the values from Remark~\ref{remark-powers}.

Let us compute
$\lanle\varTheta_1,\bfW_1(\epsilon)\varTheta_1\ranle$,
with $\bfW_1$ from~\eqref{W1}:
\begin{align}
&\lanle\varTheta_1,\bfW_1(\epsilon)\varTheta_1\ranle
\nonumber
\\
&=
\frac{\epsilon^2}{4m^2}
\int_{\R}
\Big\{
(-2q^2+mq^4)
\big((1-2mq^2)^2+1\big)
+
2(2mq^4-3q^2)
(1-2mq^2)^2
\Big\}\dy
+O(\epsilon^4)
\nonumber
\\
&
=\frac{\epsilon^2}{4m^3}
\int_{\R}
\Big\{
(-2s+s^2)
\big((1-2s)^2+1\big)
+
(4s^2-6s)
(1-2s)^2
\Big\}\dy
+O(\epsilon^4)
\nonumber
\\
&=
\frac{\epsilon^2}{4m^3}
\int_{\R}
(
-10s+38 s^2
-52s^3
+20s^4
)\dy
+O(\epsilon^4).
\label{w1}
\end{align}
Using \eqref{W2}, we have:
\begin{align*}
\lanle\varTheta_1,
\bfW_2(\epsilon)\varTheta_1\ranle
&=
\int_\R
\varTheta_1^*
\Big(
\frac{\epsilon^2q^2}{2m^2}\Pi_1
+
\frac{\epsilon^2q^4}{2m}(1+2\Pi_1)
+
\epsilon^2\frac{(qq')'}{4m^2}
(1-2\Pi_1)
\Big)
\varTheta_1
\dy
+O(\epsilon^4)
\\
&=
\int_\R
\varTheta_1^*
\Big(
\frac{\epsilon^2 s}{2m^3}\Pi_1
+
\frac{\epsilon^2 s^2}{2m^3}(1+2\Pi_1)
+
\frac{\epsilon^2 s''}{8m^3}
(1-2\Pi_1)
\Big)
\varTheta_1
\dy+O(\epsilon^4).
\end{align*}
Substituting the expression
for $\varTheta_1$,
we proceed:
\begin{align*}
\lanle\varTheta_1,
\bfW_2(\epsilon)\varTheta_1\ranle
&=
\int_\R
\Big(
\frac{\epsilon^2 s}{2m^3}
(1-2s)^2
+
\frac{\epsilon^2s^2}{2m^3}
(3(1-2s)^2+1)
+
\frac{\epsilon^2 s''}{8m^3}
(1-(1-2s)^2)
\Big)
\dy
\\
&=
\frac{\epsilon^2}{4m^3}
\int_\R
\Big(
2s(1-2s)^2
+2 s^2(4-12s+12s^2)
+\frac 1 2 s''(1-(1-2s)^2)
\Big)
\dy+O(\epsilon^4)
\\
&=
\frac{\epsilon^2}{4m^3}
\int_\R
\Big(
2s(1-2s)^2
+8 s^2(1-3s+3s^2)
-2 s'(1-2s)s'
\Big)
\dy+O(\epsilon^4).
\end{align*}
Writing the second relation from \eqref{qps}
as
$(2mqq')^2=4m^2q^4-4m^3q^6$
and then
\[
(s')^2=4s^2(1-s),
\]
we have:
\begin{align}
\label{W2f}
\lanle\varTheta_1,
\bfW_2(\epsilon)\varTheta_1\ranle
&
=\frac{\epsilon^2}{4m^3}
\int_{\R}
2s\Big(
(1-2s)^2
+s(4-12s+12s^2)
+(2s-1)(4s-4s^2)
\Big)\dy+O(\epsilon^4)
\nonumber
\\
&
=\frac{\epsilon^2}{4m^3}
\int_{\R}
(2s
-8s^2
+8s^3
+8 s^4
)
\dy+O(\epsilon^4).
\end{align}
Finally,
using the expression for
$\bfW_3$ from~\eqref{W3}
and taking into account that
$\varTheta_1(x)^*
\big[\Pi_1,\frac{z\bfJ}{2m}\big]
\varTheta_1(x)=0$,
we compute:
\begin{align}
\label{W3-positive}
\lanle\varTheta_1,
\bfW_3(z,\epsilon)
\varTheta_1
\ranle
&=
\frac{z}{m\epsilon^2}
\int_{\R}
\begin{bmatrix}
1-2s\\0\\\jj\\0
\end{bmatrix}^*
\begin{bmatrix}
0&I_2\\-I_2&0
\end{bmatrix}
v^2\Pi_1
\begin{bmatrix}
1-2s\\0\\\jj\\0
\end{bmatrix}\dy
+O(\epsilon^4)
\nonumber
\\
&=
\frac{z}{m}
\int_{\R}
\begin{bmatrix}
1-2s\\0\\\jj\\0
\end{bmatrix}^*
\begin{bmatrix}
0\\0\\s(-1+2s)\\0
\end{bmatrix}\dy
+O(\epsilon^4)
\nonumber
\\
&=
\frac{\jj z}{m}
\int_\R
(1-2s)s\dy
+O(\epsilon^4)
=\frac{\jj z}{m^2}
\Big(2-2\cdot\frac 4 3\Big)
=-\frac{2}{3}\frac{\jj z}{m^2}
+O(\epsilon^4)
.
\end{align}
Using \eqref{tco2}
and \eqref{W3-positive}, we have:
\begin{align*}
\lanle\varTheta_1,
\bfW_0(z,\epsilon)\varTheta_1\ranle
+
\lanle\varTheta_1,\bfW_3(z,\epsilon)\varTheta_1\ranle
=
\frac{\Re(z^2)}{m\epsilon^2}\frac{8}{3}
-
\frac{2}{3}\frac{\jj z}{m^2}
+O(\epsilon^4).
\end{align*}
We only need to consider
$z\in\jj[0,m-\omega]$;
then the above expression
achieves its smallest value at
the endpoint $z=\jj(m-\omega)$, leading
to
\begin{align}
&
\lanle\varTheta_1,
(\bfW_0(z,\epsilon)+\bfW_3(z,\epsilon))
\varTheta_1\ranle
\ge
-\frac{(m-\omega)^2}{m\epsilon^2}
\frac{8}{3}
+
\frac{2}{3}\frac{m-\omega}{m^2}
+O(\epsilon^4)
\nonumber
\\
&
=
-\frac{\epsilon^2}{m(m+\omega)^2}
\frac{8}{3}
+
\frac{2}{3}\frac{\epsilon^2}{(m+\omega)m^2}
+O(\epsilon^4)
=
-\frac{2\epsilon^2}{3m^3}
+\frac{\epsilon^2}{3m^3}
+O(\epsilon^4)
=
-\frac{\epsilon^2}{3m^3}
+O(\epsilon^4).
\label{20}
\end{align}
Using \eqref{w1}
and \eqref{W2f},
we derive:
\begin{align}
&\lanle\varTheta_1,\bfW_1(\epsilon)\varTheta_1\ranle
+
\lanle\varTheta_1,\bfW_2(\epsilon)\varTheta_1\ranle
=\frac{\epsilon^2}{4m^3}
\int_{\R}
\Big(
-8s
+30s^2
-44s^3+28s^4
\Big)\dy
+O(\epsilon^4)
\nonumber
\\
&
\qquad\qquad\qquad
=\frac{\epsilon^2}{4m^3}
\Big(
-8\cdot2
+30\cdot\frac{4}{3}
-44\cdot\frac{16}{15}
+28\cdot\frac{32}{35}
\Big)
+O(\epsilon^4)
=\frac{\epsilon^2}{4m^3}\frac{8}{3}
+O(\epsilon^4).
\label{21}
\end{align}
The relations
\eqref{20} and \eqref{21}
lead to
$\lanle\varTheta_1,
\sum_{i=0}^3\bfW_i
\varTheta_1
\ranle
\ge\frac{\epsilon^2}{4m^3}\frac{2}{3}+O(\epsilon^4)$;
Lemma~\ref{lemma-w-positive}
is proved.
\end{proof}


This concludes the proof of
Proposition~\ref{prop-true-threshold}.
\end{proof}


\section{Limiting absorption principle near the embedded thresholds}
\label{sect-embedded-thresholds}

Let us consider the limiting absorption principle
near the embedded thresholds located at $z=\pm\jj(m+\omega)$.
It is enough to consider the
upper embedded threshold
$z=\jj(m+\omega)$
and the values of $z$
satisfying $\Re z>0$.
We recall that
$\omega$ and $\epsilon$
are related by
(cf. \eqref{oe})
\[
\omega=\sqrt{m^2-\epsilon^2},
\qquad
\epsilon\in(0,\epsilon_0),
\quad
\epsilon_0\in(0,m).
\]

\begin{proposition}\label{prop-embedded-threshold}
There is
$\omega_0\in(0,m)$
such that
for $\omega\in(\omega_0,m)$,
\begin{enumerate}
\item
\label{prop-embedded-threshold-1}
Eigenvalue
$2\omega\jj$
is
of geometric multiplicity $1$,
with the corresponding
eigenvector
(cf. \eqref{def-psi-2-omega-i})
\[
\Psi_{2\omega\jj}
=\Sigma_1\Phi+\jj\bfJ\Sigma_1\Phi
\]
and the spectral projector
\begin{equation}
\label{def-p-2-omega}
P_{2\omega\jj}
=
\frac{1}{
\norm{\Psi_{2\omega\jj}}^2}
\Psi_{2\omega\jj}
\lanle \Psi_{2\omega\jj},\,\cdot\,\ranle.
\end{equation}

\item
\label{prop-embedded-threshold-2}
The mapping
\[
(\bfJ\bfL(\omega)-z I)^{-1}(I
-P_{2\omega\jj}
)
:\;
L^2_{s}(\R,\C^4)\to L^2_{-s}(\R,\C^4),
\qquad
s\ge 1,
\]
is
bounded by $O(\epsilon^{-4})$
for
\begin{align}
\label{z-such}
z\in\mathbb{D}_{K\epsilon^2}(\jj(m+\omega))
\setminus\sigma_{\mathrm{ess}}(\bfJ\bfL(\omega)),
\end{align}
with
$K\ge 1/m$
from Lemma~\ref{lemma-lap-away}.
\end{enumerate}
\end{proposition}

\begin{proof}
As in Section~\ref{sect-thresholds}, we consider $\bfJ\bfL(\omega)$
acting on functions of
$y=\epsilon x$
so that
$\bfD_x=\epsilon\bfD_y$
(cf. \eqref{def-dy}, \eqref{def-y}). 
The action of
$-\bfJ(\bfJ\bfL(\omega)-z)
=\bfL(\omega)+z\bfJ$
(see \eqref{def-L})
onto
$
\begin{bmatrix}
\pi_P^{+}\psi\\\pi_A^{+}\psi\\\pi_P^{-}\psi\\\pi_A^{-}\psi\end{bmatrix}
\in L^2(\R,\C^{16})
$, recall~
\eqref{def-pi-pa-pm},
is represented by the matrix
\begin{align}
\label{lzj}
&
\begin{bmatrix}
\pi_P^{+}(\bfL+\jj z)\pi_P^{+}
&\pi_P^{+}\bfL\pi_A^{+}
&\pi_P^{+}\bfL\pi_P^{-}
&\pi_P^{+}\bfL\pi_A^{-}
\\
\pi_A^{+}\bfL\pi_P^{+}&
\pi_A^{+}(\bfL+\jj z)\pi_A^{+}&
\pi_A^{+}\bfL\pi_P^{-}&
\pi_A^{+}\bfL\pi_A^{-}
\\
\pi_P^{-}\bfL\pi_P^{+}&
\pi_P^{-}\bfL\pi_A^{+}&
\pi_P^{-}(\bfL-\jj z)\pi_P^{-}&
\pi_P^{-}\bfL\pi_A^{-}
\\
\pi_A^{-}\bfL\pi_P^{+}
&\pi_A^{-}\bfL\pi_A^{+}
&\pi_A^{-}\bfL\pi_P^{-}
&\pi_A^{-}(\bfL-\jj z)\pi_A^{-}
\end{bmatrix}
.
\end{align}
We note that
since we consider $\omega$ near $m$ 
and
$z$ is from \eqref{z-such},
the smallest diagonal term
is the one at the bottom-right,
\[
\pi_A^{-}
(\bfL-\jj z)\pi_A^{-}
=
\bar\phi\phi
-m-\!2\upchi_{-}\sotimes\upchi_{-}^*
-\omega-\jj z
=
O_{L^\infty}(\epsilon^2),
\]
while
the off-diagonal terms
are either derivatives or small;
this will allow us to deal
with \eqref{lzj}
using the reduction
based on the Schur complement
(Lemma~\ref{lemma-schur-complement}).
Above, we use the notations
\begin{align}\label{def-var-pm}
\upvarphi_\pm
=\pi^\pm\upvarphi
=\pi^\pm\pi_P\Phi
,
\qquad
\upchi_\pm
=\pi^\pm\upchi
=\pi^\pm\pi_A\Phi
.
\end{align}

The following lemma
gives the bound
on the inverse of
the top-left 
$2\times 2$
block of the matrix
in the right-hand side
of \eqref{lzj},
\begin{align}\label{def-M}
M_1(z,\epsilon)
=
\begin{bmatrix}
\pi_P^{+}(\bfL+\jj z)\pi_P^{+}
&
\pi_P^{+}\bfL\pi_A^{+}
\\
\pi_A^{+}\bfL\pi_P^{+}
&
\pi_A^{+}(\bfL+\jj z)\pi_A^{+}
\end{bmatrix},
\end{align}
which could formally be considered
as $\pi^{+}(\bfL+\jj z)\pi^{+}$.

\begin{lemma}
\label{lemma-M}
For any $\nu\in\R$ and $s>1/2$, there is $C>0$ such that
for all
$\epsilon\in(0,\epsilon_0)$
and
$z$ from \eqref{z-such},
the operators
\[
M_0(z,\epsilon),
\ M_1(z,\epsilon):
\;L^2(\R,
\ran(\pi_P^{+})\oplus\ran(\pi_A^{+})
)
\to
L^2(\R,
\ran(\pi_P^{+})\oplus\ran(\pi_A^{+})
)
\]
with domains
\[
\dom(M_1(z,\epsilon))
=\dom(M_0(z,\epsilon))
=H^1(\R,\ran(\pi_P^{+})\oplus\ran(\pi_A^{+})),
\]
which are given explicitly by
\begin{align}
M_0(z,\epsilon)
&=
\begin{bmatrix}
m-\omega
+\jj z
&\epsilon\bfD_y\\
\epsilon\bfD_y&-m-\omega+\jj z
\end{bmatrix}
\label{Eq:DefM0}
\\[1ex]
M_1(z,\epsilon)
&=
\begin{bmatrix}
m-\bar\phi\phi
-2\upvarphi_{+}\sotimes\upvarphi_{+}^*-\omega+\jj z
&
\epsilon\bfD_y+2\upvarphi_{+}\sotimes\upchi_{+}^*
\\
\epsilon\bfD_y+2\upchi_{+}\sotimes\upvarphi_{+}^*
&
\!\!
\bar\phi\phi-m-2\upchi_{+}\sotimes\upchi_{+}^*-\omega+\jj z
\end{bmatrix},
\label{Eq:DefM}
\end{align}
have their inverses,
considered as mappings 
$
H^\nu_s(\R,\C^8)\to H^\nu_{-s}(\R,\C^8)
$,
bounded by
$C\epsilon^{-1}$;
as mappings
$L^2_s(\R,\C^8)\to H^1_{-s}(\R,\C^8)$,
they are bounded by
$C\epsilon^{-2}$;
moreover,
\[
\norm{
M_1(z,\epsilon)^{-1}
-M_0(z,\epsilon)^{-1}
}_{L^2_s\to L^2_{-s}}
\le C.
\]
\end{lemma}

\begin{proof}
One has:
\begin{equation}\label{RM}
M_0(z,\epsilon)^{-1}
=
\epsilon^{-2}
R_0(z,\epsilon)
\begin{bmatrix}
m+\omega-\jj z
&
\epsilon\bfD_y
\\
\epsilon\bfD_y
&
-m+\omega-\jj z
\end{bmatrix},
\end{equation}
with
\begin{align}\label{R0}
R_0(z,\epsilon)
&=(-\Delta-\epsilon^{-2}
\xi(z,\epsilon))^{-1}:
\;
L^2_s(\R,\C)\to L^2_{-s}(\R,\C),
\\
\label{def-xi}
\xi(z,\epsilon)
&=
(m-\omega+\jj z)(-m-\omega+\jj z),
\qquad
\omega=\sqrt{m^2-\epsilon^2}.
\end{align}

Since
$z\in\mathbb{D}_{K\epsilon^2}
(\jj(m+\omega))\cap\C_{+}$
and
$\omega$ is close enough to $m$,
one has
$\xi(z,\epsilon)\in
\C^{-}
$,
$\Re \xi(z,\epsilon)\ge 7 m^2$.
Due to the estimate
\begin{equation}
\label{Eq:EstimatesR0}
\norm{
(-\Delta-\zeta I)^{-1}}
\sb{L^2_\sigma(\R)\to H^\nu\sb{-\sigma}(\R)}
\le C\abs{\zeta}^{-(
1-\nu)/2},
\qquad
\zeta
\in\C\setminus(\mathbb{D}\sb\delta\cup\R\sb{+})
\end{equation}
valid 
for any
$\sigma>1/2$,
$0\leq \nu\le 2$,
$\delta>0$,
with some $C=C(\sigma,\nu,\delta)>0$
(see e.g.
\cite[Lemma\,VI.11]{boussaid2019nonlinear}),
$R_0(z,\epsilon)=
(-\Delta-\xi(z,\epsilon)\epsilon^{-2})^{-1}$
is bounded
by $O(\epsilon)$
as a mapping
$L^2_s(\R,\C)\to L^2_{-s}(\R,\C)$,
and so is
\[
R_0\circ\epsilon \eubD_y:\;
L^2_s(\R,\C^4)
\to
L^2_{-s}(\R,\C^4)
.
\]
It is immediate to see that these operators 
extend to continuous mappings
$H^\nu_s(\R,\C^4)\to H^\nu_{-s}(\R,\C^4)$, for $\nu\in\R$, 
bounded by $O(\epsilon)$.
Using~\eqref{Eq:EstimatesR0}
with $\nu\in \{1,2\}$
instead of $\nu\in\{0,1\}$ shows that $R_0$
and $R_0\circ\epsilon \eubD_y$
are bounded
uniformly in $\epsilon\in(0,\epsilon_0)$
as mappings
$L^2_s(\R,\C)\to H^1_{-s}(\R,\C)$ 
and $L^2_s(\R,\C^4)\to H^1_{-s}(\R,\C^4)$ respectively.
Therefore, from \eqref{RM}, 
one can see that
$\norm{M_0(z,\epsilon)^{-1}}
_{L^2_s\to L^2_{-s}}
=O(\epsilon^{-1})$.

Since
\begin{equation}\label{MV}
M_1(z,\epsilon)-M_0(z,\epsilon)
=O_{L^2_{-s}\to L^2_s}(\epsilon^2),
\end{equation}
one has
$\norm{(M_1-M_0)M_0^{-1}}
_{L^2_s\to L^2_s}
=O(\epsilon)$,
and then
$M_1^{-1}
=
M_0^{-1}(I+(M_1-M_0)M_0^{-1})^{-1}
$
is also bounded by $O(\epsilon^{-1})$
as a mapping $L^2_s(\R,\C^8)\to L^2_{-s}(\R,\C^8)$,
while
$
M_1^{-1}-M_0^{-1}
=
M_1^{-1}(M_0-M_1)M_0^{-1}
:\,L^2_s(\R,\C^8)
\to L^2_{-s}(\R,\C^8)$
is bounded uniformly in $\epsilon\in(0,\epsilon_0)$.
As a matter of fact, the same claims hold for
the extensions
to $H^\nu_s(\R,\C^8)
\to H^\nu_{-s}(\R,\C^8)$ for any $\nu\in\R$. The 
claim on the extension
$L^2_s(\R,\C^8)
\to H^1_{-s}(\R,\C^8)$
is obtained similarly.
\end{proof}

The Schur complement to the top-left $2\times 2$ block
of \eqref{lzj}
is given by
\[
\bfS_1(z,\epsilon):\;
L^2(\R,\ran(\pi_P^{-})
\oplus\ran(\pi_A^{-})
)
\to L^2(\R,
\ran(\pi_P^{-})
\oplus\ran(\pi_A^{-})
),
\quad
\dom(\bfS_1)=
H^1(\R,
\ran(\pi_P^{-})
\oplus
\ran(\pi_A^{-})
),
\]
\begin{align}
\label{def-bfs-1}
\bfS_1(z,\epsilon)
&=
\begin{bmatrix}
\pi_P^{-}(\bfL-\jj z)\pi_P^{-}&
\pi_P^{-}\bfL\pi_A^{-}
\\
\pi_A^{-}\bfL\pi_P^{-}
&
\pi_A^{-}(\bfL-\jj z)\pi_A^{-}
\end{bmatrix}
-
\eubQ(z,\epsilon)
\nonumber
\\
&=
\begin{bmatrix}
m-\bar\phi\phi
-2\upvarphi_{-}\sotimes\upvarphi_{-}^*-\omega
-\jj z&\epsilon\bfD_y
+2\upvarphi_{-}\sotimes\upchi_{-}^*
\\
\epsilon\bfD_y
+2\upchi_{-}\sotimes\upvarphi_{-}^*
&
\bar\phi\phi
-m-2\upchi_{-}\sotimes\upchi_{-}^*-\omega-\jj z
\end{bmatrix}
-\eubQ(z,\epsilon),
\end{align}
where
$\eubQ(z,\epsilon):
\;L^2(\R,\ran(\pi_P^{-})
\oplus\ran(\pi_A^{-})
)
\to L^2(\R,\ran(\pi_P^{-})
\oplus\ran(\pi_A^{-})
)$
is defined by
\begin{equation}\label{def-Q}
\eubQ(z,\epsilon)
=
\begin{bmatrix}
-2\upvarphi_{-}\sotimes\upvarphi_{+}^*&2\upvarphi_{-}\sotimes\upchi_{+}^*
\\
2\upchi_{-}\sotimes\upvarphi_{+}^*&-2\upchi_{-}\sotimes\upchi_{+}^*
\end{bmatrix}
M_1(z,\epsilon)^{-1}
\begin{bmatrix}
-2\upvarphi_{+}\sotimes\upvarphi_{-}^*&2\upvarphi_{+}\sotimes\upchi_{-}^*
\\
2\upchi_{+}\sotimes\upvarphi_{-}^*&-2\upchi_{+}\sotimes\upchi_{-}^*
\end{bmatrix},
\end{equation}
with $M_1(z,\epsilon)$
from Lemma~\ref{lemma-M}.
Although initially defined only for $z\in\mathbb{D}_{K\epsilon^2}(\jj(m+\omega))
\cap\C_{+}$, we can analytically continue $\bfS_1(z,\epsilon)$ to a larger region using the following lemma.

\begin{lemma}
\label{lemma-a}
The sandwiched resolvent
$e^{-\mu\langle x\rangle}
\circ R_0(z,\epsilon)
\circ e^{-\mu\langle x\rangle}:\,L^2\to L^2$,
with $\mu>0$,
allows analytic continuation
from $z\in\C_{+}$
to $\C_{-}$
for
$\Re z<0$
 satisfying
$\Re z=O(\epsilon\mu)$.
\end{lemma}

\begin{proof}
It suffices to notice that
$\Im\sqrt{\epsilon^{-2}\xi(z,\epsilon)}
=O(\epsilon^{-1}\Re z)$
is dominated by
$(
\langle x\rangle
+\langle y\rangle
)\mu$
as long as
$\Re z=O(\epsilon\mu)$.
For more details, see e.g.
\cite[Section VI.5]{boussaid2019nonlinear}.
\end{proof}

We note that in view of
Lemma~\ref{lemma-a}
and exponential decay of the solitary wave
profile and hence of
$\upvarphi_\pm$
and
$\upchi_\pm$,
the operator
$\eubQ(z,\epsilon)$
has an analytic continuation
in $z$
from
$\mathbb{D}_{K\epsilon^2}(\jj(m+\omega))
\cap\C_{+}$
into
$\mathbb{D}_{c\epsilon}(\jj(m+\omega))$ for some $c>0$.
We take $\epsilon_0>0$ sufficiently small so that $2K\epsilon<c$ for all $\epsilon\in(0,\epsilon_0)$,
so that $\eubQ(z,\epsilon)$
has analytic continuation in $z$
into
$\mathbb{D}_{K\epsilon^2}(\jj(m+\omega))$.

\begin{lemma}
\label{lemma-lambda}
For any
$z\in\mathbb{D}_{K\epsilon^2}
(\jj(m+\omega))$,
one has:
\[
\bfS_1(z,\epsilon)\Psi_{2\omega\jj}
=(-2\omega-\jj z)\Psi_{2\omega\jj},
\qquad
\bfS_1(z,\epsilon)^*\Psi_{2\omega\jj}
=(-2\omega+\jj \bar z)\Psi_{2\omega\jj}.
\]
\end{lemma}

\begin{proof}
To verify the first relation,
it is enough to prove that
for any
$z\in\mathbb{D}_{K\epsilon^2}
(\jj(m+\omega))$,
one has
$\eubQ(z,\epsilon)\Psi_{2\omega\jj}=0$.
Indeed for $z\in\mathbb{D}_{K\epsilon^2}(\jj(m+\omega))
\cap\C_{+}$, the last factor from
\eqref{def-Q}
acting onto
$\begin{bmatrix}
\pi^{+}\Phi_{2\omega\jj}
\\
\pi^{-}\Phi_{2\omega\jj}
\end{bmatrix}
=\begin{bmatrix}
0
\\
\Phi_{2\omega\jj}
\end{bmatrix}$
gives zero;
this can be seen from
\[
\pi^{+}\bfL\pi^{-}
\Psi_{2\omega\jj}
=
\pi^{+}(\bfL+2\omega\jj\bfJ)\pi^{-}
\Psi_{2\omega\jj}
=
\pi^{+}(\bfL+2\omega\jj\bfJ)
\Psi_{2\omega\jj}
=0.
\]
Similarly one establishes that
$\eubQ(z,\epsilon)^*
\Psi_{2\omega\jj}=0$ for $z\in\mathbb{D}_{K\epsilon^2}(\jj(m+\omega))
\cap\C_{+}$. These relations then extend to the whole disk by analytic continuation.
\end{proof}

\begin{lemma}\label{lemma-Q}
For $s\in\mathbb R$ and
$z\in
\mathbb{D}_{K\epsilon^2}(\jj(m+\omega))$,
the operator
$\eubQ(z,\epsilon):
\,L^2(\R,\ran(\pi^{-}))
\to L^2(\R,\ran(\pi^{-}))
$
satisfies:
\begin{align}\label{r1}
\norm{\eubQ}_{L^2_{-s}\to L^2_{s}}=O(\epsilon^3),
\ \norm{\pi_A\eubQ}_{L^2_{-s}\to L^2_{s}}
+
\norm{\eubQ\pi_A}_{L^2_{-s}\to L^2_{s}}=O(\epsilon^4),
\ \norm{\pi_A\eubQ\pi_A}_{L^2_{-s}\to L^2_{s}}=O(\epsilon^5),
\end{align}
\begin{align}\label{r2}
\norm{\eubQ}_{H^1_{-s}\to H^1_{s}}=O(\epsilon^3),
\ \norm{\pi_A\eubQ}_{H^1_{-s}\to H^1_{s}}
+
\norm{\eubQ\pi_A}_{H^1_{-s}\to H^1_{s}}=O(\epsilon^4),
\ \norm{\pi_A\eubQ\pi_A}_{H^1_{-s}\to H^1_{s}}=O(\epsilon^5),
\end{align}
\begin{align}\label{r3}
&\norm{\eubQ}_{L^2_{-s}\to H^1_{s}}=O(\epsilon^2),
\ \norm{\pi_A\eubQ}_{L^2_{-s}\to H^1_{s}}
+
\norm{\eubQ\pi_A}_{L^2_{-s}\to H^1_{s}}=O(\epsilon^3),
\ \norm{\pi_A\eubQ\pi_A}_{L^2_{-s}\to H^1_{s}}=O(\epsilon^4).
\end{align}
\end{lemma}
\begin{proof}
\eqref{r1}--\eqref{r3} follow from the
bounds
$\norm{M_1(z,\epsilon)^{-1}}_{L^2_s\to L^2_{-s}}
=O(\epsilon^{-1})$,
$\norm{M_1(z,\epsilon)^{-1}}_{H^1_s\to H^1_{-s}}
=O(\epsilon^{-1})$,
and
$\norm{M_1(z,\epsilon)^{-1}}_{L^2_s\to H^1_{-s}}
=O(\epsilon^{-2})$
from
Lemma~\ref{lemma-M} for $s>\frac12$,
the exponential decay of
$\upvarphi$ and $\upchi$,
and the bounds
$\norm{\upvarphi}_{L^\infty}=O(\epsilon)$,
$\norm{\upchi}_{L^\infty}=O(\epsilon^2)$
(cf. \eqref{def-phip-phia}).
\end{proof}

In the following, we use the theory of characteristic roots by M.\,Keldysh
\cite{MR0300125};
here we recall the definition
and refer to  
\cite[III.9]{boussaid2019nonlinear}
for more details.
Let
$\bfX$ be a separable Hilbert space and
let $\mathcal{U}$ be a complex domain.
Following
\cite[Section VII.2]{kato1976perturbation},
the
operator family 
$A(z)\in\calC(\bfX)$, $z\in
\mathcal{U}
$,
is called
a \emph{holomorphic family of type (A)} 
if $\dom(A(z))$
is the same
for all $z\in\mathcal{U}$
and for any $\psi\in\dom(A(z))$
the vector-function $A(z)\psi$ is holomorphic in $\mathcal{U}$.

\begin{definition}[Characteristic roots]
\label{def-characteristic-roots}
If $z_0\in\mathcal{U}$
is such that
the equation
\[
A(z_0)\varphi=0
\]
has a non-trivial solution $\varphi_0\in\dom(A(z_0))$,
then we call $z_0$
a \emph{characteristic root} of $A$
and $\varphi_0$
an \emph{eigenvector}
corresponding to the characteristic root $z_0$.
The characteristic root $z_0$ of $A$
is said to be
\emph{normal}
if $A(z_0)$ is a Fredholm operator
and if there is $R>0$
such that for all $z\in\mathcal{U}$ satisfying $0<|z-z_0|<R$
the operator $A(z)$ has a bounded inverse.
\end{definition}

\begin{proposition}
\label{prop-s1}
\begin{enumerate}
\item
\label{prop-s1-1}
There is $\epsilon_0\in(0,m)$
such that for all
$\epsilon\in(0,\epsilon_0)$
the operator $\bfS_1(z,\epsilon)$
has exactly one characteristic root,
$z(\epsilon)=2\omega\jj$,
in the region
$\mathbb{D}_{K\epsilon^2}(\jj(m+\omega))
\setminus\jj[m+\omega,+\infty)$,
and this characteristic root is
normal
and of multiplicity one.
\item
\label{prop-s1-2}
For
$z\in
\mathbb{D}_{\epsilon^2/(4m)}(2\omega\jj)
\cap\C_{+}
\setminus
\mathbb{D}_{\epsilon^2/(16m)}(2\omega\jj)
$,
one has:
\begin{align*}
\norm{
\bfS_1(z,\epsilon)^{-1}
}
_{L^2\to L^2}
=O(\epsilon^{-2}).
\end{align*}
\item
\label{prop-s1-3}
Let $k>0$ and $s\geq1$.
For
$z\in
\mathbb{D}_{K\epsilon^2}(\jj(m+\omega))
\cap\C_{+}
\setminus
\mathbb{D}_{k\epsilon^2}(2\omega\jj)
$,
one has:
\begin{align*}
\norm{
\bfS_1(z,\epsilon)^{-1}
}
_{L^2_s\to L^2_{-s}}
=O(\epsilon^{-4}).
\end{align*}
\item
\label{prop-s1-6}
There is
$k\in(0,1/(16m))$
such that
if $\epsilon_0>0$ is sufficiently small,
then for all $\epsilon\in(0,\epsilon_0)$
and
all
$z\in
\mathbb{D}_{k\epsilon^2}(2\omega\jj)
\cap\C_{+}$
one has:
\begin{align}
\norm{
\bfS_1(z,\epsilon)^{-1}
(1-p_1(\epsilon))
}
_{L^2\to L^2}
=O(\epsilon^{-2}),
\label{lower}
\end{align}
where
\[
p_1(\epsilon)=
\frac{1}{
\norm{\Psi_{2\omega\jj}}^2}
\lanle\Psi_{2\omega\jj},\,\cdot\,\ranle\Psi_{2\omega\jj}.
\]
\end{enumerate}
\end{proposition}

Let us show
how Proposition~\ref{prop-s1}
concludes the proof of
Proposition~\ref{prop-embedded-threshold}.
By Lemma~\ref{lemma-spectrum},
there is an eigenvalue $z=2\omega\jj$
of $\bfJ\bfL(\omega)$;
in view of Proposition~\ref{prop-s1}~\itref{prop-s1-1},
we conclude that
$z(\epsilon)=2\omega\jj$.
Since
it is a normal characteristic root
of $\bfS_1(z,\epsilon)$ of multiplicity one
(to make $z=2\omega\jj$ the interior point
of the domain where $\bfS_1(z,\epsilon)$
is defined,
we consider
the analytic extension
of $\bfS_1(z,\epsilon)$;
it suffices to mention that this extension
is possible for the resolvent
$R_0(z,\epsilon)$ from \eqref{R0}
sandwiched by exponentially weighted functions;
see \eqref{def-Q}),
by \cite[Lemma III.145]{boussaid2019nonlinear}
one has ${\rm dim}\ker\bfS_1(2\omega\jj,\epsilon)=1$
and it follows that
$z=2\omega\jj$
is an eigenvalue
of $\bfJ\bfL(\omega)$
also of geometric multiplicity
one.
(For the equality of the dimension of kernels
of some mapping and a Schur complement
of one of its invertible blocks,
see Remark~\ref{remark-Schur}.)
This completes the proof of
Proposition~\ref{prop-embedded-threshold}~\itref{prop-embedded-threshold-1}.

Let us prove
Part~\itref{prop-embedded-threshold-2}.
We consider
the LDU-decomposition
for $\bfL+\bfJ z$
(cf. Remark~\ref{remark-Schur})
acting onto
$\begin{bmatrix}
\pi^{+}\Psi
\\
\pi^{-}\Psi
\end{bmatrix}
$,
\begin{align}
\label{ldu}
\begin{bmatrix}
M_1&\pi^{+}\bfL\pi^{-}
\\\pi^{-}\bfL\pi^{+}
&\pi^{-}(\bfL-\jj z)\pi^{-}
\end{bmatrix}
=
\begin{bmatrix}
I&0
\\
\pi^{-}\bfL\pi^{+}
M_1^{-1}
&I
\end{bmatrix}
\begin{bmatrix}
M_1
&0\\0&\bfS_1
\end{bmatrix}
\begin{bmatrix}
I&
M_1^{-1}
\pi^{+}\bfL\pi^{-}
\\
0&I
\end{bmatrix},
\end{align}
where
$M_1(z,\epsilon)
=\pi^{+}(\bfL(\omega)+\jj z)\pi^{+}$
has the inverse by
Lemma~\ref{lemma-M}
(which is bounded
as a mapping $L^2_s\to L^2_{-s}$
by $O(\epsilon^{-1})$)
and
$\bfS_1(z,\epsilon)=
\pi^{-}(\bfL-\jj z)\pi^{-}
-
\pi^{-}\bfL\pi^{+}
M_1(z,\epsilon)^{-1}
\pi^{+}\bfL\pi^{-}
$
(cf.
\eqref{def-M},
\eqref{def-bfs-1}).
By Proposition~\ref{prop-s1}~\itref{prop-s1-3},
$\bfS_1(z,\epsilon)$ has
the inverse
for $z\in
\mathbb{D}_{K\epsilon^2}(\jj(m+\omega))
\cap\C_{+}
\setminus
\mathbb{D}_{k\epsilon^2}(2\omega\jj)
$,
bounded as a mapping
$L^2_s\to L^2_{-s}$
by $O(\epsilon^{-4})$.
The desired $L^2_s\to L^2_{-s}$ bounds
for these values of $z$
follow from \eqref{ldu}
even without the restriction onto the range
of the projector $1-P_{2\omega\jj}$.
To handle the first and last
factors in \eqref{ldu},
we notice that
$\pi^\pm\bfL\pi^\mp$
are bounded as mappings
$L^2_{-s}\to L^2_s$.


Now we consider
$z\in\mathbb{D}_{k\epsilon^2}(2\omega\jj)\cap\C_{+}$.
In this case, by Proposition~\ref{prop-s1}~\itref{prop-s1-6},
the mapping
$\bfS_1(z,\epsilon)^{-1}(1-p_1(\epsilon))$
is bounded in $L^2$,
with a bound $O(\epsilon^{-2})$;
by Lemma~\ref{lemma-M},
\[
\begin{bmatrix}
M_1(z,\epsilon)^{-1}
&0\\
0&\bfS_1(z,\epsilon)^{-1}
\end{bmatrix}
\Big(I-
\begin{bmatrix}
0&0\\0&
p_1(\epsilon)
\end{bmatrix}
\Big)
\]
is bounded
as a mapping $L^2_s\to L^2_{-s}$,
also with the bound $O(\epsilon^{-2})$,
hence ---
due to the boundedness of
the mappings
$\pi^\pm\bfL\pi^\mp:\,L^2_{-s}\to L^2_s$
--- so is
\begin{align*}
&
\begin{bmatrix}
I&-M_1^{-1}\pi^{+}\bfL\pi^{-}\\0&I
\end{bmatrix}
\begin{bmatrix}
M_1^{-1}&0\\0&\bfS_1^{-1}
\end{bmatrix}
\Big(I-
\begin{bmatrix}
0&0\\0&
p_1(\epsilon)
\end{bmatrix}
\Big)
\begin{bmatrix}
I&0\\-\pi^{-}\bfL\pi^{+}M_1^{-1}&I
\end{bmatrix}
\\
&
=
\begin{bmatrix}
M_1&\pi^{+}\bfL\pi^{-}\\\pi^{-}\bfL\pi^{+}
&\pi^{-}(\bfL-\jj z)\pi^{-}
\end{bmatrix}^{-1}
\begin{bmatrix}
I&0\\\pi^{-}\bfL\pi^{+}M_1^{-1}&I
\end{bmatrix}
\Big(I-
\begin{bmatrix}
0&0\\0&
p_1(\epsilon)
\end{bmatrix}
\Big)
\begin{bmatrix}
I&
0
\\
-\pi^{-}\bfL\pi^{+}M_1^{-1}&I
\end{bmatrix}
\\
&=
\begin{bmatrix}
M_1&\pi^{+}\bfL\pi^{-}
\\\pi^{-}\bfL\pi^{+}
&\pi^{-}(\bfL-\jj z)\pi^{-}
\end{bmatrix}^{-1}
(I-P_1(\epsilon));
\end{align*}
here we used \eqref{ldu}
and defined
$P_1(\epsilon):
\,L^2_s\big(
\ran(\pi^{+})\oplus\ran(\pi^{-})\big)
\to L^2_s\big(\ran(\pi^{+})\oplus\ran(\pi^{-})\big)$
by
\begin{align*}
P_1(\epsilon)
&=
\begin{bmatrix}
I&0\\\pi^{-}\bfL\pi^{+}M_1^{-1}&I
\end{bmatrix}
\begin{bmatrix}
0&0\\0&
p_1(\epsilon)
\end{bmatrix}
\begin{bmatrix}
I&0\\-\pi^{-}\bfL\pi^{+}M_1^{-1}&I
\end{bmatrix}
\\
&
=
\begin{bmatrix}
I&0\\\pi^{-}\bfL\pi^{+}M_1^{-1}&I
\end{bmatrix}
\begin{bmatrix}
0&0\\
0&p_1(\epsilon)
\end{bmatrix}
=
\begin{bmatrix}
0&0\\
0&p_1(\epsilon)
\end{bmatrix}
=\frac{1}{\norm{\Psi_{2\omega\jj}}^2}
\begin{bmatrix}
0\\\Psi_{2\omega\jj}
\end{bmatrix}
\Lanle
\begin{bmatrix}
0\\\Psi_{2\omega\jj}
\end{bmatrix},\,\cdot\,
\Ranle.
\end{align*}
Above, in the second equality,
we took into account that
$p_1(\epsilon)
\circ\pi^{-}\bfL\pi^{+}=0$,
since
\[
\lanle\Psi_{2\omega\jj},\,\cdot\,\ranle
\circ\pi^{-}\bfL\pi^{+}
=
\lanle
\pi^{+}\bfL\pi^{-}
\Psi_{2\omega\jj},\,\cdot\,\ranle
=
\lanle
\pi^{+}(\bfL+2\omega\jj\bfJ)\pi^{-}
\Psi_{2\omega\jj},\,\cdot\,\ranle
=
\lanle
\pi^{+}(\bfL+2\omega\jj\bfJ)
\Psi_{2\omega\jj},\,\cdot\,\ranle
=0.
\]
In the second equality,
we used selfadjointness of
$\bfL$ and
$\pi^\pm$.

Thus,
the resolvent of $\bfJ\bfL(\omega)$,
considered as a mapping
$(I-P_{2\omega\jj})L^2_s\to L^2_{-s}$,
satisfies LAP:
it is bounded by
$O(\epsilon^{-4})$
uniformly in
$z\in\mathbb{D}_{K\epsilon^2}(\jj(m+\omega))
\cap\C_{+}$.
This concludes
the proof of
Proposition~\ref{prop-embedded-threshold}.
\end{proof}

\begin{proof}[Proof of Proposition~\ref{prop-s1}]
The top-left entry of the expression
\eqref{def-bfs-1}
for $\bfS_1(z,\epsilon)$,
\begin{align*}
M_2(z,\epsilon)
=\pi_P^{-}(\bfL-\jj z)\pi_P^{-}
-\pi_P^{-}\eubQ\pi_P^{-}
:\;L^2(\R,\ran(\pi_P^{-}))
\to L^2(\R,\ran(\pi_P^{-})),
\end{align*}
given in the explicit form by
\begin{align}
\label{def-M2}
M_2(z,\epsilon)
&
=
m-\bar\phi\phi
-2\upvarphi_{-}\sotimes\upvarphi_{-}^*-\omega-\jj z
-
\pi_P^{-}\eubQ\pi_P^{-}
=
2m+O_{H^\nu_\sigma\to H^\nu_\sigma}(\epsilon^2)
,
\end{align}
has the inverse in $\pi_P^{-}L^2_s$ for any $s\in\R$,
bounded uniformly in
$\epsilon\in(0,\epsilon_0)$
and $z\in\mathbb{D}_{K\epsilon^2}(\jj(m+\omega))$.
Thus, the LAP for $\bfS_1(z,\epsilon)$ follows from the LAP
of the top-left entry's Schur complement
considered in
$\Range(\pi_A^{-})$:
\begin{align}\label{def-bfs-2}
\bfS_2(z,\epsilon)
&
:\;
L^2(\R,\Range(\pi_A^{-}))
\to
L^2(\R,\Range(\pi_A^{-})),
\\[1ex]
\bfS_2(z,\epsilon)
&=
-\pi_A^{-}
\big(
m-\bar\phi\phi+2\upchi_{-}\sotimes\upchi_{-}^*
+\omega
+\jj z
+
\eubQ
\nonumber
\\
\nonumber
&
\qquad
\quad
+
(\epsilon\bfD_y+2\upchi_{-}\sotimes\upvarphi_{-}^*
-
\eubQ)\pi^{-}_P
\eubR(z,\epsilon)
\pi^{-}_P (\epsilon\bfD_y+2\upvarphi_{-}\sotimes\upchi_{-}^*
\!-\!
\eubQ)
\big)
\pi^{-}_A,
\end{align}
where
$\eubR(z,\epsilon)=M_2(z,\epsilon)^{-1}:\,
L^2(\R,\ran(\pi_P^{-}))
\to
L^2(\R,\ran(\pi_P^{-}))
$
is given by
(cf. \eqref{def-M2})
\begin{align}
\label{def-eubr}
\eubR(z,\epsilon)
=
\big(m-
\bar\phi\phi
-2\upvarphi_{-}\sotimes\upvarphi_{-}^*
-\omega-\jj z
-\pi_P^{-}\eubQ(z,\epsilon)\pi_P^{-}\big)^{-1}
=
\frac{1}{2m}
+O_{H^\nu_\sigma\to H^\nu_\sigma}(\epsilon^2).
\end{align}

\begin{remark}
Above,
in \eqref{def-bfs-2},
the expressions
such as
$\pi_P^{-}(\epsilon\bfD_y
+2\upvarphi_-\sotimes\upchi_-^*
-\eubQ)\pi_A^{-}$
are 
an abuse of notation,
since
$\eubQ$ acts onto $\C^8$-valued functions
while e.g. $\bfD_y$
acts onto $\C^4$-valued functions.
The accurate writing is e.g.
$
\pi_P^{-}(\epsilon\bfD_y
+2\upvarphi_-\sotimes\upchi_-^*
-\pi_P^{-}\eubQ\pi_A^{-})\pi_A^{-},
$
where
$\pi_P^{-}\eubQ\pi_A^{-}$
is interpreted as
(cf. \eqref{def-Q})
\[
\pi_P^{-}\eubQ\pi_A^{-}
=
\begin{bmatrix}
-2\upvarphi_{-}\sotimes\upvarphi_{+}^*
\ &
\ 2\upvarphi_{-}\sotimes\upchi_{+}^*
\end{bmatrix}
M_1(z,\epsilon)^{-1}
\begin{bmatrix}
2\upvarphi_{+}\sotimes\upchi_{-}^*
\\
-2\upchi_{+}\sotimes\upchi_{-}^*
\end{bmatrix},
\]
an operator which maps functions
valued in
$\ran(\pi_A^{-})\subset\C^4$
to functions valued in
$\ran(\pi_P^{-})\subset\C^4$.
\end{remark}

We point out that there is the relation
(cf. \eqref{def-bfs-1}, \eqref{ldu})
\begin{align}\label{s1-s2}
\bfS_1(z,\epsilon)
=
\begin{bmatrix}
I&0\\
\pi_A^{-}(\bfL-\eubQ)\pi_P^{-}
M_2^{-1}&I
\end{bmatrix}
\begin{bmatrix}
M_2
&0\\
0&\bfS_2
\end{bmatrix}
\begin{bmatrix}
I&M_2^{-1}
\pi_P^{-}(\bfL-\eubQ)\pi_A^{-}
\\0&I
\end{bmatrix},
\end{align}
where 
$M_2(z,\epsilon)
=\pi_P^{-}(\bfL-\jj z-\eubQ)\pi_P^{-}$,
\[
\pi_A^{-}(\bfL-\eubQ)\pi_P^{-}
=\epsilon\bfD_y+2\upchi_{-}
\sotimes\upvarphi_{-}^*
-\pi_A^{-}\eubQ\pi_P^{-},
\qquad
\pi_P^{-}(\bfL-\eubQ)\pi_A^{-}
=\epsilon\bfD_y+2\upvarphi_{-}
\sotimes\upchi_{-}^*
-\pi_P^{-}\eubQ\pi_A^{-}.
\]
It follows that
\begin{align}\label{s1-s2-inv}
\bfS_1(z,\epsilon)^{-1}
=
\begin{bmatrix}
I&-M_2^{-1}\pi_P^{-}(\bfL-\eubQ)\pi_A^{-}
\\0&I
\end{bmatrix}
\begin{bmatrix}
M_2^{-1}
&0\\
0&\bfS_2^{-1}
\end{bmatrix}
\begin{bmatrix}
I&0\\
-\pi_A^{-}(\bfL-\eubQ)\pi_P^{-}
M_2^{-1}&I
\end{bmatrix}.
\end{align}
We note that
by Lemma~\ref{lemma-M}
and Lemma~\ref{lemma-Q},
e.g.
$
\pi_A^{-}(\bfL-\eubQ)\pi_P^{-}
=\epsilon\bfD_y+2\upchi_{-}
\sotimes\upvarphi_{-}^*
-\pi_A^{-}\eubQ\pi_P^{-}
$
are bounded by $O(\epsilon)$
as mappings
$H^1\to L^2$
and
$L^2\to H^{-1}$.
Therefore, the statement that
$\bfS_1(z,\epsilon)^{-1}$
is bounded in $L^2$
for a particular value of
$z\in\mathbb{D}_{K\epsilon^2}(\jj(m+\omega))
\cap\C_{+}$
is equivalent to the likewise
boundedness of
$\bfS_2(z,\epsilon)^{-1}$
as a mapping
$L^2\to L^2$
(hence $L^2\to H^2$
and then also $H^{-1}\to H^1$).

We note that
$\eubR(z,\epsilon)$,
with
$z\in\mathbb{D}_{K\epsilon^2}(\jj(m+\omega))$,
extends to bounded mappings
$H^t_\sigma(\R,\ran(\pi_P^{-}))
\to H^t_\sigma(\R,\ran(\pi_P^{-}))$,
with
\begin{align}
\label{any-k-sigma-1}
\norm{\eubR(z,\epsilon)}_{H^t_\sigma\to H^t_\sigma}
&=O(1),
\qquad
\forall t,\,\sigma\in\R,
\\
\label{any-k-sigma-2}
\norm{\eubR(z,\epsilon)-(m-\omega-\jj z)^{-1}I_4}_{H^t_\sigma\to H^t_\sigma}
&=O(\epsilon^2),
\qquad
\forall t,\,\sigma\in\R,
\end{align}
uniformly in
$\epsilon\in(0,\epsilon_0)$,
$z\in\mathbb{D}_{K\epsilon^2}(\jj(m+\omega))\cap\C_{+}$.

For $z\in\C_{+}$
($\Re z>0$),
we introduce $Z\in\C^{-}$
($\Im Z<0$)
by
\begin{align}
\label{z-Z}
z
=2\omega\jj+\epsilon^2 Z\jj.
\end{align}
Since we assumed that 
$ K\ge 1/m$
(see Lemma~\ref{lemma-lap-away}),
the inclusion
$z\in\mathbb{D}_{K\epsilon^2}(\jj(m+\omega))
\cap\C_{+}$
implies that
\begin{align}
\label{Z-such}
Z=\frac{z-2\omega\jj}{\jj\epsilon^2}
\in
\mathbb{D}_{K}
\Big(\frac{1}{m+\omega}\Big)
\cap\C^{-}
\subset
\mathbb{D}_{2K}
\cap\C^{-}.
\end{align}
Considering all the quantities
as functions of $Z$,
we have:
\begin{align}
\bfS_2(Z,\epsilon)
&=
-\pi_A^{-}
\big(
m-\bar\phi\phi
+2\upchi_{-}\sotimes\upchi_{-}^*
-\omega-\epsilon^2 Z
+\eubQ
\nonumber\\
&\qquad
+
(\epsilon\bfD_y+2\upchi_{-}\sotimes
\upvarphi_{-}^*-\eubQ)
\pi_P^{-}\eubR\pi_P^{-}
(\epsilon\bfD_y+2\upvarphi_{-}\sotimes
\upchi_{-}^*-\eubQ)
\big)
\pi_A^{-},
\label{def-s2}
\\[1ex]
\eubR(Z,\epsilon)
&=
(m+\omega-\bar\phi\phi
-2\upvarphi_{-}\sotimes\upvarphi_{-}^*
+\epsilon^2 Z
-
\pi_P^{-}\eubQ\pi_P^{-}
)^{-1}.
\end{align}

Let us introduce operators
which approximate
$\bfS_2$
and $\eubR$,
substituting $\eubQ$ by zero:
\begin{align}
\label{def-hat-s2}
\hat\bfS_2(Z,\epsilon)
&=
-\pi_A^{-}
\big(
m-\bar\phi\phi
+2\upchi_{-}\sotimes\upchi_{-}^*
-\omega-\epsilon^2 Z
\nonumber\\
&\qquad
+
(\epsilon\bfD_y+2\upchi_{-}\sotimes
\upvarphi_{-}^*)
\pi_P^{-}
\hat\eubR\pi_P^{-}
(\epsilon\bfD_y+2\upvarphi_{-}\sotimes
\upchi_{-}^*)
\big)\pi_A^{-},
\\[1ex]
\label{def-hat-eubr}
\hat\eubR(Z,\epsilon)
&=
(m+\omega-\bar\phi\phi
-2\upvarphi_{-}\sotimes\upvarphi_{-}^*
+\epsilon^2 Z
)^{-1}.
\end{align}

\begin{lemma}
\label{lemma-s-hat-s}
One has:
\begin{align}\label{oh}
\norm{\bfS_2(Z,\epsilon)
-\hat\bfS_2(Z,\epsilon)}_{H^2_{-s}
\to L^2_s}
=O(\epsilon^5),
\qquad
\epsilon\in(0,\epsilon_0),
\quad
z\in\mathbb{D}_{K\epsilon^2}(\jj(m+\omega))
\cap\C_{+}.
\end{align}
\end{lemma}

\begin{proof}
Taking the difference of
\eqref{def-s2}
and \eqref{def-hat-s2},
we compute:
\begin{align*}
\bfS_2-\hat\bfS_2
&=
-\pi_A^{-}
\big(
\eubQ
+
\eubQ
\pi_P^{-}\eubR\pi_P^{-}
\eubQ
-
\eubQ
\pi_P^{-}\eubR\pi_P^{-}
(\epsilon\bfD_y+2\upvarphi_{-}
\sotimes\upchi_{-}^*)
-
(\epsilon\bfD_y+2\upchi_{-}\sotimes
\upvarphi_{-}^*)
\pi_P^{-}\eubR\pi_P^{-}
\eubQ
\big)
\pi_A^{-}
\\
&
\qquad
-\pi_A^{-}
(\epsilon\bfD_y+2\upchi_{-}\sotimes
\upvarphi_{-}^*)
\pi_P^{-}
(\eubR
-
\hat\eubR)
\pi_P^{-}
(\epsilon\bfD_y+2\upvarphi_{-}\sotimes
\upchi_{-}^*)
\pi_A^{-}.
\end{align*}
By Lemma~\ref{lemma-Q},
the first line is bounded
as a mapping
$H^1_{-s}(\R,\ran(\pi_A^{-}))
\to L^2_s(\R,\ran(\pi_A^{-}))$
by $O(\epsilon^5)$.
In the second line,
the only part which we need to consider
is
\[
\epsilon^2
\pi_A^{-}
\bfD_y
\pi_P^{-}
(\eubR
-
\hat\eubR)
\pi_P^{-}
\bfD_y
\pi_A^{-}
=
\epsilon^2
\pi_A^{-}
\bfD_y
\pi_P^{-}
\eubR
(\hat\eubR^{-1}
-\eubR^{-1})
\hat\eubR
\pi_P^{-}
\bfD_y
\pi_A^{-}
=
\epsilon^2
\pi_A^{-}
\bfD_y
\pi_P^{-}
\eubR
\eubQ
\hat\eubR
\pi_P^{-}
\bfD_y
\pi_A^{-};
\]
we notice that
$
\eubQ:\;H^1_{-s}(\R,\ran(\pi^{-}))
\to H^1_s(\R,\ran(\pi^{-}))$
is bounded by $O(\epsilon^3)$
due to Lemma~\ref{lemma-Q}.
\end{proof}

To prove the properties of
$\bfS_1(z,\epsilon)$ stated in
Proposition~\ref{prop-s1},
we need to prove similar statements
for $\hat\bfS_2(Z,\epsilon)$,
with $z$ and $Z$ related by
\eqref{z-Z}:

\begin{enumerate}
\item
We need to show that
there is
$\epsilon_0\in(0,m)$
sufficiently small
such that the operator
$\hat\bfS_2(Z,\epsilon)$
with
$\epsilon\in(0,\epsilon_0)$
and
$
Z=\frac{z-2\omega\jj}{\jj\epsilon^2}
$
has exactly one characteristic root
in the region
\[
z\in
\mathbb{D}_{K\epsilon^2}(\jj(m+\omega))
\setminus\jj[m+\omega,+\infty)
\qquad\Leftrightarrow
\qquad
Z\in
\mathbb{D}_{K}\Big(\frac{1}{m+\omega}\Big)
\setminus
\Big[\frac{1}{m+\omega},+\infty\Big)
\]
which has multiplicity $1$:
\begin{align}\label{lower-hat}
\hat Z\in\mathbb{D}_k,
\qquad
\lim_{\epsilon\to 0}\hat Z(\epsilon)=0,
\qquad
\mbox{
$\hat Z(\epsilon)$
is normal and of multiplicity $1$.}
\end{align}
Then, by
\cite[Theorem III.147]{boussaid2019nonlinear},
the characteristic root
$Z=0$ of $\bfS_2(Z,\epsilon)$ 
--- which can be considered as a perturbation of
$\hat\bfS_2(Z,\epsilon)$ ---
is also normal and of multiplicity $1$
(as long as
$\epsilon\in(0,\epsilon_0)$
with $\epsilon_0>0$ small enough).

\item
We need to show that
if $\epsilon_0>0$ is sufficiently small,
then for
$\epsilon\in(0,\epsilon_0)$,
and
$Z\in\mathbb{D}_{K}\Big(\frac{1}{m+\omega}\Big)
\cap\C^{-}\setminus\mathbb{D}_k$,
one has:
\begin{align}
\norm{
\hat\bfS_2(Z,\epsilon)^{-1}
}_{L^2_s\to L^2_{-s}}
&=O(\epsilon^{-4}),
\qquad
Z\in\mathbb{D}_{K}\Big(\frac{1}{m+\omega}\Big)
\cap\C^{-}\setminus\mathbb{D}_k;
\label{upper-hat}
\\
\norm{
\hat\bfS_2(Z,\epsilon)^{-1}
}_{L^2\to L^2}
&=O(\epsilon^{-2}),
\qquad
Z\in\mathbb{D}_{1/(4m)}
\cap\C^{-}\setminus
\mathbb{D}_{1/(16m)}.
\label{in-between}
\end{align}
We note that
\eqref{upper-hat}
also implies the estimate
\begin{align}\label{upper-hat-h2}
\norm{
\hat\bfS_2(Z,\epsilon)^{-1}
}_{L^2_s\to H^2_{-s}}
&=O(\epsilon^{-4}),
\qquad
Z\in\mathbb{D}_K\Big(\frac{1}{m+\omega}\Big)
\cap\C^{-}\setminus\mathbb{D}_k,
\\
\norm{
\hat\bfS_2(Z,\epsilon)^{-1}
}_{L^2\to H^2}
&=O(\epsilon^{-2}),
\qquad
Z\in\mathbb{D}_{1/(4m)}
\cap\C^{-}\setminus
\mathbb{D}_{1/(16m)},
\label{in-between-2}
\end{align}
and then similar bounds
on $\bfS_2(z,\epsilon)^{-1}$,
\begin{align}
\norm{
\bfS_2(z,\epsilon)^{-1}
}_{L^2_s\to H^2_{-s}}
&=O(\epsilon^{-4}),
\qquad
z\in\mathbb{D}_{K\epsilon^2}(\jj(m+\omega))
\cap\C_{+}\setminus\mathbb{D}_{k\epsilon^2}(2\omega\jj),
\\
\norm{
\bfS_2(z,\epsilon)^{-1}
}_{L^2\to H^2}
&=O(\epsilon^{-2}),
\qquad
z\in\mathbb{D}_{\epsilon^2/(4m)}(2\omega\jj)
\cap\C_{+}\setminus
\mathbb{D}_{\epsilon^2/(16m)}(2\omega\jj),
\end{align}
follow from the identity
\begin{align}\label{ok}
\bfS_2^{-1}
=
\hat\bfS_2^{-1}
\big(I+(\bfS_2-\hat\bfS_2)
\hat\bfS_2^{-1}
\big)^{-1}
,
\end{align}
where the mapping
$(\bfS_2-\hat\bfS_2)\hat\bfS_2^{-1}
:\,L^2_s(\R,\Range(\pi_A^{-}))
\to 
L^2_{s}(\R,\Range(\pi_A^{-}))
$
is bounded by $O(\epsilon)$
for
$\epsilon\in(0,\epsilon_0)$,
$z\in \mathbb{D}_{K\epsilon^2}(\jj(m+\omega))\cap\C_{+}
\setminus\mathbb{D}_{k\epsilon^2}(2\omega\jj)
$,
in view of Lemma~\ref{lemma-s-hat-s}
and \eqref{upper-hat-h2}.
\end{enumerate}

Thus, one can see that
Parts~\itref{prop-s1-1},~\itref{prop-s1-2},
and~\itref{prop-s1-3}
of Proposition~\ref{prop-s1}
follow from
\eqref{lower-hat},
\eqref{upper-hat},
and \eqref{in-between}.

\bigskip

In terms of $Z$
from \eqref{z-Z},
we can write 
(omitting $\pi_A^{-}$
since we are considering the operator
acting in its range):
\begin{align}
\hat\bfS_2(Z,\epsilon)
&=
-\big(m-\omega
-\bar\phi\phi
+2\upchi_{-}\sotimes\upchi_{-}^*
-\epsilon^2 Z
\big)
\nonumber
\\
&
\quad
-
(\epsilon\bfD_y+2\upchi_{-}\sotimes\upvarphi_{-}^*)
\big(
m+\omega+\epsilon^2 Z-\bar\phi\phi
-2\upvarphi_{-}\sotimes\upvarphi_{-}^*
\big)^{-1}
(\epsilon\bfD_y+2\upvarphi_{-}\sotimes\upchi_{-}^*)
\nonumber
\\
\nonumber
&
=
-\frac{2m\epsilon^2}{m+\omega}
\Big\{
\frac{1}{2m}
-\frac{m+\omega}{2m}
\frac{\bar\phi\phi}{\epsilon^2}
+
\frac{m+\omega}{2m}
\frac{2\upchi_{-}\sotimes\upchi_{-}^*}{\epsilon^2}
-
\frac{m+\omega}{2m}
Z
\\
&
\quad
+
\frac{1}{2m}
\Big(\bfD_y+\frac{2\upchi_{-}\sotimes\upvarphi_{-}^*}{\epsilon}\Big)
\Big(
1+
\frac{
\epsilon^2 Z-\bar\phi\phi
-2\upvarphi_{-}\sotimes\upvarphi_{-}^*
}{m+\omega}
\Big)^{-1}
\Big(\bfD_y+\frac{2\upvarphi_{-}\sotimes\upchi_{-}^*}{\epsilon}\Big)
\Big\}
\nonumber
\\
\nonumber
&
=
-\frac{2m\epsilon^2}{m+\omega}
\Big\{
\frac{1}{2m}
-\frac{m+\omega}{2m}\frac{\bar\phi\phi}{\epsilon^2}
+
\frac{m+\omega}{2m}
\frac{2\upchi_{-}\sotimes\upchi_{-}^*}{\epsilon^2}
-
\frac{m+\omega}{2m}
Z
\\
&
\quad
+
\frac{1}{2m}
\Big(\jj\p_y+\frac{2\upchi_{-}\sotimes\tilde\upvarphi_{-}^*}{\epsilon}\Big)
\circ
\Big(
1+
\frac{
\epsilon^2 Z-\bar\phi\phi
-2\tilde\upvarphi_{-}\sotimes\tilde\upvarphi_{-}^*
}{m+\omega}
\Big)^{-1}
\Big(\jj\p_y+\frac{2\tilde\upvarphi_{-}\sotimes\upchi_{-}^*}{\epsilon}\Big)
\Big\},
\end{align}
with
\[
\tilde\upvarphi=\Sigma_2\upvarphi.
\]
Thus, we need to consider LAP for the operator
\begin{align}
\label{def-h1}
&\hat H(Z,\epsilon)
=
-
\frac{m+\omega}{2m\epsilon^2}
\hat\bfS_2(Z,\epsilon)
=
\frac{1}{2m}
-\frac{m+\omega}{2m}
\frac{\bar\phi\phi}{\epsilon^2}
+
\frac{m+\omega}{2m}
\frac{2\upchi_{-}\sotimes\upchi_{-}^*}{\epsilon^2}
-\frac{m+\omega}{2m}Z
\nonumber
\\
&
\quad
+
\frac{1}{2m}
\Big(\jj\p_y+\frac{2\upchi_{-}\sotimes\tilde\upvarphi_{-}^*}{\epsilon}\Big)
\circ
\Big(
{1+\frac{
\epsilon^2 Z-\bar\phi\phi
-2\tilde\upvarphi_{-}\sotimes\tilde\upvarphi_{-}^*
}{m+\omega}
}
\Big)^{-1}
\Big(\jj\p_y+\frac{2\tilde\upvarphi_{-}\sotimes\upchi_{-}^*}{\epsilon}\Big)
\nonumber
\\
&
=
\frac{1}{2m}
-q^2
+q^2\frac{m-\omega}{2m}
-
\frac{m+\omega}{2m}
\Big(
\frac{\bar\phi\phi}{\epsilon^2}-q^2
\Big)
+\frac{2\upchi_{-}\sotimes\upchi_{-}^*}{\epsilon^2}
-\frac{m+\omega}{2m}Z
\nonumber
\\
&\quad
+
\frac{1}{2m}
\Big(\jj\p_y+\frac{2\upchi_{-}\sotimes\tilde\upvarphi_{-}^*}{\epsilon}\Big)
\circ
\Big(
1+\frac{\epsilon^2 Z-\bar\phi\phi
-2\tilde\upvarphi_{-}\sotimes\tilde\upvarphi_{-}^*
}{m+\omega}
\Big)^{-1}
\Big(\jj\p_y+\frac{2\tilde\upvarphi_{-}\sotimes\upchi_{-}^*}{\epsilon}\Big)
+q^2 O(\epsilon^4)
\nonumber
\\
&
=
\frac{1}{2m}
-q^2
+
\underbrace{
q^2\frac{\epsilon^2}{4m^2}
-
\frac{\bar\phi\phi}{\epsilon^2}
+q^2
+
\frac{2\upchi_{-}\sotimes\upchi_{-}^*}{\epsilon^2}
}_{W_1}
-\frac{m+\omega}{2m}Z
+
\underbrace{
\jj\p_y\circ
\frac{2\tilde\upvarphi_{-}\sotimes\upchi_{-}^*}{2m\epsilon}
+
\frac{2\upchi_{-}\sotimes\tilde\upvarphi_{-}^*}{2m\epsilon}
\jj\p_y
}_{W_2}
\nonumber
\\
&
\qquad
-\frac{1}{2m}
\p_y\circ
\Big(
1+\frac{
\epsilon^2 Z-\bar\phi\phi
-2\tilde\upvarphi_{-}\sotimes\tilde\upvarphi_{-}^*
}{m+\omega}
\Big)^{-1}
\p_y
+q^2 O_{C^\infty_b}(\epsilon^4)
\nonumber
\\
&=
\frac{1}{2m}-q^2
+W_1
-\frac{m+\omega}{2m}Z
+W_2
-\frac{1}{2m}\p_y\circ
\Big(
1+\frac{\epsilon^2 Z
-\bar\phi\phi
-2\tilde\upvarphi_{-}\sotimes\tilde\upvarphi_{-}^*
}{m+\omega}
\Big)^{-1}
\p_y+q^2 O_{C_b^\infty}(\epsilon^4),
\end{align}
where we use the definitions
$W_1,\,W_2:\;
L^2(\R,\ran(\pi_A^{-}))
\to
L^2(\R,\ran(\pi_A^{-}))
$
by
\begin{align}
W_1(\epsilon)
&=
\frac{\epsilon^2 q^2}{4m^2}
-\frac{\bar\phi\phi}{\epsilon^2}
+q^2
+\frac{2\upchi_{-}\sotimes\upchi_{-}^*}{\epsilon^2}
=
\frac{\epsilon^2 q^2}{4m^2}
-\frac{\bar\phi\phi}{\epsilon^2}
+q^2
+\frac{u^2}{\epsilon^2},
\label{WW1}
\\
W_2(\epsilon)&
=
\jj\p_y\circ
\frac{\tilde\upvarphi_{-}\sotimes\upchi_{-}^*}{m\epsilon}
+
\frac{\upchi_{-}\sotimes\tilde\upvarphi_{-}^*}{m\epsilon}
\jj\p_y
=
\jj
\frac{
\p_y\big(
\tilde\upvarphi_{-}\sotimes\upchi_{-}^*
\big)
}{m\epsilon}
=-\frac{\p_y(uv)}{2m\epsilon}
.
\label{WW2}
\end{align}
Above, we took into account that
\[
\upchi_-
=
\pi^{-}\upchi
=
\frac{1+\jj\bfJ}{2}
\begin{bmatrix}
0\\u\\0\\0
\end{bmatrix}
=
\frac{u}{2}
\begin{bmatrix}
0\\1\\0\\-\jj
\end{bmatrix},
\qquad
\tilde\upvarphi_{-}
=
\pi^{-}\Sigma_2\upvarphi
=
\frac{1+\jj\bfJ}{2}
\begin{bmatrix}
0\\\jj v\\0\\0
\end{bmatrix}
=
\frac{\jj v}{2}
\begin{bmatrix}
0\\1\\0\\-\jj
\end{bmatrix}
,
\]
both belonging to
$\ran(\pi_A^{-})$;
therefore,
\begin{align}\label{rep}
\upchi_{-}
\sotimes\upchi^*_{-}
=
\frac{u^2}{2}
\frac{1}{\sqrt{2}}
\begin{bmatrix}
0\\1\\0\\-\jj
\end{bmatrix}^*
\otimes
\frac{1}{\sqrt{2}}
\begin{bmatrix}
0\\1\\0\\-\jj
\end{bmatrix}
=
\frac{u^2}{2}
\pi_A^{-}
\end{align}
is represented in $\ran(\pi_A^{-})$
by multiplication by
$u^2/2$,
and likewise
$\tilde\upvarphi_{-}
\sotimes
\upchi_{-}^*$
and
$\upchi_{-}\sotimes\tilde\upvarphi_{-}^*    $
are represented
by multiplication by
$\jj u v/2$,
and
$-\jj u v/2$,
respectively.

The LAP for $\hat H$
is equivalent to
considering 
uniform
$L^2_s\to L^2_{-s}$
estimates
on the inverse
of the operator
\begin{align}
\label{def-h2}
\hat H_2(Z,\epsilon)
&=
\upeta\circ \hat H(Z,\epsilon)\circ\upeta
\\
\nonumber
&
=
\upeta\circ
\Big(
\frac{1}{2m}
-q^2
+W_1(\epsilon)
+W_2(\epsilon)
-\frac{m+\omega}{2m}Z
-\p_y
\circ
\frac{\upxi^{-1}}{2m}
\p_y
\Big)
\circ
\upeta
+q^2 O_{C^\infty_b}(\epsilon^4)
,
\end{align}
where
(cf. \eqref{def-eubr})
\begin{align}
\label{def-upxi-2}
\upxi(Z,\epsilon)
=
1+
\frac{1}{m+\omega}
\big(\epsilon^2 Z-\bar\phi\phi
-2\tilde\upvarphi_{-}\sotimes\tilde\upvarphi_{-}^*
\big):
\;
L^2(\R,\ran(\pi_A^{-}))
\to
L^2(\R,\ran(\pi_A^{-}))
\end{align}
and
$\upeta(Z,\epsilon)$
defined as the principal square root of
$\upxi(Z,\epsilon)$:
\begin{equation}
\label{def-upeta-5}
\upeta^2=\upxi,
\qquad
\upeta=I_4+O_{C^\infty_b}(\epsilon^2).
\end{equation}
Simplifying,
\begin{align*}
\hat H_2(Z,\epsilon)
=
\Big(
\frac{1}{2m}
-q^2
+W_1(\epsilon)+W_2(\epsilon)
-\frac{m+\omega}{2m}Z
\Big)
\upxi
-
\upeta\circ
\p_y
\circ
\frac{\upxi^{-1}}{2m}
\circ
\p_y
\circ\upeta
+q^2 O_{C^\infty_b}(\epsilon^4)
.
\end{align*}

Define
$W_3:\;
L^2(\R,\Range(\pi_A^{-}))
\to
L^2(\R,\Range(\pi_A^{-}))$
by
\begin{align}
W_3(\epsilon)
&
=
\frac{
\p^2_y(\bar\phi\phi
+2\tilde\upvarphi_{-}\sotimes\tilde\upvarphi_{-}^*)}{8m^2}
=
\frac{
\p^2_y(\bar\phi\phi
+v^2)}{8m^2};
\label{WW3}
\end{align}
above, we took into account
that
$\tilde\upvarphi_{-}
\sotimes\tilde\upvarphi_{-}^*$
is represented in $\ran(\pi_A^{-})$
by multiplication by $v^2/2$
(cf. \eqref{rep}).

\begin{lemma}\label{lemma-com}
One has:
\begin{align*}
-
\upeta\circ
\p_y\circ\frac{\upxi^{-1}}{2m}\circ\p_y\circ\upeta
=
-\frac{\Delta}{2m}
+
W_3(\epsilon)
+q^2 O_{C^\infty_b}(\epsilon^4).
\end{align*}
\end{lemma}

\begin{proof}
This is similar to \eqref{eta-d-xi},
except that now the error term is only
$q^2 O_{C^\infty_b}(\epsilon^4)$.
Since $\upxi$
in $\ran(\pi_A^{-})$
is represented by multiplication by
a scalar function,
so is $\upeta$; by an
abuse of notation,
we will denote the latter by $\upeta$.
For $f\in C^2(\R)$,
we have:
\begin{align*}
-\upeta\circ
\p_y\circ\upeta^{-2}\circ\p_y
\circ\upeta f
&=
-\upeta\p_y
(\upeta^{-2}\p_y(\upeta f))
=
\big(
2\upeta^{-2}(\upeta')^2
-\upeta^{-1}\upeta''\big)f
-f''.
\end{align*}
Taking into account that
\begin{align}
\upeta
=1+O_{C^\infty_b}(\epsilon^2),
\qquad
\upeta'
=-
\frac{\p_y(\bar\phi\phi
+2\tilde\upvarphi_{-}\sotimes\tilde\upvarphi_{-}^*)}{4m}
+
q^2 O_{C^\infty_b}(\epsilon^4)
=q^2 O_{C^\infty_b}(\epsilon^2)
\end{align}
(cf.
\eqref{tia}), we arrive at
\[
-\upeta\circ\p_y\circ\upxi^{-1}
\circ\p_y\circ\upeta
=
-\p_y^2-\upeta''+
q^2 O_{C^\infty_b}(\epsilon^4)
=
-\p_y^2
+
\frac{\p_y^2
(\bar\phi\phi+2\tilde\upvarphi_{-}\sotimes\tilde\upvarphi_{-}^*)}{4m}
+q^2 O_{C^\infty_b}(\epsilon^4).
\qedhere
\]
\end{proof}

Taking into account
Lemma~\ref{lemma-com},
\begin{align}
\label{def-h2-hat}
\hat H_2(Z,\epsilon)
&=\ell_{-}
+W_1(\epsilon)+W_2(\epsilon)
+W_3(\epsilon)
-\frac{m+\omega}{2m}Z
\nonumber
\\
&
\qquad
+
\Big(\frac{1}{2m}-q^2
-\frac{m+\omega}{2m}Z
\Big)
\frac{\epsilon^2 Z
-\bar\phi\phi
-2\tilde\upvarphi_{-}\sotimes\tilde\upvarphi_{-}^*
}{m+\omega}
+q^2 O_{C^\infty_b}(\epsilon^4)
\nonumber
\\
&=\ell_{-}
+W_1(\epsilon)+W_2(\epsilon)
+W_3(\epsilon)
-\frac{m+\omega}{2m}Z
+
\Big(\frac{1}{2m}-\frac{m+\omega}{2m}Z
\Big)
\frac{\epsilon^2 Z}{m+\omega}
\nonumber
\\
&
\qquad
-q^2\frac{\epsilon^2 Z}{2m}
-
\Big(\frac{1}{2m}-q^2
-\frac{m+\omega}{2m}Z
\Big)
\frac{\bar\phi\phi
+2\tilde\upvarphi_{-}\sotimes\tilde\upvarphi_{-}^*
}{2m}
+q^2 O_{C^\infty_b}(\epsilon^4)
\nonumber
\\
&=\ell_{-}
+W_1(\epsilon)+W_2(\epsilon)
+W_3(\epsilon)
-\frac{m+\omega}{2m}Z
+
\Big(\frac{1}{2m}-\frac{m+\omega}{2m}Z
\Big)(m-\omega)Z
\nonumber
\\
&
\qquad
-q^2\frac{\epsilon^2 Z}{2m}
+
\Big(q^2+Z-\frac{1}{2m}\Big)
\frac{\bar\phi\phi
+2\tilde\upvarphi_{-}\sotimes\tilde\upvarphi_{-}^*
}{2m}
+q^2 O_{C^\infty_b}(\epsilon^4)
\nonumber
\\
&
=\ell_{-}
+W_1(\epsilon)+W_2(\epsilon)
+W_3(\epsilon)
\nonumber
\\
&
\qquad
\underbrace{
-q^2\frac{\epsilon^2 Z}{2m}
+\Big(
q^2+Z-\frac{1}{2m}
\Big)
\frac{\bar\phi\phi+2\tilde\upvarphi_{-}\sotimes\tilde\upvarphi_{-}^*}{2m}
}_{W_4(Z,\epsilon)}
+q^2 O_{C^\infty_b}(\epsilon^4)
-\frac{\omega}{m}Z-\frac{\epsilon^2}{2m}Z^2
\nonumber
\\
&
=\ell_{-}
+W(Z,\epsilon)
+q^2 O_{C^\infty_b}(\epsilon^4)
-\frac{\omega}{m}
Z-\frac{\epsilon^2}{2m}Z^2
,
\end{align}
where
\begin{align}
\label{w-w}
W(Z,\epsilon)
=W_1(\epsilon)+W_2(\epsilon)
+W_3(\epsilon)
+W_4(Z,\epsilon),
\end{align}
with
$W_i:\,
L^2(\R,\Range(\pi_A^{-}))
\to
L^2(\R,\Range(\pi_A^{-}))
$,
$1\le i\le 3$,
defined by
\eqref{WW1},
\eqref{WW2},
and
\eqref{WW3},
respectively,
and
$W_4:\,
L^2(\R,\Range(\pi_A^{-}))
\to
L^2(\R,\Range(\pi_A^{-}))
$
defined by
\begin{align}
W_4(Z,\epsilon)
&
=
-q^2\frac{\epsilon^2 Z}{2m}
+\Big(q^2
+Z-\frac{1}{2m}
\Big)
\frac{\bar\phi\phi+2\tilde\upvarphi_{-}\sotimes\tilde\upvarphi_{-}^*}{2m}
=
-q^2\frac{\epsilon^2 Z}{2m}
+\Big(q^2
+Z-\frac{1}{2m}
\Big)
\frac{\bar\phi\phi+v^2}{2m}
.
\label{WW4}
\end{align}

Since the spectrum of $\ell_{-}$
only contains eigenvalue zero
(which is simple)
and the essential spectrum
$[(2m)^{-1},+\infty)$
(see
\eqref{spectrum-nls}),
there is $\epsilon_0>0$ small enough
such that
for any $\epsilon\in[0,\epsilon_0)$
the operator
$\hat H_2(Z,\epsilon)$
has the only characteristic root
$\hat Z(\epsilon)$
inside $\mathbb{D}_k$;
this characteristic root
is normal and satisfies
$\lim_{\epsilon\to 0}\hat Z(\epsilon)=0$
and also has multiplicity $1$.
For more details, see
\cite[III.9]{boussaid2019nonlinear}.

To prove that new characteristic roots of
$\hat H_2(Z,\epsilon)$
do not appear
for $Z$
in $\mathbb{D}_K\setminus\mathbb{D}_{1/(16m)}$
as long as $\epsilon\in(0,\epsilon_0)$
(they can only emerge from the essential spectrum of $\ell_{-}$),
it suffices to show that
$\hat H_2(Z,\epsilon)$
satisfies LAP
(its inverse
is uniformly bounded
as a mapping $L^2_s\to L^2_{-s}$)
for $Z$
near the essential spectrum of $\ell_{-}$
for all $\epsilon\in(0,\epsilon_0)$,
with $\epsilon_0>0$ small enough.

Let us prove LAP
for the inverse of
$\hat H_2(Z,\epsilon)$
for $Z$ near the essential spectrum
of $\ell_{-}$.
In the 
analogy with
the Rayleigh--Schr\"odinger theory
(Theorem~\ref{theorem-rs}~\itref{theorem-rs-part1}
from
Section~\ref{sect-rs}),
LAP follows from the condition
that the perturbation
is a positive-definite quadratic form on
the virtual state
\begin{align}
\label{theta2}
\varTheta_2
=
\begin{bmatrix}0\\1\\0\\-\jj
\end{bmatrix}\tanh y
\in\Range(\pi_A^{-})
\end{align}
which
corresponds to the virtual level
of $\ell_{-}$ at the threshold;
let us first check this positivity.

\begin{lemma}
\label{lemma-w-positive-5}
There is $\delta>0$ such that
$
\lanle\varTheta_2,
\p_{\epsilon^2}
W(Z,\epsilon)
\varTheta_2
\ranle\at{Z\ge 1/(2m)-\delta,\,\epsilon=0}
>0$,
with
$W(Z,\epsilon)$
from \eqref{w-w}.
\end{lemma}

In this lemma,
the role of $\tau$
(cf. Lemma~\ref{lemma-w-positive})
is played by $\epsilon^2$.

\begin{proof}
Recall that
\begin{align}
\label{w-w-1}
W(Z,\epsilon)
=W_1(\epsilon)+W_2(\epsilon)
+W_3(\epsilon)+W_4(Z,\epsilon)
,
\end{align}
with $W_i$,
$1\le i\le 4$,
defined in 
\eqref{WW1},
\eqref{WW2},
\eqref{WW3},
and
\eqref{WW4}.
We see
from \eqref{WW4}
that the minimal value
is contributed by the smallest
value of $Z$,
and that this contribution
comes with a factor of $O(\epsilon^2)$.
Thus, it is enough to prove that
for $Z=1/(2m)$
the 
quantity in question is bounded from below
by $c\epsilon^2+o(\epsilon^2)$
with some $c>0$;
then the positivity is not affected
by taking $Z=1/(2m)-\delta$
with $\delta>0$ small enough.

Substituting $Z=1/(2m)$
into \eqref{WW4}
and using the identity
$\varTheta_2^*\varTheta_2
=2\tanh^2 y=2(1-mq^2)$,
we compute:
\begin{align}
\lanle
\varTheta_2,
\sum_{i=1}^4
W_i\varTheta_2\ranle
&
=
\int_{\R}
\varTheta_2^*\varTheta_2
\Big(
\frac{\epsilon^2q^2}{4m^2}
-\frac{\bar\phi\phi}{\epsilon^2}
+q^2
+
\frac{u^2}{\epsilon^2}
-
\frac{(uv)'}{2m\epsilon}
+
\frac{(\bar\phi\phi+v^2)''}{8m^2}
-\frac{\epsilon^2 q^2}{4m^2}
+q^2
\frac{\bar\phi\phi+v^2}{2m}
\Big)
\dy
\nonumber
\\
&=
\int_{\R}
2(1-mq^2)
\Big(
-\frac{\bar\phi\phi}{\epsilon^2}
+q^2
+\frac{u^2}{\epsilon^2}
-\frac{(uv)'}{2m\epsilon}
+\frac{(v^2)''}{4m^2}
+q^2\frac{v^2}{m}
\Big)
\dy
+O(\epsilon^4)
\nonumber
\\
&=
2\epsilon^2
\int_{\R}
(1-mq^2)
\Big(
-\frac{2q^2-mq^4}{4m^2}
+\frac{(q')^2}{4m^2}
+\frac{(qq')'}{4m^2}
+\frac{(q^2)''}{4m^2}
+\frac{q^4}{m}
\Big)
\dy
+O(\epsilon^4)
\nonumber
\\
&=
2\epsilon^2
\int_{\R}
(1-mq^2)
\Big(
\frac{5mq^4-2q^2}{4m^2}
+\frac{q^2-mq^4}{4m^2}
+\frac{3(qq')'}{4m^2}
\Big)
\dy
+O(\epsilon^4)
\nonumber
\\
&=
2\epsilon^2
\int_{\R}
\Big[
(1-mq^2)
\frac{4mq^4-q^2}{4m^2}
+2mqq'\frac{3qq'}{4m^2}
\Big]
\dy
+O(\epsilon^4)
\nonumber
\\
&=
2\epsilon^2
\int_{\R}
\Big[
(1-mq^2)
\frac{4mq^4-q^2}{4m^2}
+m\frac{6q^2(q^2-mq^4)}{4m^2}
\Big]
\dy
+O(\epsilon^4)
\nonumber
\\
&=
2\epsilon^2
\int_{\R}
\frac{
-s+11s^2-10s^3}{4m^3}
\dy
+O(\epsilon^4)
=
\frac{\epsilon^2}{m^3}
+O(\epsilon^4)
.
\label{positive}
\end{align}
In the third line,
we used
\eqref{bpp-is};
in the fifth line,
we integrated by parts.
In the last line, we used the values
for the integrals
$\int_{\R}s^k\dy$ from
Remark~\ref{remark-powers}.
This completes the proof.
\end{proof}

Thus,
there is the only characteristic root
of $\hat H_2(Z,\epsilon)$;
it satisfies
$\lim_{\epsilon\to 0}\hat Z(\epsilon)=0$
and
$\hat Z(\epsilon)\in\mathbb{D}_k$
for $\epsilon\in(0,\epsilon_0)$
if $\epsilon_0>0$ is small enough;
new characteristic roots cannot emerge
from the essential spectrum
for $\epsilon>0$.
This proves \eqref{lower-hat};
Part~\itref{prop-s1-1}
of Proposition~\ref{prop-s1} follows.

Bounds
\eqref{upper-hat}
and \eqref{in-between}
on $\bfS_2(Z,\epsilon)$
are obtained from the following bounds
on $\hat H_2(Z,\epsilon)$:

\begin{lemma}
\label{lemma-hat-h}
There is $\epsilon_0\in(0,m)$
such that for $\epsilon\in(0,\epsilon_0)$
one has
\[
\begin{cases}
\norm{
\hat H_2(Z,\epsilon)^{-1}}_{L^2_s\to H^2_{-s}}
=O(\epsilon^{-2}),
\qquad
&Z\in\mathbb{D}_{K}\Big(\frac{1}{m+\omega}\Big)
\cap\C_{-}
\setminus\mathbb{D}_{k}
,
\\[2ex]
\norm{
\hat H_2(Z,\epsilon)^{-1}}_{L^2\to H^2}
=O(1),
\qquad
&Z\in\mathbb{D}_{1/(4m)}
\cap\C_{-}
\setminus\mathbb{D}_{1/(16m)}.
\end{cases}
\]
\end{lemma}

\begin{proof}
By \eqref{def-h2-hat},
    $$
        \hat H_2(Z,\epsilon)=\ell_--Z+O_{L^2\to L^2}(\epsilon^2),
    \qquad Z\in\mathbb D_{2K}.
    $$
Since $\ell_-$ is self-adjoint, we have that
    $$
        \|(\ell_--Z)^{-1}\|_{L^2\to L^2}\leq\frac1{|\Im Z|}.
    $$
For some $C>0$ sufficiently large and $|\Im Z|\geq C\epsilon^2$, a Neumann series argument yields
    $$
        \norm{
\hat H_2(Z,\epsilon)^{-1}}_{L^2\to H^2}
=O(\epsilon^{-2}).
    $$

Consider now $|\Im Z|\leq C\epsilon^2$.
We note that the bound
\begin{align}\label{delta-is-here}
\norm{
\hat H_2(Z,\epsilon)^{-1}}_{L^2\to H^2}
=O(1),
\qquad
Z\in\mathbb{D}_{1/(2m)-\delta}
\cap\C_{-}
\setminus\mathbb{D}_{1/(16m)},
\end{align}
with $\delta>0$
from Lemma~\ref{lemma-w-positive-5},
follows from the resolvent of
$\ell_{-}$
being uniformly bounded
in $L^2$
(and hence also as a mapping
$L^2\to H^2$)
for the value of the spectral parameter
in any closed bounded set
which has no intersection with
$\sigma(\ell_{-})
=\{0\}\cup[(2m)^{-1},+\infty)$.
Indeed, one may consider
$W=q^2 O_{C_b^\infty}(\epsilon^2)$
as a small
perturbation of $\ell_{-}$,
$\zeta=\frac{\omega}{m}Z+\frac{\epsilon^2}{2m}Z^2$ a spectral parameter,
and require that $\epsilon_0>0$ is
small enough.

It remains to prove that 
\[
\Norm{
\Big(A(\Re Z,\epsilon)
-\frac{\omega}{m}Z
-\frac{\epsilon^2}{2m}Z^2
\Big)^{-1}}_{L^2_s\to H^2_{-s}}
=O(\epsilon^{-2}),
\]
with
\begin{align}
\label{def-a-nu}
A(\nu,\epsilon)
=
\ell_{-}+
\sum_{i=1}^3 W_i(\epsilon)
+W_4(\nu,\epsilon),
\qquad
\dom(A(\nu,\epsilon))
=H^2(\R,\C^4)
;
\end{align}
we substituted
$\nu=\Re Z$
in place of $Z$
into $W_4$
(see \eqref{WW4}),
took into account that
it is enough to consider
$|\Im Z|\leq C\epsilon^2$,
and dropped $q^2 O_{C^\infty_b}(\epsilon^4)$
terms
(they are irrelevant in view of
the Born expansion as in
\eqref{ok}).
Thus, it is enough to prove
LAP
for the resolvent
$(A(\nu,\epsilon)-\zeta)^{-1}$
of
a selfadjoint operator
$A(\nu,\epsilon)$
with parameters
\begin{align}\label{such-nu}
\nu\in
\Big[
\frac{1}{2m}-\delta,
2K\Big],
\qquad
\epsilon\in(0,\epsilon_0),
\end{align}
and the spectral parameter
$\zeta$
(in place of
$\frac{\omega}{m}Z
+\frac{\epsilon^2}{2m}Z^2$)
satisfying
\[
(1+O(\epsilon^2))\Re\zeta\in
\Big[\frac{1}{2m}-\delta,2K\Big],
\quad
\abs{\Im\zeta}\le O(\epsilon^2),
\]
proving the bound
\begin{align}
\label{a-bound}
\norm{
(A(\nu,\epsilon)-\zeta)^{-1}}_{L^2_s\to L^2_{-s}}
=O(\epsilon^{-2}),
\qquad
\nu\in
\Big[\frac{1}{2m}-\delta,2K\Big],
\quad
\epsilon\in(0,\epsilon_0).
\end{align}

Since $\ran(\pi_A^{-})$ is one-dimensional,
the operator
$A(\nu,\epsilon)$
is represented by a scalar Schr\"odinger operator.
We note that $W(Z,\epsilon)$ and $\partial_{\epsilon^2} W(Z,\epsilon)$ are from the Schwartz class
for $\epsilon> 0$, while $W(Z,\epsilon)=q^2O_{C_ b^\infty}(\epsilon^2)$. 
Now the estimate
\eqref{a-bound}
follows from
Lemma~\ref{lemma-12}
in Appendix~\ref{app-12}
applied to
$A(\nu,\epsilon)$
and the positivity of the quantity
$\lanle\varTheta_2,
\p_{\epsilon^2}\at{\epsilon=0}
W\varTheta_2\ranle$
proved in
Lemma~\ref{lemma-w-positive-5}.
\end{proof}

Lemma~\ref{lemma-hat-h}
verifies the bounds
\eqref{upper-hat}
and \eqref{in-between}
on $\bfS_2(Z,\epsilon)$
and thus concludes the proof of
Part~\itref{prop-s1-2}
and Part~\itref{prop-s1-3}
of Proposition~\ref{prop-s1}.

Let us prove Part~\itref{prop-s1-6}.
We assume that
\begin{align}\label{zeta-small}
z\in\mathbb{D}_{k\epsilon^2}(2\omega\jj)
\end{align}
with some $k\in(0,1/(16m))$.
We note that
for
$\epsilon\in(0,\epsilon_0)$,
with $\epsilon_0>0$ small enough,
and
$\abs{\zeta}=\epsilon^2/(8m)$,
the operator
$\bfS_1(z,\epsilon)-\zeta$
is invertible.
Indeed, we have:
\begin{align*}
\bfS_1(z,\epsilon)-\zeta
&=
\bfS_1(z,\epsilon)-\jj(-\jj\zeta)
=
\bfS_1(z-\jj\zeta,\epsilon)
+\eubQ(z-\jj\zeta,\epsilon)
-\eubQ(z,\epsilon)
\\
&
=
\bfS_1(z-\jj\zeta,\epsilon)
\big(
I+
\bfS_1(z-\jj\zeta,\epsilon)^{-1}
(\eubQ(z-\jj\zeta,\epsilon)
-\eubQ(z,\epsilon)
\big)
\end{align*}
and
    $$
        \norm{\bfS_1(z-\jj\zeta,\epsilon)^{-1}(\eubQ(z-\jj\zeta,\epsilon)
-\eubQ(z,\epsilon))}_{L^2\to L^2}=O(\epsilon).
    $$
Since $k<1/(16m)$, we have 
    $$
        \frac{\epsilon^2}{16m}<|z-\jj\zeta-2\omega\jj|<\frac{3\epsilon^2}{16m}.
    $$
We remark that Part~\itref{prop-s1-2} can be extended to this annular region and thus
gives the bound $O(\epsilon^{-2})$
for the mapping
$\bfS_1^{-1}(z-\jj\zeta,\epsilon)
:\,L^2\to L^2$.
Hence
\begin{align}\label{klein}
(\bfS_1(z,\epsilon)-\zeta)^{-1}=O_{L^2\to L^2}(\epsilon^{-2}),
\qquad
\abs{\zeta}=\frac{\epsilon^2}{8m}.
\end{align}

By Part~\itref{prop-s1-1}, $\mu\mapsto\bfS_1(z-\jj\mu,\epsilon)$ has exactly one characteristic root in $\mathbb D_{\epsilon^2/(8m)}$, given by
$\mu=-2\omega-\jj z\in\mathbb{D}_{k\epsilon^2}$ (cf. \eqref{zeta-small}),
which is normal and of multiplicity one. 
It follows from \cite[Theorem III.147]{boussaid2019nonlinear} that $\mu\mapsto\bfS_1(z,\epsilon)-\mu$
has the same, unique characteristic root in $\mathbb{D}_{k\epsilon^2}$ which is normal and of multiplicity one.
This is equivalent to
$\mu=-2\omega-\jj z$
being a simple isolated
eigenvalue of $\bfS_1(z,\epsilon)$.

Let
\begin{align}
\label{def-p}
p(z,\epsilon)
=-\frac{1}{2\pi\jj}
\oint_{\abs{\zeta}
=\epsilon^2/(8m)}
(\bfS_1(z,\epsilon)-\zeta)^{-1}\,\mathrm{d}\zeta;
\end{align}
by \eqref{klein},
the right-hand side is defined for all
$z\in\mathbb{D}_{k\epsilon^2}(2\omega\jj)$
and
there is $C>0$
such that
\begin{align}\label{p-bdd}
\norm{p(z,\epsilon)}_{L^2\to L^2}
\le C,
\qquad
z\in\mathbb{D}_{k\epsilon^2}(2\omega\jj),
\quad
\epsilon\in(0,\epsilon_0).
\end{align}
Since 
$\rank p(2\omega\jj,\epsilon)=1$,
one also has
$\rank p(z,\epsilon)=1$
for all
$z\in\mathbb{D}_{k\epsilon^2}(2\omega\jj)$.
We conclude that
$p(z,\epsilon)$
is the Riesz projector
corresponding to eigenvalue
$-2\omega-\jj z$ of $\bfS_1(z,\epsilon)$,
and, by Lemma~\ref{lemma-lambda},
\begin{align}\label{p-is-p}
p(z,\epsilon)
=
p_1(\epsilon)
=\frac{1}{\norm{\Psi_{2\omega\jj}}^2}
\Psi_{2\omega\jj}\lanle\Psi_{2\omega\jj},\,\cdot\,\ranle.
\end{align}
Since
$p(z,\epsilon)$
does not depend on
$z
\in\mathbb{D}_{\epsilon^2/(4m)}(2\omega\jj)$,
we get
    $$
\bfS_1(z,\epsilon)^{-1}
(I-p_1(\epsilon))
=
        \bfS_1(z,\epsilon)^{-1}
(I-p(z,\epsilon))=\frac1{2\pi\jj}\oint_{|\zeta|=\epsilon^2/(8m)}\frac{(\bfS_1(z,\epsilon)-\zeta)^{-1}}{\zeta}d\zeta;
    $$
thus, by \eqref{klein} and \eqref{p-bdd},
    $$
        \|\bfS_1(z,\epsilon)^{-1}
(I-p_1(\epsilon))\|_{L^2\to L^2}=O(\epsilon^{-2}),
\qquad
z\in\mathbb{D}_{k\epsilon^2}(2\omega\jj).
    $$

This completes the proof of
Proposition~\ref{prop-s1}.
\end{proof}

\newpage

\appendix

\begin{center}
{\huge Appendix}
\end{center}

\section{Solitary waves of cubic NLS
and NLD in 1D}
\label{appendix-sw}

\subsection{NLS solitary waves}
\label{appendix-sw-nls}

Let
$\eurQ(y)=\frac{\sqrt{2}}{\ch y}$;
then
$\eurQ(y)e^{\jj t}$
is a solitary wave
solution to the nonlinear Schr\"odinger equation
\[
\jj\p_t \Psi=-\p_y^2\Psi-\abs{\Psi}^2\Psi,
\qquad
\Psi(t,y)\in\C,
\quad
t,\,y\in\R.
\]
Substituting
$\Psi(t,y)=(\eurQ(y)+\rho(t,y))
e^{\jj t}
$,
one can see that the linearized equation
for $\rho(t,y)$ is given by
\[
\p_t
\begin{bmatrix}
\Re\rho
\\
\Im\rho
\end{bmatrix}
=
\begin{bmatrix}
0&L_{-}
\\
-L_{+}&0
\end{bmatrix}
\begin{bmatrix}
\Re\rho
\\
\Im\rho
\end{bmatrix},
\qquad
\mbox{with}
\quad
L_{-}=1-\p_y^2-\eurQ^2,
\quad
L_{+}=1-\p_y^2-3 \eurQ^2.
\]
We note that $z=1$ is a virtual level
of $L_{-}$:
\begin{equation}\label{lm-vl-0}
\p_y\tanh y=\frac{1}{\ch^2 y},
\qquad
\p_y^2\tanh y=-\frac{2\sh y}{\ch^3 y},
\qquad
(-\p_y^2-\eurQ^2)\tanh y=0.
\end{equation}
According to \cite[Eq.\,(2.12) and Eq.\,(3.54)]{chang2007},
the virtual state corresponding to
the virtual level $z=\jj$
of the linearization operator is given by
$\varTheta=\begin{bmatrix}
1-\eurQ^2\\\jj
\end{bmatrix}
$;
that is,
$
\begin{bmatrix}
0&L_{-}\\-L_{+}&0
\end{bmatrix}
\begin{bmatrix}
1-\eurQ^2\\\jj
\end{bmatrix}
=
\jj
\begin{bmatrix}
1-\eurQ^2\\\jj
\end{bmatrix}$.
There are the following identities:
\begin{align}\label{identities}
-\eurQ=-\eurQ''-\eurQ^3,
\qquad
(\eurQ')^2+\frac{1}{2}\eurQ^4=\eurQ^2;
\qquad
\eurQ(y)=\frac{\sqrt{2}}{\ch y}.
\end{align}
By
\cite[Eq.\,(2.1)]{chang2007}
and
\cite[Eq.\,(3.5)]{chang2007},
one has:
\[
L_{+}
\big(\eurQ+y\eurQ'\big)
=-2\eurQ;
\qquad
\eurQ^{-k}L_{+}\eurQ^k
=\frac{(k+3)(k-2)}{2}\eurQ^2+(1-k^2),
\quad
k\in\R;
\]
taking $k=1$, 
$k=2$,
and $k=3$, one has:
\begin{equation}\label{lp2}
L_{+}\eurQ=-2\eurQ^3,
\qquad
L_{+}\eurQ^2=-3\eurQ^2,
\qquad
L_{+}\eurQ^3=3\eurQ^5-8\eurQ^3.
\end{equation}
Since $L_{+}\eurQ'=0$,
one also has
\begin{equation}\label{lp22}
L_{+}(y \eurQ')=-2\eurQ''
=2\eurQ^3-2\eurQ.
\end{equation}
It will be more convenient for us
to consider the nonlinear Schr\"odinger equation
with a factor of $1/(2m)$ in front of the
Laplacian:
\[
\jj\p_t\psi=-\frac{1}{2m}\Delta\psi-\abs{\psi}^2\psi.
\]
In this case,
there is a solitary wave solution
\begin{equation}\label{def-q}
\psi(t,y)=q(y)e^{\frac{\jj}{2m} t},
\qquad
q(y)=\frac{1}{\sqrt{m}\ch y};
\end{equation}
by \eqref{identities},
$q(y)$
satisfies
\begin{align}\label{qps}
-q=-q''-2mq^3,
\qquad
(q')^2+mq^4=q^2.
\end{align}
In place of $L_{-}$ and $L_{+}$,
we define the operators
\begin{align}\label{def-lp}
\ell_{-}=\frac{1}{2m}-\frac{\p_y^2}{2m}-q^2,
\qquad
\ell_{+}=\frac{1}{2m}-\frac{\p_y^2}{2m}-3 q^2;
\end{align}
the operator of the linearization at a solitary wave
\eqref{def-q}
is given by
\begin{equation}\label{def-l-nls-0}
\calA_{NLS}=
\begin{bmatrix}0&1\\-1&0
\end{bmatrix}
\begin{bmatrix}
\ell_{+}&0\\0&\ell_{-}
\end{bmatrix}
=
\begin{bmatrix}0&\ell_{-}\\-\ell_{+}&0
\end{bmatrix}.
\end{equation}
By \eqref{lp2},
\begin{align}\label{lp3}
\ell_{+}
\Big(
-\frac{1}{2}(q+y q')
\Big)
=\frac{1}{2m} q,
\qquad
\ell_{+}q=-2q^3,
\qquad
\ell_{+}q^2=-\frac{3}{2m}q^2,
\qquad
\ell_{+}q^3=3q^5-\frac{4}{m}q^3;
\end{align}
we note that this leads to
\begin{align}\label{lp5}
\ell_{+}\Big(q^3-\frac{2}{m}q\Big)=3 q^5.
\end{align}

The virtual state
of $\ell_{-}$
corresponding to
$z=1/(2m)$ is given by
$\theta(y)=\tanh y$
(cf. \eqref{lm-vl-0}):
\begin{equation}\label{lm-vl}
\Big(\ell_{-}-\frac{1}{2m}\Big)\tanh y=0.
\end{equation}
The virtual state
of the linearization operator
corresponding to
$z=\frac{\jj}{2m}$
is given by
$\begin{bmatrix}
1-2m q^2\\\jj
\end{bmatrix}
$:
\begin{align}\label{ll-theta}
\begin{bmatrix}
0&\ell_{-}\\-\ell_{+}&0
\end{bmatrix}
\begin{bmatrix}
1-2m q^2\\\jj
\end{bmatrix}
=
\frac{\jj}{2m}
\begin{bmatrix}
1-2m q^2\\\jj
\end{bmatrix};
\end{align}
cf. \eqref{def-l-nls-0}.
Indeed, using \eqref{def-lp} and \eqref{lp3}, one has
\[
\ell_{+}(1-2mq^2)
=\frac{1}{2m}-3q^2-2m\ell_{+}q^2
=\frac{1}{2m},
\qquad
\ell_{-}1
=\frac{1}{2m}-q^2
=\frac{1}{2m}(1-2mq^2).
\]

\subsection{NLD solitary waves}

\label{appendix-sw-nld}

Recall $\epsilon=\sqrt{m^2-\omega^2}$ for $\omega\in(0,m)$ and the explicit expressions $v(x,\omega)$ and $u(x,\omega)$ for the Gross--Neveu solitary wave components defined in \eqref{nld-sw}. In this section, we prove the following lemma.

\begin{lemma}\label{lemma-nld-asymptotics}
    There exist $\omega_0\in(0,m)$ and $C>0$ such that for any $\omega\in(\omega_0,m)$ and $y\in\mathbb R$, we have
$$
\left|v(\epsilon^{-1}y,\omega)-\epsilon q(y)-
\epsilon^3
\frac{
3q(y)-2mq(y)^3
}{8m^2}
\right|\leq C\epsilon^5q(y),
$$
$$
\left|\partial_y^j\left(v(\epsilon^{-1}y,\omega)-\epsilon q(y)\right)\right|\leq C\epsilon^3q(y),\quad j=0,1,2,
$$
    and
\begin{equation}\label{u-small}
\left|\partial_y^j\left(u(\epsilon^{-1}y,\omega)+\epsilon^2
\frac{q'(y)}{2m}
\right)\right|\leq C\epsilon^4q(y),\quad j=0,1,2.
        \end{equation}
\end{lemma}

This lemma implies that
\begin{align}
\label{vv-is}
v^2
&=
\epsilon^2 q^2
+\epsilon^4
\frac{3q^2-2mq^4}{4m^2}
+q^2 O(\epsilon^6),
\end{align}
\begin{align}
\label{bpp-is}
\bar\phi\phi
=v^2-u^2
&=
\epsilon^2 q^2
+\epsilon^4
\frac{3q^2-2mq^4}{4m^2}
-
\epsilon^4
\frac{(q')^2}{4m^2}
+q^2 O(\epsilon^6)
\nonumber
\\
&
=
\epsilon^2 q^2
+\epsilon^4
\frac{3q^2-2mq^4}{4m^2}
-
\epsilon^4
\frac{q^2-mq^4}{4m^2}
+q^2 O(\epsilon^6)
\nonumber
\\
&
=
\epsilon^2 q^2
+\epsilon^4
\frac{2q^2-mq^4}{4m^2}
+q^2 O(\epsilon^6);
\end{align}
above, we used
\eqref{qps}.

\begin{proof}
    We prove the first estimate; the remaining estimates follow analogously. Explicitly,
        \begin{align*}
            v(\epsilon^{-1}y,\omega)=\sqrt{\frac{2m}{m+\omega}}\epsilon q(y)\left(1-\left(\frac\epsilon{m+\omega}\tanh y\right)^2\right)^{-1}.
        \end{align*}
    For $\omega_0$ sufficiently close to $m$, we have
        $$
            \sqrt{\frac{2m}{m+\omega}}=1+\frac{\epsilon^2}{8m^2}+O(\epsilon^4)
        $$
    and
$$
\left(1-\left(\frac\epsilon{m+\omega}\tanh y\right)^2\right)^{-1}
=1+\frac{\epsilon^2}{4m^2}\tanh^2 y
+O(\epsilon^4),
$$
where the $O$ terms are uniform in $y$. Expanding the product and using
the identity
$q(y)\left(1+2\tanh^2 y\right)
=3q(y)-2mq(y)^3$ yields the claim.
\end{proof}

\section{Virtual levels
of Schr\"odinger operators
and the LAP
}

Here we present the results
on virtual levels and LAP
for the Schr\"odinger operators
from \cite{virtual-levels}.
Let us recall \cite[Lemma 3.3]{virtual-levels}.

\begin{lemma}
\label{lemma-1d-positive-potential}
Let $V$ be a real-valued
nonnegative
locally $L^2$-integrable
function on $\R$ which is not identically zero.
\begin{enumerate}
\item
\label{lemma-1d-positive-potential-1}
There is no nontrivial solution to
$\Delta\Psi=V\Psi$
(with the left-hand side
understood in the sense of distributions)
such that
$\Psi\in L^2_{-3/2}(\R)$.
\item
\label{lemma-1d-positive-potential-2}
If, further,
$V\in L^1_1(\R)$
and $s_1,\,s_2>1/2$, $s_1+s_2\ge 2$,
then
there is a limit
\begin{eqnarray}\label{lim-1d}
(-\Delta+V-z_0 I)^{-1}_{L^2_{s_1},L^2_{-s_2},\C\setminus\overline{\R_{+}}}
=
\lim\sb{z\to z_0,\,z\in\C\setminus\overline{\R_{+}}}
(-\Delta+V-z I)^{-1},
\end{eqnarray}
with $z_0=0$,
in the strong operator topology of
$\scrB\big(L^2_{s_1}(\R),L^2_{-s_2}(\R)\big)$.
\item
\label{lemma-1d-positive-potential-3}
If, moreover,
$s_2\le 3/2$
and $u\in L^2_{-s_2}(\R)$
satisfies $(-\Delta+V)u\in L^2_{s_1}(\R)$
(in the sense of distributions),
then
\[
u=(-\Delta+V-z_0 I)^{-1}_{L^2_{s_1},L^2_{-s_2},\C\setminus\overline{\R_{+}}}
(-\Delta+V)u,
\qquad
z_0=0.
\]
\end{enumerate}
\end{lemma}
Let $V\in L^1_1(\R)$ be a real-valued
nonnegative
locally $L^2$-integrable
function on $\R$ which is not identically zero.
Define
\begin{align*}
\ell_{V}=\frac{1}{2m}-\frac{\p_y^2}{2m}+V.
\end{align*}
The operator
$
JL_V:=
\begin{bmatrix}0&\ell_{V}\\-\ell_{V}&0
\end{bmatrix}
$
is unitarily equivalent to
$
\begin{bmatrix}
\jj\ell_{V}&0
\\
0&-\jj\ell_{V}
\end{bmatrix}$.
By Lemma~\ref{lemma-1d-positive-potential}, we deduce that $\pm \jj \Lambda$,
with $\Lambda:=\frac{1}{2m}$, are regular points of
$\sigma_{\mathrm{ess}}(JL_V)$
relative to
$\big(L^2_{s_1},\,L^2_{-s_2},\,\C\setminus \big((-\infty,-\jj\Lambda]\cup[\jj\Lambda,\infty)\big)\big)$
for $s_1,\,s_2>1/2$, $s_1+s_2\ge 2$.

We now propose an adaptation of Theorem 3.4 from \cite{virtual-levels}.
\begin{theorem}
\label{theorem-1d-general}
Let
$s_1,\,s_2>1/2$, $s_1+s_2\ge 2$,
$s_2\le 3/2$,
and
assume that
$W:\,L^2_{-s_2}(\R,\C^2)\to L^2_{s_1}(\R,\C^2)$
is $\Delta$-compact
(with $\Delta$ considered in $L^2_{-s_2}(\R,\C^2)$).
There is the following dichotomy:

\medskip

\noindent
Either there is a nontrivial solution
to
\begin{equation}\label{3.4.psi}
(JL_0+W\pm \jj \Lambda)\Psi=0,
\qquad
\Psi\in L^2_{-s_2}(\R,\C^2),
\end{equation}
or
there is $\delta>0$
such that
$\mathbb{D}_\delta(\pm\jj\Lambda)\setminus\overline{\R_{+}}
\subset\C\setminus\sigma(JL_0+W)$
and the resolvent
\begin{equation}\label{3.4.r}
R_W(z)=(JL_0+W-z I)^{-1},
\qquad
z\in\C\setminus\sigma(JL_0+W)
\end{equation}
is bounded as a mapping
$L^2_{s_1}(\R,\C^2)\to L^2_{-s_2}(\R,\C^2)$,
uniformly in
$z\in\mathbb{D}_\delta(\pm \jj \Lambda)\setminus\overline{\jj(\R\setminus(-\Lambda,\Lambda))}$.

Moreover, in the former case,
a solution $\Psi$ to \eqref{3.4.psi}
satisfies the relation
\begin{eqnarray}\label{w-is-w}
\Psi
=
(JL_{V_0}-z_0 I)^{-1}_{L^2_{s_1},L^2_{-s_2},\C\setminus\overline{\R_{+}}}
(JV_0-W)\Psi,
\qquad
z_0=\pm\jj\Lambda,
\end{eqnarray}
with any
$V_0\in C^\infty_{\mathrm{comp}}(\R)$, $V_0\geq 0$, $V_0\ne 0$.

In the latter case, the resolvent $R_W(z)$
from \eqref{3.4.r}
has a limit
as $z\to z_0=\pm\jj\Lambda$,
$z\in\C\setminus\sigma(JL_0+W)$,
in the 
strong
operator topology
of $\scrB\big(L^2_{s}(\R,\C^2),L^2_{-s}(\R,\C^2)\big)$
as long as
$s\ge 1$
and
$W$ extends to a mapping
$L^2_{-s}(\R,\C^2)\to L^2_s(\R,\C^2)$
which is $\Delta$-compact,
with $\Delta$ considered in $L^2_{-s}(\R,\C^2)$.
\end{theorem}

\begin{proof}
This is a rewriting of 
the proof of Theorem~3.4 from \cite{virtual-levels}.

Let
$V_0\in C^\infty_{\mathrm{comp}}(\R)$, $V_0\geq 0$, $V_0\ne 0$.
One has
$\sigma(JL_{V_0})
=\sigma_{\mathrm{ess}}(JL_{V_0})
=\overline{\jj \R\setminus(-\Lambda,\Lambda)}$.
The Laplace operator $-\Delta$
in $L^2(\R)$
is closable as a mapping
$L^2_{-s_2}(\R)\to L^2_{-s_2}(\R)$.
By
Lemma~\ref{lemma-1d-positive-potential}~\itref{lemma-1d-positive-potential-1},
there is no nontrivial solution $\Psi\in L^2_{-3/2}(\R,\C^2)$
to $(JL_{V_0}\pm \jj \Lambda)\Psi=0$,
and hence no solution in $L^\infty(\R,\C^2)\cap H^2_{\mathrm{loc}}(\R,\C^2)$.
Therefore,
\cite[Theorem 3.2]{virtual-levels}
shows,
after diagonalizing $J$,
that
$z_0=\pm \jj \Lambda$
is
a regular point 
of the essential spectrum of $JL_{V_0}$
relative to
$\big(L^2_{s_1},\,L^2_{-s_2},\,\C\setminus\overline{\R_{+}}\big)$
and that
$R_{V_0}(z)=(JL_{V_0}-z I)^{-1}$
is uniformly bounded as a mapping $L^2_{s_1}(\R,\C^2)\to L^2_{-s_2}(\R,\C^2)$
near $z_0=\pm \jj \Lambda$
and has a limit as $z\to z_0$ in the strong operator topology
of $\scrB\big(L^2_{s_1}(\R,\C^2),L^2_{-s_2}(\R,\C^2)\big)$.
We note that $W-JV_0:\,L^2_{-s_2}(\R,\C^2)\to L^2_{s_1}(\R,\C^2)$
is
$JL_{V_0}$-compact
(with $JL_{V_0}$ considered in $L^2_{-s_2}(\R,\C^2)$)
since, by assumption, it is
$\Delta$-compact.
Therefore, the assumptions of \cite[Theorem~2.5]{virtual-levels}
are satisfied (with $\bfX=L^2(\R,\C^2)$, $\bfE=L^2_{s_1}(\R,\C^2)$,
$\bfF=L^2_{-s_2}(\R,\C^2)$, $A=JL_{V_0}$, $z_0=\pm\jj\Lambda$,
$\varOmega=\C\setminus\overline{\R_{+}}$,
and $\calB=W-JV_0$).

If $\Psi\in L^2_{-s_2}(\R,\C^2)$
is a solution to
$(JL_0+W\pm \jj\Lambda)\Psi=0$, 
then
$(JL_{V_0}\pm \jj\Lambda)\Psi=(JV_0-W)\Psi\in L^2_{s_1}(\R,\C^2)$,
hence
by Lemma~\ref{lemma-1d-positive-potential}~\itref{lemma-1d-positive-potential-3}
one has
$\Psi
=
(JL_{V_0}-z_0 I_\bfX)^{-1}_{L^2_{s_1},L^2_{-s_2},\C\setminus\overline{\R_{+}}}
JL_{V_0}\Psi
$,
thus yielding the relation \eqref{w-is-w};
in particular, there is the inclusion
$\Psi\in
\Range\big((JL_{V_0}\pm\jj \Lambda I_\bfX)^{-1}_{L^2_{s_1},L^2_{-s_2},\C\setminus\overline{\R_{+}}}\big)
$.
Having such $\Psi\ne 0$
is the opposite of the statement
of 
\cite[Theorem 2.5 (2a)]{virtual-levels}.
Now the dichotomy
stated in the theorem
follows from the equivalence
of Parts {\it(2a)} and {\it(2e)}
of 
\cite[Theorem 2.5]{virtual-levels}.

\smallskip

We now suppose that
$R_W(z)=(JL_0+W-z I)^{-1}$,
$z\in\C\setminus\sigma(JL_0+W)$,
is bounded as a mapping $L^2_{s_1}(\R,\C^2)\to L^2_{-s_2}(\R,\C^2)$
uniformly in
$z\in\mathbb{D}_\delta(\pm \jj \Lambda)\setminus\overline{\R\setminus(-\Lambda,\Lambda)}$
with some $\delta>0$;
let us prove
the convergence of $R_W(z)$ stated in the theorem.
There is nothing to prove if
$s\ge s_1$ and $s\ge s_2$.
We assume that $W:\,L^2_{-s}(\R,\C^2)\to L^2_s(\R,\mathbb C^2)$ is $\Delta$-compact
(with $\Delta$ considered in $L^2_{-s}(\R,\mathbb C^2)$).
Above, we already proved that
there is a convergence of
$(JL_0+W-z I)^{-1}$
in $\scrB\big(L^2_{s_1}(\R, \C^2),L^2_{-s_2}(\R,\C^2)\big)$
as $z\to z_0=\pm\jj \Lambda$, $z\in\C\setminus\sigma(JL_0+W)$.
Now we apply \cite[Theorem 2.18]{virtual-levels} (with 
$A=JL_0+W$,
$\bfE_1=L^2_{s_1}(\R,\C^2)$,
$\bfF_1=L^2_{-s_2}(\R,\C^2)$,
$\bfE_2=L^2_{s}(\R,\C^2)$,
$\bfF_2=L^2_{-s}(\R,\C^2)$;
$\bfE=\bfE_1\cap\bfE_2=L^2_S(\R,\C^2)$,
$\bfF=\bfF_1+\bfF_2=L^2_{-S'}(\R,\C^2)$,
with $S=\max(s_1,s)$ and $S'=\max(s_2,s)$);
we infer that there is also a convergence
of $(JL_0+W-z I)^{-1}$
in $\scrB\big(L^2_{s}(\R,\C^2),L^2_{-s}(\R,\C^2)\big)$.
By 
\cite[Theorem 2.18]{virtual-levels},
this convergence holds in the weak operator topology;
then 
\cite[Theorem 2.5{\it(2d)}]{virtual-levels}
and 
\cite[Theorem 3.2]{virtual-levels} 
provide the
convergence in the
strong operator topology.
This concludes the proof.
\end{proof}

\section{Jost solutions
of the perturbation
of $\bfJ\calL_{NLS}$}
\label{sect-jost}

Let
$\mu\in\R$ and
\[
\calA_{0,\mu}
=\begin{bmatrix}0&\ell_{0}+\jj \mu\\-\ell_{0}-\jj\mu&0\end{bmatrix},
\qquad
\ell_{0}:=\frac{1}{2m}-\frac{1}{2m}\partial_x^2
.
\]
Without loss of generality,
we assume that $m=1/2$ and set
\begin{align*}
 &\kappa_1(z,\mu)=-\sqrt{1 +\jj\mu-\jj z},
 &&\kappa_2(z,\mu)=-\sqrt{1 +\jj\mu+\jj z},
 \\
 &\kappa_3(z,\mu)=-\kappa_2(z,\mu),
 &&\kappa_4(z,\mu)=-\kappa_1(z,\mu).
\end{align*}
For square roots $\sqrt{Z}$,
we choose 
the principal value branch (with positive real part for $Z\not\in\overline{\R_{-}}$).

The Jost solutions $\Psi_k^0$ to $\calA_{0,\mu} \Psi_k^0=z\Psi_k^0$ are given by
\begin{align*}
\Psi_1^0(x,z,\mu)&=\frac{e^{\kappa_1(z,\mu)x}}{\sqrt{2}}\begin{pmatrix}1\\-\jj\end{pmatrix},&
\Psi_2^0(x,z,\mu)&=\frac{e^{\kappa_2(z,\mu)x}}{\sqrt{2}}\begin{pmatrix}1\\\jj\end{pmatrix},\\
 \Psi_3^0(x,z,\mu)&=\frac{e^{\kappa_3(z,\mu)x}}{\sqrt{2}}\begin{pmatrix}1\\\jj\end{pmatrix},&
 \Psi_4^0(x,z,\mu)&=\frac{e^{\kappa_4(z,\mu)x}}{\sqrt{2}}\begin{pmatrix}1\\-\jj\end{pmatrix},
\end{align*}
for $x\in\R$, $z\in\C$.

Let
$F_k^0(x,z,\mu)
=\begin{bmatrix}\partial_x\Psi_k^0(x,z,\mu)
\\\Psi_k^0(x,z,\mu)\end{bmatrix}$.
Note that if $z\not\in\{0,\pm(\mu -\jj)\}$ then $$\left\{F_1^0(x,z,\mu),F_2^0(x,z,\mu),F_3^0(x,z,\mu),F_4^0(x,z,\mu)\right\}$$
is linearly independent.

Note that for $z=\jj(1+\lambda^2)$, $\lambda>0$, and $\mu=0$
\[
 \kappa_1(0,\jj(1+\lambda^2))=-\sqrt{2+\lambda^2},
 \qquad
 \kappa_2(0,\jj(1+\lambda^2))=-\jj\lambda.
\]
For simplicity, we assume $\Im(z)\in (1,3)$ and $|\Re\kappa_2(z,\mu)|\leq -\Re\kappa_1(z,\mu)$. This last requirement is valid for instance when
$\Im(z)\in (1,3)$ if $\Re(z)$ and $\mu$ are sufficiently small.

In the next assertion, we state the existence of Jost solutions for a class of perturbations.
\begin{lemma}
\label{Lem:JostPertubed}
Let $\mu\in\R$ and $z\in\C$ such that $\Im(z)\in (1,3)$ and
$|\Re\kappa_2(z,\mu)|\leq -\Re\kappa_1(z,\mu)$.

Let $\calA_\mu:=\calA_{0,\mu}+V$,
with
\begin{equation}
V(x)=V_0(x)
+V_1(x)\p_x-\p_x\circ V_1(x)^*,
\qquad
x\in\R,
\end{equation}
and $V_0,\,V_1\in\mathscr{S}(\R,\End(\C^2))$.

For $k\in\{1,2,3,4\}$,
assume that
\begin{equation}
\label{Eq:ConditionPlus}
V_0,\,V_1, \,\partial_xV_1\in L^1\big(\R^{+},\End(\C^2), e^{(\Re\kappa_k(z,\mu)-\Re\kappa_1(z,\mu))x}\mathrm{d}x\big).
\end{equation}
Then
there exists a solution
$\theta_k^{+}(x,z,\mu)$
which satisfies
$(\calA_\mu-z)\theta_k^{+}=0$
and has asymptotics
\begin{align}
\label{asymptotics-both-c-plus}
\theta_k^{+}(x,z,\mu)
=\Psi_k^0(x,z,\mu)(1+o(1)),
\quad
\p_x\theta_k^{+}(x,z,\mu)
=\kappa_k(z,\mu)\Psi_k^0(x,z,\mu)(1+o(1)),
\quad
x\to+\infty.
\end{align}

For $k\in\{1,2,3,4\}$
and some
$z\in\C$,
assume that
\begin{equation}
\label{Eq:ConditionMinus}
V_0,\,V_1, \,\partial_xV_1\in L^1\big(\R^{-},\End(\C^2), e^{(\Re\kappa_k+\Re\kappa_1(z,\mu))x}\mathrm{d}x\big).
\end{equation}
Then
there exists a solution
$\theta_k^{-}(x,z,\mu)$
which satisfies
$(\calA_\mu-z)\theta_k^{-}=0$
and has asymptotics
\begin{align}
\label{asymptotics-both-c-minus}
\theta_k^{-}(x,z,\mu)
=\Psi_k^0(x,z,\mu)(1+o(1)),
\quad
\p_x\theta_k^{-}(x,z,\mu)
=\kappa_k(z,\mu)\Psi_k^0(x,z,\mu)(1+o(1)),
\quad
x\to-\infty.
\end{align}

Moreover, 
for each
$\kappa \in\R $,
the mapping
$z\mapsto \theta_k^\pm(\mu,z,\cdot)$
is continuous from 
$$\left\{z\in \C,\,\Re\kappa_k(z,\mu)\leq \mp\kappa
\right\}
$$ 
to 
$L^\infty(\R^\pm, e^{\pm \kappa x}\dx)$.
\end{lemma}

\begin{proof}
The case  $x\to-\infty$ is obtained by the symmetry $x\mapsto -x$
from the case  $x\to+\infty$;
we thus focus on $x\to+\infty$.

Let us construct solutions to $\calA_\mu\Psi=z\Psi$
with prescribed asymptotics.
Writing
$(\calA_\mu-z)\Psi=0$
in the form
\begin{align}\label{ddpsi}
\partial_x^2\Psi+
\begin{bmatrix}
-1-\jj \mu&-z
\\
z&-1-\jj \mu
\end{bmatrix}\Psi+J(V_0-(\partial_xV_1^*))\Psi + J(V_1-V_1^*)\partial_x\Psi=0
\end{align}
and setting
$
F
=\begin{bmatrix}\partial_x\Psi\\\Psi\end{bmatrix}
$,
we rewrite
\eqref{ddpsi} as
\[
 \partial_xF=
 \begin{bmatrix}
 - J(V_1-V_1^*)&-A(z,\mu)-J(V_0-(\partial_xV_1^*))\\
 I_2&0_2
\end{bmatrix}F,
\]
where
\[
A(z,\mu)=\begin{bmatrix}
-1-\jj\mu&-z
\\
z&-1-\jj\mu
\end{bmatrix};
\]
the asymptotics on $\Psi$
are equivalent to the following
asymptotics on $F$:
\[
 F(x,z,\mu)
=F_k^0(x,z,\mu)(1+o(1)),
\qquad
x\to+\infty.
\]
We note that 
\[
 \partial_xF_k^0=
H(z,\mu)F_k^0,
\]
where
\[
H(z,\mu)=
\begin{bmatrix}
0_2&-A(z,\mu)\\
I_2&0_2
\end{bmatrix}.
\]
Then
$f_k(x,z,\mu)=F_k(x,z,\mu)-F_k^0(x,z,\mu)
\in\C^4$
has to satisfy
\begin{align}
 f_k(x)&=-\int_x^\infty e^{(x-y)H(z,\mu)}
  \begin{bmatrix}
 - J(V_1(y)-V_1^*(y))&J(\partial_xV_1^*)(y)-JV_0(y)\label{Eq:FirstLineJost}\\
 0_2&0_2
\end{bmatrix}
f_k(y,z,\mu)\,\mathrm{d}y
\\
&\quad
-\int_x^\infty e^{(x-y)H(z,\mu)}\begin{bmatrix}
 - J(V_1(y)-V_1^*(y))&J(\partial_xV_1^*)(y)-JV_0(y)\\
 0_2&0_2
\end{bmatrix}F_k^0(y,z,\mu)\,\mathrm{d}y.\label{Eq:SecondLineJost}
\end{align}
We note that under the assumptions of the lemma
\[
\norm{e^{x H(z,\mu)}}_{\End(\C^4)}\leq M e^{-\Re\kappa_1(z,\mu) |x|},
\qquad
x\in \R;
\]
we thus have
\begin{align*}
\lefteqn{\left\|
\int_x^\infty
e^{(x-y)H(z,\mu)}
  \begin{bmatrix}
 - J(V_1(y)-V_1^*(y))&J(\partial_xV_1^*)(y)-JV_0(y)\\
 0_2&0_2
\end{bmatrix}
f_k(y,z,\mu)\,\mathrm{d}y
\right\|_{\C^4}}\\
&\leq
  M
  e^{\Re\kappa_1(z,\mu)x}\left[
  \int_x^\infty
 \max\Big\{\|V_1(y)\|_{\End(\C^2)},\|(\partial_xV_1)(y)\|_{\End(\C^2)}+\|V_0(y)\|_{\End(\C^2)}
\Big\}
\,\mathrm{d}y\right]\times\\
&\qquad\qquad\times\sup_{y\geq x}e^{-\Re\kappa_1(z,\mu)y}\left\|f_k(y,z,\mu)\right\|_{\C^4},
\end{align*}
so that the right-hand side in~\eqref{Eq:FirstLineJost}
defines
a mapping in $L^\infty\big([x_0,\infty),e^{-\Re\kappa_1(z,\mu) x}\dx\big)$;
we can ensure that
this mapping is a contraction
taking $x_0$
to be sufficiently large,
so that
\[
  M
\left[
  \int_{x_0}^\infty
 \max\Big\{\|V_1(y)\|_{\End(\C^2)},\|(\partial_xV_1)(y)\|_{\End(\C^2)}+\|V_0(y)\|_{\End(\C^2)}
\Big\}
\,\mathrm{d}y\right]<1.
\]

Similarly,
\begin{align*}
\lefteqn{\left\|
\int_x^\infty
e^{(x-y)H(z,\mu)}
  \begin{bmatrix}
 - J(V_1(y)-V_1^*(y))&J(\partial_xV_1^*)(y)-JV_0(y)\\
 0_2&0_2
\end{bmatrix}
F_k^0(y,z,\mu)\,\mathrm{d}y
\right\|_{\C^4}}\\
&\leq
  M
  e^{\Re \kappa_1(z,\mu)x}
\sup_{y\geq x}e^{-\Re\kappa_k(z,\mu)y}\left\|F_k^0(y,z,\mu)\right\|_{\C^4}
\times
\\
&
\qquad
\times
 \int_x^\infty
e^{
(\Re\kappa_k(z,\mu)-\Re\kappa_1(z,\mu))
y}
 \max\Big\{\|V_1(y)\|_{\End(\C^2)},
 \|(\partial_xV_1)(y)\|_{\End(\C^2)}+\|V_0(y)\|_{\End(\C^2)}
\Big\}\dy
.
\end{align*}
Hence,
the term in~\eqref{Eq:SecondLineJost}
belongs to $L^\infty\big([x_0,\infty),e^{-\Re\kappa_1(z,\mu) x}\dx\big)$.
This defines
$f_k(x,z,\mu)$
for $x\ge x_0$.
The functions $f_k(x,z,\mu)$
then extend globally to
$x\in\R$ as solutions of a globally defined linear problem.

Finally, we define
$\theta_k^{+}(x,z,\mu)=
\Psi_k^0(x,z,\mu)+f_k^{(2)}(x,z,\mu)$,
with
$f_k^{(2)}(x,z,\mu)\in\C^2$ the second
component of $f_k(x,z,\mu)\in\C^4$.

The asymptotics~\eqref{asymptotics-both-c-plus} follow from~\eqref{Eq:FirstLineJost}--\eqref{Eq:SecondLineJost} noting that the integrals
of the matrix components
are $o(1)$ as $x\to\infty$.

The last claim follows from the continuous dependence of $F^0_k$ and the Picard fixed point.
\end{proof}

\begin{remark}
\label{Rem:Conditions}
In the applications of
Lemma~\ref{Lem:JostPertubed}, we consider
$V_0(x)$ and $V_1(x)$ equivalent to some $Ce^{-2|x|}$ and $\partial_xV_1$ equivalent to some $Cxe^{-2|x|}$ at $\pm\infty$. Therefore the conditions~\eqref{Eq:ConditionPlus} and~\eqref{Eq:ConditionMinus}, for $k\in\{1,2,3,4\}$, may induce some restrictions on $z$.

Condition~\eqref{Eq:ConditionPlus} can be rewritten as $\Re\kappa_k(z,\mu)-\Re\kappa_1(z,\mu)<2$. For $k=1$, there is no restriction. For $k=2$ or $3$, for 
$z=\jj (1+\lambda^2)$, $\lambda\in\R$, and
$\mu=0$ this imposes $\lambda^2<2$ and $z\in \jj[1,3)$. Note that if $z\in\C^{+}$ with $\Im z$ close to $1$, 
$\Re z$ and $\mu$ small,
Condition~\eqref{Eq:ConditionPlus} is also satisfied. For $k=4$, there is no $\lambda\in \R$ such that $z=\jj(1+\lambda^2)$ satisfies $\Re\kappa_4(z,\mu)-\Re\kappa_1(z,\mu)<2$ when $\mu=0$.

In the applications, Lemma~\ref{Lem:JostPertubed} does not provide the existence of growing Jost solutions.
\end{remark}

The following assertion provides the existence of growing Jost solutions under the condition that the bounded ones exist.
\begin{lemma}
Let $\mu\in\R$ and $z\in\C$ such that $\Im(z)\in (1,3)$ and
$|\Re\kappa_2(z,\mu)|\leq -\Re\kappa_1(z,\mu)$ as in Lemma \ref{Lem:JostPertubed}. Let $\calA_\mu:=\calA_{0,\mu}+V$,
with
\begin{equation}
V(x)=V_0(x)
+V_1(x)\p_x-\p_x\circ V_1(x)^*,
\qquad
x\in\R,
\end{equation}
and $V_0,\,V_1\in\mathscr{S}(\R,\End(\C^2))$.

If~\eqref{Eq:ConditionPlus} holds,
then, for $z$ sufficiently close to $\jj$, any solution $\tilde{\Psi}_4$ to $(\calA_\mu-z)\tilde{\Psi}_4=0$ with $z\neq \jj$
such that
${\tilde F}_4
=\begin{bmatrix}\partial_x\tilde{\Psi}_4
\\\tilde{\Psi}_4\end{bmatrix}$
is linearly independent of $F_1$, $F_2$ and $F_3$ from Lemma~\ref{Lem:JostPertubed},
is unbounded as $x\to +\infty$.

If~\eqref{Eq:ConditionMinus} holds,
then, for $z$ sufficiently close to $\jj$, any solution $\tilde{\Psi}_1$ to $(\calA_\mu-z)\tilde{\Psi}_1=0$ with $z\neq \jj$
such that
${\tilde F}_1
=\begin{bmatrix}\partial_x\tilde{\Psi}_1
\\\tilde{\Psi}_1\end{bmatrix}$ is linearly independent of $F_2$, $F_3$ and $F_4$ from Lemma~\ref{Lem:JostPertubed},
is unbounded as $x\to -\infty$.
\end{lemma}
\begin{proof}
 Again, by symmetry, we only consider $x\to +\infty$ in the proof.
 We use the notations of the proof of Lemma~\ref{Lem:JostPertubed}.
 Let $v_0\in\C^4$ be
 a vector independent of $F_1(0)$, $F_2(0)$ and $F_3(0)$ and denote ${\tilde F}_4
=\begin{bmatrix}\partial_x\tilde{\Psi}_4
\\\tilde{\Psi}_4\end{bmatrix}$
where $\tilde{\Psi}_4$ is
the global solution to $(\calA_\mu -z)\tilde{\Psi}_4=0$. 

 Let $W$ be the determinant of $F_1$, $F_2$, $F_3$ and $\tilde{F}_4$; then
 \[
  W(t)=e^{-\int_0^t2\Re{\rm Tr}(JV_1(y))\dy}W(0).
 \]
 Due to the integrability of $V_1$,
 one has $W(t)\to W_\infty:=e^{-\int_0^{+\infty}2\Re{\rm Tr}(JV_1(y))\dy}W(0)\neq0$
 as $t\to+\infty$.
 Consider the linear form $G\in\C^4\mapsto \det(F_1^0(0,z), F_2^0(0,z), F_3^0(0,z), G)$,
 there exists $\tilde{G}_4$ normalized and orthogonal to
 $\{F_1^0(0,z), F_2^0(0,z), F_3^0(0,z)\}$
 such that
 \[
  \det(F_1^0(0,z), F_2^0(0,z), F_3^0(0,z), G)=\big\langle \tilde{G}_4,G\big\rangle_{\C^4}
 \]
 (so $ \det(F_1^0(0,z), F_2^0(0,z), F_3^0(0,z), \tilde{G_4})=1$).
 With the asymptotics of $F_1$,
 $F_2$ and $F_3$, there exist $a_1$, $a_2$ and $a_3$ defined on $\R^{+}$,
 such that
 \[
 \tilde{F}_4(x)\sim W_\infty \tilde{G}_4 e^{-\kappa_1(z,\mu)x}+ \sum_{k=1}^3 a_k(x)F_k^0(x,z) ,\quad x\to +\infty.
 \]
 Therefore, taking the coupling with $\tilde{G}_4$,
 we conclude that $\tilde{F}_4$ is not bounded as $x\to +\infty$.

Note that
the orthogonality of
\[
\tilde{G}_4=\begin{pmatrix}
    G_4^1\\
    G_4^2\\
    G_4^3\\
    G_4^4
   \end{pmatrix}
  \]
to  $\{F_1^0(0,z), F_2^0(0,z), F_3^0(0,z)\}$
implies that $|G_4^3|^2+|G_4^4|^2\neq 0$ and thus
$\tilde{\Psi}_4$, the last $\C^2$-component of $\tilde{F}_4$,
is not bounded, which concludes the proof.
\end{proof}

\section{The Sommerfeld radiation condition}
\label{sect-Sommerfeld}

In this section, we derive asymptotics of virtual states at infinity.
Since virtual states may become eigenvalues under an arbitrarily small perturbation,
these asymptotics
match either outgoing or incoming plane
waves.
This idea can be traced back to
the radiation condition
due to Ignatowsky~\cite{ignatowsky1905reflexion}
and
Sommerfeld~\cite{sommerfeld1912greensche}.

\begin{lemma}
\label{lemma-no-vl-a-appendix}
Let
\[
\calA=J(1-\Delta+V):\;
L^2(\R,\C^2)
\to
L^2(\R,\C^2),
\qquad
\dom(\calA)
=H^2(\R,\C^2),
\]
with
$J
=\begin{pmatrix}0&1\\-1&0\end{pmatrix}$,
and assume that
\begin{equation*}
V=V_0
+V_1\p_x-\p_x\circ V_1^*
,
\end{equation*}
with
$V_0,\,V_1\in\mathscr{S}(\R,\End(\C^2))$
and with $V_0$
selfadjoint. Let $\Xi$ be the normalized eigenvector of $J$ corresponding to eigenvalue $\jj$. Fix $z_0=i\lambda$ with $\lambda>1$ and suppose that $z_0$ is a virtual level of $\calA$ relative to $(L^2_s,L^2_{-s},\mathbb C_+)$ for $s>1$. Let $\Psi\in L^2_{-s}$ be a corresponding virtual state. Then there exist $c_+,c_-\in\mathbb C$ such that 
    $$
        \Psi(x)= e^{\mp\jj\sqrt{\lambda-1}x}(c_\pm\Xi+o(1)),\quad x\to\pm\infty
    $$
along with its derivative
    $$
        \partial_x\Psi(x)=\mp\jj\sqrt{\lambda-1}e^{\mp\jj\sqrt{\lambda-1}x}(c_\pm\Xi+o(1)),\quad x\to\pm\infty.
    $$
In particular, if $z_0$ is a genuine (non-$L^2$) virtual level, then at least
one of $c_\pm$ is nonzero.
\end{lemma}
\begin{proof}
    From \cite[Theorem 2.5]{virtual-levels}, we have that 
        $$
            \Psi=-R_0^{+}(z_0)JV\Psi.
        $$
    For the sake of notational simplicity, set $k=\sqrt{\lambda-1}$ and $\gamma=\sqrt{\lambda+1}$. Writing $P_\pm=\frac12(I_2\mp\jj J)$, we can express the kernel of $R_0^{+}(z_0)$ as
        $$
            R_0^{+}(z_0)(x,y)=-\frac{e^{-\jj k|x-y|}}{2k}P_++\frac{\jj e^{-\gamma|x-y|}}{2\gamma}P_-.
        $$
    Combining this with the previous equation and isolating the $P_+$ component yields the two integrals
        $$
            \int_{-\infty}^xe^{-\jj k(x-y)}(P_+JV\Psi)(y)\dy+\int_x^\infty e^{-\jj k(y-x)}(P_+JV\Psi)(y)\dy.
        $$
    The first integral we write as
        $$
            \int_{-\infty}^xe^{-\jj k(x-y)}(P_+JV\Psi)(y)\dy=e^{-\jj kx}\int_{\mathbb R}e^{\jj ky}(P_+JV\Psi)(y)\dy-e^{-\jj kx}\int_x^{\infty}e^{\jj ky}(P_+JV\Psi)(y)\dy.
        $$
    Since $\Psi\in L^2_{-s}$ is a virtual state and $V_0,V_1\in\mathscr{S}(\R,\End(\C^2))$, the second integral is $o(1)$ as $x\to\infty$. The same holds for the remaining integral. A similar argument shows that the $P_-$ component is also $o(1)$ as $x\to\infty$. Noting that $P_+Jv=\jj\langle\Xi,v\rangle_{\mathbb C^2}\Xi$ for any $v\in\mathbb C^2$, we define
        $$
            c_+:=\frac1{2k}\int_{\mathbb R}e^{\jj ky}\langle \Xi,(P_+JV\Psi)(y)\rangle_{\mathbb C^2}dy
        $$
therefore yielding the first claim. The $x\to-\infty$ case is analogous with
        $$
            c_-:=\frac1{2k}\int_{\mathbb R}e^{-\jj ky}\langle\Xi,(P_+JV\Psi)(y)\rangle_{\mathbb C^2}dy
        $$
    as well as the derivatives. 

    Now suppose $z_0$ is a genuine (non-$L^2$) virtual level and, by way of contradiction, suppose that $c_+=c_-=0$. The $o(1)$ terms, in both directions, can be shown to decay like $\langle x\rangle^{-2}$, hence $\Psi\in L^2$. This contradicts the assumption
    that $z_0$ is a genuine virtual level.
\end{proof}

\section{LAP estimates
for the resolvent of a perturbed
operator at a threshold}
\label{app-12}

If the Schr\"odinger operator
is perturbed so that the virtual level
disappears, then the LAP estimates
on the resolvent are regained.
We are going to show that generically
the resolvent estimates behave like
$O(\tau^{-1})$,
where $\tau$ is a perturbation parameter.

\begin{lemma}
\label{lemma-12}
Let
\[
A(\tau)=-\Delta+V+W(\tau):\;L^2(\R,\C)
\to L^2(\R,\C),
\qquad
\dom(A(\tau))=H^2(\R,\C),
\qquad
\tau\in[0,1],
\]
with $V(x)$, $W(x,\tau)$,
and $\p_\tau W(x,\tau)$
real-valued,
even and from the Schwartz class
in $x$
for each $\tau\in[0,1]$,
with
$W\at{\tau=0}=0$,
be a family of selfadjoint operators
such that
$A(0)$ has a virtual level
at $z_0=0$
of rank one,
with virtual state $\theta$,
and assume that
$\lanle\theta,\p_\tau W\at{\tau=0}\theta\ranle
\ne 0$.
Then
for any $\Lambda>0$
there is
$C>0$ and
$\tau_0\in(0,1]$ such that
\[
\norm{(A(\tau)-z
\pm 0\jj
)^{-1}}_{L^2_s\to L^2_{-s}}
\le\frac{C}{\tau},
\qquad
z\in[0,\Lambda],
\quad
\tau\in(0,\tau_0).
\]
\end{lemma}

\begin{proof}
Let $\zeta\in\overline{\C^{+}}$
be such that
$z=\zeta^2$.
Let $\theta_\pm(x,\zeta,\tau)$
be the Jost solutions
to the equation
\[
\zeta^2 u(x)
=-\p_x^2 u(x)+(V(x)+W(x,\tau))u(x),
\qquad
x\in\R,
\]
that satisfy the
asymptotics
\[
\theta_\pm(x,\zeta,\tau)
\sim e^{\pm \jj\zeta x},
\qquad
x\to\pm\infty.
\]
Due to our assumptions
on $V$ and $W(\tau)$,
these Jost solutions
are differentiable functions
of $x$, $\tau$, and $\zeta$
and satisfy
\[
\theta_{-}(x,\zeta,\tau)
=
\theta_{+}(-x,\zeta,\tau),
\qquad
x\in\R,
\quad
\zeta\in\overline{\C^{+}},
\quad
\tau\in[0,1].
\]

\noindent
{\it Step 1.\ }
Let us show that
the Wronskian of $\theta_\pm(x,\zeta,\tau)$,
\[
w(\zeta,\tau)
:=
w\{\theta_+(x,\zeta,\tau),\theta_-(x,\zeta,\tau)\},
\qquad
\zeta\in\R,
\quad
\tau\in[0,1],
\]
is nonzero for $\zeta\in\R\setminus\{0\}$
and any $\tau\in[0,1]$.
As in Lemma~\ref{lemma-no-vl-a}
(cf. \eqref{def-m}),
given any solution
$\psi\in C^2(\R)$
to $(A-\zeta^2)\psi=0$,
with some $\zeta\in\R$,
the quantity
\begin{align}\label{def-m-2}
M(\psi)=\Re(\psi(x)^*(-\jj\p_x)\psi(x))
\end{align}
does not depend on $x$:
\[
\p_x
\Re(\bar\psi(-\jj\p_x)\psi)
=\Re(
-\jj\p_x\bar\psi\p_x\psi
-\jj\bar\psi\p_x^2\psi)
=\Re(
-\jj\p_x\bar\psi\p_x\psi
-\jj\bar\psi(V+W(\tau)-\zeta^2)\psi)
=0.
\]
Since
\begin{equation}\label{mmm}
M(\theta_\pm)(\zeta,\tau)
=\lim_{x\to\pm\infty}
\Re
\big(
\theta_\pm(x,\zeta)^*
(-\jj\p_x)\theta_\pm(x,\zeta)
\big)
=\pm\zeta,
\end{equation}
we see that
$\theta_+(x,\zeta,\tau)$ and $\theta_-(x,\zeta,\tau)$
are linearly independent 
if $\zeta\ne 0$,
hence
\begin{align}\label{hen}
w(\zeta,\tau)\ne 0
\qquad
\mbox{for}
\quad
\zeta\in\R\setminus\{0\},
\quad
\tau\in[0,1].
\end{align}

\medskip

\noindent
{\it Step 2.}
Let us show that
since $z_0=0$ is a virtual level
at $\tau=0$,
the Wronskian
$w\{\theta_+,\theta_-\}(\zeta,\tau)$
satisfies
\[
\Im
\p_\zeta
w\{\theta_+,\theta_-\}\at{\zeta=0,\,\tau=0}
=\pm 2.
\]
Taking into account
\eqref{mmm},
we have:
\begin{equation}\label{m-is-zeta}
M(\theta_+)\at{\tau=0}
=\Re\big(
-\jj\overline{\theta_+}
\p_x\theta_+\at{x=0,\,\tau=0}
\big)
=
\lim_{x\to+\infty}M(\theta_+)\at{\tau=0}
=
\zeta,
\quad
\zeta\in\R.
\end{equation}
Applying the $\zeta$-derivative
to \eqref{m-is-zeta}
at $\zeta=0$,
we have:
\begin{align}
\label{is-one}
1&=
\Re\big(
-\jj\overline{\theta_+}
\p_x\p_\zeta\theta_+
-\jj
\p_\zeta\overline{\theta_+}
\p_x\theta_+
\big)
\at{x=0,\,\zeta=0,\,\tau=0}
=
\Im\big(
\theta_+
\p_x\p_\zeta\theta_+
-\p_\zeta\theta_+
\p_x\theta_+
\big)
\at{x=0,\,\zeta=0,\,\tau=0}
.
\end{align}
Above, we took into account
that
$\theta_\pm\at{\zeta=0}$
are real-valued,
and so are
both $\theta_\pm\at{\zeta=0}$
and $\p_x\theta_\pm\at{\zeta=0}$.
Indeed,
both $\theta_+(x,0,0)$ and
$\overline{\theta_+(x,0,0)}$ satisfy the same
equation and have the same asymptotics
at $+\infty$,
\[
\lim\sb{x\to+\infty}
\theta_+(x,0,0)
=1
=\lim\sb{x\to+\infty}
\overline{\theta_+(x,0,0)},
\]
and hence coincide;
similarly for $\theta_-$.

Since $V(x)$ and $W(x,\tau)$ are even
in $x$,
$\theta_+(x,0,0)$
is either odd or even
(due to the symmetry,
if $\theta(x)$ is a virtual state, then so is
$\tilde\theta(x)=\theta(-x)$;
since the space of
$L^\infty$-solutions is one-dimensional,
either of
$\theta(x)\pm\theta(-x)$
equals zero).
This leads to the following two cases:
\begin{align}
\label{c2}
&
\theta_+(0,0,0)
=0,
\qquad
\p_x\theta_+(0,0,0)
\in\R\setminus\{0\}
\qquad
\mbox{($\theta_+(x,0,0)$ is odd)};
\\[1ex]
\label{c1}
&
\theta_+(0,0,0)
\in\R\setminus\{0\},
\qquad
\p_x\theta_+(0,0,0)
=0
\qquad
\mbox{($\theta_+(x,0,0)$ is even}).
\end{align}
We note that
one of the two terms in the brackets
in the right-hand side of \eqref{is-one}
is zero.

Taking into account that
$\theta_-(x,\zeta,0)=\theta_+(-x,\zeta,0)$
and
$\p_x\theta_-(x,\zeta,0)
=-\p_x\theta_+(-x,\zeta,0)$,
we have:
\begin{align*}
w\{\theta_{+},\theta_{-}\}\at{\tau=0}
&=
\big(
\theta_{+}
\p_x\theta_{-}
-\p_x\theta_{+}
\theta_{-}
\big)\at{x=0,\,\tau=0}
=
-2
\theta_{+}
\p_x\theta_{+}
\at{x=0,\,\tau=0}.
\end{align*}
Applying
the $\zeta$-derivative to the above relation
and taking the imaginary part
leads to
\begin{align}
\Im
\p_\zeta
w\{\theta_+,\theta_-\}
\at{\zeta=0,\,\tau=0}
&=
-2\Im
\big(
\theta_+\p_\zeta\p_x\theta_+
+
\p_\zeta
\theta_+\p_x\theta_+
\big)
\at{x=0,\,\zeta=0,\,\tau=0},
\end{align}
which equals
$\pm 2$
in view of \eqref{is-one}
whether $\theta_+(x,0,0)$
is odd or even
(whether \eqref{c2}
or \eqref{c1} is satisfied
hence either
the first
or the second
term in the brackets
in the right-hand side of \eqref{is-one},
respectively,
is zero).

\medskip

\noindent
{\it Step 3.\ }
Let us now show that
\begin{align}\label{psw0}
\p_\tau w\{\theta_+,\theta_-\}
(\zeta,\tau)\at{\tau=0,\,\zeta=0}
=\lanle
\theta_+,
\p_\tau W\at{\tau=0}
\theta_-\ranle\in\R\setminus\{0\}.
\end{align}
Below, all the quantities
are considered at $\zeta=0$.
One has:
\begin{align}
\label{psw}
\p_\tau w
=\p_\tau w\{\theta_+,\theta_-\}
=w\{\p_\tau\theta_+,\theta_-\}
+
w\{\theta_+,\p_\tau\theta_-\};
\end{align}
we note that
while the left-hand side
is $x$-independent,
the terms
in the right-hand side
do depend on $x$
(since $\p_\tau\theta_\pm$
are not necessarily solutions to
$\zeta^2 u=(-\Delta+V+W)u$).
Using the relations
\[
\p_x^2\theta_\pm=(V+W)\theta_\pm,
\qquad
\p_x^2\p_\tau\theta_\pm
=(V+W)\p_\tau\theta_\pm
+\theta_\pm\p_\tau W
,
\quad
x\in\R,
\quad
\zeta\in\R,
\quad
\tau\in[0,1],
\]
we derive for each $x\in\R$:
\begin{align*}
\p_x w\{\theta_+,\p_\tau\theta_-\}
\at{\zeta=0,\,\tau=0}
&
=\theta_+\p_x^2\p_\tau\theta_-\at{\zeta=0,\,\tau=0}
-\p_x^2\theta_+\p_\tau\theta_-\at{\zeta=0,\,\tau=0}
=\theta_+\theta_-\p_\tau W\at{\zeta=0,\,\tau=0}
,
\\[1ex]
\p_x w\{\p_\tau\theta_+,\theta_-\}
\at{\zeta=0,\,\tau=0}
&
=-\theta_+\theta_-
\p_\tau W\at{\zeta=0,\,\tau=0}
;
\end{align*}
therefore, fixing $x\in\R$
and also taking into account that
both
$\p_\tau\theta_\pm(x,0,\tau)$
and
$\p_x\p_\tau\theta_\pm(x,0,\tau)$
vanish as $x\to\pm\infty$
(since $\lim_{x\to\pm \infty}\theta_\pm(x,0,\tau)=1$)
and $\theta_\pm\at{\tau=0} \in L^\infty$,
we arrive at
\[
w\{\theta_+,\p_\tau\theta_{-}\}(x,0,0)
=\int_{-\infty}^x
\theta_+\theta_-
\p_\tau W\at{\zeta=0,\,\tau=0}
\dy,
\]
\[
w\{\p_\tau\theta_{+},\theta_-\}(x,0,0)
=\int_x^{+\infty}
\theta_+\theta_-
\p_\tau W\at{\zeta=0,\,\tau=0}
\dy;
\]
then \eqref{psw}
leads to
\eqref{psw0}.
We note that the conclusion that
$\theta_+(x,\zeta,\epsilon)$
is differentiable in $\tau$
and that
\[
\lim_{x\to+\infty}
\p_\tau\theta(x,0,\tau)
=0
\]
can be proved by the standard
recurrent construction
of $\theta_+$
via the series
$\theta_{+}
=\sum_{n\in\N_0}\theta_{+,\,n}$,
with
\[
 \theta_{+,\,n+1}(x,0,\tau )
 =
 \int_x^{+\infty}(y-x)(V(y)+W(y,\tau))\theta_{+,\,n}(y,0,\tau)\dy,
 \qquad
 n\in\N_0,
 \]
 with $\theta_{+,\,0}(x,0,\tau)=1$,
and proving differentiability
at each step 
and the resulting series of derivatives is convergent exactly as the series $\theta_{+}
=\sum_{n\in\N_0}\theta_{+,\,n}$ is. The differentiability in $x$ and the limits as $x$ tends to $+\infty$ are then immediate by-products.

\medskip

\noindent
{\it Step 4.\ }
Let us summarize our results.
We know that
$w(\zeta,\tau)$ does not vanish
for any $\tau\ge 0$ and $\zeta\in\R\setminus\{0\}$,
$w(0,0)=0$,
$\Im(\p_\zeta w\at{\tau=0,\,\zeta=0})=\pm
2$,
and
$\p_\tau w\at{\tau=0,\,\zeta=0}\in\R\setminus\{0\}$.
Let us show that
there is $c>0$
and $\tau_0>0$
such that
\begin{align}\label{sdf}
\abs{w(\zeta,\tau)}\ge c \tau,
\qquad
\zeta\in[-\sqrt{\Lambda},\sqrt{\Lambda}],
\quad
\tau\in[0,\tau_0].
\end{align}
The Jacobian of
the mapping
$\R^2\to\R^2$,
$(\zeta,\tau)\mapsto (\Re w,\Im w)$,
$(0,0)\mapsto(0,0)$
at the point $(0,0)$ is given by
$\begin{bmatrix}\Re \p_\tau w\at{(0,0)}&
\Re\p_\zeta w\at{(0,0)}
\\
0&
\Im\p_\zeta w\at{(0,0)}
\end{bmatrix}$.
We note that
the lower left $0$ is due to
the fact that
$\theta_\pm\at{\zeta=0}$ are real-valued,
hence so is $w\at{\zeta=0}$.
Since the diagonal entries are nonzero,
this mapping is ``bounded from below''
for $(\zeta,\tau)\in\mathbb{B}^2_{2\tau_0}$
with $\tau_0\in(0,1)$ sufficiently small:
there is $\varkappa>0$ such that
\begin{align}\label{near}
\abs{w(\zeta,\tau)}\ge \varkappa(\abs{\tau}+\abs{\zeta}),
\qquad
(\zeta,\tau)\in\mathbb{B}^2_{2\tau_0}.
\end{align}
Due to \eqref{hen} and the continuity of
$w(\zeta,\tau)$
in $\tau\in[0,1]$ and $\zeta\in\R$,
for any
$\Lambda\ge 1$
one has
\begin{align}\label{away}
\inf_{\tau\in[0,\tau_0],\,
\tau_0\le \abs{\zeta}\le
\sqrt{\Lambda}
}
\abs{w(\zeta,\tau)}
>0.
\end{align}
Relations
\eqref{near} and \eqref{away}
lead to \eqref{sdf}.

Since the integral kernel
of the resolvent
is given by
    \[
K(x,y,\zeta,\tau)
=
\frac{1}{w\{
\theta_+,
\theta_-
\}(\zeta,\tau)}
\begin{cases}
\theta_-(x,\zeta,\tau)\theta_+(y,\zeta,\tau),
&x\le y,
\\
\theta_+(x,\zeta,\tau)\theta_-(y,\zeta,\tau),
&x\ge y,
\end{cases}
\]
with
$\abs{\theta_\pm(x,\zeta,\tau)}
\le C\langle x_\mp\rangle$
(with some $C>0$
independent of $x\in\R,\,
\tau\in[0,1],\,\zeta\in\overline{\C^{+}}$)
and with $w$ satisfying
\eqref{sdf},
the proof follows.
\end{proof}

\bigskip
\bigskip
\bigskip

\noindent
{\sc Acknowledgements.}
This research has been funded in whole or in part by the French National Research Agency (ANR) as part of the QuBiCCS project `` https://doi.org/10.67599/ANR-24-CE40-3008 ".
This work was supported by a grant from the Simons Foundation (851052, A.C.).

For the purpose of its open access publication, the author/rights holder applies a CC-BY open access license to any article/manuscript accepted for publication (AAM) resulting from that submission.

\bigskip
\bigskip
\bigskip

\noindent
{\sc AI use statement.}
This paper was written by the authors, and no part of it was generated by AI. OpenAI's ChatGPT 6.2 Astra was used to check calculations, identify potential errors in proofs, and identify typos. The authors take full responsibility for the mathematical content and final text of the manuscript.

\bibliographystyle{sima-doi}
\bibliography{bibcomech}
\end{document}